\documentclass[12pt,a4paper]{article}
\usepackage{amsmath,amssymb,amsthm,mathtools}
\usepackage[T1]{fontenc}
\usepackage{lmodern}
\usepackage{microtype}
\usepackage{tikz}
\usetikzlibrary{arrows.meta,positioning,decorations.pathreplacing,calc,patterns,shapes.geometric}
\usepackage[shortlabels]{enumitem}
\usepackage{array,booktabs,placeins,needspace}
\usepackage[numbers,square,sort&compress]{natbib}
\usepackage{xcolor}
\usepackage[a4paper,left=19.5mm,right=19.5mm,top=17.5mm,bottom=17.5mm,headheight=14.5pt]{geometry}
\usepackage{fancyhdr}
\usepackage[bottom]{footmisc}
\usepackage{hyperref}
\newcommand{\bibdoi}[1]{\url{https://doi.org/#1}}
\usepackage{bookmark}
\usepackage{aliascnt}
\usepackage[capitalise,nameinlink,noabbrev]{cleveref}
\numberwithin{equation}{section}
\theoremstyle{plain}
\newtheorem{theorem}{Theorem}[section]
\newaliascnt{lemma}{theorem}
\newtheorem{lemma}[lemma]{Lemma}
\aliascntresetthe{lemma}
\newaliascnt{proposition}{theorem}
\newtheorem{proposition}[proposition]{Proposition}
\aliascntresetthe{proposition}
\newaliascnt{corollary}{theorem}
\newtheorem{corollary}[corollary]{Corollary}
\aliascntresetthe{corollary}

\theoremstyle{definition}
\newaliascnt{definition}{theorem}

\aliascntresetthe{definition}

\theoremstyle{remark}
\newaliascnt{remark}{theorem}

\aliascntresetthe{remark}

\numberwithin{figure}{section}
\crefname{definition}{Definition}{Definitions}
\crefname{remark}{Remark}{Remarks}
\newcommand{\keywords}[1]{\par\noindent\textbf{Keywords.} #1}
\allowdisplaybreaks[2]

\definecolor{ReferenceBlue}{HTML}{1752A2}
\definecolor{curvegreen}{HTML}{246149}
\definecolor{curverust}{HTML}{A14E23}
\definecolor{curveplum}{HTML}{704883}
\definecolor{PaperMuted}{HTML}{515B55}
\definecolor{PaperRule}{HTML}{C5D1CA}
\colorlet{continuum}{curvegreen!11}
\tikzset{
  diagram/.style={font=\small,>=Stealth,line cap=round,line join=round},
  axis/.style={->,draw=PaperMuted},
  guide/.style={draw=PaperRule!60!PaperMuted,densely dotted},
  primary/.style={draw=curvegreen,line width=1pt},
  secondary/.style={draw=curverust,line width=1pt,dashed},
  tertiary/.style={draw=curveplum,line width=1pt,dash dot}
}

\DeclareMathOperator{\sech}{sech}
\title{\textbf{Two Growing Modes and Intersecting Spectral Figure Eights in Two-Layer Water Waves}}
\author{Zhibo Hou\textsuperscript{1},\quad Liang Li\textsuperscript{2},\quad and Quan Wang\textsuperscript{3,*}\\[4pt]
  \small \textsuperscript{1}School of Science, Xihua University, Chengdu 610039, China\\
  \small \textsuperscript{2}School of Mathematics, Guangxi University, Nanning 530004, China\\
  \small \textsuperscript{3}College of Mathematics, Sichuan University, Chengdu 610065, China}
\date{}
\hypersetup{
  colorlinks=true,
  linkcolor=ReferenceBlue,
  citecolor=ReferenceBlue,
  urlcolor=ReferenceBlue,
  filecolor=ReferenceBlue,
  pdfauthor={Zhibo Hou, Liang Li, Quan Wang},
  pdftitle={Two Growing Modes and Intersecting Spectral Figure Eights in Two-Layer Water Waves},
  pdfsubject={Longitudinal spectrum of surface and internal gravity waves},
  bookmarksdepth=2,
  pdfkeywords={Benjamin--Feir instability, two-layer Euler equations, surface and internal modes, constant vorticity, density boundary}
}

\makeatletter
\renewcommand{\section}{\@startsection{section}{1}{\z@}%
   {-2.5ex \@plus -.7ex \@minus -.2ex}{1.05ex \@plus .2ex}%
   {\normalfont\Large\bfseries}}
\renewcommand{\subsection}{\@startsection{subsection}{2}{\z@}%
   {-2.05ex \@plus -.6ex \@minus -.2ex}{.75ex \@plus .2ex}%
   {\normalfont\large\bfseries}}
\renewcommand{\subsubsection}{\@startsection{subsubsection}{3}{\z@}%
   {-1.75ex \@plus -.45ex \@minus -.2ex}{.55ex \@plus .15ex}%
   {\normalfont\normalsize\bfseries}}
\makeatother
\AtBeginDocument{%
  \setlength{\abovedisplayskip}{8pt plus 2pt minus 4pt}%
  \setlength{\belowdisplayskip}{8pt plus 2pt minus 4pt}%
  \setlength{\abovedisplayshortskip}{3pt plus 2pt minus 1pt}%
  \setlength{\belowdisplayshortskip}{3pt plus 2pt minus 1pt}%
  \setlength{\jot}{3pt}%
}

\usepackage{mathrsfs}
\DeclareMathOperator{\csch}{csch}
\DeclareMathOperator{\diag}{diag}
\newcommand{\avg}[1]{\langle #1\rangle}

\begin{document}
\maketitle
\begingroup
\renewcommand{\thefootnote}{}
\setlength{\footnotemargin}{0pt}
\footnotetext[0]{%
  \textsuperscript{1}\,\href{mailto:houzhibo@mail.xhu.edu.cn}{\nolinkurl{houzhibo@mail.xhu.edu.cn}}\\
  \textsuperscript{2}\,\href{mailto:liliang18781904610@163.com}{\nolinkurl{liliang18781904610@163.com}}\\
  *Corresponding author: \href{mailto:xihujunzi@scu.edu.cn}{\nolinkurl{xihujunzi@scu.edu.cn}}%
}
\endgroup
\vspace{-2.5em}

\begin{abstract}
We consider small periodic Euler waves in two fluid layers, each of constant
density and vorticity. A surface mode and an internal mode can grow at the
same Floquet exponent. For pure gravity and equal Bernoulli offsets, every
exterior long-wave collision opens toward instability once the upper depth
exceeds an absolute threshold, independent of the admissible densities,
shears and lower depth. The internal instability band can be any prescribed
positive multiple of the one-fluid deep-water band to leading order. For a
multiple greater than one, the infimum, over the open one-fluid band, of the ratio of
the internal growth rate to the one-fluid growth rate is asymptotic to an explicit constant times
$D^{5/4}$ for $0<s^2\le D^{-N/2}$ and $N$ sufficiently large. Here $D$ is
the upper depth in carrier units and $s$ the surface amplitude. In a second
regime, the two spectral figure eights intersect transversely at eight points.
We prescribe the two positive intersection heights relative to the carrier tip
and calculate the asymptotic area of the parameter region with eight intersections. With interfacial tension, we construct a flat
current whose phase speeds are real at every wave number and whose bifurcating
Stokes waves have both growing modes. Varying the tension about its unique
neutral value with nondegenerate long-wave splitting opens an instability
interval at finite wave number. Its width is proportional to the change in
tension. At the neutral value, the internal band separates from zero when
$s^2$ is of order $\sqrt r$, where $r$ is the density ratio.

\end{abstract}

\begingroup
\small
\setcounter{tocdepth}{2}
\hypersetup{linkcolor=blue}
\tableofcontents
\endgroup
\medskip

\section{Introduction}\label{chap:intro}
\subsection{The density interface and the collision of long waves}
For a single fluid, Benjamin--Feir instability gives one growing mode near zero frequency at
each Floquet exponent in the instability band \citep{benfeir,whitham}. Bridges and Mielke
proved instability at finite depth \citep{bridges}, and Nguyen and Strauss treated deep
water \citep{nguyen}. Deconinck and Oliveras computed a spectral figure eight
\citep{oliveras}. Berti, Maspero and Ventura found the cutoff and described the four
eigenvalues near zero at finite and infinite depth \citep{bmvdeep,bmv}. A higher-order
coefficient determines onset at the critical depth \citep{critical}. Hsiao and Maspero
describe the eigenvalue splitting with surface tension at finite depth \citep{hsiaomaspero}.

In two layers, interface displacement couples the pressure on both sides to the free-surface
velocity. Two long-wave speeds can coincide away from the carrier group speed, and an
internal mode and a surface mode can then grow at the same Floquet exponent on the Stokes
branch. We classify the exterior collisions and compare growth at the same physical wave
amplitude.

The fluids are inviscid and incompressible, with constant densities $0<\rho_+<\rho_-$ and
constant vorticity in each layer. The bed is flat. We use the simple in-phase traveling
waves of \citep{base,common}, with equal Bernoulli offsets, positive relative speed
magnitudes, and flux and vorticity fixed in each layer along the branch. Let $g$ be gravity,
$k_0$ the carrier wave number and $d_\pm$ the laminar depths. Set $r=\rho_+/\rho_-$,
$D=k_0d_+$, $d=d_-/d_+$ and $h=k_0d_-=Dd$. The wave coefficients use $g=k_0=1$. Write
$a_s,a_+,a_-$ for the speed magnitudes at the surface and on the upper and lower sides of
the interface, $\theta=a_+/a_s$, and $\Gamma=\sqrt D\,\gamma_-$ for the scaled lower
vorticity. The amplitude $s$ is the first cosine coefficient of the free surface in the
physical horizontal coordinate.

We consider longitudinal perturbations preserving both layer vorticities, of the form
$e^{\Lambda\tau+\mathrm i\mu q}U(q)$ in the moving coordinate $q$, with time $\tau$,
$2\pi$-periodic $U$ and $-1/2<\mu<1/2$. A flat reference is \emph{locally neutral} if, for
every sufficiently small real $\mu\ne0$, all temporal eigenvalues in a fixed disk about zero
are imaginary. An \emph{exterior reference} has a stationary in-phase carrier and a double
long-wave speed with positive complementary eigenvalue of the mean boundary matrix. Write
$c_g$ for the carrier group speed and $P_0(V)$ for the flat mean determinant. For the two
speeds $V_+,V_-$ near the collision, put $D_{\rm i}=(V_+-V_-)^2/4$ and
$\chi=\partial_{s^2}D_{\rm i}(0,0)$, with arguments $(s^2,\mu^2)$. At real $\mu\ne0$,
negative $D_{\rm i}$ gives one growing mode since $\Lambda=-\mathrm i\mu V$. Set $L_D=D\coth
D-1$, $R_D=D\csch^2D$ and $t=D^{-1/2}$.

\begin{theorem}\label{th:shear-cut}
For pure gravity, put $m=1-2r$. An exterior reference at some
finite lower depth and lower vorticity exists exactly when $0<m<1$
and
\begin{equation}\label{eq:cut-budget}
 (L_D+\theta)m^2>(1-\theta^2)m+(1+\theta)^2.
\end{equation}
At each such $(D,r,\theta)$ there is a unique $\Gamma_{\rm cut}<0$.
An exterior reference exists at prescribed $\Gamma$ exactly for
$\Gamma>\Gamma_{\rm cut}$, with unique surface speed and depth
ratio $d$. The map $\Gamma\mapsto d$ is analytic and strictly
decreasing onto $(0,\infty)$, and for some $C_*>0$,
\begin{equation}\label{eq:shear-cut-pole}
 d\sim C_*/(\Gamma-\Gamma_{\rm cut})
 \qquad(\Gamma\downarrow\Gamma_{\rm cut}).
\end{equation}
Every such reference is locally neutral and bifurcates at fixed
fluxes and vorticities; $c_g$ is separated from all four mean
speeds and $P_0(c_g)<0$.

There is an absolute threshold $D_*$ such that, for $D>D_*$, every
admissible reference has $\chi<0$. This threshold is independent of
$r,\theta$ and of the lower depth $0<h<\infty$.
\end{theorem}

The classification and residue are in \Cref{sec:class-proof}. Speed separation and the
uniform sign follow from \Cref{prop:automatic-carrier,prop:all-density-sign}. The internal
splitting coefficient is also negative just above the least admissible depth $D_{\rm c}$,
where $D_{\rm c}\coth D_{\rm c}=3$. At fixed admissible $D,\theta$, a rigid-strip quadratic
determines the sign near the upper density endpoint $r_g$ of \eqref{eq:cut-budget},
uniformly in lower depth when its boundary value is nonzero. At $h\asymp(r_g-r)^3$ the
normalized splitting acquires a factor of up to $4/3$
(\Cref{prop:least-depth-sign,prop:density-edge-law}). In the remaining parameter region,
open questions are the existence of a pure-gravity finite-depth reference with $r>0$ and
$\chi=0$ at zero amplitude, and the sign of $B$ in \eqref{eq:critical-minor} at such a
reference.

\subsection{Two growing modes on a neutral current}
Equal Bernoulli offsets give $a_-^2-a_+^2=2(1-r)D$ in carrier units, hence interfacial slip
and, under pure gravity, high-frequency Kelvin--Helmholtz instability (\Cref{unit:2}). With
interfacial tension and zero free-surface tension, we construct a flat current with real
phase speeds at every wave number whose Stokes waves have both growing modes. Let $p,q_{\rm
sp}$ be the carrier dispersion and cubic coefficients, normalized so that the carrier
squared speed splitting starts with $p^2\mu^2-pq_{\rm sp}s^2/2$. Set
$\eta=\partial_{\mu^2}D_{\rm i}(0,0)$.

\begin{theorem}\label{th:neutral-two}
For each sufficiently large finite $D$ there exist $\theta>1$
arbitrarily close to one such that, for all sufficiently small
$r>0$ depending on $D,\theta$, there are positive endpoint speeds,
a finite lower depth and a positive interfacial tension with the
following properties.
\begin{enumerate}[1.,leftmargin=*]
\item The flat current has an exterior long-wave collision, zero
lower vorticity and a simple in-phase stationary carrier at wave
number $D$ in upper-depth units. The four flat phase speeds are
real for all $k>0$ and simple except at one $k_d$, where the middle
speed is double with two independent boundary displacements.
\item At these fixed fluxes, vorticities and tension, the small
even Stokes waves have two growing longitudinal eigenvalues for
every $0<|\mu|<b_{\rm both}(s)$, in carrier units, where
\[
 b_{\rm both}(s)=|s|\sqrt{\min\{q_{\rm sp}/(2p),-\chi/\eta\}}
                   +O(|s|^3).
\]
\end{enumerate}
The reference is fixed before $s$ is chosen. For these endpoint speeds,
this is the unique tension for which all flat phase speeds are real at
every wave number and the real long-wave splitting is nondegenerate.
This spectral statement concerns exponential growth. Uniform bounds in
time at a multiple frequency would require a separate estimate.
\end{theorem}

\Cref{sec:neutral-current} gives the construction. Detuning opens one interval of nonreal
flat speeds near $k_d$ (\Cref{prop:neutral-detune}). At the selected tension, the internal
band detaches from zero within the carrier band when $s^2$ is of order $\sqrt r$
(\Cref{th:neutral-detachment}).

\subsection{Growth at a common Floquet exponent}
For pure gravity, compare growth at the same surface amplitude $|s|$ and Floquet exponent
$\mu$. Write $b_{\rm B},\sigma_{\rm B}$ for the first positive cutoff and open-band growth
rate of the deep-water Benjamin--Feir pair \citep[Thms.~1.1 and 2.3]{bmvdeep}, and
$b_j,\sigma_j$ for the corresponding two-layer quantities, $j=\mathrm c,\mathrm i$.

Define $A=t a_s$, $B=t a_+$ and $c_+=\tfrac12(A+B+\sqrt{(A-B)^2+4})$, $z=a_- -c_+/t$.

\begin{theorem}
\label{th:gain}
Fix $0<z\le1$ and $L>0$, and take the scaled lower vorticity $\Gamma$ in a bounded set.
Set $T_0=(9+6z)/(32L^2)$. For every sufficiently large $D$ there
is a locally neutral exterior reference with $\theta=t^5T_0$
such that its fixed-flux branch satisfies, for $0<s^2\le t^N$,
\begin{equation}\label{eq:gain-bands}
 b_{\rm c}/b_{\rm B}=1+O(t),\qquad b_{\rm i}/b_{\rm B}=L(1+O(t)).
\end{equation}
The exponent $N$ and the error bounds are uniform on compact subsets of this parameter range. On their respective open bands the two growth rates satisfy
\begin{align}
 \sigma_{\rm c}&=\tfrac18 |\mu|\sqrt{b_{\rm c}^2-\mu^2}\,(1+O(t)),
 \nonumber\\
 \sigma_{\rm i}&=D^{5/4}\sqrt{2z/27}\,|\mu|
              \sqrt{b_{\rm i}^2-\mu^2}\,(1+O(t)).
 \label{eq:gain-factors}
\end{align}
For $L>1$ fixed, the internal band strictly contains the one-fluid
band, with the following sharp comparisons:
\begin{align}
 \inf_{0<\mu<b_{\rm B}}\frac{\sigma_{\rm i}(\mu,s)}
                                   {\sigma_{\rm B}(\mu,s)}
 &=8L\sqrt{2z/27}\,D^{5/4}(1+O(t)),\nonumber\\
 \frac{\max_{0\le\mu\le b_{\rm i}}\sigma_{\rm i}(\mu,s)}
      {\max_{0\le\mu\le b_{\rm B}}\sigma_{\rm B}(\mu,s)}
 &=8L^2\sqrt{2z/27}\,D^{5/4}(1+O(t)).
 \label{eq:gain-comparison}
\end{align}
Rates are extended continuously by zero at their endpoints.
In the low-frequency cluster the number of growing eigenvalues at
each $0<|\mu|\le C|s|$ is
$\mathbf 1_{\{|\mu|<b_{\rm c}\}}+\mathbf 1_{\{|\mu|<b_{\rm i}\}}$
for any fixed $C$ (enlarge $N$ if needed).
\end{theorem}

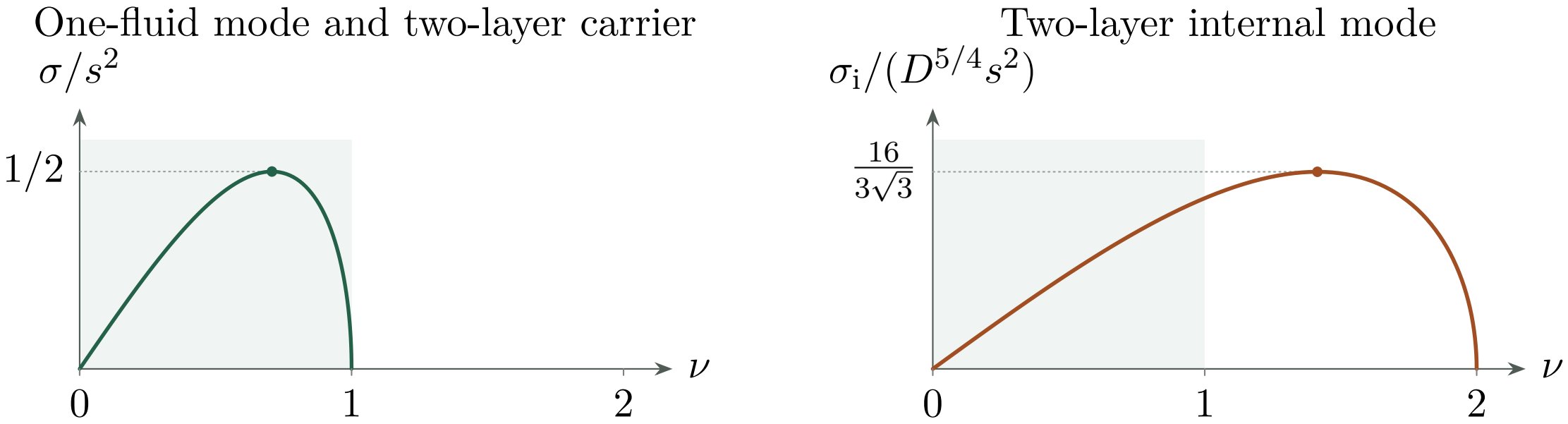
\begin{figure}[!htbp]
\centering
\begin{tikzpicture}[font=\small,>=Stealth,line cap=round,line join=round]
\begin{scope}[x=2.55cm,y=3.7cm]
\fill[curvegreen!7] (0,0) rectangle (1,.58);
\draw[axis] (0,0)--(2.18,0) node[right] {$\nu$};
\draw[axis] (0,0)--(0,.66) node[above] {$\sigma/s^2$};
\draw[guide] (0,.5)--(.7071,.5);
\node[left] at (0,.5) {$1/2$};
\draw[primary,domain=0:90,samples=81,variable=\a]
 plot ({sin(\a)},{sin(\a)*cos(\a)});
\fill[curvegreen] ({1/sqrt(2)},.5) circle[radius=1.4pt];
\foreach \n in {0,1,2}{\draw[black!50] (\n,0)--(\n,-.016) node[below,black] {$\n$};}
\node at (1.05,.87) {One-fluid mode and two-layer carrier};
\end{scope}
\begin{scope}[shift={(8.0cm,0)},x=2.55cm,y=.6cm]
\fill[curvegreen!7] (0,0) rectangle (1,3.58);
\draw[axis] (0,0)--(2.18,0) node[right] {$\nu$};
\draw[axis] (0,0)--(0,4.07) node[above] {$\sigma_{\rm i}/(D^{5/4}s^2)$};
\draw[guide] (0,{16/(3*sqrt(3))})--({sqrt(2)},{16/(3*sqrt(3))});
\node[left] at (0,{16/(3*sqrt(3))}) {$\frac{16}{3\sqrt3}$};
\draw[curverust,line width=1.05pt,domain=0:90,samples=81,variable=\a]
 plot ({2*sin(\a)},{32*sin(\a)*cos(\a)/(3*sqrt(3))});
\fill[curverust] ({sqrt(2)},{16/(3*sqrt(3))}) circle[radius=1.4pt];
\foreach \n in {0,1,2}{\draw[black!50] (\n,0)--(\n,-.1) node[below,black] {$\n$};}
\node at (1.05,5.36) {Two-layer internal mode};
\end{scope}
\end{tikzpicture}
\caption{Leading growth rates for $z=1/2$, $L=2$, at $\nu=|\mu|/(\sqrt8\,|s|)$. Shading
marks the limiting one-fluid band. The internal mode also grows for $1<\nu<2$. Its vertical
scale includes the factor $D^{5/4}$ in \eqref{eq:gain-factors}. Dots mark the maxima.}
\label{fig:common-exponent}
\end{figure}

For $z=1/2$ and $\theta=3t^5/32$, the internal bandwidth is twice the one-fluid bandwidth to
leading order, with $h=(16/27+O(t))tz^3$ and $a_-=t^{-1}+O(1)$ (\Cref{fig:common-exponent}).
Varying $T_0$ by $O(t)$ at fixed $D,s,z,\Gamma$ gives $b_{\rm i}=Lb_{\rm B}$ or $b_{\rm
i}=Lb_{\rm c}$ exactly (\Cref{sec:gain-proof}). At $L=1$, tuning to $b_{\rm B}$ gives rate
ratio $8\sqrt{2z/27}\,D^{5/4}(1+O(t))$ uniformly on the open band. Tuning to $b_{\rm c}$
gives a common cutoff at distinct imaginary frequencies.

\begin{figure}[!htbp]\centering
\begin{tikzpicture}[font=\small,>=Stealth,line cap=round,line join=round]
\foreach \off/\rhoP/\zetaP/\ttl/\lab in {
0/2/3/Nested/{(2,3)},
5.45/.5/.75/Four crossings/{(1/2,3/4)},
10.9/1.125/3.375/Matched limit/{(9/8,27/8)}}{
\begin{scope}[shift={(\off cm,0)},x=2.40cm,y=.92cm]
\pgfmathsetmacro{\htI}{sqrt(9/(4*\rhoP))}
\pgfmathsetmacro{\ampI}{\htI*sqrt(\zetaP/(6*\rhoP))}
\draw[->,draw=black!45] (-.74,0)--(.77,0) node[right] {$X$};
\draw[->,draw=black!45] (0,-2.30)--(0,2.32) node[above] {$Y$};
\draw[draw=curvegreen,line width=1.25pt,domain=0:360,samples=161,variable=\u]
 plot ({sin(\u)*cos(\u)},{sqrt(2)*sin(\u)});
\draw[draw=curverust,line width=.95pt,dash pattern=on 3pt off 1.65pt,domain=0:360,samples=161,variable=\u]
 plot ({\ampI*sin(\u)*cos(\u)},{\htI*sin(\u)});
\ifdim\off pt=5.45pt
 \foreach \sgn in {-1,1} {\foreach \sgm in {-1,1}
 {\fill ( {\sgn*3*sqrt(5)/14},{\sgm*3/sqrt(7)} ) circle[radius=1.35pt];}}
\fi
\node[font=\small\bfseries] at (0,3.02) {\ttl};
\node[font=\small] at (0,-2.73) {$(\rho,\zeta)=\lab$};
\end{scope}}
\begin{scope}[shift={(4cm,-3.25cm)}]
\draw[draw=curvegreen,line width=1.25pt] (0,0)--(.55,0) node[right,black] {Surface carrier};
\draw[draw=curverust,line width=.95pt,dash pattern=on 3pt off 1.65pt] (3.45,0)--(4.0,0) node[right,black] {Internal mode};
\end{scope}
\end{tikzpicture}

\caption{Limiting lobes from \eqref{eq:eight-profiles} on common axes. The middle panel has
four intersections away from the origin. In the right panel the limiting curves
coincide.}\label{fig:double-eight}
\end{figure}
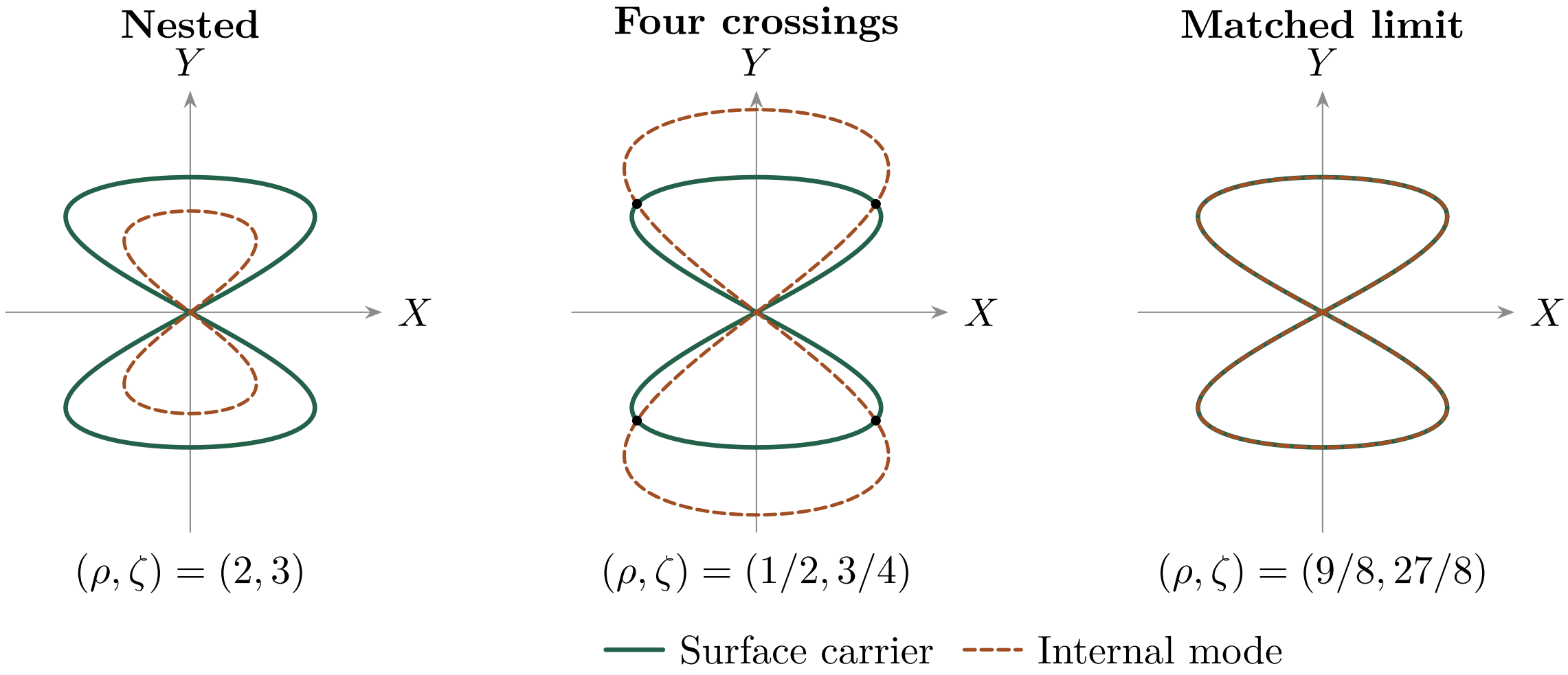

Use spectral coordinates $X=\Re\Lambda/s^2$ and $Y=\Im\Lambda/|s|$. Let $r_2(D)$ be the
supremal density ratio for coexistence on a locally neutral branch over $\theta>0$
(\Cref{main:density}). In \Cref{fig:double-eight} the parameters are $\rho=\theta/t^3$ and
$\zeta=(r_2(D)-r)/t^2$. When the leading curves coincide, a third mean speed fixes the
curvature sign of the profile difference as a function of squared height, leaving at most
two interior zeros. Prescribing both zeros as fractions of the squared carrier tip height
gives eight transverse intersections away from the origin. The two modes reach each
intersection at distinct Floquet exponents. Under the hypotheses of
\Cref{th:eight-crossings,th:window}, the area of the corresponding region in $(\theta,r)$ is
asymptotic to $(25/13122)s^4D^{3/2}$.

\subsection{The interface conditions and the spectral reduction}
The two fluids share the normal velocity at the interface and may have different tangential
velocities. Dividing the pressure jump by $\rho_+$ introduces $1/r$ in the lower pressure
term. The lower Dirichlet-to-Neumann symbol $|k|\coth(|k|h)$ contributes $1/h$ at zero
frequency. Separate pressure estimates can therefore diverge when the two instability bands
have comparable widths.

We solve the two elliptic problems with a common interface displacement and retain the
density weights in the boundary equation (\Cref{sec:pencil}). Near zero there are two
carrier harmonics and four mean speeds. The carrier and internal pairs have separate speed
contours by \Cref{th:shear-cut}. The first two power sums give the center and squared
splitting of each pair analytically through collision. Their splitting signs count the
growing modes at fixed $\mu$ (\Cref{sec:six-summary,cor:two-test}).

To calculate $\chi$, separate the flat determinant drift at fixed fluxes from the wave
correction at the same Bernoulli head. The drift has a strict sign at every exterior
collision. Eliminating the first-harmonic interface displacement cancels the singular lower
pressure energy. For large $D$, the positive part of the remaining term is at most $C/(\sqrt
D+\theta)$ times the magnitude of the flat contribution, uniformly as $r$ or $h$ tends to
zero (\Cref{lem:global-flat-sign,prop:all-density-sign}). We integrate from the exact cutoff
to estimate growth up to the band edge and compare profiles at equal imaginary parts to
count intersections (\Cref{chap:uniform,chap:opt}). Appendix~\ref{app:coefficients} gives
the harmonic projections and boundary variations.

In one layer with constant vorticity, the induced mean enters the envelope equation
\citep{thomas}. Finite-depth spectral results with vorticity are in
\citep{fansun,chennguyen}. For interfacial wavetrains, the mean, shear and tension affect
modulation \citep{gpmod,pullin,lxcs,interfacialI,interfacialII}. Work on free-surface and
internal waves includes dispersion relations \citep{parau}, Hamiltonian formulations with
piecewise constant vorticity \citep{cgk,ci,cim}, and theoretical and experimental studies of
resonant transfer \citep{ball,joyce,cgs,cgsthree}. Related settings include bilinear
currents with continuous interfacial velocity \citep{bv} and surface--internal group
resonance \citep{taklo}. Here two mean speeds resonate, with the carrier group speed outside
their cluster.

\section{The Euler equations and the low-frequency spectrum}\label{chap:model}

\subsection{The free boundaries and the traveling-wave branch}\label{unit:1}
Use the moving coordinate $q=x-ct$ and measure $z$ upwards from the laminar interface. The
bed, free surface and interface are $B=-d_-$, $S(q,t)=d_++\eta_S(q,t)$ and
$I(q,t)=\eta_I(q,t)$. Set $r=\rho_+/\rho_-$ with $0<\rho_+<\rho_-$. In layer $i\in\{+,-\}$,
$(u_i,w_i)$ is the velocity in this frame and $P_i$ is the pressure relative to atmosphere.
The Euler equations on $I<z<S$ for the upper layer and $B<z<I$ for the lower layer are
\begin{equation}\label{eq:euler}
 \left\{\begin{aligned}
  u_{i,t}+u_i u_{i,q}+w_i u_{i,z} &=-P_{i,q}/\rho_i,\\
  w_{i,t}+u_i w_{i,q}+w_i w_{i,z} &=-P_{i,z}/\rho_i-g,\\
  u_{i,q}+w_{i,z}&=0,\qquad w_{i,q}-u_{i,z}=\gamma_i .
 \end{aligned}\right.
\end{equation}
We use the displacements of the two material graphs as boundary unknowns. For a Hamiltonian
formulation of this geometry, see \citep{ci}. We restrict to perturbations preserving each
prescribed constant $\gamma_i$, as allowed by two-dimensional vorticity transport. With both
tensions zero, the boundary conditions are
\begin{equation}\label{eq:bc}
 \begin{alignedat}{3}
 S_t+u_+S_q&=w_+, &\qquad P_+&=0        &\quad &(z=S),\\
 I_t+u_\pm I_q&=w_\pm, & P_+&=P_-          &&(z=I),\\
 w_-&=0         &     &                  &&(z=B).
 \end{alignedat}
\end{equation}
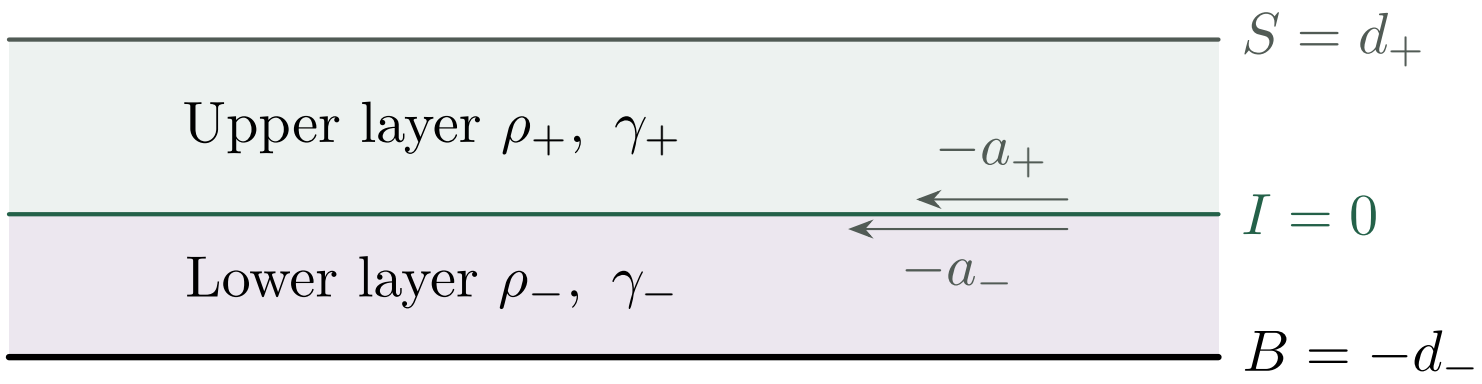
\begin{figure}[!htbp]
\centering
\begin{tikzpicture}[diagram,x=1cm,y=.7cm,font=\small]
\fill[curvegreen!8] (0,0) rectangle (8,1.65);
\fill[curveplum!13] (0,-1.35) rectangle (8,0);
\draw[thick,PaperMuted] (0,1.65)--(8,1.65) node[right] {$S=d_+$};
\draw[thick,curvegreen] (0,0)--(8,0) node[right] {$I=0$};
\draw[very thick] (0,-1.35)--(8,-1.35) node[right] {$B=-d_-$};
\node at (2.8,.81) {Upper layer $\rho_+,\ \gamma_+$};\node at (2.8,-.65) {Lower layer $\rho_-,\ \gamma_-$};
\draw[-{Stealth},PaperMuted] (7,.14)--(6,.14) node[midway,above] {$-a_+$};
\draw[-{Stealth},PaperMuted] (7,-.14)--(5.55,-.14) node[midway,below] {$-a_-$};
\end{tikzpicture}
\caption{Laminar layers. The arrows show horizontal velocities on either side of the
interface in the traveling frame.}\label{fig:domain}
\end{figure}
\FloatBarrier
See \Cref{fig:domain} for the geometry and interface velocities.
The laminar velocity is $u_i=U_i(z)=-a_i(z)$, $w_i=0$, with $U_i'=\beta_i=-\gamma_i$ and
$a_i>0$ throughout. From top to bottom, the endpoint speed magnitudes are $a_s,a_+,a_-$. For
prescribed relative fluxes $\ell_i$ and Bernoulli offset difference $\mathfrak j/2$, the
laminar family of~\citep{base} satisfies $a_-^2-a_+^2=2(1-r)gd_++\mathfrak j$. We take
$\mathfrak j=0$ unless stated otherwise. Since $r<1$, there is interfacial slip.

\subsection{Laminar dispersion and the six low-frequency branches}\label{unit:2}
Normalize the carrier period to $2\pi$. For a mode $e^{i(kq-\omega t)}$ with $k>0$ and
$v=\omega/k$, write $(f_i',-ikf_i)$ for the velocity perturbation and $\pi_i$ for the
pressure perturbation at fixed height. The vorticity, horizontal momentum and boundary
conditions give
\begin{align*}
 &f_i''-k^2f_i=0, \qquad \pi_i/\rho_i=(a_i+v)f_i'+\beta_i f_i,\\
 &f_+(d_+)=(a_s+v)e_S, \qquad f_\pm(0)=(a_\pm+v)e_I,\\
 &f_-(-d_-)=0, \qquad \pi_+(d_+)=\rho_+ge_S,\\[-3pt]
 &\pi_-(0)-\pi_+(0)=(\rho_--\rho_+)ge_I. 
\end{align*}
Let $e_S,e_I$ be the boundary displacements. Eliminate the interior velocity and pressure
using
\[
 C_\pm=k\coth(kd_\pm),\qquad S_+=k\csch(kd_+).
\]
For streamfunction traces $y_s,y_+,y_-$, the corresponding upward derivatives are
\[
 \mathcal N_k(y_s,y_+,y_-)
 =(C_+y_s-S_+y_+,\ S_+y_s-C_+y_+,\ C_-y_-).
\]

At $k=0$ use the continuous extension $\mathcal N_0$, obtained by
setting $C_\pm=1/d_\pm$ and $S_+=1/d_+$.
With $b_s=a_s+v$, $b_+=a_++v$, and $b_-=a_-+v$, define
\begin{align}
 &A=C_+ b_s^2-\gamma_+b_s-g, \qquad K=S_+b_sb_+,\\
 &I_k=C_+b_+^2+\gamma_+b_+
       +r^{-1}\{C_-b_-^2-\gamma_-b_--(1-r)g\},\\[-2pt]
 &M(k,v)=\begin{pmatrix} A&-K\\-K&I_k\end{pmatrix}, \qquad P(k,v)=AI_k-K^2.\label{eq:P}
\end{align}
The pressure conditions give $M(k,v)(e_S,e_I)^t=0$. Let $\lambda=a_s^2$ be the laminar
parameter and $\lambda_*$ its carrier value. At zero temporal frequency the determinant is
the steady bifurcation determinant of~\citep{base},
\[
 P(n,0)=\mathscr D_n(\lambda_*),\qquad n=1,2,\ldots .
\]
In $P_v$ the depths and background velocities are fixed. In $\mathscr D'_1(\lambda_*)$ the
depths and endpoint speeds vary along the laminar family. We take a root satisfying
\begin{equation}
 P(1,0)=0,\qquad A(1,0)>0,\qquad \mathscr D'_1(\lambda_*)\ne0.\label{eq:root}
\end{equation}
These conditions give an analytic branch of even waves with first surface cosine coefficient
$s$ and possibly varying mean depths. We construct it below in the mean-surface coordinate.
See also \citep[Sec.~4]{base}. The normalization $e_S=1$ gives $e_I=A(1,0)/K(1,0)>0$, so the
boundaries are in phase.

\subsubsection{The high-frequency Kelvin--Helmholtz branches}
As $k\to\infty$, $k^{-2}P(k,v)\to(a_s+v)^2[(a_++v)^2+r^{-1}(a_-+v)^2]$ uniformly on compact subsets of the complex $v$-plane. When $a_+\ne a_-$, the second factor has two simple roots,
\[
 v_{\mathrm{KH}}^{\pm}=-\frac{r a_++a_-}{1+r}
 \ \pm i\frac{\sqrt r\,|a_--a_+|}{1+r}.
\]
By Rouch\'e's theorem, roots of the full dispersion relation approach these limits. The
unstable laminar branch grows at rate $k|\Im v_{\mathrm{KH}}^+|+o(k)$. See~\citep{lannes}
for the role of slip. The Benjamin--Feir branches below approach $\Lambda=-i\omega=0$ as
$\mu\to0$. Single-fluid Stokes waves can also be unstable away from zero
\citep{huryang,firstisola}. \Cref{th:gain} uses the cluster bifurcating at zero.

\subsubsection{Simplicity, group velocity, and the six low-frequency branches}\label{unit:3}
\begin{proposition}\label{res:1}
Suppose $a_i>0$ and the first two conditions in \eqref{eq:root} hold. Then
\[
 P_v(1,0)>0,\qquad c_g:=\omega'(1)<0,\qquad M(k,0)>0\quad (k>1).
\]
\end{proposition}

\begin{proof}
Set $b_i=a_i+v$ and $f_i=b_iW_i$. For real $v$ near zero,
\[
 (b_i^2W_i')'-k^2 b_i^2W_i=0,\qquad \pi_i/\rho_i=b_i^2W_i'.
\]
For $E=(e_S,e_I)^t$, prescribe traces $e_S$ at the surface, $e_I$ on both sides of the
interface, and zero at the bed. On the resulting affine space of piecewise $H^1$ functions,
\begin{equation}
 E^tM E =
 \min_W\sum_{i=\pm}\frac{\rho_i}{\rho_+}
    \int_{D_i^z} b_i^2\big((W_i')^2+k^2 W_i^2\big)\,dz
 -g e_S^2-(r^{-1}-1)g e_I^2 .\label{eq:energy}
\end{equation}
Here $D_i^z$ is the vertical interval of layer $i$. Integration by parts gives
\eqref{eq:energy}. Stationarity at the minimizer leaves only explicit integrand derivatives.
For $k>0$, $b_i>0$, and $E\ne0$,
\begin{align*}
 &E^tM_v E=2\sum_i(\rho_i/\rho_+)\int b_i((W_i')^2+k^2W_i^2)\,dz>0,\\
 &E^tM_k E=2k\sum_i(\rho_i/\rho_+)\int b_i^2 W_i^2\,dz>0.
\end{align*}
Since $K(1,0)>0$, $A(1,0)>0$, and $AI_1=K^2$ at the root, $M(1,0)$ has one simple zero eigenvalue and one positive eigenvalue. Differentiation of the determinant gives $P_v,P_k>0$. For the root $v(k)$ through $(1,0)$, $\omega(k)=kv(k)$, hence $c_g=-P_k/P_v<0$. Integrating $M_k>0$ from $1$ to $k$ proves the last assertion.
\end{proof}

Let $p=\omega''(1)/2$. Differentiation at fixed background gives, with all partial
derivatives at $(1,0)$,
\begin{equation}
 p=c_g-\frac{P_{kk}+2c_gP_{kv}+c_g^2P_{vv}}{2P_v}.\label{eq:curv}
\end{equation}
The long-wave polynomial $P_0(v)=P(0,v)$ is obtained by setting $C_\pm=1/d_\pm$ and $S_+=1/d_+$. It is quartic with leading coefficient $1/(rd_+d_-)$.

\subsubsection{The steady Bernoulli parameter and the zero mode}
Let $a_b=a_--\gamma_-d_-$ be the bed speed and $Q$ twice the surface Bernoulli head measured
from the bed. Its flat value is $Q_{\rm f}(\lambda)=\lambda+2g(d_++d_-)$. The branch
parameter is $\kappa_{\rm B}=Q-2g\langle S-B\rangle$, where $B$ is the bed height and
brackets denote period averaging. On flat states $\kappa_{\rm B}=\lambda=a_s^2$. To compare
the two parameters, set
\[
 k_u=a_s a_+/d_+,\qquad k_l=a_-a_b/(r d_-),\qquad
 b_Q=(1,r^{-1}-1)^t,\qquad e_1=(1,0)^t .
\]
At fixed $Q$ the mean matrix obtained from \eqref{eq:P} is
\[
 M_0=M(0,0)=
 \begin{pmatrix}k_u-g&-k_u\\-k_u&k_u+k_l-(r^{-1}-1)g\end{pmatrix}.
\]
A head variation gives $M_0\delta Z+b_Q\delta Q/2=0$, where $\delta Z$ collects the mean
displacements. The rows are the surface head and lower minus $r$ times upper head at fixed
offset difference, normalized as in \eqref{eq:P}. Fixing $\kappa_{\rm B}$ gives $\delta Q=2g
e_1^t\delta Z$. The zero-mode matrix becomes $N=M_0+g b_Qe_1^t$, with determinant $k_u
k_l>0$. Thus the local branch can bifurcate at a turning point of $Q_{\rm f}$.

Fix the bed, fluxes, vorticities and offset difference. Each flat flux is the depth times
the average endpoint speed. Solving successively for the upper and lower depths uses the
positive divisors $a_+$ and $a_b$, so $Z_{\rm f}(\lambda)$ is analytic. Set
$\lambda=\kappa_{\rm B}$ and measure graph displacements $z$ from $Z_{\rm f}(\lambda)$.
Solve $\Delta\Psi_i=-\gamma_i$ with constant Dirichlet traces whose differences prescribe
the flux. Use the surface Bernoulli law and the lower law minus $r$ times the upper law at
the interface, with $Q=\lambda+2g\langle S-B\rangle$ in both rows. For $0<\nu<1$ these
residuals define an analytic map $F(\lambda,z)$ from pairs of even $C^{2,\nu}$ graphs to
pairs of even $C^{1,\nu}$ functions. The affine vertical flattening is analytic while its
Jacobian is positive. The transformed Dirichlet operator is a small perturbation of the
invertible flat operator $C^{2,\nu}_0\to C^{0,\nu}$, where the subscript denotes zero trace.
Its Neumann series, the first-derivative trace and multiplication in $C^{1,\nu}$ give
analyticity.

Write $E=(1,e_I)^t$ for the normalized carrier displacement.
With the signs in \eqref{eq:P}, $F(\lambda,0)=0$. The graph derivative has blocks $N$ on
constants and $M(n,0)$ on the nonconstant cosine modes, since the shape derivative has trace
$-U_j z_j$. On the complement of $E\cos q$ the inverse maps $C^{1,\nu}$ to $C^{2,\nu}$. For
low modes use \Cref{res:1} and $\det N>0$. For large $n$ the principal inverse symbol is
$n^{-1}\operatorname{diag}(a_s^{-2},(a_+^2+a_-^2/r)^{-1})$. The diagonal entries without
hyperbolic corrections are reciprocals of affine functions of $n$. Their convergent $1/n$
expansions give the order-minus-one bound. Equivalently, differentiating the principal
inverse gives the periodic Hilbert transform on $C^{0,\nu}$, the next term gains another
derivative, and the exponential remainder is smoothing.

Project off $E\cos q$ and use the analytic implicit function theorem to solve the
complementary equation, with $t$ the coordinate along $E\cos q$. The scalar residual
vanishes at $t=0$ and divides by $t$. Its $\lambda$ derivative at $(\lambda_*,0)$ is a
nonzero multiple of $E^t(\partial_\lambda M(1,0))E$ by \eqref{eq:root}, since the complement
derivative lies in the range of the linearization. A second implicit function theorem gives
the locally unique even nonlaminar branch, with analytic coordinate $s=t+O(t^2)$.
Half-period translation sends $s$ to $-s$ and preserves the head. The construction includes
$Q_{\rm f}'(\lambda_*)=0$.

A flat state at the wave's actual head is governed by
\begin{equation}\label{eq:fixed-head-derivative}
 Q_{\rm f}'(\lambda)=\frac{P_0(0)}{k_u k_l}.
\end{equation}
Varying $\lambda=\kappa_{\rm B}$ gives $N\partial_\lambda Z_{\rm f}=-b_Q/2$, with heights
measured from the fixed bed. Hence $Q_{\rm f}'=1-g e_1^tN^{-1}b_Q$. The determinant formula
for $M_0=N-gb_Qe_1^t$ gives the identity. If $P_0(0)\ne0$, the equation $Q_{\rm
f}(\lambda(s))=Q_{\rm wave}(s)$ selects the unique nearby flat reference. For a traveling
packet, the induced mean uses $M(0,c_g)$.

\subsection{Wave-induced means and Stokes coefficients}\label{unit:4}
Henceforth $k_0=g=1$. Index the surface and the two sides of the interface by $j=S,+,-$. At
each endpoint the background velocity is $U=-a$ with slope $\beta=-\gamma_i$. The
first-order displacements are $e=(1,e_I,e_I)$, the streamfunction traces are $f_j=a_je_j$,
and $f'=\mathcal N_1f$. Products of endpoint quantities are componentwise.

On a material graph $Z$, let $u,w,P$ be the one-sided traces. The tangential momentum per
unit horizontal length and unit density is $T=u+wZ_q$. The Euler equations give
\begin{equation}
 T_t+\partial_q\!\left(uT-\tfrac12(u^2+w^2)+P/\rho+gZ\right)=0.\label{eq:tang}
\end{equation}
On the graph, $(\partial_t+u\partial_q)Z=w$. Apply this derivative to $T$, substitute the
momentum equations and add $T\partial_q u$ to obtain \eqref{eq:tang}. At the interface
subtract $r$ times the upper law from the lower law to cancel the pressure. Layer volume
conservation gives
\[
 \partial_t(I-B)+\partial_q\!\int_B^I u_- dz=0,\qquad
 \partial_t(S-I)+\partial_q\!\int_I^S u_+ dz=0 .
\]

Write $m_S,m_I$ for the mean displacements and $M_+,M_-$ for the mean horizontal velocities
at fixed height, all at order $s^2$. Constant vorticity makes $M_i$ independent of height at
this order. Set $X=s(q-c_gt)$ and $T_{\!s}=s^2t$. For a localized packet, choose integration
constants so the means return to the background where the packet vanishes. Equivalently,
differentiate the induced means with respect to wave intensity. For unit cosine amplitude,
set
\begin{equation}
 L_j=\beta_j e_j+f'_j,\qquad B_j=\tfrac14\beta_j e_j^2+\tfrac12e_j f'_j,
 \qquad J_j=\tfrac14(L_j^2-f_j^2).\label{eq:stress}
\end{equation}
The averaged volume balances give
\begin{align}
 &d_-M_-+(U_--c_g)m_I+B_-=0,\nonumber\\
 &d_+M_++(U_S-c_g)m_S-(U_+-c_g)m_I+B_S-B_+=0.\label{eq:meanmass}
\end{align}
With $m=(m_S,m_I,m_I)$ and $M=(M_+,M_+,M_-)$, equation~\eqref{eq:tang} gives
\begin{equation}
 G_j=(U_j-c_g)(M_j+\beta_jm_j)+m_j+J_j,\qquad
 G_S=0,\quad G_--rG_+=0.\label{eq:meanmom}
\end{equation}
The first-order boundary velocity is $(L_j\cos q,f_j\sin q)$. Let $\avg{\cdot}_2$ denote the
$s^2$ coefficient of the period average. In $\avg{T}_2$, the trace correction $e_j f_j''/2$
cancels $\avg{wZ_q}_2=-e_j f_j/2$ since $f''=f$. The remaining contribution to
$\avg{uT-(u^2+w^2)/2}_2$ is $U_j(M_j+\beta_jm_j)+J_j$. The endpoint contributes $U_jm_j+B_j$
to the volume flux, giving \eqref{eq:meanmass}.

\subsubsection{Harmonic projections of the Bernoulli conditions}\label{unit:5}
In the formal multiple-scale expansion below, the amplitude $s$ is the first surface cosine coefficient. Use the induced means of \eqref{eq:meanmass} and \eqref{eq:meanmom}. Let $s^2 C$ be the phase-speed correction relative to the original moving frame and set $\theta=q-s^2Ct$. In the corrected frame write
\begin{align*}
 &Z_j=z_j+s e_j\cos\theta+s^2(m_j+t_j\cos2\theta)
                +s^3l_j\cos\theta+\cdots,\\
 &\Psi_i=\Psi_{0,i}+s f_i(z)\cos\theta
       +s^2\{(M_i-C)z+h_i(z)\cos2\theta\}
       +s^3 F_i(z)\cos\theta+\cdots .
\end{align*}
Here $\Psi_{0,i}'=U_i$. Only the first harmonic at cubic order enters the projection below, by
orthogonality of the Fourier modes. The corresponding vertical profiles satisfy $f_i''=f_i$, $h_i''=4h_i$, and $F_i''=F_i$, with zero bed trace for each nonzero harmonic. The streamfunction is constant along each material boundary. All nonconstant Fourier coefficients of $|\nabla\Psi_+|^2/2+Z$ vanish at the surface. At the interface the same holds for the lower-layer expression minus $r$ times its upper-layer counterpart. These relations follow from the tangential steady Euler equation and pressure continuity for each prescribed constant vorticity.

Let $t=(t_S,t_I,t_I)$. The coefficients of $s^2\cos2\theta$ satisfy
\begin{align}
 &h_j=a_j t_j-B_j,\qquad h'=\mathcal N_2 h,\nonumber\\
 &D_{2,j}=(1+U_j\beta_j)t_j+U_j(h'_j+e_jf_j/2)+J_j,\nonumber\\
 &D_{2,S}=0,\qquad D_{2,-}-rD_{2,+}=0.\label{eq:second}
\end{align}
The homogeneous system reduces to $M(2,0)(t_S,t_I)^t=0$. \Cref{res:1} therefore gives uniqueness for \eqref{eq:second}.

Set $l=(0,l_I,l_I)$ to fix the first cosine coefficient at the surface. At each endpoint define
\begin{align*}
 &o_j=m_j+t_j/2,\qquad
 R_j=L_jo_j+3 f_je_j^2/8+h'_je_j/2+(M_j-C)e_j,\\
 &F_j=a_jl_j-R_j,\qquad F'=\mathcal N_1 F,\\
 &U_{20,j}=\beta_jm_j+M_j-C+e_j f_j/2,\qquad
 U_{22,j}=\beta_jt_j+h'_j+e_j f_j/2,\\
 &W_{22,j}=e_jf'_j/2+2h_j.
\end{align*}
Here $U_{20}$ and $U_{22}$ are the constant and second cosine coefficients of the second-order boundary horizontal velocity. The coefficient of the second sine harmonic in the vertical velocity is $W_{22}$. Projecting the Bernoulli quantity onto $s^3\cos\theta$ gives
\begin{align}
 &D_{3,j}= (1+U_j\beta_j)l_j+U_j\!
 \left(F'_j+f_jo_j+3e_j^2f'_j/8+2e_jh_j\right)\nonumber\\
 &+L_j(U_{20,j}+U_{22,j}/2)+f_jW_{22,j}/2,\nonumber\\
 &D_{3,S}= 0,\qquad D_{3,-}-rD_{3,+}=0 .\label{eq:cubic}
\end{align}
The unknowns in this $2\times2$ system are $l_I$ and $C$. Differentiation with respect to phase speed gives the column for $C$. Its projection onto the left kernel is proportional to $E^tM_v E\ne0$, with the factor determined by the boundary row scaling. Hence the normalization $l_S=0$ selects a unique solution.
\subsection{The boundary spectral problem at an exact wave}\label{unit:7}\label{sec:pencil}
On the analytic branch of~\citep{base}, write $Z_S$ for the surface and $Z_+=Z_-=Z_I$ for
the interface. The traces obey $w_j=u_jZ'_j$. Use perturbations with factor $e^{\Lambda
t+i\mu q}$ and periodic part, where $0<|\mu|<1/2$. Set $D_\mu=\partial_q+i\mu$,
$J(x,y)=(x,y,y)$, and $R(x,y,z)=(x,r^{-1}z-y)$. In each layer the harmonic streamfunction
$f$ and conjugate potential $\phi$ satisfy $(\delta u,\delta w)=(f_z,-D_\mu
f)=(D_\mu\phi,\phi_z)$. The operator $\mathcal N_{s,\mu}$ maps the three traces of $f$ to
the upward conormal derivatives $(f_z-Z'_jD_\mu f)^Z_j$, with superscript $Z$ denoting graph
evaluation. At the bed $f=0$, and $\mu\ne0$ fixes the additive constant of $\phi$.

Let $\zeta=(\zeta_S,\zeta_I)$ denote the boundary displacements. By incompressibility, the linearized kinematic conditions and tangential differentiation of $\phi$ give
\[
 \Lambda J\zeta+D_\mu(uJ\zeta+f^Z)=0,\qquad
 D_\mu\phi^Z=\mathcal N_{s,\mu}f^Z .
\]
At fixed height the integrated momentum law is
$\pi/\rho=-\Lambda\phi-uD_\mu\phi-w\phi_z-\gamma f$. Its gradient gives both linearized
momentum equations by layerwise constant vorticity. Displacing the graph adds $P_zJ\zeta$ to
the pressure variation. The steady vertical momentum equation gives
$G_j=P_{j,z}/\rho_j=-1-u_j\partial_q(u_jZ_j')$.
Set $\Lambda=-i\mu V$ and introduce the operators on triples of boundary traces
\[
 T=u-i\mu V D_\mu^{-1},\qquad
 \Gamma=\diag(\gamma_+,\gamma_+,\gamma_-).
\]
Substituting $f^Z=-TJ\zeta$ into the two pressure conditions yields the exact boundary equation
\begin{equation}\label{eq:pencil}
 \mathcal B(s,\mu,V)\zeta
    =R\{T\mathcal N_{s,\mu}T+\Gamma T+G\}J\zeta=0.
\end{equation}
Here $u$ and $G$ act by diagonal multiplication. Harmonic extension and conjugation recover
the interior mode from $\zeta$. If $\zeta=0$, the interior perturbation vanishes.

\subsubsection{Continuation through zero Floquet exponent}
The symbol of $T-u$ is $-\mu V/(n+\mu)$ on mode $n$. It equals $-V$ on the mean and
continues at $\mu=0$ to $-V\Pi_0$, where $\Pi_0$ projects onto constants. Put
$X=(H^{1/2}_{\rm per})^2$ and $Y=(H^{-1/2}_{\rm per})^2$. Flatten each layer by vertical
affine interpolation. The zero-trace flat Dirichlet operator is invertible by Poincar\'e's
inequality, and its transformed coefficients are analytic in $(s,\mu)$. A bounded trace
lifting and a Neumann series give the analytic interior solution. The variational boundary
form gives the conormal trace, so $\mathcal N_{s,\mu}:(H^{1/2}_{\rm per})^3\to(H^{-1/2}_{\rm
per})^3$ is analytic. See \citep{bmvDN} for one fluid at infinite depth. The pencil
\eqref{eq:pencil} is analytic from $X$ to $Y$, also in complex $V$.

\section{Spectral reduction at the carrier and the long-wave collision}\label{chap:spectrum}

\subsection{Carrier reduction and the spectral coefficient}\label{unit:8}\label{sec:theorem}
At $(s,\mu,V)=(0,0,c_g)$, the blocks of \eqref{eq:pencil} are $M(0,c_g)$ on the mean and
$M(|n|,0)$ otherwise. Let $E=(1,e_I)^t$ and project orthogonally onto the Fourier complement
of $Ee^{\pm iq}$ by $Q$. When $P_0(c_g)\ne0$, \Cref{res:1} and
$|n|^{-1}M(|n|,0)\longrightarrow\diag(a_s^2,a_+^2+r^{-1}a_-^2)>0$ give invertibility of
$Q\mathcal BQ:QX\to QY$ at this point, with a uniformly bounded inverse nearby. Let $H$ be
the $2\times2$ matrix of $\mathcal B-\mathcal BQ(Q\mathcal BQ)^{-1}Q\mathcal B$ paired on
both sides with the unnormalized carrier vectors by period averaging. Define
\[
 \alpha=E^t M_v(1,0)E>0,\quad
 b=\tfrac12\partial_s^2H_{+,-}(0,0,c_g),\quad q_{\rm sp}=4b/\alpha .
\]
\begin{lemma}\label{res:3}
Assume \eqref{eq:root}, $P_0(c_g)\ne0$, and $p q_{\rm sp}>0$. Fix a real $K$ such that $0<K^2<q_{\rm sp}/(2p)$. For all sufficiently small $s>0$ and $\mu=sK$, the linearized Euler equations have two eigenvalues in the class of longitudinal perturbations preserving the vorticity of each layer:
\begin{equation}\label{eq:bfmain}
 \Lambda_\pm=-ic_gsK\ \pm s^2\sqrt{K^2(pq_{\rm sp}/2-p^2K^2)}
                 +O_K(s^3).
\end{equation}
The remainder is uniform on compact subsets of the open sideband.
\end{lemma}

\begin{proof}
The analytic Schur complement gives $\det H=0$. Half-period translation sends $s$ to $-s$
and acts as $-1$ on both carriers, so $H$ is even in $s$. On the laminar flow $H$ is
diagonal. The positive carrier has phase speed $\mu V/(1+\mu)$ and dispersion root
$\omega(1+\mu)/(1+\mu)$. The off-block terms vanish at the root, so the reduced speed
derivative is $\alpha$. The negative carrier has signed wavenumber $\mu-1$ and frequency
$-\omega(1-\mu)$. At $\mu=sK$, $V=c_g+sz$, the laminar terms have $s^2$ coefficients
$\alpha(\pm Kz-pK^2)$.

At $\mu=0$, reflection makes the two diagonal entries of the wave correction equal and the
two off-diagonal entries equal. Differentiation in the translation direction gives the odd
kernel vector $(Z_S',Z_I')$, whose carrier projection is nonzero and antisymmetric. The mean
projection annihilates odd functions, so the kernel persists for every $V$. Thus all four
order-$s^2$ entries equal $b$, and
\[
 s^{-2}H=
 \alpha\begin{pmatrix}Kz-pK^2&0\\0&-Kz-pK^2\end{pmatrix}
 +b\begin{pmatrix}1&1\\1&1\end{pmatrix}+O_K(s).
\]
The left-hand side extends analytically through $s=0$, with uniform remainder for bounded complex $z$. The leading determinant has roots satisfying $z^2=p^2K^2-2pb/\alpha$. The roots are purely imaginary in this interval and, by simplicity,
continue analytically in $s$. Substitution into $\Lambda=-i\mu(c_g+sz)$ gives \eqref{eq:bfmain}.
\end{proof}

At $\mu=0$, $V=c_g$, let $B_d(n)$ be the block of the $s^d$ Taylor coefficient of $\mathcal
B$ mapping harmonic $n$ to $n+d$, with the Taylor factorial included. At second order, the
coupling from $-1$ to $+1$ is the sum of a direct shift by two and two shifts by one through
the mean:
\begin{equation}\label{eq:off}
 b=E^t\{ B_2(-1)E-B_1(0)M(0,c_g)^{-1}B_1(-1)E\}.
\end{equation}

\subsubsection{The first two variations of the boundary pencil}\label{unit:9}\label{sec:cert}
We use the Fourier blocks $B_d(n)$ in \eqref{eq:off} with $\mu=0$ and $V=c_g$.
Equation~\eqref{eq:second} determines the required second harmonic $(t,h)$. Only the nonconstant part of the second-order deformation contributes
to this off-diagonal entry. At each endpoint write
\[
 z_1=e/2,\quad z_2=t/2,\quad u_1=L/2,\quad
 u_2=(\beta t+h'+ef/2)/2,\quad T_n=U-c_g\mathbf1_{\{n=0\}} .
\]
For $x=J\xi$, put $g_0=T_nx$, $g_1=u_1x$, and $g_2=u_2x$. Vertical Taylor expansion of the Dirichlet data on the graphs gives the following values and derivatives on the fixed planes:
\begin{align*}
 &F_0=g_0, \qquad d_0=\mathcal N_{|n|}F_0,\\
 &F_1=g_1-z_1d_0, \qquad d_1=\mathcal N_{|n+1|}F_1,\\
 &F_2=g_2-z_1d_1-z_2d_0-z_1^2 n^2F_0/2, \qquad d_2=\mathcal N_{|n+2|}F_2 .
\end{align*}
Substitution into the upward derivative $F_z-Z'F_q$ and use of the harmonic equation for each Fourier mode give
\begin{align*}
 &N_0=d_0,\qquad N_1=d_1+z_1n(n+1)F_0,\\
 &N_2=d_2+z_1(n+1)(n+2)F_1+z_2n(n+2)F_0+z_1^2 n(n+2)d_0/2 .
\end{align*}
The first and second positive Fourier coefficients of $G=-1-u(uZ')'$ at their leading orders are $U^2z_1$ and $4U^2z_2+3Uu_1z_1$, respectively. Equation~\eqref{eq:pencil} then gives
\begin{align*}
 &B_0(n)\xi=R(T_nN_0+\Gamma g_0-x),\\
 &B_1(n)\xi=R(T_{n+1}N_1+u_1N_0+\Gamma g_1+U^2z_1x),\\
 &B_2(n)\xi=R\{T_{n+2}N_2+u_1N_1+u_2N_0+\Gamma g_2
                      +(4U^2z_2+3Uu_1z_1)x\}.
\end{align*}
\subsection{The sideband edge and maximal growth}\label{unit:10}\label{sec:edge}
Assume \eqref{eq:root}, $P_0(c_g)\ne0$ and $p\ne0$. We seek the two characteristic values
$V=\Lambda/(-i\mu)$ near $c_g$ in a neighborhood excluding the other limiting long-wave
speeds.

\begin{lemma}\label{res:5}
There are real analytic functions $m(x,y)$ and $d(x,y)$, with $x=s^2$ and $y=\mu^2$, such that for $0<|\mu|\ll1$ the two carrier eigenvalues, counted with multiplicity, are exactly
\begin{equation}\label{eq:exact-pair}
 \Lambda_\pm=-i\mu\{c_g+m(x,y)\pm\sqrt{d(x,y)}\},
 \qquad
 \begin{aligned}
 &m(x,y)=O(x+y),\\
 &d(x,y)=p^2y-\tfrac12 p q_{\rm sp}x+O((x+y)^2).
\end{aligned}
\end{equation}
If $p q_{\rm sp}>0$, the locally unique positive band edge satisfies
\begin{equation}\label{eq:edge}
 \mu_*(s)=|s|\sqrt{q_{\rm sp}/(2p)}+O(|s|^3).
\end{equation}
For each sufficiently small $s\ne0$, the carrier pair has opposite nonzero real parts throughout $0<|\mu|<\mu_*(s)$. At $|\mu|=\mu_*(s)$ the two roots coincide on the imaginary axis. For $\mu_*(s)<|\mu|\ll1$ they are distinct and purely imaginary. If $p q_{\rm sp}<0$, the pair is purely imaginary and distinct throughout $0<|\mu|\ll1$ for all sufficiently small $|s|$.
\end{lemma}

\begin{proof}
Write $h=\det H$ and $w=V-c_g$. Half-period translation gives evenness in $s$. Reflection
interchanges the carriers and sends $D_\mu$ to $-D_{-\mu}$ and $Z'$ to $-Z'$, giving
evenness in $\mu$. Conjugation followed by reflection fixes each carrier and intertwines the
pencils at $V$ and $\bar V$ for real $s,\mu$, so $h$ is real on real arguments. The
complement inverse preserves these symmetries since $Q$ commutes with them.
For $\mu=0$ the translation mode gives $h(s,0,V)=0$ for every small $s\ne0$ and every $V$ near $c_g$, as in the proof of \Cref{res:3}. Analyticity and evenness therefore give a convergent factorization $h=-\alpha^2\mu^2 F(x,y,w)$. At $s=0$ the carrier blocks are diagonal. For fixed small $w$ their linear terms in $\mu$ are respectively $\alpha\mu w$ and $-\alpha\mu w$. It follows that $F(0,0,w)=w^2$ identically near zero.

By Rouch\'e's theorem, $F$ has exactly two zeros inside a fixed small circle $|w|=\delta$
for small $|x|,|y|$. Their first two power sums are analytic through coalescence:
\[
 a_j(x,y)=\frac{1}{2\pi i}\int_{|w|=\delta}
 w^j\frac{\partial_w F(x,y,w)}{F(x,y,w)}\,dw,\qquad j=1,2 .
\]
Thus $m=a_1/2$, $d=a_2/2-m^2$ give the two zeros $m\pm\sqrt d$. Both functions are real for real arguments and vanish at the origin.

To determine the linear part of $d$, set $s=\epsilon$, $\mu=K\epsilon$, $w=\epsilon z$ in the matrix expansion in \Cref{unit:8}, for arbitrary fixed real $K\ne0$. The determinant gives, uniformly on compact $z$-sets,
\[
 \epsilon^{-2}F(\epsilon^2,K^2\epsilon^2,\epsilon z)
   =z^2-p^2K^2+2pb/\alpha+O_K(\epsilon).
\]
On a circle enclosing both limiting zeros, the scaled roots therefore converge as an unordered pair, with multiplicity. Hence
$d_x(0,0)+K^2d_y(0,0)=p^2K^2-2pb/\alpha$. Varying $K$ proves \eqref{eq:exact-pair}.

Since $d_y(0,0)=p^2>0$, the implicit function theorem gives a unique zero $y=Y(x)$, with
\[
 \begin{aligned}
 &Y(0)=0,\qquad Y'(0)=q_{\rm sp}/(2p),\qquad
 d(x,y)=(y-Y(x))\,a(x,y),\\
 &a(x,y)=\int_0^1d_y(x,Y(x)+t(y-Y(x)))\,dt>0 .
\end{aligned}
\]
If $pq_{\rm sp}>0$, then $Y(s^2)>0$ for $s\ne0$ small and $\mu_*=\sqrt{Y(s^2)}$. The sign of $d$ proves all three assertions, including at detunings arbitrarily close to zero or the edge. At the edge the reduced matrix has rank one: its off-diagonal entry is $bs^2+o(s^2)$ and $b\ne0$. If $pq_{\rm sp}<0$, then $Y(s^2)<0$, so $d>0$ for all small $y>0$.
\end{proof}

\subsection{The spectral and envelope coefficients}\label{unit:14}\label{sec:identity}
Assume \eqref{eq:root}. Replace $c_g$ by a real parameter $V$ in the induced-mean equations.
When $M(0,V)$ is invertible, let $(m,M,C(V))$ solve \eqref{eq:meanmass}, \eqref{eq:meanmom},
\eqref{eq:second} and \eqref{eq:cubic}. Denote the right side of \eqref{eq:off} by $b(V)$
and evaluate $B_d(n)$ at the same $V$. The carrier coefficient uses $V=c_g$.

\begin{lemma}\label{res:13}
For every such $V$, $b(V)=-\alpha C(V)$. In particular, at a nonresonant carrier,
\begin{equation}\label{eq:cubic-id}
 q_{\rm sp}=-4C(c_g).
\end{equation}
This identifies the cubic coefficients by finite identities in the Euler boundary equations. It does not require an error estimate for an NLS approximation of the time evolution.
\end{lemma}

\begin{proof}
To distinguish the endpoint traces from the two displacements, set $m_0=(m_S,m_I)^t$, $m=Jm_0$, and write $\mathcal J$ for the stress triple $J_j$ of \eqref{eq:stress}. Use $D=U-V$, $g_1=f'$, $k_2=h'$ and $\mathcal N_n$ for the flat upward derivative. Here $h$ denotes the second-harmonic streamfunction traces from \eqref{eq:second}. The mass laws and the mean pressure laws give, respectively,
\begin{align}
 &M=-\mathcal N_0(Dm+B), \qquad M(0,V)m_0=R(\mathcal J-D\mathcal N_0 B).\label{eq:mean-id}
\end{align}
Indeed, on each layer the derivative of the zero-mode harmonic extension is the difference of the two boundary values divided by depth, with zero bed trace. Substitution in $R[D(M+\beta m)+m+\mathcal J]=0$ gives the second equality.

For the input $n=-1$, $\xi=E$, the recursion in \Cref{unit:9} reads $F_0=-f$, $d_0=-g_1$, $F_1=u_1e+z_1 g_1=2B$. Consequently
\[
 v(V):=B_1(-1)E=2R(D\mathcal N_0B-\mathcal J),\qquad
 -M(0,V)^{-1}v(V)=2m_0 .
\]
The spectral mean displacement is twice the induced mean in the unit-cosine convention.

Let $\mathcal T$ be the endpoint triple $D_3$ of \eqref{eq:cubic} with $l=C=0$, retaining the computed $m,M,t,h$. With $u_2=(\beta t+k_2+ef/2)/2$, the cubic Dirichlet correction at $l=C=0$ is $-R_0$, where $R_0=L(m+t/2)+3fe^2/8+k_2 e/2+Me$. The full cubic residual after taking the two pressure combinations is
\[
 R D_3=R\mathcal T-M(1,0)(l_S,l_I)^t-C M_v(1,0)E.
\]
For example the $C$ column is $R[U\mathcal N_1 e-L]$, which follows by differentiating the flat pencil in speed. Hence $E^tR\mathcal T=\alpha C$.

The Dirichlet coefficients of $B_2(-1)E$ and $B_1(0)(2m_0)$ are respectively $u_2e-e\mathcal
N_0B+tg_1/2+e^2f/8$ and $Lm-e\mathcal N_0(Dm)$. Their sum equals $R_0$ by
\eqref{eq:mean-id}. In the sum of these two blocks and $R\mathcal T$, the terms containing
$U\mathcal N_1R_0$ therefore cancel. For explicit verification, the other terms of the two
blocks together, before $R$, are
\[
 -LM-u_2L-\beta Lm+Utf/2+Ue^2g_1/8+2U^2te
       +3ULe^2/4+U^2em .
\]
The remaining terms of $\mathcal T$ are
\[
 U[f(m+t/2)+3e^2g_1/8+2eh]
 +L(\beta m+M+ef/2+u_2)+f(eg_1/2+2h)/2 .
\]
Using $f=-Ue$ and $e(g_1+L)/4=B$, their sum reduces componentwise to $Ue(Ut+h+B)=0$ by \eqref{eq:second}. We obtain
$B_2(-1)E+B_1(0)(2m_0)=-R\mathcal T$. Pairing with $E$ proves the identity.
\end{proof}

\subsection{Counting all the modes near zero}
\begin{lemma}\label{lem:count}
For a fixed simple in-phase branch, every eigenvalue in a sufficiently
small temporal disk has bounded characteristic speed as
$(s,\mu)\to0$, $\mu\ne0$. In the speed variable the six limiting
roots, counted with multiplicity, are the roots of
$(V-c_g)^2P_0(V)$. If the four mean roots are simple and real,
at most one eigenvalue in the disk grows at any common exponent.
\end{lemma}
\begin{proof}
Write $\lambda=i\Lambda$ and, for $\lambda\ne0$, $\tau=\mu/\lambda$. Let $\Pi$ project pairs
or triples onto horizontal constants and put $W_\tau=I-\Pi+\tau\Pi$. Define
$L_qe^{inx}=e^{inx}/(n+q)$ for $n\ne0$ and $L_q1=0$.
The products with the kinematic multiplier are
\[
 T W_\tau=u W_\tau-\Pi-\lambda L_{\tau\lambda},\qquad
 W_\tau T=W_\tau u-\Pi-\lambda L_{\tau\lambda}.
\]
The maps $J,R$ commute with the respective $W_\tau$. Hence
$W_\tau\mathcal B(s,\tau\lambda,1/\tau)W_\tau$ extends analytically
as a map $X\to Y$ near $(s,\lambda,\tau)=(0,0,0)$ by the strip
construction in \Cref{unit:7}. The conormal term contains both preceding products, and $W_\tau\Gamma T W_\tau$, $W_\tau G W_\tau$ in
the lower order terms. For $\tau\ne0$ multiplication by $W_\tau$ is
invertible.

At the origin, in the flat Fourier decomposition, its mean quadratic
form is $(X_S-X_I)^2/d_+ + X_I^2/(rd_-)$. Indeed this is the coefficient of $V^2$ in $M(0,V)$. It is positive
definite. The nonzero Fourier blocks are the usual steady blocks, so
the complement of $Ee^{\pm iq}$ is invertible with the high-mode bound
of \Cref{unit:8}. Denote the determinant after eliminating this complement
by $h(s,\lambda,\tau)$. Reflection takes $(\mu,\lambda)$ to
$(-\mu,-\lambda)$, leaving $\tau$ fixed and interchanging the two
carriers. Thus $h$ is even in $\lambda$. When $\lambda=0$ and
$\tau\ne0$, the continued pencil has the odd translation kernel at
$V=1/\tau$: the mean projections in the kinematic multiplier vanish
on odd fields, as do those on their odd conormal traces. The projection
of the translation mode on the two carriers is nonzero for $s\ne0$.
Analyticity extends $h(s,0,\tau)=0$ across $s=0$ and $\tau=0$.
Divide by $\lambda^2$. At $s=\tau=0$, the flat carrier entries have linear terms
$\pm\alpha\lambda$ from the signed phase speeds $\pm\lambda$ at unit wavenumber. The
eliminated directions leave these terms unchanged. Hence
$(h/\lambda^2)(0,0,0)=-\alpha^2\ne0$. The quotient is nonzero on a fixed polydisk, so for
sufficiently small $|s|,|\mu|$, each eigenvalue with $0<|\lambda|<\Lambda_0$ satisfies
$|\mu/\lambda|\ge c_0>0$. At $\lambda=0$, $V=0$.

Retain the full two-dimensional mean space and the two carrier
vectors $Ee^{\pm iq}$ in \eqref{eq:pencil}. The complement is invertible
at $s=\mu=0$ by \Cref{res:1} and the large-mode elliptic estimate.
The reduced determinant divided by
$-\alpha^2\mu^2$ is analytic in $(s^2,\mu^2,V)$: the odd translation
kernel at $\mu=0$ gives the zero and reflection gives evenness.
At $(s,\mu)=(0,0)$ it equals
\begin{equation}\label{eq:six-count}
 (V-c_g)^2 P_0(V).
\end{equation}
Indeed, the flat mean block is $M(0,V)$, the first-order carrier
diagonals are $\pm\alpha\mu(V-c_g)$, and the retained Fourier
harmonics decouple. Complex conjugation followed by reflection gives
the conjugate-root symmetry at fixed real $s,\mu$. By the argument principle, the number of roots inside each sufficiently small circle about a real zero of \eqref{eq:six-count} is constant. The determinant is bounded away from zero on the remaining compact subsets of the speed plane. A simple real root remains real,
and a cluster of size two or three can contain at most one conjugate
pair off the real axis. Such a pair contributes one growing eigenvalue.

With four simple mean roots only the carrier cluster can have
multiplicity greater than one, even when one mean root equals $c_g$.
\end{proof}

\subsection{Simplicity and multiple long-wave roots}\label{unit:18}\label{sec:double-exclusion}
Use dimensional gravity $g>0$ and let $a_b=a_--\gamma_-d_-$ be the positive relative bed
speed. At trial phase speed $v$ put
\[
 U(v)=\frac{(v+a_s)(v+a_+)}{d_+},\qquad
 L(v)=\frac{(v+a_-)(v+a_b)}{r d_-},\qquad G=(r^{-1}-1)g .
\]
Substitute $a_s-a_+=\gamma_+d_+$ and $a_--a_b=\gamma_-d_-$ in the zero-wavenumber limit of
\eqref{eq:P} to obtain
\begin{equation}\label{eq:zero-spring}
 M(0,v)=\begin{pmatrix}U-g&-U\\-U&U+L-G\end{pmatrix},
 \qquad P_0(v)=(U-g)(L-G)-gU.
\end{equation}
Thus $U\ne g$ at a real zero, and the kernel of the mean matrix is one-dimensional.

Differentiating the determinant at a root of \eqref{eq:zero-spring}
gives the multiple-root condition
\begin{equation}\label{eq:zero-balance}
 g^2 U'(v)+(U(v)-g)^2L'(v)=0 .
\end{equation}
In carrier units, let $V_*$ be a multiple root, $H$ a unit mean kernel vector and $J_0$ a
perpendicular unit vector. The complementary eigenvalue is $\ell=J_0^tM(0,V_*)J_0\ne0$.
Differentiating the Schur complement along $H$ gives the coefficients of $(V-V_*)^2$ and
$k^2$:
\begin{equation}\label{eq:double-jet}
 m_2=\tfrac12 H^tM_{vv}H-(J_0^tM_vH)^2/\ell,\qquad
 m_y=H^t(\partial_{k^2}M)H .
\end{equation}
For $b_j=V_*+a_j$ the flat hyperbolic symbols give

\begin{equation}\label{eq:my-double}
 m_y=\frac{d_+}{3}\big[(b_sH_S)^2+b_s b_+H_SH_I+(b_+H_I)^2\big]
       +\frac{d_-}{3r}(b_-H_I)^2 .
\end{equation}
\begin{proposition}\label{prop:fixed-depth-bound}
If both modes grow on a locally neutral reference, a double mean speed lies outside the interval of upper background velocities. Moreover, $0<m=1-2r<1$ and
\begin{equation}\label{eq:free-rigidity}
 L_Dm^2-1-m>(2-m^2)\theta+(1-m)\theta^2.
\end{equation}
At an exterior double root the other two mean roots are simple, and
the flat double root splits into real speeds at small nonzero $k$.
\end{proposition}
\begin{proof}
By \Cref{lem:count}, coexistence requires a multiple mean root,
once local neutrality excludes nonreal roots.

Use $d_+$ as length unit and $\sqrt{g d_+}$ as speed unit. Put
$h=1-r$, $d=d_-/d_+$, and let $A,B,b,e$ be the positive relative speeds
at the surface, at the two sides of the interface, and at the bed, in
that order. Thus $b^2-B^2=2h$. With $c=-V$, set $U(c)=(c-A)(c-B)$, $L(c)=(b-c)(e-c)/(rd)$. Equation \eqref{eq:zero-spring} gives
$P_0(-c)=(U-1)(L-h/r)-U$. At a real zero the mean matrix has rank one:
if $U=1$ its determinant is $-1$, and at a zero the surface entry $U-1$ is therefore nonzero. The complementary eigenvalue $\ell$ has the sign of $U-1$.
Suppose a root is multiple and let $H$ be its unit kernel vector.
The derivative of the scalar Schur complement in speed is then zero.
For $\ell<0$ its quadratic coefficient $m_2$ in \eqref{eq:double-jet}
is strictly positive, since the quadratic form of $M_{VV}$ is
$2(X_S-X_I)^2+2X_I^2/(rd)$. Its wavenumber coefficient $m_y$ in
\eqref{eq:my-double} is also positive. Indeed $H_I\ne0$ by the first
row and $U\ne1$. If $m_y$ vanished, the positive definite form of the
two upper traces and the square of the lower trace would force both
$(B-c)H_I=0$ and $(b-c)H_I=0$, contrary to $b>B$.
Consequently for $k=|\mu|>0$ the laminar mean speeds split as $V=-c\ \pm i k\sqrt{m_y/m_2}+O(k^2)$. This follows by setting $V+c=kW$ in the scalar Schur equation and
continuing the two simple limiting roots. Local neutrality therefore
requires $U>1$ at every real multiple speed. A nonreal root of $P_0$
is excluded as well: its small contour separated from the real axis
retains its roots at small $k$, and the conjugate contour does likewise.

At a root with $U>1$, $L=h/r+U/(U-1)>0$. By \eqref{eq:zero-balance}, the derivatives of
$U,L$ have opposite signs and are nonzero. Thus either $c>\max(A,B)$ and $c<\min(b,e)$, or
$c<\min(A,B)$ and $c>\max(b,e)$. The latter requires $B>b$.
Define
\[
 c_+=\frac{A+B+\sqrt{(A-B)^2+4}}{2}.
\]
All the remaining candidates are in
$\mathcal I=(c_+,\min(b,e))$. In particular
\begin{equation}\label{eq:density-obstruction}
 1<U(c)<(b-A)(b-B)=2(1-r)\frac{b-A}{b+B}<2(1-r).
\end{equation}
For $r\ge1/2$ every locally neutral reference thus has four
\emph{simple} real long-wave speeds. The argument used only the four
endpoint velocities and holds at $r=1/2$ as well.

When $\mathcal I$ is nonempty, the dispersion equation there is $d=T(c)$,
where
\[
 T(c)=(b-c)(e-c)\frac{U(c)-1}{U(c)-h},\qquad
 P_0(-c)=\frac{U(c)-h}{r}\,[T(c)/d-1].
\]
With fixed endpoints, $d$ determines the lower vorticity. The logarithmic derivative of $T$
is
\[
 (\log T)'=-\frac1{b-c}-\frac1{e-c}
             +\frac{rU'}{(U-1)(U-h)}.
\]
Both negative terms decrease. The positive term decreases too, since
$U''/(U')^2\le1/(2U)<1/(U-1)+1/(U-h)$, using
$(U')^2=4U+(A-B)^2$ and $U''=2$. The logarithmic derivative runs
from $+\infty$ to $-\infty$. Therefore $d=T(c_m)$ is necessary and
sufficient for this exterior multiple root at the given endpoints.
It is exactly double, with $m_2<0$ by the displayed determinant and
$\ell>0$. Its split at small $k$ is real because $m_y>0$.
The other two roots at this depth are real and simple. Indeed $P_0$
is positive at both infinities, negative at the smaller root of $U=1$,
and negative at $c=\max(b,e)$ since $L=0$ and $U>1$ there. This
gives a root on each of the two exterior half-lines, exhausting the
quartic together with the double root.

At the carrier the surface diagonal in these upper-depth units is
$L_D A^2+AB-1>0$. Also $b^2-B^2=1+m$ and $b>c_+$ imply
$(1+m)A+B<mb$. Squaring gives
$(1+m)A^2+2AB+(1-m)B^2<m^2$.
Combining the two strict inequalities with $B=\theta A$ yields
\eqref{eq:free-rigidity}.
\end{proof}

\subsection{Classification at prescribed carrier depth and lower shear}\label{sec:class-proof}

For admissible upper data, let $m_g$ be the positive root of
\begin{equation}\label{eq:geo-boundary}
 (L_D+\theta)m_g^2-(1-\theta^2)m_g-(1+\theta)^2=0.
\end{equation}

Thus $r_g=(1-m_g)/2$ is the density boundary for \eqref{eq:cut-budget}.

We prove the flat classification and the lower-shear cutoff in
\Cref{th:shear-cut}.

\begin{proof}
Work in upper-depth units, so the carrier wave number is $D$ and
$A,B=\theta A,b=\sqrt{1+m+B^2},e=b-\Gamma d$ are the four
positive endpoint speeds. By \Cref{prop:fixed-depth-bound} the
necessary interval for $A$ is
\[
 A_0=(L_D+\theta)^{-1/2}< A <
 A_1=\frac{m}{\sqrt{(1+\theta)^2+m(1-\theta^2)}} .
\]
For $0<m<1$ these bounds are equivalent to the strict positivity
of the carrier surface diagonal and the strict inequality $b>c_+$,
respectively. For the latter equivalence square the positive sides of
$mb>(1+m)A+B$, or use $(b-A)(b-B)>1$ together with $b>A,B$.
Thus $A_0<A_1$ is precisely \eqref{eq:cut-budget}. Assume henceforth that this interval is nonempty.

Use the gap variable $y=b-c$, $\epsilon=b-c_+$ and
$U_A(y)=(b-y-A)(b-y-B)$. On $0<y<\epsilon$ put
$w_A(y)=(U_A(y)-1)/(U_A(y)-1+r)$ and $P_A(y)=y w_A(y)$.
With inverse depth $s_0=1/d$ define
\begin{equation}\label{eq:cut-max}
 G(A,s_0)=\max_{0<y<\epsilon}
        \{s_0 y-1/P_A(y)\},\qquad g_0(A)=G(A,0)<0 .
\end{equation}
The mean equation at $c=b-y$ is $\Gamma=s_0y-1/P_A(y)$,
by \eqref{eq:zero-spring}; its derivative in $y$ must vanish at
a collision. There is exactly one critical point. Indeed
$(\log w)'=rU'/[(U-1)(U-1+r)]$ in the $c$ coordinate.
This derivative decreases strictly: $U''/(U')^2\le1/(2U)$
whereas the logarithmic derivative of its denominator with respect
to $U$ is $1/(U-1)+1/(U-1+r)$. The second derivative in $y$
has the same sign. Thus $\log P_A$ is strictly concave, $1/P_A$
is strictly convex with positive second derivative, and
$s_0y-1/P_A(y)$ tends to $-\infty$ at both ends. Its maximizer
$y(A,s_0)$ is interior, nondegenerate and analytic.
Consequently $G_{s_0}=y>0$. Also $G\to\infty$ as
$s_0\to\infty$ by testing any fixed interior $y$.
For $s_0>0$ at this maximum,
$e=b-\Gamma/s_0=c+1/(s_0P_A(y))>c>0$.
The double root is therefore exterior on both layers in the sense
of \Cref{prop:fixed-depth-bound}.

To prove $G_A<0$, differentiate at fixed $y$. The affine function $\partial_A U_A(y)$ is
negative at zero since
\[
 U_A(0)=(1+m)\frac{1-A/b}{1+\theta A/b}
\]
and $A/b$ is strictly increasing. At $y=b-\max(A,B)$ its value
is nonpositive: for $B\ge A$ it is $(b'-\theta)(B-A)$ with
$b'=\theta B/b<\theta$; for $A\ge B$ it is $(b'-1)(A-B)$ with
$b'<\theta\le1$. Thus $\partial_A U_A(y)<0$ on the entire
Hence $\partial_A w_A<0$ on the collision interval, and evaluation at the maximizer in
\eqref{eq:cut-max} gives $G_A<0$, including $g_0'<0$.
As $A\uparrow A_1$, $\epsilon\downarrow0$ and
$\max P_A\le\epsilon\to0$. Hence $g_0\to-\infty$.
For a given $\Gamma$, a finite collision depth exists at a given
$A$ precisely for $\Gamma>g_0(A)$. There $s_0(A,\Gamma)$ is
analytic with $\partial_A s_0=-G_A/y>0$. It tends to infinity
as $A\uparrow A_1$, since bounded $s_0$ would force
$G\le s_0\epsilon+g_0\to-\infty$.

Let $K(A,s_0,\Gamma)$ be the flat matrix at wave number $D$ and
speed zero in these units. Explicitly, with $e_2=(0,1)^t$ it is
\[
 K=A^2K_u+
 r^{-1}\{D b^2\coth(D/s_0)-\Gamma b\}e_2e_2^t
       -\operatorname{diag}(1,(1-r)/r),
\]
where $K_u$ is the kinetic matrix of the upper strip at endpoint
speeds $1,\theta$. It is positive definite by \eqref{eq:energy}.
At $s_0=0$ interpret $\coth(D/s_0)$ as $1$. The off-diagonal
is $-DAB\csch D<0$, so the smaller eigenvalue is simple, and
its zero is exactly an in-phase carrier.

This eigenvalue increases strictly along $A\mapsto s_0(A,\Gamma)$
on its domain. The upper quadratic form has strictly positive
derivative $2AK_u$. For the lower form, compare its minimizing
energy \eqref{eq:energy} between two successive values of $A$.
The strip shortens, while its top speed $b$ increases. At equal
height measured from the top the positive speed $b+\Gamma z$ thus
increases throughout the shorter strip. Extend its test functions
by zero through the old bed interval, using their zero bottom trace.
Minimization shows that the lower quadratic form is nondecreasing.
This argument also bounds the derivative of the smaller eigenvalue
below by the smallest eigenvalue of $2AK_u$.
At $A\uparrow A_1$ the lower diagonal tends to infinity while
the surface diagonal has a strictly positive limit. Thus the smaller
eigenvalue is positive near that end.

To determine its sign at the other end, write
\begin{equation}\label{eq:cut-half}
 \lambda_{\min} K(A_*,0,g_0(A_*))=0,\quad A_0<A_*<A_1,
 \qquad \Gamma_{\rm cut}=g_0(A_*).
\end{equation}
The half-space eigenvalue increases strictly with $A$: the upper form increases, and
$Db^2-g_0(A)b$ increases since $b'>0$ and $g_0,g_0'<0$. At $A_0$ the surface diagonal
vanishes while the off-diagonal is nonzero, so the determinant is negative. As $A\uparrow
A_1$, the lower diagonal diverges and the surface diagonal remains positive. This gives the
unique root in \eqref{eq:cut-half}.
If $\Gamma\ge g_0(A_0)$, the finite-depth curve starts at $A_0$
in the limit, with negative smaller eigenvalue (also for its
half-space limit at equality). Otherwise its left end is the unique
$A_l$ with $g_0(A_l)=\Gamma$ and $s_0\downarrow0$. The limiting
eigenvalue there is negative exactly for $A_l<A_*$, equivalently
$\Gamma>\Gamma_{\rm cut}$. Strict increase precludes a finite root
at equality. This proves the asserted range and uniqueness.
At the selected point the flat carrier is simple by \Cref{res:1},
the other two long-wave roots are simple real and the double mean
root splits into real speeds at small nonzero wave number by
\Cref{prop:fixed-depth-bound}. The flat carrier harmonics also
have real local dispersion branches, which proves local neutrality.
Finally the positive density root in \eqref{eq:geo-boundary} lies
below one exactly when $L_D>2+\theta$, which gives the lower bound on the upper depth.

Let $v$ be a unit kernel vector of $K(A_*,0,\Gamma_{\rm cut})$ and
set $J=v^tK_Av$, $k=b(v^te_2)^2/r$, with the matrix derivative
at fixed $s_0,\Gamma$. Both are positive since $K_u>0$,
$\Gamma_{\rm cut}<0$ and the off-diagonal does not vanish.
The symbol $\coth(D/s_0)$ extends smoothly from the right to
$s_0=0$ with zero derivative (extend it by $1$ on the left).
On imposing $\Gamma=G(A,s_0)$, the smaller-eigenvalue equation
has $A$ derivative $J-kg_0'(A_*)>0$ there. The implicit function
theorem gives a local solution $A=A(s_0)$. Differentiating the
two equations at zero gives $JA'=k\Gamma'$ and
$\Gamma'=g_0'A'+y(A_*,0)$. Therefore
\begin{equation}\label{eq:cut-residue}
 C_* = \frac{J\,y(A_*,0)}{J-k g_0'(A_*)}>0 .
\end{equation}
As $s_0\downarrow0$, $\Gamma=\Gamma_{\rm cut}+C_*s_0+o(s_0)$.
Uniqueness identifies this branch with the global selection, proving
\eqref{eq:shear-cut-pole}.

The same differentiation yields strict monotonicity at every finite
point. Use $J,k$ as above at the running kernel, and let
$H_s=v^tK_{s_0}v$ denote the partial derivative at fixed $A,\Gamma$.
Here $H_s>0$ by differentiation of $\coth(D/s_0)$.
Also $J>0$: the upper form increases, and the derivative of the
lower coefficient in $b$ has the sign of $2Db\coth(Dd)-\Gamma$.
This is positive since the bed speed satisfies $b-\Gamma d>0$
and $D\coth(Dd)>1/d$. Thus $J-kG_A>0$, and the two implicit
equations give
\[
 \frac{d\Gamma}{ds_0}=\frac{J y-G_AH_s}{J-kG_A}>0.
\]
This gives an analytic inverse. The bound $\Gamma=G(A,s_0)\le s_0\epsilon\le
s_0\epsilon(A_0)$ implies $s_0\to\infty$ as $\Gamma\to\infty$. Together with the pole at the
other endpoint, this proves that each $d>0$ occurs once.
\end{proof}

\subsection{Regularity and separation of the carrier on the full shear ray}
\begin{proposition}\label{prop:automatic-carrier}
On every reference in \Cref{th:shear-cut} the fixed-flux derivative
of the steady determinant is positive and $P_0(c_g)<0$.
In upper-depth units, let $c_+$ be the larger solution of
$(c-A)(c-B)=1$ and let $c_{\rm gr}$ denote the group speed in these
units. Then
\begin{equation}\label{eq:automatic-group}
 0<-c_{\rm gr}\le\max\{A,B,b^2/(b+c_+)\}<c_+ .
\end{equation}
\end{proposition}
\begin{proof}
Use the upper depth and its gravity speed at the reference as fixed
units. Write $C=D\coth D$, $S=D\csch D$, $C_l=D\coth(Dd)$,
$e=b-\Gamma d$, $h_r=1-r$ and $y=b-c$ at the double speed.
Then $e,c>c_+>\max(A,B)$ (with $e>c$),
$\Gamma<(b-c_+)/d$, and $c_+^2>B^2+1$ by the equation for $c_+$.
Hence $b/c_+<\sqrt2$. Also $U(b)>1$ gives
$A<b-1/(b-B)\le(b-B)/2$, since $b^2-B^2=2h_r<2$.
In particular $AB<h_r B/(b+B)<h_r$.

At zero carrier speed, use \eqref{eq:energy}. On any nonzero pair of traces, the upper-layer
ratio of the contributions to $D M_k$ and $M_v$ is at most $\max(A,B)$ by
$a^2\le\max(A,B)a$. In the lower layer the ratio on a nonzero interface trace is
\[
 \frac{b^2D[\coth(Dd)-Dd\,\csch^2(Dd)]}{2bC_l-\Gamma}
 \le \frac{b^2}{b+c_+}.
\]
Indeed $\Gamma\le(b-c_+)C_l$. Both denominator contributions are
positive. Their weighted average gives $-c_{\rm gr}$ since the
phase speed vanishes at the carrier. The last strict inequality of
\eqref{eq:automatic-group} uses $b/c_+<\sqrt2$ and
$2<1+\sqrt2$. As $AB<1$, the smaller zero $c_-$ of $U(c)-1$
is negative. The two simple mean roots in the $c$ coordinate lie
below $c_-$ and above $\max(b,e)$; the double one lies above $c_+$.
The leading coefficient of the quartic is positive, so its sign is
negative throughout $0<c<c_+$. This proves $P_0(c_g)<0$ also in
carrier units.

For the flux derivative use $\lambda=A^2$ and
$\mathcal D=2AB\partial_\lambda$. Keep the physical wave number,
fluxes, vorticities, densities, bed and offset difference fixed, with
the upper depth $H$ allowed to vary from its reference value $1$.
Differentiating the fluxes and $b^2-B^2=2h_r H$ gives
\[
 \mathcal D A=B,\quad \mathcal D B=A,\quad \mathcal D H=-1,
 \quad \mathcal D b=-j/b,\quad \mathcal D d=dj/(be),\quad
 j=h_r-AB\in(0,b^2/2).
\]
Here $d$ denotes the actual lower thickness in the fixed length unit
throughout the differentiation. Write $F,K,I$ for the surface
diagonal, the positive coupling and the interface diagonal of the
carrier matrix. At the reference $K=SAB$, and
\[
 I=(C-1)B^2+AB+r^{-1}(J_l-h_r),\qquad
 J_l=C_l b^2-\Gamma b\ge C_l b c_+ .
\]
Since $D\coth D>3+\theta$ and $k\coth k$ is increasing,
$D>5/2$, $\coth D<6/5$ and $S<1/2$.
These bounds follow from $e^5>11$ and
$\sinh(5/2)>5$ by the first two positive terms of its series.
Since $bc_+>1$, $J_l>2h_r$, hence
$I\ge J_l/(2r)\ge Db^2/\sqrt2$.

Direct differentiation of the upper entries gives
\[
 \mathcal DF=(2C-1)AB+B^2+A^2S^2,\quad
 \mathcal DK=S(A^2+B^2+C AB),\quad
 \mathcal D I_{\rm upper}=S^2B^2+(2C-1)AB+A^2 .
\]
The lower kinetic derivative is
$\mathcal D J_l=-j[2C_l-\Gamma/b+
 (b/e)dD^2\csch^2(Dd)]$. Its bracket is positive and at most
$5J_l/b^2$, since $dD^2\csch^2(Dd)\le C_l$,
$b/e<\sqrt2$ and $C_l\le\sqrt2 J_l/b^2$. Thus
$\mathcal DI\ge-5I$. At the carrier root,
\[
 \mathcal D(F-K^2/I)\ge\mathcal DF-
    \frac{S^2 AB}{I}\{2(A^2+B^2)+(2C+5)AB\}.
\]
Both $A,B<b$. The term subtracted, divided by $AB$, is at most
$\sqrt2 S^2(9+2C)/D<9/4$, using the elementary bounds just proved.
Since $2C-1>5$, this yields
\begin{equation}\label{eq:automatic-trans}
 \mathcal D(F-K^2/I)\ge
 \tfrac12[(2C-1)AB+B^2+A^2S^2]>0.
\end{equation}
Since $I>0$ and $F-K^2/I=0$, the determinant derivative has the same sign. Scaling to
carrier units preserves the sign, and \Cref{unit:3} gives the fixed-flux Stokes branch.
\end{proof}

Fix $D,\theta$ with $D\coth D>3+\theta$. Let $m_g$ be the root in
\eqref{eq:geo-boundary}, $r_g=(1-m_g)/2$, $B_0=\theta A_0$ and
$c_0=(A_0+B_0+\sqrt{(A_0-B_0)^2+4})/2$. Put
\[
 \epsilon_0=\sqrt{1+m+B_0^2}-c_0,\qquad
 k_g=\frac{r_g}{2c_0-A_0-B_0}.
\]
As $m\downarrow m_g$ one has
\begin{equation}\label{eq:fixed-shear-limit}
 \epsilon_0^2\Gamma_{\rm cut}\longrightarrow-4k_g .
\end{equation}
For $\epsilon_0^2\Gamma\to g>-4k_g$ the unique collision depth
obeys $d/\epsilon_0^3\to1/S_g$, where $S_g>0$ is determined by
\begin{equation}\label{eq:fixed-shear-profile}
 g=\max_{0<v<1}\left\{S_gv-\frac{k_g}{v(1-v)}\right\}.
\end{equation}
At fixed finite upper depth and fixed lower shear, $d\sim4\epsilon_0^3/(27k_g)$.

Since $U_A(y)$ decreases with $A$ at fixed $y$,
$\epsilon\le\epsilon_0=(m-m_g)/(\sqrt{1+m+B_0^2}+c_0)$. Put $y=\epsilon v$. The identity
$U_A(y)-1=(\epsilon-y)[2c_+-A-B+\epsilon-y]$, with $A_1\to A_0$ and $r\to r_g>0$, gives
$P_A(\epsilon v)=\epsilon^2v(1-v)[1+o(1)]/k_g$ uniformly in $v$.
At the half-space carrier $-g_0(A_*)\ge-g_0(A_0)\gtrsim\epsilon_0^{-2}$.
The zero determinant gives
$(L_D+\theta)(A_*^2-A_0^2)=K_{12}^2/K_{22}$ and
$K_{22}\gtrsim\epsilon_0^{-2}$. Hence $A_*-A_0=O(\epsilon_0^2)$
and $\epsilon(A_*)/\epsilon_0\to1$. Maximizing $v(1-v)$ gives \eqref{eq:fixed-shear-limit}.

If $\epsilon_0^2\Gamma\to g>-4k_g$, the bound $G(A,s_0)\le s_0\epsilon_0+g_0(A_0)$ gives
$s_0\gtrsim\epsilon_0^{-3}$. In $K_{22}$, the term $Db^2\coth(D/s_0)$ dominates
$|\Gamma|b=O(\epsilon_0^{-2})$. The determinant identity then gives $A-A_0=O(\epsilon_0^3)$
and $\epsilon/\epsilon_0\to1$. Testing $v=1/2$ in \eqref{eq:cut-max} bounds $s_0\epsilon^3$
from above. The reciprocal estimate for $P_A$ and the midpoint test keep the maximizers away
from $0,1$. Multiply \eqref{eq:cut-max} by $\epsilon^2$ to obtain
\eqref{eq:fixed-shear-profile} at each subsequential limit of $s_0\epsilon^3$. Its right
side is continuous and strictly increasing in $S_g$, from $-4k_g$ to infinity, so the limit
is unique. The maximizing fraction $v$ parametrizes it by
\[
 \frac{g}{k_g}=\frac{3v-2}{v(1-v)^2},\qquad
 \frac{S_g}{k_g}=\frac{2v-1}{v^2(1-v)^2},\qquad \tfrac12<v<1.
\]
The second equation is stationarity in \eqref{eq:fixed-shear-profile}. Substitution gives
the first. Strict concavity gives a unique maximizer. At $g=0$, $v=2/3$ and $S_g=27k_g/4$.

\subsection{The common band on an individual branch}
Let $\mu_{\rm both}(s)$ be the positive endpoint of the common instability band issuing from
zero and $G(s)$ the maximum of the smaller growth rate over its closure.

\begin{lemma}\label{cor:two-test}
Suppose the reference is an exterior collision, $P_0(c_g)\ne0$
and $p\ne0$. Write $x=s^2$, $y=\mu^2$ and $D_{\rm i}(x,y)$ for
the squared half-difference of the two characteristic speeds near
$V_*$. Set $\chi=\partial_xD_{\rm i}(0,0)$ and
$\eta=-m_y/m_2>0$. If $pq_{\rm sp}>0$ and $\chi<0$, put
$a_c=pq_{\rm sp}/2$, $B_c=p^2$, $a_i=-\chi$, $B_i=\eta$,
$v_0=\min(a_c/B_c,a_i/B_i)$. Then
\begin{equation}\label{eq:both-opt}
 \lim_{s\to0}\frac{\mu_{\rm both}^2}{s^2}=v_0,\qquad
 \lim_{s\to0}\frac{G^2}{s^4}
 =\max_{0\le v\le v_0}v\min(a_c-B_c v,a_i-B_i v).
\end{equation}
\end{lemma}
\begin{proof}
The contour power sums of \Cref{res:5}, applied to the continued determinant
\eqref{eq:six-count}, give two separated local quadratic factors. The internal squared
splitting is real analytic and equals $\chi x+\eta y+O((x+y)^2)$, with $\eta$ obtained by
setting $V-V_*=kW$ in the flat mean Schur equation. The carrier splitting is
\eqref{eq:exact-pair}. A negative splitting gives one growing eigenvalue with squared real
part
$-yD_j(x,y)$ for $j=c,i$. Since $\partial_yD_j(0,0)=B_j>0$,
the exact edges in $y$ are $(a_j/B_j)x+O(x^2)$. On putting
$y=xv$, the squared rates divided by $x^2$ converge uniformly
to $v(a_j-B_jv)$ on the common interval, after a linear rescaling
of its endpoint. This proves both assertions.
\end{proof}

\subsection{The six modes near zero}\label{sec:six-summary}
There are four long-wave mean speeds, as in Duch\^ene's KdV approximation \citep{duchene}.
At an exterior double speed $V_*$ with nonzero quadratic coefficient, assume $c_g$, $V_*$
and the two simple mean speeds are distinct. The carrier pair and colliding mean pair have
analytic centers $M_j$ and squared half-differences $D_j$ in $(x,y)=(s^2,\mu^2)$, with
$M_{\rm c}(0,0)=c_g$ and $M_{\rm i}(0,0)=V_*$. For small $s,\mu$ with $\mu\ne0$, their
temporal eigenvalues are

\begin{equation}\label{eq:two-cluster-summary}
 \Lambda_{j,\pm}=
 \begin{cases}
  -\mathrm i\mu M_j\ \pm |\mu|\sqrt{-D_j}, & D_j<0,\\
  -\mathrm i\mu M_j, & D_j=0,\\
  -\mathrm i\mu\big(M_j\pm\sqrt{D_j}\big), & D_j>0 ,
 \end{cases}
 \qquad j\in\{\mathrm c,\mathrm i\}.
\end{equation}
At $D_j=0$ the root is double. The other two speeds stay real and simple
(\Cref{lem:count,res:5,cor:two-test}).

\subsection{A transverse onset at every finite-depth exterior collision}
\begin{proposition}\label{th:all-depth-onset}
At any reference in \Cref{th:shear-cut}, vary the lower depth at fixed $D,r,\theta,\Gamma$ and adjust the surface speed to preserve the carrier. Write $u=1/d$, $h=u-u_*$. On each resulting Stokes
branch the two fluxes and vorticities are fixed. Put $x=s^2$ and
$y=\mu^2$ in carrier units. There is a unique local real analytic
function $h=H(x,y)$ such that the internal pair grows on $h<H(x,y)$,
coalesces on the graph, and is imaginary on $h>H(x,y)$ for $y>0$.
With $\eta,\chi$ as in \Cref{cor:two-test},
\begin{equation}\label{eq:all-depth-onset}
 H(x,y)=-\frac{\chi}{k_*}x-\frac{\eta}{k_*}y+
 O((|x|+|y|)^2),\qquad k_*>0,\quad \eta>0 .
\end{equation}
Here $k_*=\partial_hD_{\rm i}(0,0,0)$ for the detuned family. Along the
locally neutral side $h\ge0$, if $p q_{\rm sp}>0$, a common open band
issuing from $\mu=0$ exists exactly when $0\le h<H(x,0)$ for small
$x>0$. In particular $\chi<0$ gives an interval of inverse depths
of width $(-\chi/k_*)s^2+O(s^4)$; $\chi>0$ gives no such interval.
For $\chi=0$ the same exact test holds and its linear term vanishes.
The neighborhoods may depend on the chosen finite-depth reference.
\end{proposition}
\begin{proof}
Use the upper-depth variables of \Cref{th:shear-cut}. On the carrier
let $v$ be a real unit null vector of $K$. The two derivatives
$J=v^t K_A v>0$, $J_u=v^t K_u^{\prime} v>0$ denote the derivatives
at fixed $u,\Gamma$ and at fixed $A,\Gamma$, respectively
($K_u^{\prime}=\partial_u K$). Indeed, the upper kinetic form
increases with $A$, $2Db\coth(D/u)-\Gamma>0$ by positivity of the
bed speed, and $\partial_u\coth(D/u)>0$ multiplies a nonzero
interface component. Thus $A=A(u)$ is analytic and $A'=-J_u/J$.
Let $Y=b-c$ and use $P_A(Y)$ and $G(A,u)$ of \eqref{eq:cut-max}.
At the maximizing argument $Y_*$ one has $G_u=Y_*>0$, $G_A<0$.
Consequently along the carrier
\[
 \frac{d}{du}\{G(A(u),u)-\Gamma\}
 =Y_*-G_A J_u/J>0
\]
at every exterior collision. This strict inequality includes all
admissible finite lower shears.

Set $B_*=(1/P_A)''(Y_*)>0$, with primes in $Y$. By Taylor's formula, the drop from the
maximum of $uY-1/P_{A(u)}(Y)$ is $(Y-Y_{\max})^2$ times a positive analytic factor equal to
$B_*/2$ at the reference. Multiplying $Y-Y_{\max}$ by the square root of that factor gives
an analytic coordinate. The inverse evaluated at opposite roots gives squared
half-difference $2(G-\Gamma)/B_*+O(h^2)$. Translation by $b$ preserves it and conversion to
carrier speed units multiplies it by $D$. Thus
\begin{equation}\label{eq:all-depth-k}
 \partial_h D_{\rm i}(0,0,0)
 = k_* = \frac{2D}{B_*}\bigl(Y_*-G_A J_u/J\bigr)>0 .
\end{equation}
Thus the flat split is real on the side $h>0$. The other two mean
speeds are simple and the carrier is separated by
\Cref{prop:automatic-carrier}. The fixed-flux branch, the
complement inverse and the four separating root contours used in
\Cref{lem:count,cor:two-test} persist analytically with $h$ by
the same inverse series on fixed strips and contours. Translation
and reflection apply at every $h$. In particular $D_{\rm i}$ is real
analytic in $(x,y,h)$ with derivatives $(\chi,\eta,k_*)$ at zero.
Solving $D_{\rm i}=0$ for $h$ proves \eqref{eq:all-depth-onset}.
Integration of $\partial_hD_{\rm i}>0$ from its exact zero gives the
side of growth; $\partial_y H<0$ gives the band criterion up to
equality. The carrier intercept is
$x[-p q_{\rm sp}/2+O(x+|h|)]$ since it vanishes for all flat
references; the two remaining speeds remain real. This proves the
common-band assertion.
\end{proof}

\subsection{The internal amplitude derivative from laminar data}
\label{sec:internal-physical}
Use $g=k_0=1$. Fix an exterior threshold satisfying \eqref{eq:root}, with double speed
$V_*\ne c_g$. Choose a real unit vector $H\in\ker M(0,V_*)$ and evaluate $m_2,m_y$ from
\eqref{eq:double-jet} at $V_*$. The endpoint indices are $S,+,-$, with weights
$W=(1,-1,1/r)$ and $R=J^t\diag(W)$. Products of triples are componentwise.

Set $E=(1,e_I)^t$, $e=JE$, $f=-Ue$ and $f'=\mathcal N_1f$. Obtain $L,B,\mathcal J$ from
\eqref{eq:stress} and $t,h,h'$ from \eqref{eq:second}. The three scalar pressure equations
below determine the actual mean displacements $m=Jm_0$ and head coefficient $Q_2=[s^2]Q$.
The entries of $M^{\rm w}$ are mean velocity corrections at fixed physical height:
\begin{align}
 M^{\rm w}&=-\mathcal N_0(Um+B),\nonumber\\
 M(0,0)m_0+b_Q Q_2/2&=R(\mathcal J-U\mathcal N_0 B),\qquad
 E^tR\mathcal T=0.\label{eq:physical-border}
\end{align}
Here $b_Q$ is the head column preceding \eqref{eq:fixed-head-derivative}
and $\mathcal T$ denotes $D_3$ from \eqref{eq:cubic} at $l=C=0$,
with $M=M^{\rm w}$. Put
\[
 X=JH,\quad g_0=(U-V_*)X,\quad b_0=\mathcal N_0g_0,\quad
 v_{20}=M^{\rm w}+\beta m+ef/2,\quad w=LX-b_0 e .
\]
Define the direct mean coefficient by
\begin{equation}\label{eq:physical-direct}
 A_0=\sum_j W_j\left\{2 b_{0,j}v_{20,j}X_j-b_{0,j}^2m_j+
 \tfrac12 w_j(\mathcal N_1w)_j+
 X_j^2(\gamma_j v_{20,j}+ U_j L_j e_j/2)\right\}.
\end{equation}
Set $Z=e/2$, $u_1=L/2$ and $b_0(\mu)=\mathcal N_{|\mu|}g_0$. With
$M_+(\mu)=M(1+\mu,\mu V_* /(1+\mu))$, form
\begin{align}
 b(\mu)=R\big\{&(U-\mu V_* /(1+\mu))[
 \mathcal N_{1+\mu}(u_1 X-Zb_0(\mu))+Z\mu(1+\mu)g_0]\nonumber\\
 &+u_1 b_0(\mu)+\gamma u_1X+U^2ZX\big\},\label{eq:physical-vertex}\\
 n(\mu)&=b(\mu)^t\operatorname{adj}(M_+(\mu))b(\mu),\qquad
 \delta(\mu)=\det M_+(\mu).\nonumber
\end{align}
Write $n_j=[\mu^j]n$ and $\delta_j=[\mu^j]\delta$.

\begin{proposition}
\label{prop:physical-chi}
The bordered system \eqref{eq:physical-border} is uniquely solvable.
The fixed-flux derivative of the internal squared
half-difference is
\begin{equation}\label{eq:physical-chi}
 \chi=-\frac{1}{m_2}\left[A_0-2\left(
 \frac{n_1}{\delta_1}-\frac{n_0\delta_2}{\delta_1^2}\right)\right],
 \qquad \delta_1=P_v(1,0)(V_*-c_g)\ne0 .
\end{equation}
The bracket has the sign of $\chi$. All entries use only the flat
harmonic extensions at orders zero, one and two and derivatives of
their explicit symbols.
\end{proposition}

\begin{proof}
The zero-mode flux gives the first line of \eqref{eq:physical-border}. The mean horizontal
velocity correction on the graphs is $M^{\rm w}+\beta m+ef/2$.
In the mean Bernoulli law, $Uef/2+(L^2+f^2)/4=\mathcal J$ since
$Ue=-f$. This gives the two head rows with the sign convention of
\eqref{eq:fixed-head-derivative}. At cubic order the unknown first
harmonic enters as $-M(1,0)l_0$ in the pressure projection, where
$Jl_0=l$. Projection by $E^t$ gives the last scalar equation.
The first two pressure rows have full rank since the column operation
adding $b_Q e_1^t$ to $M(0,0)$ gives the invertible matrix $N$ above
\eqref{eq:fixed-head-derivative}. Their nullspace is spanned by
$(\partial_\lambda Z_{\rm f},Q'_{\rm f})$, nonzero since
$Q'_{\rm f}-2e_1^t\partial_\lambda Z_{\rm f}=1$.
Along this vector the change in the last row is
$-E^t(\partial_\lambda M(1,0))E$. Indeed insert a flat-family
shift $\lambda\mapsto\lambda+\varepsilon s^2$ before taking the
first pressure harmonic. Its linear part is
$-sM(1,0;\lambda+\varepsilon s^2)E$, where the last argument
indicates the background. The quadratic and higher terms have zero variation through cubic order, except for precisely
the changes of base height and velocity so included. A change of
the first eigenvector adds an element of the range of $M(1,0)$.
Simplicity and \eqref{eq:root} make this directional derivative
nonzero. This proves invertibility without division by $P_0(0)$. At an exterior
collision $P_0(0)<0$: in the coordinate $c$ of
\Cref{prop:automatic-carrier}, zero lies strictly between the two
simple roots and is distinct from the double root.

At $\mu=0$, apply Green's identity to the kinetic term of \eqref{eq:pencil} on the constant
displacement $H$. Subtract the flat affine harmonic field of slope $b_0$ on each strip. Its
energy changes by the squared slope times the mean thickness change. The cross term is twice
the slope times the difference of mean residual traces, with endpoint coefficients
$v_{20}X-b_0m$. The residual vanishes at $s=0$, so its quadratic energy is the flat cosine
energy of trace $w$. This gives the third term of \eqref{eq:physical-direct}.
The shear multiplication has mean correction $\gamma v_{20}$. For
$G=-1-u(uZ_j')'$ integration by parts gives
$\langle G+1\rangle=\langle u'u Z_j'\rangle$, with coefficient
$U_jL_je_j/2$. Summing the oriented endpoint contributions gives
\eqref{eq:physical-direct}.

At $\mu\ne0$ the first variation from a mean into mode $+1$ has input
trace $g_0$. Taylor expansion at a displaced endpoint subtracts
$Zb_0(\mu)$ from the trace of the harmonic correction and adds
$Z\mu(1+\mu)g_0$ to its conormal derivative. The latter sum is
$Z\mu^2 g_0+Z\mu g_0$ from vertical evaluation and the graph normal,
respectively. Varying the two multiplications by $T$ and the
multipliers $\Gamma T+G$ in \eqref{eq:pencil} gives exactly
\eqref{eq:physical-vertex}. Reflection gives the negative harmonic
at $-\mu$. These are the only intermediate modes at order two.
The two Schur terms thus subtract $n(\mu)/\delta(\mu)$ and its
reflection. Their simple poles cancel; their joint constant term
is twice the parenthesis in \eqref{eq:physical-chi}.

To justify evaluation at $\mu=0$, keep both means and the two first
carrier vectors before the Schur reduction. The other flat blocks
are invertible on their complements. In even and odd carrier
coordinates the odd carrier column at $\mu=0$ vanishes: the
projection of the translation mode is a nonzero multiple of that
coordinate for $s\ne0$, and continuity gives $s=0$. The row
vanishes by the Green identity. Its diagonal is even in $\mu$.
Divide its row and column by $\mu$. All entries extend analytically,
and the carrier submatrix at the origin is invertible: its even
diagonal vanishes and its mixed entry has absolute value
$|\alpha(V_*-c_g)|$ by the flat carrier slopes used in \eqref{eq:six-count}.
The resulting matrix on the mean mode is analytic, even in $s$ by half-period
translation. At the origin its other mean direction is orthogonal
to $H$ and invertible. Eliminating it does not change the displayed
coefficient of $s^2$. The scalar Schur complement has quadratic
speed term $m_2(V-V_*)^2$, so the coefficient of $s^2$ in its
squared speed splitting is the negative of its mean coefficient
divided by $m_2$. At an exterior maximum $m_2<0$ by
\Cref{prop:fixed-depth-bound}.
\end{proof}

To obtain \eqref{eq:physical-chi} directly from the determinant, let $h(s,\mu,V)$ be the
determinant in \Cref{lem:count} retaining both means and both carriers in a fixed basis
before division by $\mu^2$. Evaluate its derivatives at $(0,0,V_*)$:
\begin{equation}\label{eq:derivative-check}
 \chi=-\frac{h_{ss\mu\mu}}{h_{VV\mu\mu}},\qquad
 \eta=-\frac{h_{\mu\mu\mu\mu}}{6h_{VV\mu\mu}} .
\end{equation}
The two contour roots give $h/\mu^2=U(x,y,V)[(V-M_{\rm i})^2-D_{\rm i}]$ with
$U(0,0,V_*)\ne0$. At the double root the $VV$, $x$ and $y$ derivatives are $2U$, $-U\chi$
and $-U\eta$. The substitutions $x=s^2$, $y=\mu^2$ give the factorials in
\eqref{eq:derivative-check}. At $s=0$ the scalar mean entry and its first speed derivative
vanish, while the complementary factor is nonzero. This gives
$\eta=-2\partial_{k^2}P/P_{vv}=-m_y/m_2$ independently. At the distinct carrier speed the
ratio $-h_{ss\mu\mu}/h_{VV\mu\mu}$ gives $-pq_{\rm sp}/2$.

As in the one-fluid critical-depth calculation \citep{critical}, a vanishing leading
coefficient requires a higher-order expansion. Here the internal double speed also moves,
contributing to the fourth-order coefficient even at fixed finite reference.

\begin{corollary}\label{th:critical-internal}
At a finite exterior reference with $\chi=0$, write
$F(x,y,V)=h(s,\mu,V)/\mu^2$ for the analytic continuation in
\eqref{eq:derivative-check}, where $x=s^2$, $y=\mu^2$. Evaluate
derivatives at $(0,0,V_*)$ and put
\begin{equation}\label{eq:critical-minor}
 B=\frac{F_{xV}^2-F_{xx}F_{VV}}{F_{VV}^2}.
\end{equation}
If $B<0$, the internal cutoff and maximum growth on the collision
branch are
\[
 b_{\rm i}=s^2\sqrt{-B/\eta}\,(1+O(s^2)),\qquad
 \max\sigma_{\rm i}=\frac{-B}{2\sqrt\eta}\,s^4(1+O(s^2)).
\]
If the carrier is focusing, it grows throughout this band and the
same maximum is attained for the lesser of the two growth rates.
The width in neutral-side inverse depth is $(-B/k_*)s^4+O(s^6)$.
If $B>0$ there is no internal band at or just to the neutral side
of the collision for sufficiently small amplitude and exponent.

At a simple zero of $\chi$ in the lower shear $\Gamma$, with the
exterior reference followed along its collision ray, the exact
transition moves to
\[
 \Gamma_{\rm cr}(s)=\Gamma_0-
 \frac{B}{\partial_\Gamma\chi(\Gamma_0)}s^2+O(s^4).
\]
The internal band exists on the side
$(\Gamma-\Gamma_{\rm cr}(s))\partial_\Gamma\chi(\Gamma_0)<0$.
\end{corollary}
\begin{proof}
At $y=0$, factor $F=U[(V-M)^2-D_{\rm i}]$. At the double root, $F_{VV}=2U\ne0$, $F_x=0$,
$F_{xV}=-2UM_x$, and $F_{xx}=U(2M_x^2-\partial_x^2D_{\rm i})$. Thus $B=[x^2]D_{\rm i}(x,0)$
and is invariant under multiplication of $F$ by a nonvanishing analytic factor. In the
original
amplitude and Bloch variables the same formula is
\[
 12 h_{VV\mu\mu}^2 B
 =3 h_{ss\mu\mu V}^2-h_{ssss\mu\mu}h_{VV\mu\mu}.
\]
Indeed $h_{VV\mu\mu}=2F_{VV}$,
$h_{ss\mu\mu V}=4F_{xV}$ and $h_{ssss\mu\mu}=24F_{xx}$.
On $0\le y\le Cx^2$ the $y$ derivative is $\eta+O(x)>0$.
For $B<0$ the exact zero is $b_{\rm i}^2=(-B/\eta)x^2(1+O(x))$.
Integration from this zero gives
$\sigma_{\rm i}^2=y(b_{\rm i}^2-y)(\eta+O(x))$ uniformly
throughout the band. The factor $y(b_{\rm i}^2-y)$ has maximum
$b_{\rm i}^4/4$. On the same interval, if $p q_{\rm sp}>0$,
$-D_{\rm c}=(p q_{\rm sp}/2)x+O(x^2)$ whereas $-D_{\rm i}=O(x^2)$.
The common growth and depth width now follow from
\Cref{th:all-depth-onset}. For $B>0$ the internal intercept is
positive and increases locally in both $y$ and inverse-depth detuning.
Finally $D_{\rm i}(x,0;\Gamma)/x$ extends analytically as
$\chi(\Gamma)+B(\Gamma)x+O(x^2)$ because the flat splitting vanishes
identically along the collision ray. Solve its zero in $\Gamma$ and
use its nonzero shear derivative for the asserted side.
\end{proof}

If $B=0$ and $D_{\rm i}(x,0)$ has first nonzero term $b_mx^m$ with $b_m<0$, integration
gives bandwidth $|s|^m\sqrt{-b_m/\eta}(1+O(s^2))$ and peak growth
$(-b_m)s^{2m}/(2\sqrt\eta)(1+O(s^2))$. A positive leading term or an identically zero
intercept gives no internal growth at the collision for small $s,\mu$. These are conditional
formulas for the order of degeneracy.

\subsection{Critical points of the pure-gravity internal spectrum}
\label{sec:gravity-critical-search}
Both tensions vanish, the Bernoulli offsets are equal, and fluxes are fixed on each branch.
Let $h,D$ be the lower and upper depths in carrier units and $x=s^2$. At a flat collision
put $B_2=[x^2]D_{\rm i}(x,0)$. It agrees with $B$ in \eqref{eq:critical-minor} when
$\chi=0$. The two can differ when $\chi\ne0$.

\begin{lemma}
\label{th:gravity-sign-exclusion}
Fix $D$ with $D\coth D>4$, set $\theta=1$ and prescribe
$0<h<\infty$. On the exterior pure-gravity references with this
pair of depths, for all sufficiently small positive $r$,
\[
                  \chi<0,\qquad B_2>0 .
\]
More precisely there are $w>0$ and $P<-3/20$, determined by the
limiting flat data in carrier units, such that
\begin{equation}\label{eq:gravity-sign-exclusion}
 \chi=\sqrt r\,w P+O(r),\qquad B_2=P^2/4+O(\sqrt r).
\end{equation}
The signs persist for $\theta$ in a neighborhood of one. The
density neighborhood can be chosen uniformly on compact subsets
of the stated $(D,h)$ range, together with a sufficiently small
upper-ratio neighborhood.
\end{lemma}

\begin{proof}
Fix an admissible upper speed ratio ($D\coth D>3+\theta$) and use $c=-V$ in carrier units.
The upper endpoints are $a,a_+=\theta a$ and the lower interface speed is
$b=\sqrt{a_+^2+2(1-r)D}$. Put $U=(c-a)(c-a_+)/D$, $Y=b-c$, $J=Y^2/h-\gamma_-Y-1$. By
\eqref{eq:zero-spring}, the mean determinant times $r$ is $(U-1)J-r$. At an exterior double
root, eliminate $\gamma_-$ from the determinant and its speed derivative:
\begin{align}
 (U-1)^2(1+Y^2/h)+r(U-1)&=r Y U',\qquad
 \gamma_-=Y/h-(1+r/(U-1))/Y.\label{eq:gravity-small-r-stationary}
\end{align}
Let $c_s$ be the larger root of $U=1$. In a formula with
subscript zero or in a limiting coefficient below, the flat
endpoints are evaluated at $r=0$ and the rigid carrier speed
$a=[\coth D-(1-\theta)/D]^{-1/2}$. Then $Y_0=b-c_s>0$:
this is the strict inequality in
\eqref{eq:cut-budget} at $m=1$. With $e=\sqrt r$ write
$c=c_s+e W$ in \eqref{eq:gravity-small-r-stationary}.
Division by $e^2$ gives a simple positive limiting root $W=w=\sqrt{Y_0/[U'(c_s)(1+Y_0^2/h)]}$. Both the root and the recovered shear are analytic in $e$ and in
the trial $a$ near this value. At the limit the bed speed is
$b_{\rm bed}=c_s+j$, where $j=h/Y_0>0$.
The carrier surface Schur entry tends to
$a^2[\coth D-(1-\theta)/D]-1$ with nonzero $a$ derivative.
The lower pressure row multiplied by $r$ has strictly positive
stationary entry even at zero wave number at the limit, since
$b b_{\rm bed}/h>1$; it increases with $k\coth(kh)$.
Thus the coupled carrier selects the rigid value of $a$ up to
$O(r)$. The collision is the one in \Cref{th:shear-cut} by uniqueness.

To compare derivatives, temporarily vary $r$ and $\gamma_-$
independently at fixed $D,h,\theta$, keeping the carrier by its
simple scalar equation. At $r=0$ the lower pressure row is
autonomous after multiplication by $r$. Its nonconstant harmonics
are invertible in the steady problem, and its zero mode at fixed
head is regular by $b b_{\rm bed}/h>1$. The lower graph along the
upper carrier branch is therefore the flat lower graph at the
running head. The upper block, with lower displacement set to zero,
is a rigid-bed wave. Denote their two mean speeds at zero exponent
by $C_l(x),C_s(x)$, with the carrier speed coordinate convention
just specified. Each is a simple root in its own block: the
rigid long roots are distinct, the lower two roots are distinct,
and the carrier group speed is separated from the larger upper
$c$ root. Near $\theta=1$ the group speed is separated from all
mean roots by continuity from the rigid irrotational group speed;
for a general upper ratio the bound in
\eqref{eq:automatic-group} also separates it from the collision.
Only this latter gap is needed on the contour around $c_s$.

Let $g(x)=C_l(x)-C_s(x)$ evaluated at zero density but at the shear
of the selected positive-density reference. For the first two
$x$ derivatives, the squared splitting at positive density differs
from $g(x)^2/4$ by $O(r)$ in Taylor coefficients. For this comparison we retain both means inside one contour in the speed plane.
Indeed, the mean determinant multiplied by $r$ has the nonzero
complementary factor on that contour. Differentiating the retained
Schur determinant in \Cref{lem:count}, as in \eqref{eq:derivative-check},
uses only finitely many Fourier blocks at the required amplitude orders.
Each order-$j$ Taylor term shifts a harmonic by at most $j$, while
flat inverses and Bloch derivatives preserve the harmonic index.
These finite systems extend regularly after the same lower-row scaling:
the nonconstant
lower blocks just checked are positive, the complementary upper
harmonics are the rigid ones, the fixed-parameter steady mean
block is invertible, and the rigid carrier is transverse since
$2a a_+\coth D-\gamma_+a_+ +a^2D\csch^2 D>0$.
Neither the two-root power sums nor their derivatives require
separation of these two mean speeds. At zero density the triangular
system gives $g^2/4$ exactly. Analyticity of these finite jets
in $r,\gamma_-$ and the other data gives the claimed comparison
also after one parameter derivative. At the actual collision
$J=r/(U-1)$; at the limiting lower root
$-J'=Y_0/h+1/Y_0$. Hence $C_l(0)$ exceeds the double speed by
$e w+O(r)$, while the latter exceeds $C_s(0)$ by $e w+O(r)$.
Replacing the carrier and $b$ by their zero-density values at the same shear introduces an $O(r)$ error. Thus $g(0)=2ew+O(r)$, proving
\eqref{eq:gravity-sign-exclusion} with
$P=\partial_x(C_l-C_s)$ at the limiting collision.

Let $L_0\mathcal D$ be the derivative of the running flat state,
where $\mathcal D=2aa_+\partial_{a^2}$ at fixed fluxes and
vorticities. At zero density, the upper flux and vorticity give
$\mathcal D a_+=a$ and $\mathcal D D=-D$, as in the fixed-flux
calculation of \Cref{prop:automatic-carrier}. Differentiating
$b^2-a_+^2=2D$ gives $\mathcal D b=(aa_+-D)/b$. The lower flux
$bh-\gamma_- h^2/2$ and bed speed $b_{\rm bed}=b-\gamma_-h$
then give $\mathcal D h=-h\mathcal D b/b_{\rm bed}$ and
$\mathcal D b_{\rm bed}=(b/b_{\rm bed})\mathcal D b$.
Differentiate $(b-C_l)(b_{\rm bed}-C_l)=h$ at the lower root
$C_l=c_s$. Since the lower fluid remains flat this gives
\begin{equation}\label{eq:gravity-lower-mult}
 \partial_x C_l=L_0 K(j)\frac{a a_+-D}{b},\qquad
 K(j)=1+\frac{Y_0^2}{(c_s+j)(Y_0+j)} .
\end{equation}
In particular $K(j)>1$ for every finite positive $h$.

Now set $\theta=1$. Write $q=\sqrt D$, $C=\coth D$, $E=\csch^2 D$, $a=C^{-1/2}$,
$c_s=a+q$, $b=\sqrt{a^2+2D}$. The flat part of
$\partial_x C_s$ is $L_0(a-q/2)$.
In the rigid upper strip let $m,M$ be the relative mean elevation
and velocity at the actual head. The steady relative mean equations
\eqref{eq:meanmass}--\eqref{eq:meanmom} at speed zero yield
\[
 J_s=(C-a^2)/4,\quad M=-\frac{1/(2a)+aJ_s}{D-a^2},
 \qquad m=aM-J_s.
\]
In the rigid irrotational strip, \eqref{eq:second} gives the
second-harmonic displacement $t_2=(3-a^4)/(4a^6)$ and trace
$h_2=at_2-1/(2a)=3(1-a^4)/(4a^5)$. The projected cubic
\eqref{eq:cubic} and flat derivative give $L_0=N/(2+a^2DE)$,
where $N=1+(C-a^2)(m+t_2/2)+h_2/a^3+2M/a$.
Let $Z=1+2q/a+a^2DE$, $C_1=C-DE$, $v_0=1/(aq)-2J_s$.
In the scalar rigid pressure entry at speed $-c_s$ the coefficient
due to the wave shape relative to the running flat is
\begin{align}
 R_s={}&(2/q-a/q^2)M+(J_s+C/2)/q^2-aE/q+E/2\nonumber\\
       &-2v_0 C_1/Z+2v_0^2(C+DE)(a+q)^2/Z^2 .
 \label{eq:gravity-shape}
\end{align}
For verification, the affine slope in \eqref{eq:physical-direct}
is $1/q$. The direct entry is
$2(M+a/2)/q-m/q^2+C(1/a-1/q)^2/2-1/2$, the first line above.
In \eqref{eq:physical-vertex} the scalar vertex and its derivative
in $\mu$ are $v_0$ and $-C_1/2$: the terms containing $q E a$
and $DE a/q$ cancel. The scalar carrier divisor is
$(1+\mu)\coth((1+\mu)D)[a-\mu c_s/(1+\mu)]^2-1$.
Its first two derivatives are $-Z$ and $2(C+DE)(a+q)^2$.
Subtracting the constant terms of the two reflected quotients of
the squared vertex gives the second line. The mean entry has
$c$ derivative $2/q$. The displacement of its simple zero is
therefore $-qR_s/2$, so that
\[
 P=L_0\left[K(j)(a^2-D)/b-a+q/2\right]+qR_s/2 .
\]

Monotonicity of $D\coth D$ gives $D>3.9$. The exponential formula gives
$C<1.002$, $a>0.999$, $DE<0.009$, and $J_s<0.001$ throughout:
$D\csch^2D$ is decreasing in this range and $e^{7.8}>2000$.
It follows that $|M|<0.174$, $|m|<0.176$, $t_2\ge1/2$ and
$h_2>0$. Hence $L_0>0.32$. Also $v_0>0$ since
$2J_s=a^2E/2$ and $qE<0.009/q$. The second line of
\eqref{eq:gravity-shape} is nonpositive: $v_0\le1/(aq)$ and,
with $n=q/a>1.97$,
\[
 \frac{v_0(C+DE)(a+q)^2}{C_1 Z}
 \le \frac{C+DE}{C-DE}\frac{n+2+1/n}{1+2n}<1 .
\]
The last rational factor decreases for $n>0$ and is less than
$0.92$ at $1.97$. Dropping the negative terms in the first line
now gives $qR_s/2<0.14$.
Finally $b<1.51q$ and
$(D-a^2)/b+a-q/2\ge(q-1/q)/1.51+a-q/2>0.95$,
using $q>\sqrt{3.9}$. Equations \eqref{eq:gravity-lower-mult}
and \eqref{eq:gravity-shape} yield
$P<-0.32\cdot0.95+0.14<-3/20$.
The flat selections and all the finite jets are analytic near
each such reference. Compactness gives the asserted uniform
neighborhoods and the strict signs at positive density.
\end{proof}

\begin{corollary}
\label{cor:pure-entire-ray}
On a compact upper-depth interval in $D\coth D>4$ there are
$r_0>0$, $\delta_0>0$ and constants $0<c<C$ such that for
$0<r<r_0$, $|\theta-1|<\delta_0$, and every exterior reference
at these upper data,
\begin{equation}\label{eq:pure-ray-scale}
 c\sqrt{r\,h/(1+h)}\le-\chi\le C\sqrt{r\,h/(1+h)},\qquad
 c\le B_2\le C .
\end{equation}
Here all lower depths are finite, and their range is $(0,\infty)$.
In particular the limits $r\downarrow0$ and $h\downarrow0$ can
both make the measured quadratic coefficient arbitrarily small
without producing a critical flat point at positive parameters.
\end{corollary}
\begin{proof}

Set $q_l=h\gamma_-$, $t=\sqrt{rh}$. The exact flat mean equation is
$(U-1)[Y^2-q_lY-h]=rh$. The collision equations become
\[
 (U-1)^2(h+Y^2)=t^2(Y U'-(U-1)),\qquad
 q_l=Y-h/Y-t^2/[Y(U-1)] .
\]
At $c=c_s+t W$ the divided first equation has a simple positive
limiting root $W^2=Y_0/[U'(c_s)(h+Y_0^2)]$, bounded above and
away from zero as $h\to0$. The second quotient cancels one power
of $t$. Treating $t,r,h$ as independent for these flat equations
gives uniform analytic selection near the corner, followed by
$t^2=rh$. The surface carrier equation is simple there, as is
also seen from the scaled symbols below. In particular
$q_l=Y_0-h/Y_0+O(r+t)$.

For the Taylor systems, scale the interface displacement as $h\xi$ and multiply the lower
pressure row by $r$. Treat $r,h,q_l$ as independent and impose the simple carrier equation.
The required steady and spectral Taylor coefficients extend analytically to $r=h=0$:
The changing flat lower height divided by $h$ is the root $l$
near one of $l\widehat b-q_l l^2/2=b-q_l/2$, where $\widehat b$
is the running top speed. Its derivative in $l$ is $b-q_l>0$.
A nonconstant lower streamfunction trace carries a factor $h$:
the first displacement is $h\xi$ and a base shear term with two
displacements is $(q_l/h)(h\xi)^2$. More generally Taylor evaluation
on the moved graph multiplies a vertical derivative of order $j$
by $(h\xi)^j$. For a lower harmonic with top trace $h f$, the
odd derivatives of order $2i+1$ at the top are
$k^{2i}[hk\coth(kh)]f$, the even derivatives of order $2i$ are
$k^{2i}hf$. These formulas and the affine zero mode prove the
trace scaling inductively, including after varying flat height by
the factor $l$. Velocities on the graph are bounded and analytic:
the Taylor change of the base horizontal velocity is proportional
to $q_l\xi$. Equivalently in the spectral boundary equation a
lower shear multiplier acts on a trace divisible by $h$.
For the lower pressure gradient on the graph use
$G=-1-u(uZ')'$ from \Cref{sec:pencil}, which has no singular
vertical derivative. These facts prove regularity of each
finite forcing term, including Bloch derivatives since
$hk\coth(kh)$ is analytic at $kh=0$.

At the corner the lower stationary block on each nonzero harmonic
has limiting diagonal $b(b-q_l)>0$, while the upper stationary
blocks are the rigid ones. The scaled steady mean determinant is
$k_u b(b-q_l)>0$. The upper projected carrier has the rigid
transverse derivative. Thus the solutions of the finite steady systems and the complementary inverses remain bounded and analytic. In the spectral calculation we retain both components at the first harmonics before eliminating their lower entries. The determinant divided by $\mu^2$
extends in these corner parameters: the translation zero and
reflection hold in the open physical quadrant, hence also for
the regular Taylor coefficients at its boundary. At the origin
in amplitudes the complementary speed factor on the two-root
circle is nonzero. The other lower mean root at $h=r=0$ is $b$,
separated from $c_s=b-q_l$ since $q_l>0$. Thus the first two
$x$ coefficients of the squared splitting are analytic jointly
in $r,h,q_l$ near this corner.

On $r=0$ the lower system is autonomous, as above. On $h=0$
the upper system is autonomous since the upper graph sees lower
displacement $h\xi=0$. In either case the two simple scalar mean
roots in their respective blocks give analytic coefficients of a
signed speed difference, lower minus upper. This factorization
does not require the two roots to differ at the corner: in the
triangular determinant the upper translated carrier factor divides
by $\mu^2$ on the upper block, while the lower block has no stationary
nonconstant kernel. On $r=0$ it is the flat lower block and on
$h=0$ it is the block linearized about the periodic lower response.
Its limiting mean root is simple in both cases. Reflection and
half-period translation hold for each diagonal block. The signed
gaps on the two axes therefore agree at their intersection with
the same choice of roots and admit a common extension $g$ of
their jets in $x$ through order two. For instance add the two axis
jets and subtract their common corner jet, keeping $q_l$ as a
parameter. At $x=0$ choose $g$ to be the smaller root of
$Y^2-q_lY-h=0$ in the $c$ coordinate minus the root $c_s$ of
$U=1$, using the actual selected $a,b$ throughout. This choice
agrees with both axes by the exact flat determinant. The first two
$x$ coefficients of $D_{\rm i}-g^2/4$ vanish on $r=0$ and on $h=0$;
their convergent Taylor series are therefore divisible by $rh$.
Both factors are needed when $h\ll r$.

At the physical collision $g(0)=2t W+O(t^2)$, where $W$ remains strictly positive and bounded: one gap from $c_s$ to the double
speed is $tW$ and the other follows by dividing
$t^2/(U-1)$ by the absolute derivative $2Y-q_l$ of the lower
factor. To first order it equals $tW$ by the stationary equation.
Also $g_x(0)=P(h)+O(r+t)$ at $\theta=1$. Indeed, the extension is
analytic, $q_l$ differs by $O(r+t)$ from its limiting value,
and the axis derivative at that value is exactly
\eqref{eq:gravity-lower-mult} minus the upper drift.
The expression for $K$ extends to $j=0$ and remains bounded.
Thus $\chi=g(0)g_x(0)/2+O(t^2)$ and
$B_2=g_x(0)^2/4+O(t)$ uniformly at the thin end. The strict
margin already proved persists in an upper-ratio neighborhood
by continuity.

Write $u=1/h$ and retain unscaled displacements. Now
$\gamma_-=uY-(1+r/(U-1))/Y$ approaches $-1/Y_0$ at the corner.
The original stationary equation divided after $c=c_s+\sqrt r\,W$
is regular uniformly down to $u=0$, and $W$ remains bounded above
and away from zero. At fixed flux the running height increment
$H$ satisfies
$(bu-\gamma_-)H+\Delta b+uH\Delta b-u\gamma_-H^2/2=0$,
where $\Delta b$ is the increment of the lower top speed.
Its first coefficient remains positive. Flat selection, steady
coefficients and complementary stationary inverses are regular:
nonzero lower harmonic symbols and their finite derivatives have
bounded limits, the lower zero-mode slope is $u$, and
$r k_u k_l=k_u b(bu-\gamma_-)$ remains positive.

For the spectral Taylor expansion at $y=0$, replace the lower mean symbol $\mu\coth(\mu h)$
by an independent constant $z$, keeping the harmonic equation for higher vertical
derivatives and the steady wave fixed. At $\mu=0$ the odd translation
vector is still in the kernel for every $z$ near $u$.
Indeed each Taylor coefficient of its harmonic streamfunction in
the lower flat strip is odd on the even steady graph, and its
constant Fourier component vanishes. Multiplication by the even
graph in vertical Taylor evaluation preserves this property. The
same zero and the reflection in $\mu$ therefore permit division
of the reduced determinant by $\mu^2$ identically in $z$ (to the
finite steady orders needed here). Substituting the actual even
symbol after division and then evaluating at $\mu=0$ uses only
$z=u$. In particular no derivative of $\mu\coth(\mu h)$ is
required for these intercepts. The remaining nonzero-mode
hyperbolic multipliers, differentiated finitely many times in
$k$ and flat height, remain bounded on a fixed complex disk about
each nonzero harmonic because $h^j e^{-c h}$ is bounded for every
fixed $j$. All the divisions used in the finite jets, including
the complementary determinant on the joint mean circle, have
nonzero limits at $u=r=0$ after multiplication of the interface
row by $r$. This gives bounded derivatives in $r,\gamma_-$ and
continuity in $u$ at the endpoint for the first two $x$ coefficients.
It proves the earlier $O(r)$ comparison uniformly here.
Since $K(h/Y_0)\to1$, the negative drift margin persists to this
end as well. Combining the two endpoint estimates with compactness
at intermediate lower depths proves \eqref{eq:pure-ray-scale}.
\end{proof}

\begin{proposition}
\label{prop:gravity-critical-test}
Fix $D,\theta>0$ with $D\coth D>3+\theta$. Use the limiting
rigid carrier and the speeds $c_s,b,Y_0$ defined above. Put $A_* = L_0(a a_+-D)/b$, $S_* = \partial_x C_s(0)$. Both numbers depend only on the upper data. Suppose $A_*\ne0$.
If $1<S_*/A_*< b/c_s$, there is one candidate $h_*>0$, given by
$h_*=Y_0 j_*$ with
\begin{equation}\label{eq:gravity-critical-depth}
 (c_s+j_*)(Y_0+j_*)=Y_0^2/(S_*/A_*-1).
\end{equation}
For every sufficiently small positive $r$ the exact coefficient
$\chi$ has a unique simple zero near $h_*$ at
$h(r)=h_*+O(\sqrt r)$. Conversely a sequence of zeros with
$r\downarrow0$ and lower depth tending to a finite positive value
requires this strict ratio condition and has limit $h_*$.
On the conditional critical branch let
$T_*=\partial_x^2(C_l-C_s)(0)$ on the auxiliary zero-density
branch at $h_*$ and its limiting collision shear. Then
\begin{equation}\label{eq:gravity-critical-curvature}
 B=\tfrac12\sqrt r\,w(h_*)T_*+O(r).
\end{equation}
In particular the sign, when $T_*\ne0$, is the sign of $T_*$.

The following estimate also applies away from $\theta=1$.
For any compact interval $I\subset(0,\infty)$, uniformly for
$\theta\in I$ as $D\to\infty$,
\begin{equation}\label{eq:rigid-critical-ratio}
 A_*=-\frac{\sqrt D}{2\sqrt2\,\theta}+O_I(1),\qquad
 S_*=-\frac{\sqrt D}{4\theta}+O_I(1),\qquad
 \frac{S_*}{A_*}=\frac1{\sqrt2}+O_I(D^{-1/2}).
\end{equation}
For each sufficiently large finite $D$ there is $r_0(D,I)>0$
such that $\chi<0$ at every exterior reference with
$\theta\in I$, $0<r<r_0(D,I)$ and $0<h<\infty$. More generally,
for every sufficiently large $D$ and every $0<\theta<D\coth D-3$,
the same conclusion holds with a threshold $r_0(D,\theta)>0$.
\end{proposition}
\begin{proof}
At $r=0$, the lower fluid stays flat at the running head. Relative to this interface, the
upper mean and cubic equations are those of the rigid strip. The fixed-flux, fixed-vorticity
derivatives of the upper depth and endpoint speeds depend only on the upper data. A common
vertical translation leaves the upper speed equation invariant, so $L_0$ and $S_*$ are
independent of $h$.
By \eqref{eq:gravity-lower-mult} the limiting drift difference is
$P(h)=A_*K(h/Y_0)-S_*$. The factor $K(j)$ decreases strictly from
$b/c_s$ to one, since the positive product in its denominator
increases strictly. Thus a finite positive zero exists precisely
in the stated open interval, is unique, and has $P'(h_*)\ne0$.
For fixed positive finite $h$, the analytic two-root construction
in the first part of the proof of \Cref{th:gravity-sign-exclusion}
gives $\chi/\sqrt r=w(h)P(h)+O(\sqrt r)$ analytically in
$(\sqrt r,h)$ across $r=0$. The implicit function theorem at
$h_*$ and continuity at any finite positive limit give the
two assertions about exact zeros.

The contribution of the lower layer to $T_*$ follows directly from its flux. Write $b(x)$ and $e(x)$ for the running lower top and
bed speeds and set $Y=b-C_l$, $j=e-C_l$, $K=1+Y^2/[e(Y+j)]$
along that flat branch. Regard $b$ temporarily as its coordinate.
The fixed lower flux gives $e_b=b/e$ and $h_b=-h/e$, including
the case of zero lower vorticity. Differentiating $Yj=h$ gives
$(C_l)_b=K$ at every nearby point. Therefore, at the candidate,
\begin{align*}
 T_*&=K b_{xx}+K_b b_x^2-(C_s)_{xx},\\
 K_b&=(K-1)\left[
 \frac{2(1-K)}Y-\frac{b}{e^2}
 -\frac{1+b/e-2K}{Y+j}\right].
\end{align*}
Here $b(x)^2=a_+(x)^2+2D(x)$ along the running flat state; thus
$b_x,b_{xx}$ are determined by its upper data. The formula for
$K_b$ follows by differentiating the positive quotient $K-1$.

On this branch the same contour comparison gives
$0=\chi=g(0)g_x(0)/2+O(r)$, and
$g(0)=2\sqrt r\,w(h_*)+O(r)$. Hence $g_x(0)=O(\sqrt r)$.
Extracting the second Taylor coefficient of $g(x)^2/4$ gives
$[g_x(0)^2+g(0)g_{xx}(0)]/4$, up to the $O(r)$ contour
error for $B_2$. Analyticity at the finite limiting depth gives
$g_{xx}(0)=T_*+O(\sqrt r)$. Since $B=B_2$ here, this proves
\eqref{eq:gravity-critical-curvature}.

To prove \eqref{eq:rigid-critical-ratio} put $q=\sqrt D$ and fix
$\theta\in I$. All estimates below are uniform on $I$. The rigid
carrier equation gives $a=1+O(D^{-1})$ and
$\gamma_+=(1-\theta)a/D=O(D^{-1})$. Consequently
$b=\sqrt2\,q+O(q^{-1})$ and
$c_s=(a+a_++\sqrt{(a-a_+)^2+4D})/2=q+O(1)$.
We measure drift relative to the flat state at the same head.
Write $C=\coth D$ and $l=a^{-2}$. In the steady mean equations
$M=(am-B_S)/D$, $(1+a\gamma_+)m-aM+J_S=0$, the forcings are
$B_S=a(C+l)/4$ and $J_S=a^2(l^2-1)/4$. Thus $m,M=O(D^{-1})$.
The second harmonic solves $h_2=at_2-B_S$ and
$(1+a\gamma_+)t_2-a[(C+C^{-1})h_2+a/2]+J_S=0$.
Its scalar divisor is $-a^2/C$, giving
$t_2=1/2+O(D^{-1})$, $h_2=O(D^{-1})$. With $o=m+t_2/2$
the projected cubic in \eqref{eq:cubic} is
\[
 N=a^2(l^2-1)o+a(C+l)M+
 a[(C+l)(C+C^{-1})/2-1]h_2+a^2(3l+C)/4=1+O(D^{-1}).
\]
Dividing by $2aa_+C-\gamma_+a_++a^2D\csch^2D
=2\theta+O(D^{-1})$ gives $L_0=1/(2\theta)+O_I(D^{-1})$.
This proves the estimate for $A_*$.

For a bound uniform over all admissible upper speed ratios at large
$D$, consider the rigid carrier at zero density. Put $z=c_s-a$,
$u=c_s-a_+$, $p=z/D$, $v=1/z$, and $W=z+u$. The mean root gives
$zu=D$, $p+\gamma_+=v$. Uniformly over the geometric range,
$a$ is bounded above and away from zero, $z\ge\sqrt D-O(1)$,
$z\gtrsim1+\theta$ and $z=O(D)$. Indeed $a^{-2}=\coth D-
(1-\theta)/D$, $u=z+a-a_+\le z+a$, and $z=a_+-a+u$.
With $b^2=z^2+u^2+2a(z-u)+a^2$ these identities give
$b/z\le\sqrt2+O(D^{-1/2})$ and $u/W\le1/2+O(D^{-1/2})$.
The exact fixed-flux derivative is $\mathcal D c_s=a-u^2/W$.
Consequently, for an absolute $k>0$ at large $D$,
\begin{equation}\label{eq:allratio-margin}
 \mathcal D c_s-(aa_+-D)/b
 =a(1-a_+/b)+\frac{D}{b}\left(1-\frac{bu}{zW}\right)
 \ge kD/z .
\end{equation}
Also $aa_+<D$, since $\theta<D\coth D-3$ and
$D/a^2=D\coth D-1+\theta>\theta$.

We verify $L_0\gtrsim(1+\theta)^{-1}$ for the steady branch.
Along any sequence $D\to\infty$ take a subsequence for which
$l=a^{-2}\to l_\infty\in[1,2]$. By the steady mean and second-harmonic equations above, $M=O(D^{-1})$,
$m\to-(l_\infty^2-1)/4$,
$t_2\to(l_\infty^2+2l_\infty-1)/4$ and
$h_2/a\to(l_\infty^2+l_\infty-2)/4$. The steady mean divisor
is $a^2(\coth D-1/D)$, bounded below. Hence
$o=m+t_2/2\to(1+2l_\infty-l_\infty^2)/8>0$.
In the formula for $N$ above, after division by $a^2$,
the terms containing $o$ and $h_2/a$ have nonnegative limits
and the last term tends to $(3l_\infty+1)/4\ge1$.
The positive flat carrier derivative is at most $C(1+\theta)$.
The subsequence argument gives the uniform lower bound for $L_0$.

For the rigid shape correction let $C_D=\coth D$,
$E_D=\csch^2D$, $L_S=1/a=aC_D-\gamma_+$.
The scalar version of \eqref{eq:physical-direct} at $c_s$,
with affine slope $p$, reduces exactly to
\[
 (p+v)M-v^2m+\tfrac12C_Dv^2+
 E_D(a^2C_D/2-av).
\]
Indeed $2p+\gamma_+=p+v$ and $L_S-p=aC_D-v$.
For $\theta\ge1$ the steady mean forcing
$J_S=a^2(l^2-1)/4$ is nonnegative. Then
$m=-(J_S+a B_S/D)/[a^2(C_D-1/D)]<0$ and $M=(am-B_S)/D<0$.
For $\theta<1$, $p,v=O(D^{-1/2})$ and $z\asymp\sqrt D$.
Thus in both cases the direct entry is bounded above by $C v^2$.
The same upper bound holds for the pole terms. In fact the scalar
vertex at zero and its first derivative from \eqref{eq:physical-vertex} are
\[
 \frac{(aC_D+L_S)v-a^2E_D}{2},\qquad
 -\frac{C_D}{2}+\frac{aE_D/v+aDE_D(aC_D-v)}{2}.
\]
These follow by using the incident trace $z$, $L_S-p=aC_D-v$
and the even mean conormal. They are $O(v)$ and $O(1)$.
The carrier divisor has first derivative
$-[(aC_D+L_S)z+1+a^2DE_D]$ and second derivative $O(z^2)$.
Taking the constant term of the reflected quotients gives $O(v^2)$.
If $R_s$ denotes the resulting relative entry, then
$S_*=L_0\mathcal D c_s-R_s D/W$, and $R_sD/W\le C D/z^3$.
Since $(1+\theta)/z^2=O(D^{-1/2})$, \eqref{eq:allratio-margin}
gives $S_*-A_*\gtrsim L_0D/z>0$. Moreover $A_*<0$, so
$P(h)=A_*K(h/Y_0)-S_*\le A_*-S_*<0$ for the entire lower-depth
range. At each fixed admissible $(D,\theta)$ the two endpoint
arguments of \Cref{cor:pure-entire-ray} now give the stated
positive-density exclusion, with a threshold depending on $D,\theta$.

For $\theta\in I$ the same bounds are uniform by compactness,
including the lower stationary divisors and the separation from the
carrier group speed. In this case $z,u=\sqrt D+O_I(1)$ and
$m,M=O_I(D^{-1})$. The formula for the direct entry and the pole
bounds give $|R_s|=O_I(z^{-2})$. Thus
$S_*=L_0(a-u^2/W)+O_I(D/z^3)=-\sqrt D/(4\theta)+O_I(1)$.
Together with the estimate for $A_*$ this proves
\eqref{eq:rigid-critical-ratio} and the assertion about $r_0(D,I)$.
\end{proof}

One term of the critical-point equation has a fixed sign at every admissible exterior
collision. In carrier units, set $\mathcal D=2a_sa_+\partial_\lambda$ for $\lambda=a_s^2$,
holding the physical fluxes, bed, vorticities, Bernoulli offset difference and trial speed
$c$ fixed.

\begin{lemma}\label{lem:global-flat-sign}
Write $a=a_s$, $b=a_-$, $b_e=b-\gamma_-h$, $y=b-c$, and set
\[
 U=(c-a)(c-a_+)/D,\quad G=U-1,\quad
 J=y^2/h-\gamma_-y-1,\quad f=GJ-r .
\]
At every finite pure-gravity exterior collision, $f=f_c=0$,
$G>0$, $f_{cc}<0$, and
\begin{equation}\label{eq:global-flat-bound}
 -\mathcal D f\ \ge\ \frac{rU_c}{G}
 \left[\frac y2+
 \frac{(b-a_+)^2(a+a_+)}{2b(2b-a-a_+)}\right]>0 .
\end{equation}
In particular the squared internal half-difference of speeds has
strictly negative derivative along $\mathcal D$ on the flat family.
Let $L$ be the rate of motion along $\mathcal D$ of the flat state
at the running head, per unit $x=s^2$. Let $\mathcal R$ be the
relative wave-shape coefficient in the normalization $f=rP_0$.
Then the exact critical-point condition is
$\mathcal R=L(-\mathcal D f)$. Wherever $L>0$, it requires a
positive shape coefficient at least $L$ times the right side of
\eqref{eq:global-flat-bound}.
\end{lemma}
\begin{proof}
At the double root, $G,J>0$ and each has two distinct real roots in $c$. Thus
$(\log(GJ))_{cc}$ is the negative sum of the four inverse squared distances to these roots.
Since $(GJ)_c=0$, $f_{cc}=r(\log(GJ))_{cc}<0$.

Put $z=c-a$, $u=c-a_+$, both positive. From $c<b$ and $zu>D$
we have $a<b-D/(b-a_+)\le (b-a_+)/2$, since
$b^2-a_+^2=2(1-r)D$. Thus $aa_+<(1-r)D$,
$\mathcal D b=(aa_+-(1-r)D)/b<0$. The flat flux gives
$\mathcal D h=-h\mathcal D b/b_e$. Differentiating at the
collision and using $J=r/G$, $2y/h-\gamma_-=rU_c/G^2$ yields
\begin{equation}\label{eq:critical-flat-identity}
 \mathcal D f=\frac rG(\mathcal D U+U_c\mathcal D b)
 +G\frac{y^2}{h b_e}\mathcal D b .
\end{equation}
The second term is negative. For the first, $D U_c=z+u$ and
$D\mathcal D U=zu-a_+u-az$. It follows that
\[
 -\frac{\mathcal D U+U_c\mathcal D b}{U_c}
 =\frac{b^2-a_+^2}{2b}-\frac{zu}{z+u}
 +\frac{a_+u(b-a)+az(b-a_+)}{b(z+u)} .
\]
The last term is positive. Since $\partial_c[zu/(z+u)]=(z^2+u^2)/(z+u)^2\ge1/2$, integration
from $c$ to $b$ gives $y/2$. At $c=b$ the first two terms give the second term in brackets
in \eqref{eq:global-flat-bound}.

The flat state at the running head exists locally. Indeed
$G(0)<0$ by $aa_+<D$, and $J(0)=bb_e/h-1>0$ by
$b_e=c+h(1+r/G)/y$ at the collision, so the steady mean matrix
is invertible at zero speed. The amplitude derivative of the flat
squared half-difference is $-2L\mathcal D f/f_{cc}$. More
explicitly, if $Q_{\rm w}$ is the full bracket in
\eqref{eq:physical-chi} for the unit kernel vector and $\nu>0$
is the complementary mean eigenvalue, then
$\mathcal R=r\nu Q_{\rm w}-L\mathcal D f$.
At the double root, the scalar Schur complement gives $f_{cc}=2r\nu m_2$. Hence
$\chi=-2(L\mathcal D f+\mathcal R)/f_{cc}$, yielding the critical-point condition.
\end{proof}

For the shallow lower-layer limit at fixed density ratio, set in carrier units
\[
 a=\big[\coth D-(1-\theta)/D\big]^{-1/2},\qquad a_+=\theta a,
 \qquad (c_s-a)(c_s-a_+)=D,\quad c_s>\max(a,a_+).
\]
Write $z=c_s-a$, $u=c_s-a_+$, $W=z+u$, and $r_g=1-(c_s^2-a_+^2)/(2D)=(u-2a)/(2z)$. The
strict geometric condition in \Cref{th:shear-cut} is $0<r<r_g$, equivalent at the rigid
carrier to $b=\sqrt{a_+^2+2(1-r)D}>c_s$ for $r>0$. Let $M$ be the rigid wave's second-order
mean horizontal velocity relative to the flat state at the same head, and take its drift
$L_0$ and upper speed derivative $S_*$ from \Cref{prop:gravity-critical-test}. All three
depend only on $D,\theta$. Set $v_1=a\csch D$ and define
\begin{equation}\label{eq:thin-density-poly}
 P(r)=\frac{L_0[aa_+-(1-r)D]}{c_s}-S_*
       +\frac{r}{2c_s}\big(v_1^2/2-2a_+M\big)
       -\frac{3r^2a_+^2v_1^2}{4c_s^3}.
\end{equation}

For the limiting lower problem at $h=0$, set $q_l=h\gamma_-$ along the thin-layer family and let $l$ denote the local lower
thickness divided by its reference value $h$. With the bed at
$Z=0$ and the interface at $Z=l$ in the stretched vertical
coordinate, the steady streamfunction divided by $h$ satisfies
$\psi_{ZZ}+h^2\psi_{qq}=-q_l$. The limiting profile has linear
horizontal velocity. Write $B_t,B_e>0$ for the magnitudes at its
top and bed. The fixed normalized flux $F=b-q_l/2$ gives
\[
 B_t=F/l+q_l l/2,\qquad B_e=F/l-q_l l/2,\qquad
 B_t^2-B_e^2=2q_l F .
\]
The harmonic extension of a perturbation trace $h f$ at the top
has limiting vertical derivative $f/l$, since the limiting
extension divided by $h$ is $Zf/l$. The slope correction to its
conormal vanishes there. In \eqref{eq:pencil} the upper row sees a
fixed bed. With the lower displacement scaled by $h$ and the lower
row multiplied by $r$, its lower diagonal at $h=0$ is
\[
 T_t l^{-1}T_t+q_lT_t=T_e l^{-1}T_t,\qquad
 T_j=-B_j-i\mu V D_\mu^{-1},\quad j=t,e .
\]
At $\mu=0$, $V=-c$, the operator $T_j=-B_j+c\Pi_0$ has kernel
precisely at $c=\langle B_j^{-1}\rangle^{-1}$, by solving its
rank-one equation. At the bed root $T_t$ is invertible since the
two flat speeds are separated by $Y=b-c_s>0$. Thus the bed speed, as
a function of the wave, is
\begin{equation}\label{eq:thin-bed-harmonic}
 C_e=\langle B_e^{-1}\rangle^{-1},\qquad
 B_e^2=\widehat b_e^{\,2}
       +r\big(U_b^2-\widehat a_+^{\,2}\big).
\end{equation}
Here $U_b$ is the signed rigid upper velocity at the bed and hats
denote the flat state at the same head. For the second identity
subtract the interfacial Bernoulli laws at the same head and
fixed streamline values. Both interfaces are at bed height on
$h=0$, their vertical velocities vanish, and the difference of
the lower squared top speeds equals $r$ times the difference
of the upper squared speeds. The flux identity above transfers
this difference to the lower bed.

\begin{proposition}\label{prop:thin-density}
Fix $D,\theta$ and $0<r<r_g$. On the exterior references of
lower depth $h$, with $w=[(W/D)(b-c_s)]^{-1/2}$, we have
\begin{equation}\label{eq:thin-density-splitting}
 \chi=\sqrt{rh}\,wP(r)+O(h),\qquad
 B_2=P(r)^2/4+O(\sqrt h)\qquad(h\downarrow0).
\end{equation}
The estimates are locally uniform in the strict parameter range.
If $\theta=1$, then $P(r)<-1/8$ throughout $0<r<r_g$.
There are also absolute constants $D_0,k>0$ such that
$P(r)\le-kD/z^2$ for $D>D_0$ throughout the geometric range of
$\theta,r$. In either case $\chi<0$ and $B_2>0$ for all sufficiently
small positive $h$ at each fixed triple.

At fixed $D,\theta$, any sequence of critical references with
$h\downarrow0$ and $r\to r_*\in(0,r_g)$ requires $P(r_*)=0$.
Conversely, each simple zero there gives a locally unique critical
branch $r(h)=r_*+O(\sqrt h)$. Its fourth-order coefficient satisfies
\begin{equation}\label{eq:thin-density-critical}
 B=\tfrac12\sqrt{r_*h}\,w_*\,
       \partial_x^2(C_e-C_s)(0)+O(h).
\end{equation}
Here $w_*=w(r_*)$, $C_s$ is the rigid upper speed, and $C_e$
is defined by \eqref{eq:thin-bed-harmonic} at the limiting data for $r_*$. Derivatives
in $x=s^2$ keep the fluxes and vorticity parameters fixed.
\end{proposition}
\begin{proof}
Set $q_l=h\gamma_-$ and $t=\sqrt{rh}$, treating $h,q_l$ as independent in the scaled
equations of \Cref{cor:pure-entire-ray}. At $h=0$ the upper carrier is rigid. For
$Y=b-c_s>0$ and $q_l=Y$, the lower stationary diagonal is $b(b-q_l)=bc_s>0$ and the scaled
steady mean determinant is $k_u b c_s>0$.
The rigid carrier is simple, with the other stationary harmonics
invertible. The trace recursion in that proof now applies at each
fixed positive $r$: its lower multipliers are $hk\coth(kh)$
and the change in background speed under displacement $h\xi$ is
$-q_l\xi$. Thus the finitely many steady and spectral Taylor
coefficients needed through $x^2$ are analytic in $(h,q_l,r)$
near $(0,Y,r)$. For the spectral coefficients one takes the contour
around the pair, separated from the other speeds even at the limit;
division by $\mu^2$ uses the translation mode as in that proof.
In particular setting $h=0$ at the same $q_l,r$ changes each
coefficient by $O(h)$.

The scaled flat collision equations in \Cref{cor:pure-entire-ray}
give $c=c_s+tw+O(h)$ and $q_l=Y-2tw+O(h)$. Indeed the first
divided equation at $c=c_s+t w$ gives $w^2 D^{-1}WY=1$.
In the second equation $t^2/[Y(U-1)]=tw+O(h)$, where
$U=(c-a)(c-a_+)/D$. The positive root is simple; the rigid
carrier speed changes by $O(h)$ by its stationary Schur equation.
These selections are analytic in $\sqrt h,r$ for $r>0$.

Relative to the running flat state the first cosine of $U_b$ is
$s v_1\cos q$ by harmonic extension, and its mean correction is
$s^2M+O(s^4)$. For $\delta=B_e^2-\widehat b_e^{\,2}$ this gives
\[
 \langle\delta\rangle=r(v_1^2/2-2a_+M)x+O(x^2),\qquad
 \langle\delta^2\rangle=2r^2a_+^2v_1^2 x+O(x^2).
\]
Expansion of the reciprocal mean in \eqref{eq:thin-bed-harmonic}
gives the respective multipliers $1/(2c_s)$ and $-3/(8c_s^3)$
at $q_l=Y$. The flat contribution is
$\partial_x\widehat b_e=L_0[aa_+-(1-r)D]/c_s$ by fixed flux.
The upper block, including the steady carrier, is autonomous on
$h=0$, so $\partial_x(C_e-C_s)=P(r)$ there at the limiting data.

Write $g=C_e-C_s$ on $h=0$ at the selected $q_l(h)$.
The triangular determinant gives the squared half-difference
$g^2/4$ there. We have $g(0)=2tw+O(h)$ and
$g_x(0)=P(r)+O(t)$. The $O(h)$ comparison of Taylor coefficients
therefore gives \eqref{eq:thin-density-splitting}. In particular
$\chi/\sqrt h$ extends analytically in $\sqrt h,r$, with limiting
value $\sqrt r\,wP(r)$. Continuity gives the necessary condition;
the implicit function theorem gives the branch at a simple zero.
There $g_x(0)=O(\sqrt h)$. Since
$[x^2](g^2/4)=(g_x^2+g g_{xx})/4$ at zero, the same coefficient
comparison proves \eqref{eq:thin-density-critical}.

It remains to bound the quadratic. From
$\mathcal D c_s=a-u^2/W$ one obtains the identity
\[
 \mathcal D c_s-\frac{aa_+-(1-r_g)D}{c_s}
 =\frac{u}{c_s}\left(a+\frac{a_+}{2}
                  +\frac{c_s(z-u)}{2W}\right).
\]
For $\theta=1$ its right side is $3a\sqrt D/(2c_s)>0.99$:
$D>3.9$, $a>0.999$ and $c_s=a+\sqrt D$. In this case
$S_*=L_0\mathcal D c_s-\sqrt D R_s/2$. The proof of
\eqref{eq:gravity-shape} gives $L_0>0.32$, $\sqrt D R_s/2<0.14$
and $|M|<0.174$. As $r<r_g<1/2$, $a\le1$ and
$\csch^2D<0.009/D$, the linear shape term of
\eqref{eq:thin-density-poly} is less than $0.03$.
Dropping its nonpositive quadratic term gives
$P(r)<-0.32\cdot0.99+0.14+0.03<-1/8$.

For large $D$ use the uniform rigid estimates proved in
\Cref{prop:gravity-critical-test}:
$a\asymp1$, $z\gtrsim\sqrt D$, $|M|\lesssim D^{-1}$,
$L_0\gtrsim(1+\theta)^{-1}$ and
$L_0\mathcal D c_s-S_*\le C D/z^3$.
Since $u>2a$, we have $c_s/W<1$.
If $z<u$, the parentheses in the identity above are at least
$a+a_+/2+(a_+-a)/2$; if $z\ge u$, they are at least $a+a_+/2$.
Thus in both cases they are bounded below by a fixed positive
multiple of $1+\theta$. Also $u/c_s\asymp D/z^2$ and
$r<r_g<D/(2z^2)$. Using $a_+<c_s$, the positive part of the
linear shape term is at most $C r/D$. Substitution gives
$P(r)\le-k_1D/z^2+C D/z^3+C/z^2$, which proves the stated bound
on increasing $D_0$. Strictness and \eqref{eq:thin-density-splitting}
give the signs at positive lower depth.
\end{proof}

For the uniform sign in \Cref{th:shear-cut}, it suffices to bound the
positive part of the relative wave coefficient.

\begin{proposition}\label{prop:all-density-sign}
There are absolute constants $D_*,k,K>0$ such that, for $D>D_*$,
every admissible pair $r,\theta$ in \eqref{eq:cut-budget} and
every finite lower depth $h>0$, the pure-gravity exterior reference
satisfies $\chi<0$. More precisely, put $Z=\sqrt D+\theta$ and
$R_D=D\csch^2D$. In the notation of \Cref{lem:global-flat-sign},
$L>0$ and
\begin{equation}\label{eq:all-density-comparison}
 \frac{\max(\mathcal R,0)}{L(-\mathcal D f)}\le \frac KZ,
 \qquad -\chi\ge k\frac{1+\theta}{2\theta+R_D}\frac{D^2G}{Z^3}.
\end{equation}
Consequently a critical reference requires $D\le D_*$ and
$1-2r>D_*^{-1/2}$.
\end{proposition}
\begin{proof}
In carrier units put $q=\sqrt D$, $z=c-a$, $u=c-a_+$, $y=b-c$, and $\ell=\min(1,h)$. All
constants are absolute. The notation $O_{\rm e}$ means a bound $C e^{-c_1D}$, with $c_1$
allowed to decrease to absorb fixed powers of $D$. The geometric condition gives
$\theta<D\coth D-3$ and $2r\theta^2<(1-2r)^2(D\coth D-1)$, so $Z\lesssim D$ and $r\lesssim
D/Z^2$. The bound $a/q<A_1\le1$ in the proof of
\Cref{th:shear-cut} makes the upper endpoint speeds polynomially
bounded in $D$. Since $b>c>q$ and $b_e>c$, the lower contribution
to the stationary interface diagonal at harmonic one is bounded
below by a positive multiple of $D/(r\ell)$ for large $D$.
Indeed the kinetic and shear terms before division by $r$ are
$b^2(\coth h-1/h)+bb_e/h$; use the second term for $h\le1$ and
the first for $h\ge1$. The upper part
$a_+^2(\coth D-1/D)+aa_+/D$ is positive.
Surface Schur elimination therefore gives
$a=[\coth D-(1-\theta)/D]^{-1/2}+O_{\rm e}\asymp1$.

It follows that $b,c,z\asymp Z$, since $b^2=a_+^2+2(1-r)D$,
$c>\max(q,a_+)$ and $a\asymp1$. Also $b-a_+\asymp D/Z$ and
\[
 0<G<U(b)-1=2(1-r)(b-a)/(b+a_+)-1
   \le (b-a_+)/(b+a_+)\lesssim D/Z^2.
\]
Thus $u=D(1+G)/z\asymp D/Z$, $y\lesssim D/Z$ and $U_c\asymp Z/D$.
The stationarity equation $G^2(1+y^2/h)+rG=ryU_c$ implies
\begin{equation}\label{eq:all-density-weights}
 G/y\lesssim Z/D,\quad G^2/(ry)\lesssim Z/D,\quad
 yG^2/(rh)\lesssim Z/D,\quad |\gamma_-|G^2/r\lesssim Z/D .
\end{equation}
For the last bound use $\gamma_-=y/h-(1+r/G)/y$.

At collision $H_I/H_S=G/(1+G)$ and $\nu\asymp1/G$.
In the proof of \eqref{eq:global-flat-bound} the difference of
the first two terms in $-(\mathcal D U+U_c\mathcal D b)/U_c$ is
nonnegative. Retain the last term and use the negative second
term of \eqref{eq:critical-flat-identity}. This gives
\begin{equation}\label{eq:retained-flat-margin}
 \frac{-\mathcal D f}{r\nu}\gtrsim
 \frac{a_+u(b-a)+az(b-a_+)}{Db}
 \gtrsim \frac{1+\theta}{Z}.
\end{equation}
The term containing $a$ persists as $\theta\downarrow0$.
Also $0<-f_{cc}\lesssim rZ^2/(D^2G^2)$, since
$f_{cc}=2r/(DG)-2r U_c^2/G^2+2G/h$ and $f_{cc}<0$.

To keep track of small densities, introduce the two positive numbers
\[
 j=\big[Z^2/h+(Z/y)(1+r/G)\big]^{-1},\qquad
 k_1=\big[Z^2/\ell+(Z/y)(1+r/G)\big]^{-1}.
\]
Then $j\lesssim\min(h/Z^2,D/Z^2)$, $k_1\le j$,
$k_1\le\ell/Z^2$ and $|\gamma_-|j\lesssim1/Z$.
At $n=1,2$ the stationary interface diagonal $I_n\asymp1/(rk_1)$;
at the mean and speed zero it is comparable to $1/(rj)$.
Indeed $bb_e/h=bc/h+(b/y)(1+r/G)$ and
$b/y-1=c/y\asymp b/y$. At nonzero harmonics add
$b^2[n\coth(nh)-1/h]$ as above. The upper entries are $O(Z^2)$
on those harmonics and $aa_+/D$ at the mean.

The first interface displacement is $O_{\rm e}r k_1$ and the lower
first boundary velocity is $O_{\rm e}r$ by \eqref{eq:P} and
\eqref{eq:stress}. The upper first velocity at the interface is
$O_{\rm e}$, and $B_-=O_{\rm e} r^2k_1$. More explicitly, with
$J=b\coth h-\gamma_-$ we have
$L_-=e_IJ$ and $4B_-=e_I^2(b\coth h+J)$.
Since $J\ge c/h$ and $b\coth h/J\le b/c$, one obtains
$\coth h\,|B_-|\lesssim L_-^2/b$, which also bounds
$|B_-|/h$.
In \eqref{eq:mean-id} at zero speed, the surface diagonal
$aa_+/D-1$ is bounded away from zero on the negative side:
the rigid value of $aa_+/D$ is
$\theta/(D\coth D-1+\theta)<1/2$.
The off-diagonal and both forcings are $O(Z/D)$.
For the forcings use $L_S=1/a+O_{\rm e}$,
$|a^{-2}-1|\lesssim Z/D$, the upper mean conormal $1/D$ and
the factor $r^2 k_1$ in the lower flux forcing.
Mean elimination and the flux identities therefore give
\[
 |m_S|\lesssim Z/D,\quad |m_I|\lesssim rj Z/D,\quad
 |M_-|+|\gamma_-m_I|\lesssim r/D .
\]
Here the means are relative to the flat state at the same head.
Use the superscript $\mathrm b$ for the rigid carrier at the same
$D,\theta$. The surface mean row and upper flux equation imply
\[
 |m_S-m_S^{\rm b}|+|M_+-M_+^{\rm b}|
 \lesssim (Z/D)|m_I|+O(e^{-c_1D})\lesssim r/D+O(e^{-c_1D}).
\]
In particular $M_+=O(D^{-1})$. At harmonic two the lower displacement
and lower Dirichlet trace are $O_{\rm e}r k_1$, and the corresponding
boundary velocity is $O_{\rm e}r$. The same inverse applies since
the lower forcing divided by $r$ contains $B_-/(r\ell)=O_{\rm e}$.
The surface second harmonic differs from its rigid value by
$O_{\rm e}$, its rigid divisor being $-(a^{\rm b})^2/\coth D$.
In \eqref{eq:cubic} the lower trace $R_-$ is $O_{\rm e}r\ell$
because $m_I=O(\ell)$, so its conormal has no thin-layer pole.
The lower cubic projection carries an extra factor $e_I/r=O_{\rm e}k_1$.
The full cubic numerator consequently differs from the rigid one by
$O(r/D)+O_{\rm e}$: the only nonexponential changes on the surface
are those of $m_S,M_+$, with bounded coefficients.
The rigid numerator is bounded above and away from zero by the
all-ratio rigid calculation in \Cref{prop:gravity-critical-test}.
The fixed-flux derivative of the carrier Schur entry is
$2aa_+\coth D-\gamma_+a_++a^2 R_D+\theta O_{\rm e}
\asymp2\theta+R_D$. Indeed its Schur correction differentiates
$(aa_+\csch D)^2/I_1$: $|\mathcal D b|\lesssim Z$,
$|\mathcal D h|\lesssim h$ and $Z|\gamma_-|k_1\lesssim1$
give $|\mathcal D I_1|\lesssim1/(rk_1)$. Hence
$L\asymp(2\theta+R_D)^{-1}$, with positive sign.

We prove the one-sided estimate $\mathcal R/(r\nu)\le K_1/Z^2$.
In the quadratic pressure entry normalize the kernel vector by
$H_S=1$; restoring the unit normalization multiplies the result
by a factor bounded above and away from zero. The common affine
slope at the two upper endpoints satisfies
\begin{equation}\label{eq:actual-upper-slope}
 p=\frac{z-uG/(1+G)}D=\frac zD-\frac Gz,\qquad
 p+\gamma_+=\frac1z=:v .
\end{equation}
In particular $|p|\lesssim Z/D$. The term $G/z$ accounts for
the mean interface displacement at the actual double root.

With $C_D=\coth D$ and $E_D=\csch^2D$, the surface part of
\eqref{eq:physical-direct} reduces to
\[
 (p+v)M_+-v^2 m_S+\tfrac12 C_Dv^2+
 E_D(a^2 C_D/2-av)+O_{\rm e}.
\]
Indeed insert $v_{20,S}=M_+-\gamma_+m_S+a/2$ and
$L_S-p=aC_D-v+O_{\rm e}$. For $\theta\ge1$ we have
$p>0$ by $z\ge u$, and $M_+^{\rm b}<0$ by the rigid mean
equations in \Cref{prop:gravity-critical-test}.
The possible positive error in $M_+$ is
$O(r/D)+O_{\rm e}=O(Z^{-2})$. For $\theta<1$, $Z\asymp q$
and $|M_+|\lesssim D^{-1}$. Thus the surface entry is bounded
above by $K_2/Z^2$. On the upper side of the interface
$|v_{20,+}|\lesssim D^{-1}$, since
$|\gamma_+m_I|\lesssim rjZ^2/D^2\lesssim r/D$.
The terms containing $pGv_{20,+}$, $p^2 m_I$ and
$\gamma_+v_{20,+}G^2$ are $O(Z^{-2})$ by $G,r\lesssim D/Z^2$,
$Z\lesssim D$ and $j\lesssim D/Z^2$: the respective bounds are
$C/(ZD)$, $CrZ/D^2$ and $C/Z^3$. The other wave traces
there are exponentially small.

For the lower side put $p_l=b_{0,-}$, $w=w_-$ and $n=\coth h$.
Then $|p_l|\lesssim yG/h$, $w=O_{\rm e}rG$ and
$v_{20,-}=O(r/D)$; indeed $k_1|p_l|\lesssim yG/Z^2$.
After division by $r$ all lower direct terms except the cosine
energy $nw^2/(2r)$ are $O(Z^{-2})$. For the velocity terms use
$(|p_l|G+|\gamma_-|G^2)/r\lesssim Z/D$ in
\eqref{eq:all-density-weights} and $rZ/D^2\lesssim Z^{-2}$.
For the displacement term use
$p_l^2 |m_I|/r\lesssim r y/D^2$, by $j\le h/Z^2$ and
$yG^2/h\lesssim rZ/D$.

We compute the lower cosine energy and the regular interface quotient
together. The following identity also applies at the two finite-depth
endpoints below. Set $H=H_I=G/(1+G)$, $e=e_I$ and
\[
 d_l=y/h,\quad s_l=(1+r/G)/y,\quad X=bn,\quad
 J=X-\gamma_-=X+s_l-d_l,\quad A=L_-=eJ .
\]
Here $\gamma_-=d_l-s_l$, $X/J\le b/c$ since $n\ge1/h$, and
$J\ge c/h+s_l$. By \eqref{eq:gravity-small-r-stationary},
$H^2(s_l+d_l)/r=U_c/(1+G)^2$.
Since $p_l=-d_lH$, the lower cosine trace is
$w=eH(X+s_l)$. In particular the entire coefficient of $v_{20,-}$
in the lower direct entry is $(2p_lH+\gamma_-H^2)/r=-U_c/(1+G)^2$.

In \eqref{eq:physical-vertex} write $b_I=-q_l+B_l$ and $I_1=I_l+C_l$,
where
\[
 q_l=\frac{eH}{2r}\{X(X+s_l)+Js_l\},\qquad I_l=bJ/r .
\]
Indeed the two terms involving $L_-$ give
$L_-(p_l+\gamma_-H)=-A s_l H$. Thus $B_l$ consists of
$b^2eH/(2r)$ and the signed upper vertex. Also
$C_l=a_+^2\coth D+\gamma_+a_+-(1-r)/r$.
Define $\mathcal E_l^0=nw^2/(2r)-2q_l^2/I_l$. Direct subtraction gives
\[
 \mathcal E_l^0=
 -\frac{A^2}{2rb}\left\{
 \frac{rU_c}{(1+G)^2}
 +H^2\big[1+X/J+(X/J)^2\big]\frac{d_l^2}{J}\right\}.
\]
In fact, on putting $T=(X+s_l)/J=1+d_l/J$, the expression
in the subtraction before multiplication by $A^2H^2/(2rb)$ is
$XT^2-(XT+s_l)^2/J=-s_l-d_l-[1+X/J+(X/J)^2]d_l^2/J$.
Both contributions have the same sign. Relative to the first term
inside the braces, the second is between zero and
$[1+b/c+(b/c)^2]y/c$: use $J\ge c/h$ and
$yG^2/(rh)\le U_c$. This bound requires no order of limits.

The two interface diagonals are comparable here since
$bJ=b^2(n-1/h)+bc/h+bs_l\asymp k_1^{-1}$ and
$rI_1\asymp k_1^{-1}$. Also $|q_l|/I_l\lesssim |A|H/b$,
using $s_l/J\le1$ and $X/J\le b/c\lesssim1$.
Restoring the actual vertex and denominator gives the error bound
\[
 \left|\frac{nw^2}{2r}-\frac{2b_I^2}{I_1}-\mathcal E_l^0\right|
 \lesssim |C_l|(|A|H/b)^2+|B_l|\,|A|H/b+B_l^2/I_1 .
\]
This follows by subtracting the two reciprocals and expanding
$(-q_l+B_l)^2$. For this large-depth family $|C_l|\lesssim
Z^2+1/r$, $A=O_{\rm e}r$, $e=O_{\rm e}rk_1$ and $B_l=O_{\rm e}$:
the surface contribution to the upper vertex carries a factor
$\csch D$, and the first-order upper interface wave traces are exponentially
small. The respective error bounds are $O_{\rm e}$ times
$(Z^2+1/r)r^2H^2/b^2$, $rH/b$ and $rk_1$. Each factor is bounded
uniformly even as $r$ or $h$ tends to zero. The remaining lower multiplication term
$-bAeH^2/(2r)$ is also $O_{\rm e}$.

The interface projection changes the surface vertex and its first
exponent derivative by $O_{\rm e}$. To estimate this derivative, let $b_{I,-}$ denote the lower contribution to $b_I$,
including the factor $1/r$. The incoming mean symbol is even, so
differentiating \eqref{eq:physical-vertex} at zero gives
\[
 2r b_{I,-}'=-V_*N(1)w+U_-N'(1)w+U_- e_I g_{0,-},
 \qquad N(k)=k\coth(kh).
\]
For this outgoing multiplier,
\[
 N'(1)=\coth h-h\csch^2h,\qquad
 N''(1)=2h\csch^2h\,(h\coth h-1).
\]
Both are bounded uniformly for $h>0$, by their expansions at zero and
infinity, and $N(1)\le1+1/h$. In particular $k_1N(1)\lesssim Z^{-2}$
since $k_1\le\ell/Z^2$. Using $w=O_{\rm e}rG$, $e_I=O_{\rm e}rk_1$
and $I_1^{-1}\lesssim rk_1$ bounds $|b_{I,-}'|/I_1$ by $O_{\rm e}$.
The upper interface terms in \eqref{eq:physical-vertex} have an
exponentially small wave trace or an upper off-diagonal multiplier.
Together with $|q_l|/I_l\lesssim |A|H/b$ and $B_l=O_{\rm e}$
this gives
$(|b_I|+|b_I'|)/I_1=O_{\rm e}$.
For the lower kinetic and shear part of the diagonal write
$B(\mu)=b+\mu V_* /(1+\mu)$ and $rI_-(\mu)=N(1+\mu)B(\mu)^2-\gamma_-B(\mu)$.
At zero its first two derivatives, multiplied by $r$, are
\[
 b^2N'(1)+(X+J)V_*,\qquad
 b^2N''(1)+4bV_*N'(1)+2nV_*^2-2(X+J)V_* .
\]
Both are $O(bJ)$ since $|V_*|=c<b$ and $X\lesssim J$. The upper
diagonal and its first two derivatives are $O(Z^2)$.
Thus $|I_1'|+|I_1''|\lesssim I_1$. Multiplying by the exponentially small off-diagonal
and its derivatives proves the assertion. For the surface vertex,
\eqref{eq:actual-upper-slope} and the incident trace $z$ give
its value and first derivative as
\[
 \tfrac12[(aC_D+L_S)v-a^2E_D]+O_{\rm e},\qquad
 \tfrac12[-C_D+a z E_D+aD E_D(a C_D-v)]+O_{\rm e}.
\]
These follow from \eqref{eq:physical-vertex} using $zv=1$;
they are $O(Z^{-1})$ and $O(1)$, respectively.
The projected surface divisor has first derivative
$-[(aC_D+L_S)z+1+a^2 D E_D]+O_{\rm e}$ and second derivative
$O(Z^2)$. The constant term of the squared vertex divided by
this simple divisor is therefore $O(Z^{-2})$.
Combining the regular and pole contributions proves
$\mathcal R/(r\nu)\le K_1/Z^2$.

Divide by $L$ times the drift bound in \eqref{eq:retained-flat-margin} and use
$(2\theta+R_D)/(1+\theta)\lesssim1$ to obtain the first inequality of
\eqref{eq:all-density-comparison}. For large $D$, $K/Z\le1/2$. Then $\chi=-2(L\mathcal D
f+\mathcal R)/f_{cc}$, the upper bound on $-f_{cc}$ and $\nu\asymp1/G$ give the second
inequality. By \eqref{eq:cut-budget}, $m^2(D\coth D-1)>1+m+(2-m^2)\theta+(1-m)\theta^2>1$
for $m=1-2r$. Since $D\coth D-1<D$ by $e^{2D}-1>2D$, admissibility requires $D>m^{-2}$,
giving the density restriction at $D\le D_*$.
\end{proof}

\begin{corollary}\label{prop:whole-depth-sign}
Fix a compact interval $K\subset(0,1/2)$ of density ratios.
There exist $D_0,c_0,C_0>0$, depending only on $K$, such that if
$D>D_0$, $r\in K$ and $\theta>0$ satisfies \eqref{eq:cut-budget},
then the exterior reference at every $0<h<\infty$ satisfies
\begin{equation}\label{eq:whole-depth-size}
 c_0\frac {DG}{2\theta+R_D}\ \le\ -\chi\ \le\
 C_0\frac {DG}{2\theta+R_D},\qquad
 G=(c-a)(c-a_+)/D-1>0,\quad R_D=D\csch^2 D .
\end{equation}
Here $c$ is the physical double speed in the positive speed
coordinate. With the determinant normalization of
\Cref{lem:global-flat-sign}, uniformly on this range,
\begin{equation}\label{eq:whole-depth-relative}
 \chi=-\frac{2\mathcal D f}{(2\theta+R_D) f_{cc}}
                 [1+O(D^{-1/2})] .
\end{equation}
At fixed $r,\theta$ the factor $G$ is comparable to
$\sqrt{h/(D+h)}$ for all sufficiently large $D$.
In particular a sequence of critical references with $D\to\infty$
must have $\operatorname{dist}(r,\{0,1/2\})\to0$.
\end{corollary}
\begin{proof}
Put $q=\sqrt D$, $d=h/D$, $\ell=\min(1,h)$, and use
$A=a/q$, $T=a_+/q$, $\bar b=b/q$, $C=c/q$, $Y=\bar b-C$.
With $m=1-2r$, \eqref{eq:cut-budget} implies
$(1-m)\theta^2<m^2(D\coth D-1)$; hence $\theta=O(q)$.
The bound $A<A_1$ in the proof of \Cref{th:shear-cut} gives
$A+T\lesssim1$ uniformly. Thus $\bar b\asymp1$, $C\asymp1$,
and $G=(C-A)(C-T)-1$ has $G'=2C-A-T\asymp1$,
since $(C-A)(C-T)>1$ and $C<\bar b$.
The stationarity and shear equations give
\begin{gather}
 G^2(1+Y^2/d)+rG=rYG',\qquad
 b_e/q=C+d(1+r/G)/Y,                                      \notag\\
 G\lesssim Y,\qquad YG^2\lesssim d,\qquad
 |\gamma_-|\lesssim qY/h+1/(qYG).                  \label{eq:whole-depth-weights}
\end{gather}
In particular $|\gamma_-|G^2\lesssim1/q$.

The estimates of \Cref{prop:all-density-sign} apply with
$Z\asymp q$; in particular $a=1+O(q^{-1})$ by the rigid carrier
equation and its exponentially small Schur correction.

At the double root the first mean row is $(G,-(1+G))$, so
$H_I=G H_S/(1+G)=O(G)$ for a unit kernel vector $H$, and
$\nu=G+(1+G)^2/G\asymp1/G$. We claim
\begin{equation}\label{eq:whole-depth-flat}
             -\mathcal D f\asymp1/G,\qquad
             -f_{cc}\asymp1/(DG^2).
\end{equation}
In \eqref{eq:global-flat-bound} the two terms in square brackets,
after division by $q$, bound $Y+T$ from below up to a positive
constant: $\bar b-T=2(1-r)/(\bar b+T)$ is bounded below.
Also $Y+T$ is bounded away from zero for all sufficiently large
$D$. Otherwise along a sequence $Y,T\to0$, $A\to0$, and
$G\to0$ by \eqref{eq:whole-depth-weights}; hence $C\to1$ and
$\bar b\to1$, forcing $r\to1/2$. Since $U_c=G'/q$, the lower
bound for $-\mathcal D f$ follows. For the upper bound use
\eqref{eq:critical-flat-identity}: $|\mathcal D b|\lesssim q$,
$|\mathcal D U|\lesssim1$, $b_e\gtrsim q$ and
$G Y^2/d\lesssim1/G$. The inverse squared distance to the upper
root of $U=1$ in $-r(\log(GJ))_{cc}$ gives the curvature lower
bound: that distance is comparable to $qG$. For the upper bound
use $J=r/G$, $J_c=-rU_c/G^2$, $J_{cc}=2/h$ in $f_{cc}$ and
$G^3\lesssim d$.

The all-density proof also gives the absolute bound
$|\mathcal R|/(r\nu)\lesssim q^{-2}$ in this regime. Indeed the
only one-sided estimate there is for $(p+v)M_+$ in the surface
entry. Here $p,v=O(q^{-1})$ and $M_+=O(q^{-2})$, so its absolute
value is $O(q^{-3})$. The remaining regular and pole contributions
are already bounded in absolute value by $O(Z^{-2})$.
For the prefactor, $a=1+O(q^{-1})$ and
$|\gamma_+|\lesssim q^{-1}$. The rigid mean and harmonic-two
equations in \Cref{prop:gravity-critical-test} then give
$m_S^{\rm b}=O(q^{-1})$, $t_2=1/2+O(q^{-1})$ and
$h_2=O(q^{-1})$; substitution in the displayed cubic numerator
there gives $N=1+O(q^{-1})$. The full numerator differs by
$O(r/D)+O_{\rm e}$. The derivative
$2aa_+\coth D-\gamma_+a_++a^2R_D+\theta O_{\rm e}$
is $(2\theta+R_D)(1+O(q^{-1}))$, including at arbitrarily small
positive $\theta$. Thus $(2\theta+R_D)L=1+O(q^{-1})$.
Using \eqref{eq:whole-depth-flat}, $\nu\asymp1/G$ and $r\in K$ gives
$|\mathcal R/(L\mathcal D f)|\lesssim(2\theta+R_D)/D\lesssim q^{-1}$.
Substitution into $\chi=-2(L\mathcal D f+\mathcal R)/f_{cc}$
proves \eqref{eq:whole-depth-relative} and \eqref{eq:whole-depth-size}.
For fixed $r,\theta$ the gap between $\bar b$ and the larger
root of $G=0$ is bounded below as $D\to\infty$, since
$\bar b\to\sqrt{2(1-r)}>1$. Hence $Y\asymp1$ by $G\lesssim Y$.
The stationarity equation is $G^2(1+Y^2/d)+rG=rYG'\asymp1$,
Thus $G\asymp\min(1,\sqrt d)$. Any sequence violating the distance assertion has a
subsequence in a compact density interval, contradicting \eqref{eq:whole-depth-size}.
\end{proof}

Now take large depths at fixed positive density ratio. Write $d=h/D$ and $\tau=\theta/\sqrt
D$. For given $(r,\tau)$ put
\[
 b_0=\sqrt{\tau^2+2(1-r)},\qquad
 C_+=\tfrac12(\tau+\sqrt{\tau^2+4}).
\]
We use the exterior region $0<r<1/2$, $\tau\ge0$, $C_+<b_0$.

\begin{corollary}\label{prop:fixed-positive-density}
Let $(r,\tau,d)$ range over a compact subset of this region with
$0<d<\infty$, and assume $\theta\ge\theta_0>0$. At all sufficiently
large finite $D$ the exterior reference at these data exists and
its pure-gravity coefficient satisfies
\[
 \frac{2\theta}{D}\chi
 =-\frac{2\mathcal H}{F''(C)}+O(D^{-1/2})<0 .
\]
The error is uniform on the indicated sets. To compute the coefficient
write $Y=b_0-C$, $G=C(C-\tau)-1$, $G'=2C-\tau$, and select
$C\in(C_+,b_0)$ by
\begin{equation}\label{eq:pos-fixed-collision}
  G^2(1+Y^2/d)+rG=rYG'.
\end{equation}
Define $\Gamma=Y/d-(1+r/G)/Y$, $e=b_0-\Gamma d$ and
$F(z)=[z(z-\tau)-1][(b_0-z)^2/d-\Gamma(b_0-z)-1]-r$.
With these coefficients held fixed in $F''$, the numerator is
\begin{equation}\label{eq:pos-fixed-drift}
 \mathcal H=\frac rG\left[(C-\tau)^2-
 \frac{(1-r)(2C-\tau)}{b_0}\right]
 -\frac{G(1-r)Y^2}{b_0 d e}<0,\qquad F''(C)<0 .
\end{equation}
In particular, at any fixed $0<r<1/2$, fixed $\theta>0$ and fixed
$d>0$ there is a strictly negative limit of $\chi/D$ as $D\to\infty$.
\end{corollary}

\begin{proof}
Write $q=\sqrt D$ and $a=a_s$, $a_+=\theta a$, $b=a_-$ for the unscaled endpoint speeds. For
trial $a$ near one let $A=a/q$, $T=a_+/q$, $\bar b=b/q=\sqrt{T^2+2(1-r)}$. With
$G=(C-A)(C-T)-1$ and $Y=\bar b-C$, \eqref{eq:pos-fixed-collision} is the flat stationarity
equation \eqref{eq:gravity-small-r-stationary} at lower depth ratio $d$. At $A=0$,
$T=\tau$ the left side minus the right side is negative at $C_+$
and positive at $b_0$. At every interior zero its derivative is $2G\{G'+(Y/d)(YG'-G)\}+r(2G'-2Y)>0$. Indeed $YG'-G=G^2(1+Y^2/d)/r>0$, $G'\ge2$ and
$Y<b_0-\tau\le\sqrt2$. Thus the zero is unique and simple,
uniformly separated from the endpoints on the specified compact sets.
It and the recovered shear continue smoothly in $A,T$. In
particular $\gamma_-=O(q^{-1})$ and the scaled bed speed limits
to $e=C+d(1+r/G)/Y>C$.

At harmonic one the interface diagonal is comparable to $D$:
the lower contribution is $b^2\coth h/r+O(1)$ and the remaining
upper contribution is bounded below. The coupling
$a a_+\csch D$ is exponentially small, including its first
derivative in the trial $a$. The surface Schur equation therefore
differs from $a^2[\coth D-(1-\theta)/D]-1=0$ by an exponentially
small term with its first derivative. Its simple zero has
$a=1+O(q^{-1})$ uniformly; the nonzero coupling gives the in-phase
carrier. Uniqueness follows from \Cref{th:shear-cut}. All scaled
endpoints, the collision speed and the scaled shear differ from
the limiting values by $O(q^{-1})$.

For the flat derivative take the units $q$ at this reference as
fixed while differentiating the physical flux identities. At fixed
physical collision speed $c$ write
\[
 U=(c-a)(c-a_+)/D,\quad y=b-c,\quad
 J=y^2/h-\gamma_-y-1,\quad f=(U-1)J-r .
\]
Use \eqref{eq:critical-flat-identity} at the double root.
Here $\mathcal D b=(aa_+-(1-r)D)/b$, and
$\mathcal D U=U-[a_+(c-a_+)+a(c-a)]/D$. Thus
$\mathcal D f=\mathcal H+O(q^{-1})$ and
$D f_{cc}=F''(C)+O(q^{-1})$. To check the signs,
$t^2/(2t+\tau)$ increases for $t>0$. Its value at
$t=C-\tau$ is strictly less than at $b_0-\tau$, where it
is at most $(1-r)/b_0$: after cancellation the latter inequality
is $2b_0(b_0-\tau)\le(2b_0-\tau)(b_0+\tau)$.
This proves the first strict sign even at $\tau=0$. At collision
both quadratic factors of $F+r$ are positive and have real
distinct roots. The second derivative of the logarithm of their
product is the negative sum of the inverse squared distances to
these roots. Its first derivative vanishes at $C$; hence
$F''(C)<0$.

Now apply \eqref{eq:whole-depth-relative}. On these compact sets
$F''(C)$ is bounded away from zero, and
$2\theta/(2\theta+R_D)=1+O(q^{-1})$ since $\theta\ge\theta_0$.
Inserting the two flat derivative estimates above gives the
claimed expansion with a uniform $O(q^{-1})$ remainder.
\end{proof}

Let $D_{\rm c}$ be the positive root of $D\coth D=3$. Admissibility requires $D>D_{\rm c}$.
An exact curvature identity gives the uniform sign near this endpoint.

\begin{proposition}\label{prop:least-depth-sign}
There exist $\varepsilon>0$ and $\kappa>0$ such that
$\chi<0$ for every admissible exterior reference with
$D_{\rm c}<D<D_{\rm c}+\varepsilon$, for every $0<h<\infty$.
In the notation of \Cref{lem:global-flat-sign}, put
\[
 \tau=\frac{G}{y U_c},\qquad \alpha=\frac{y^2}{h+y^2},
 \qquad y=b-c .
\]
Uniformly over all admissible parameters as $D\downarrow D_{\rm c}$,
\begin{equation}\label{eq:least-depth-law}
 -\frac{\chi}{G}=
 \frac{\kappa}{1-\alpha\tau(1-\tau)}+O(D-D_{\rm c}).
\end{equation}
The set of subsequential limits of $-\chi/G$ is the entire
interval $[\kappa,4\kappa/3]$.
\end{proposition}
\begin{proof}
At any finite exterior reference, $0<\tau,\alpha<1$ by $G^2(1+y^2/h)=r(yU_c-G)>0$.
Differentiate $f=GJ-r$ twice at the collision and substitute this identity to obtain
\begin{equation}\label{eq:scalar-curvature-global}
 -\frac{G^2 f_{cc}}{2r U_c^2}
 =1-\frac{G}{D U_c^2}-\alpha\tau(1-\tau).
\end{equation}
Here $J_c=-rU_c/G^2$ and $J_{cc}=2/h$.
The second subtracted term in the right-hand side comes from
$G^3/(rh U_c^2)$. The whole right-hand side lies between $1/2$
and $1$, since $D U_c^2\ge4(1+G)$.

Consider an arbitrary sequence of admissible references with
$D\downarrow D_{\rm c}$. Then $\theta\to0$ because
$\theta<D\coth D-3$, and $r\to0$ by \eqref{eq:cut-budget}:
at $D=D_{\rm c},\theta=0$ its closed inequality is
$2m^2\ge1+m$ for $m=1-2r\in[0,1]$, forcing $m=1$.
Put $a_0=\sqrt{D_{\rm c}/2}$. The bounds $A_0<a/\sqrt D<A_1$
in \Cref{th:shear-cut} both tend to $1/\sqrt2$. Consequently
$a\to a_0$, $a_+\to0$, $b\to2a_0$, and $c\to2a_0$, since
$c$ lies between the larger root of $U=1$ and $b$.
In particular $G,y\to0$, $U_c\to u_0=3/(2a_0)$ and
$G\nu=G^2+(1+G)^2\to1$. In \eqref{eq:critical-flat-identity},
$\mathcal D U\to1/2$ and $\mathcal D b\to-a_0$.
Write $\delta=D-D_{\rm c}$. The preceding convergences of the flat
data have error $O(\delta)$. Indeed $\theta=O(\delta)$, and the
budget quadratic has a simple positive root at $(D_{\rm c},0,1)$: its
partial derivative in $m$ equals $3$ there. Thus $r=O(\delta)$. The two bounding speeds
$A_0,A_1$ are smooth there. Squeezing the carrier between them and
$c$ between the larger root of $U=1$ in carrier units and $b$ gives
$|a-a_0|+a_++|b-2a_0|+|c-2a_0|+G+y=O(\delta)$.
The second term after multiplication by $G/r$ is $O(y)$ since
$G^2y^2/(rh)\le yU_c$ and $b_e>c$. We obtain
\begin{equation}\label{eq:least-drift}
                    -(G/r)\mathcal D f=1+O(\delta).
\end{equation}

The lower vorticity can be unbounded along this sequence, so the lower-layer
terms in the wave expansion require separate estimates. Denote by $L_{\rm c}$ the rigid
flat rate and by $R_{\rm c}$ the rigid relative surface pressure
coefficient at $(D_{\rm c},0,c=2a_0)$. We claim that
\begin{equation}\label{eq:least-rigid}
              L=L_{\rm c}+O(\delta),\qquad
              \mathcal R/(r\nu)=R_{\rm c}+O(\delta).
\end{equation}
All upper-strip symbols and their required derivatives are bounded
here. Write $\ell=\min(1,h)$ and
\[
 j=[h^{-1}+(1+r/G)/y]^{-1},\qquad
 k=[\ell^{-1}+(1+r/G)/y]^{-1}.
\]
The collision equations give $G/y+G^2/(ry)+yG^2/(rh)\lesssim1$,
$|\gamma_-|G^2\lesssim r$, $|\gamma_-|j\lesssim1$. The stationary
interface diagonals are comparable to $1/(rj)$ on the mean and
$1/(rk)$ at harmonics one and two. To see this, use
$bb_e/h=bc/h+(b/y)(1+r/G)$, with $b,c$ bounded above and away
from zero. At harmonic $n$ add the nonnegative
$b^2[n\coth(nh)-1/h]$ as in \Cref{prop:all-density-sign}.
Thus the first interface displacement is $O(rk)$, its lower
velocity is $O(r)$ and $B_-=O(r^2 k)$. Both steady mean forcings
in \eqref{eq:mean-id} are bounded, since $B_-/(rh)=O(r)$.
The surface mean diagonal tends to $-1$ and its coupling is bounded.
Elimination gives $m_I=O(rj)$, $M_-=O(r)$,
$\gamma_-m_I=O(r)$, and convergence of the two upper means to the
rigid means. The interface displacement and the lower Dirichlet
trace at harmonic two are $O(rk)$ by the same inverse and
\eqref{eq:second}; their contribution to the lower velocity is
$O(r)$. The surface harmonic-two divisor tends to
$-a_0^2/\coth D_{\rm c}\ne0$. In the cubic projection the lower
Dirichlet correction is $O(r\ell)$ by \eqref{eq:cubic}, so its
conormal is $O(r)$ and its projected contribution vanishes.
The upper projection tends to the rigid one: at the upper interface
the cubic pressure is bounded and its projection has a factor $e_I$;
the upper-interface cubic Dirichlet correction vanishes by the
bounds for $m_I,t_I,e_I$. The flat carrier Schur derivative also
converges, since $I_1^{-1}=O(rk)$ and
$|\mathcal D I_1|\lesssim I_1$ by $|\mathcal D h|\lesssim h$,
$|\mathcal D b|\lesssim1$ and $|\gamma_-|k\lesssim1$.
Its limit $a_0^2D_{\rm c}\csch^2D_{\rm c}$ is positive. For the
rate, the upper mean and second-harmonic equations have bounded
inverses and smooth coefficients at the limiting data. Their
lower-displacement inputs are $O(rj+rk)$; all rigid coefficients
vary by $O(\delta)$. The projected lower cubic residual is $O(rk)$
by the trace estimate above and $e_I/r=O(k)$. The flat Schur
derivative differs from its rigid value by $O(\delta+rk)$.
Since $k\le1$ and $j\le y$, taking the quotient gives the first
estimate in \eqref{eq:least-rigid}.

In the spectral coefficient take $H_S=1$; changing to unit norm
has a factor tending to one, since $H_I=G/(1+G)\to0$.
The upper affine slope tends to $a_0/D_{\rm c}$ by
\eqref{eq:actual-upper-slope}. The upper-interface direct entry
vanishes: the mean displacement $m_I$ tends to zero and the
interface component of the cosine trace is $O(G+rk)$.
The surface direct entry therefore converges to its rigid value.
For the lower entry put $p_l=b_{0,-}$ and $w=w_-$ as in
\eqref{eq:physical-direct}. We have
\[
 |p_l|\lesssim yG/h,\qquad |p_l|G+|\gamma_-|G^2\lesssim r,
 \qquad w=O(rG),\qquad v_{20,-}=O(r).
\]
The lower direct terms with the velocity are $O(r)$ after division
by $r$. The mean displacement term has the same bound because
$p_l^2 j\lesssim y^2G^2/h\lesssim ry$.
Apply the exact subtraction in \Cref{prop:all-density-sign} with
$n=\coth h$. Here $b/c$ stays bounded, $I_l\asymp I_1\asymp1/(rk)$,
$A=O(r)$ and $|C_l|\lesssim1/r$. The upper vertex is bounded,
as is $b^2eH/(2r)$ since $e=O(rk)$, so $B_l=O(1)$.
The signed term $\mathcal E_l^0$ is $O(r^2)(1+O(y))$, and the three
errors are respectively $O(rH^2)$, $O(rH)$ and $O(rk)$.
The lower multiplication term $-bAeH^2/(2r)$ is $O(rkH^2)$.
All these terms tend to zero uniformly in $h$; in particular no
smallness of $r/h$ is used. The surface pole projection converges
with its required derivatives: $(|b_I|+|b_I'|)/I_1=O(r)$ by the
same bounds. In fact the identity for $2r b_{I,-}'$ in
\Cref{prop:all-density-sign} gives $b_{I,-}'=O(1+nG)$ since
$w=O(rG)$ and $e_I=O(rk)$. The upper-layer derivative is bounded
and $k n=O(1)$. The first two exponent derivatives of $I_1$ are
$O(I_1)$ by the same outgoing multiplier bounds. Thus both the projected vertex
and the divisor converge to their rigid counterparts. Quantitatively,
the correction to the vertex and its first derivative is $O(r)$,
and the correction to the divisor and its first two derivatives is
$O(rk)$, by differentiation of $I_1^{-1}$. The upper direct term
differs from its limit by $O(\delta+G+rk)$ by the mean and slope
estimates above.

We verify $L_{\rm c}-R_{\rm c}>0$ by elementary bounds. Write
$t=a_0^2$, $C=\coth D_{\rm c}=3/(2t)$, $E=C^2-1$, $l=1/t$.
The exponential formula gives $2.98<D_{\rm c}<3$: at $2.98$ use
$e^{5.96}>300$. Thus $1.49<t<1.5$, $C<1.007$ and $E<0.015$.
Substituting $D_{\rm c}=2t$ into the rigid mean and harmonic-two
equations in \Cref{prop:gravity-critical-test} gives
\[
 m_S=-tE/4,\quad M_+/a_0=1/8-19/(32t^2),\quad
 t_2=57/(32t^3)-1/(2t),\quad h_2/a_0=t_2-5/(8t).
\]
In particular $|m_S|<0.006$, $-0.18<M_+<0$,
$0.18<t_2<0.22$ and $|h_2/a_0|<0.25$.
In the rigid cubic numerator
\[
 N=t(l^2-1)(m_S+t_2/2)+a_0(C+l)M_+
   +a_0[(C+l)(C+C^{-1})/2-1]h_2+t(3l+C)/4
\]
the last term is $9/8$; the first three terms have absolute values
less than $0.18,0.38,0.27$, respectively.
Hence $N>1/4$ and $L_{\rm c}=N/(tD_{\rm c}E)>3$.

For $R_{\rm c}$ the direct entry in \Cref{prop:all-density-sign},
now evaluated on the rigid strip exactly, has $v=1/a_0$,
$p=1/(2a_0)$ and is at most $|m_S|/t+C/(2t)<0.35$.
Here $(p+v)M_+<0$ and $tC/2-a_0v=-1/4$.
The value $k_0$ and derivative $k'_0$ of the surface vertex and
the derivatives of its scalar divisor $S$ are
\[
 k_0=(C+1/t-tE)/2,\quad k'_0=(-C+tE+D_{\rm c} E/2)/2,
 \quad S'=-(7/2+tD_{\rm c}E),\quad S''=10+12tD_{\rm c}E .
\]
For the last two identities differentiate
$(1+\mu)\coth((1+\mu)D_{\rm c})
 [a_0-2a_0\mu/(1+\mu)]^2-
 \gamma_+[a_0-2a_0\mu/(1+\mu)]-1$ at zero.
Thus $0<k_0<0.84$, $k'_0<0$, $S'<-3.5$, and $S''<11$.
The pole correction is $-4k_0 k'_0/S'+k_0^2 S''/(S')^2$.
Its first term is negative, whence
$R_{\rm c}<0.35+0.84^2\cdot11/(3.5)^2<1$.

Since $S'<-3.5$ at the rigid limit, the regular part of the pole is
a smooth function of the jets estimated above. This proves
\eqref{eq:least-rigid}.

Set $\kappa=(L_{\rm c}-R_{\rm c})/u_0^2>0$. Equations
\eqref{eq:least-drift} and \eqref{eq:least-rigid} give
$(G/r)(L\mathcal D f+\mathcal R)=-L_{\rm c}+R_{\rm c}+O(\delta)$
since $G\nu=1+O(G)$. Substitute in
$\chi=-2(L\mathcal D f+\mathcal R)/f_{cc}$ and use
\eqref{eq:scalar-curvature-global}, where $U_c=u_0+O(\delta)$
and the normalized curvature is bounded below by $1/2$. This proves
\eqref{eq:least-depth-law} along every admissible sequence and
hence uniformly, including the sign on a whole depth interval.

To attain the endpoints of the limiting interval, choose $D_n\downarrow D_{\rm c}$ and
$\theta_n=(D_n\coth D_n-3)/2$. For each $n$ the geometric upper
density $r_g(D_n,\theta_n)>0$ is the equality in \eqref{eq:cut-budget}.
As $r\uparrow r_g$ at fixed upper data, the bounds $A_0,A_1$
coalesce, and $b$ tends to the larger root of $U=1$ at their common
endpoint. Hence $0<G<U(b)-1\to0$ uniformly in $h$. Choose one
admissible $r_n$ on each such ray with $G/r_n<1/n$ for all $h$.
At $h=1$, $y\to0$ gives $\alpha\to0$. Instead select the unique
reference on the same ray with $\gamma_-=0$, available by
\Cref{th:shear-cut}. Then
\[
 h=y^2/(1+r_n/G),\qquad
 \tau=\frac{r_n}{2(G+r_n)},\qquad
 \alpha=\frac{1+r_n/G}{2+r_n/G}.
\]
Here $\alpha\tau(1-\tau)\to1/4$. Continuity along each ray between the two depths gives
every intermediate limit in \eqref{eq:least-depth-law}.
\end{proof}

At fixed upper data, the density-edge limit depends on the lower depth at the scale of the
cubed speed gap.

\begin{proposition}\label{prop:density-edge-law}
Fix $D,\theta>0$ with $D\coth D>3+\theta$. Use the rigid values
$a,a_+,c_s,r_g$ of \Cref{prop:thin-density}, and set
\[
 U'_s=(2c_s-a-a_+)/D,\qquad
 \epsilon_r=\sqrt{a_+^2+2(1-r)D}-c_s
       =\frac{2D(r_g-r)}{\sqrt{a_+^2+2(1-r)D}+c_s}.
\]
For $0<r<r_g$ and $h>0$ define $T\in(0,1)$ by
\begin{equation}\label{eq:edge-thickness-coordinate}
 \frac{T^2}{(1-T)(1+T)^3}=\frac{r_g h}{U'_s\epsilon_r^3}.
\end{equation}
Let $P$ be the explicit quadratic in \eqref{eq:thin-density-poly}.
Along the actual exterior collisions,
\begin{equation}\label{eq:edge-thickness-law}
 \frac{\chi}{G}=\frac{P(r_g)}{U'_s}\frac{1}{1-T+T^2}+O(r_g-r)
       \qquad(r\uparrow r_g),
\end{equation}
uniformly for all finite $h>0$, locally uniformly in the upper
data. The factor takes its maximum $4/3$ at $T=1/2$, or
$h=4U'_s\epsilon_r^3/(27r_g)$, and tends to one at both ends of
the scaled depth range. Zero lower vorticity realizes the maximum
in the limit. Thus the sign at a nonzero $P(r_g)$ is
uniform along the entire ray. In particular, for $\theta=1$ and
every $D\coth D>4$, there is a positive density interval below
$r_g$ on which $\chi<0$ for all $h>0$. This exclusion persists
for nearby upper data. Conversely a positive value of $P(r_g)$
at any upper data would imply an actual zero of $\chi$ at finite
depth and positive density.
\end{proposition}
\begin{proof}
Use the physical flat values $a,a_+,b,c$ and mark rigid values explicitly. As $r\uparrow
r_g$, the bounds $A_0,A_1$ of \Cref{th:shear-cut} coalesce. Thus $b,c\to c_s$, $y=b-c\to0$
and $G\to0$ uniformly in $h$. Locally in the upper data, $r_g$ stays away from zero. Set
\[
 n=\coth h,\quad s=(1+r/G)/y,\quad d=y/h,\quad
 x=bn,\quad J_1=bn-\gamma_-=x+s-d.
\]
Here $\gamma_-=d-s$. Since $0<n-1/h<1$,
$J_1=c/h+s+O(1)\asymp h^{-1}+s\to\infty$.
In particular $n+s=O(J_1)$, $d/J_1=O(y)$.
The collision equations give
\begin{equation}\label{eq:edge-stationary-sum}
 s+d=rU_c/G^2,\qquad G/y\lesssim1,\qquad yG^2/h\lesssim1.
\end{equation}
The lower interface diagonal at harmonic one is
$I_1=bJ_1/r+O(1)$, with bounded upper contribution. At harmonics
zero and two the same leading diagonal holds since
$n-\!1/h$ and $2\coth(2h)-n$ are bounded. Its first two
harmonic-one exponent derivatives are $O(J_1)$.
Indeed near wave number one the multiplier and its first two
derivatives are $O(1+1/h)$ and $|\gamma_-|=O(J_1)$.
By the carrier Schur equation the actual $a$ differs from its
rigid value by $O(J_1^{-1})=O(yG)$. At harmonic one write $e=e_I$
and $A=L_-$ for the lower boundary velocity coefficient. Then
\[
 e=\frac{aa_+\csch D}{I_1},\qquad A=eJ_1\longrightarrow
 A_*=\frac{r_g a_+^{\rm b}v_1}{c_s},\qquad
 v_1=a^{\rm b}\csch D,
\]
where the superscript $\mathrm b$ denotes the rigid carrier.

We use means relative to the flat state at the same head.
Since $e=O(J_1^{-1})$, the lower flux forcing
$B_-=O(J_1^{-1})$ and $B_-/h$ is bounded. The two steady mean
forcings in \eqref{eq:mean-id} are bounded and the surface
diagonal tends to its nonzero rigid value. Elimination gives
$m_I=O(J_1^{-1})$, and the upper means tend to their rigid
values; denote the limiting upper mean velocity by $M$.
The lower second-harmonic displacement and Dirichlet trace are
also $O(J_1^{-1})$ by \eqref{eq:second}. Their lower derivative
is bounded. In \eqref{eq:cubic} the lower cubic trace has the same
weight, because each term contains $e,m_I$ or the second-harmonic
displacement. Thus the lower cubic pressure is bounded, and its
projection has a factor $e/r$. The upper-interface cubic trace
vanishes and the surface projection tends to its rigid value.
The flat derivative of the carrier Schur correction tends to zero:
$|\mathcal D I_1|\lesssim J_1$ follows from
$|\mathcal D h|\lesssim h$, $|\mathcal D b|\lesssim1$ and
$|\gamma_-|\lesssim J_1$. Consequently $L\to L_0$, the rigid flat
rate. These estimates require no bound on $h$ or $\gamma_-$.

One lower mean term has a nonzero limit. Let $V_m$ denote the
limit of $v_{20,-}=M_--\gamma_-m_I+ef_-/2$. The steady
interfacial mean pressure equation \eqref{eq:meanmom} yields
\begin{equation}\label{eq:edge-mean-velocity}
 V_m=\frac{A_*^2/4+r_g a_+^{\rm b} M-r_g v_1^2/4}{c_s}.
\end{equation}
Indeed the lower and upper interface stress forcings tend to
$A_*^2/4$ and $v_1^2/4$, both interface elevations vanish in this
equation, and $ef_-\to0$.

In the scalar pressure calculation normalize the mean kernel by
$H_S=1$, $H_I=H=G/(1+G)$. The unit normalization differs by a
factor tending to one. The lower affine slope is $p_l=-yH/h$.
In \eqref{eq:physical-direct} the multiplier of $v_{20,-}$ is
exactly $(2p_lH+\gamma_-H^2)/r=-U_c/(1+G)^2$. The displacement term tends to zero, since
$p_l^2|m_I|\lesssim y^2G^2/h=O(y)$. The lower cosine trace
is $w=L_-H-p_le=eH(x+s)$.

The subtraction in \Cref{prop:all-density-sign} now uses
$X=x$, $d_l=d$, $s_l=s$, $J=J_1$. Its signed part is
\[
 \mathcal E_l^0=-\frac{A^2U_c}{2b(1+G)^2}\,[1+O(y)] ,
\]
uniformly since $b/c$ is bounded and $c$ stays positive. Here
$I_l\asymp I_1\asymp J_1$, $|C_l|+|B_l|=O(1)$, and $A$ is bounded.
Indeed the upper vertex is bounded, and the remaining term in $B_l$
is $b^2eH/(2r)$ with $r$ bounded away from zero on compact upper data.
Thus the three errors in the subtraction are
$O(H^2)$, $O(H)$ and $O(J_1^{-1})$. The lower multiplication term
$-bAeH^2/(2r)$ also vanishes. Since $J_1^{-1}\lesssim yG$,
the combined cosine energy and regular interface quotient tend to
$-A_*^2 U'_s/(2c_s)$ along every sequence of finite lower depths.
In particular the lower mean velocity and this quadratic term both
survive the density limit.

All other spectral terms converge to the rigid surface expressions.
The upper-interface direct term vanishes since $m_I,H,e\to0$
and the upper affine slope is bounded. In the surface pole
projection $b_I'/I_1=O(H+J_1^{-1})$. Indeed
$w=eH(x+s)=O(H)$, $N(1)=n=O(J_1)$ and $e=O(J_1^{-1})$.
The derivative identity in \Cref{prop:all-density-sign} thus
gives $b_{I,-}'=O(1+J_1H)$; the upper derivative is bounded.
The bounded upper coupling and the bounds for $I_1',I_1''$ give
convergence of the projected vertex with one derivative and the
divisor with two. Its limiting simple pole is the rigid one in
\Cref{prop:gravity-critical-test}. If $R_s$ is the rigid relative
pressure entry, we have therefore proved
\[
 \frac{\mathcal R}{r\nu}\longrightarrow
 R_s-U'_s V_m-\frac{A_*^2 U'_s}{2c_s}.
\]
In \eqref{eq:critical-flat-identity} the last term times $G/r$
vanishes by $yG^2/h\lesssim1$ and $b_e>c$.
Since $G\nu\to1$ and $(\mathcal D U)_{\rm lim}=-U'_s\mathcal D c_s$
by implicit differentiation of $U(c_s)=1$, it follows that
\[
 \frac G r (L\mathcal D f+\mathcal R)\longrightarrow U'_s P(r_g).
\]
Here we used $S_*=L_0\mathcal D c_s-R_s/U'_s$,
$\mathcal D b=[aa_+-(1-r)D]/b$ and \eqref{eq:edge-mean-velocity}.
The two lower contributions to the coefficient of $A_*^2/c_s$ sum to $-3/4$.

Set $\tau=G/(yU_c)$ and $\alpha=y^2/(h+y^2)$ as in \Cref{prop:least-depth-sign}.
Stationarity gives
\[
 1-\tau=\frac{\tau^2 U_c}{r}\left(y+\frac{y^3}{h}\right),
 \qquad (1-\alpha)(1-\tau)=\frac{G^2}{r yU_c}=O(y).
\]
The distance from $c$ to the larger root of $U=1$ at the actual
$a$ is $G/U_c+O(G^2)$. The actual and rigid flat endpoints differ
by $O(yG)$. Thus $\epsilon_r=y(1+\tau)+O(y^2)$.
The numerator error is $O(\epsilon_r)$. Indeed $y\asymp\epsilon_r$, $G=O(y)$, and
$J_1^{-1}=O(yG)$, so $b-c_s$, $c-c_s$ and $U_c-U'_s$ are $O(\epsilon_r)$. In the upper mean
and second-harmonic systems the data and interface corrections are $O(\epsilon_r+J_1^{-1})$,
with bounded rigid inverses on compact upper data. The cubic projection multiplies bounded
lower pressure by $e/r=O(J_1^{-1})$ and has a divisor within $O(\epsilon_r+J_1^{-1})$ of its
nonzero rigid limit. Hence $L-L_0=O(\epsilon_r)$. Also $A=r aa_+\csch
D/b+O(J_1^{-1})=A_*+O(\epsilon_r)$, so the mean pressure relation gives
$v_{20,-}-V_m=O(\epsilon_r)$. The lower displacement and subtraction errors in the shape
coefficient are $O(y+H+J_1^{-1})$. The upper direct and pole terms have this error plus
$O(\epsilon_r)$ from the flat data: the inverse interface diagonal and its first two
derivatives are $O(J_1^{-1})$, while $b_I/I_1$ and its first derivative are $O(H+J_1^{-1})$.
The first surface divisor derivative stays away from zero. The last term of
\eqref{eq:critical-flat-identity}, multiplied by $G/r$, is $O(y)$ by
\eqref{eq:edge-stationary-sum}.

For the depth coordinate put $K=U'_s\epsilon_r^3/(r_g h)$ and
$g(v)=v^2/(1+v)^3$. Substitution of
$y=\epsilon_r(1+\tau)^{-1}[1+O(\epsilon_r)]$ in stationarity gives
$1-\tau=O(\epsilon_r)+[1+O(\epsilon_r)]K g(\tau)$.
Here $K g(\tau)$ is bounded, even when $K$ diverges, by positivity
of the two stationary terms. Equation \eqref{eq:edge-thickness-coordinate}
is $T+Kg(T)=1$. Since $g'(v)=v(2-v)/(1+v)^4\ge0$ on $[0,1]$,
the inverse of $v\mapsto v+Kg(v)$ is $1$-Lipschitz on its range.
Hence $|\tau-T|\le C\epsilon_r$ uniformly in $h$. Also
$(1-\alpha)(1-\tau)=O(y)$. It follows that the right side of
\eqref{eq:scalar-curvature-global} is $1-T(1-T)+O(\epsilon_r)$.
This denominator stays away from zero. Substituting the numerator
estimate into $\chi=-2(L\mathcal D f+\mathcal R)/f_{cc}$ gives
\eqref{eq:edge-thickness-law} since $\epsilon_r\asymp r_g-r$.
All lower bounds for the rigid divisors persist on compact subsets
of the stated upper-data range.

The reference with zero lower vorticity exists on every such ray.
There $h=y^2/(1+r/G)$ and $\tau=r/[2(G+r)]\to1/2$, hence
$T\to1/2$. This also identifies the leading maximizing depth
in physical parameters. At $\theta=1$, continuity and \Cref{prop:thin-density} give
$P(r_g)\le-1/8$. The strict negative sign persists locally in
$D,\theta$. If instead some upper pair gave $P(r_g)>0$, fix
$h>0$ and choose an admissible $r<r_g$ close enough to $r_g$ to
have $\chi>0$. Increase $D$ holding $r,\theta,h$ fixed. The
The strict geometric inequality persists since $D\coth D-1$ increases. Selection and $\chi$
vary continuously, and \Cref{prop:all-density-sign} gives $\chi<0$ for large $D$. The
intermediate value theorem gives the finite-depth critical point.
\end{proof}

Define $D_4$ by $D_4\coth D_4=4$. The preceding exclusions localize any remaining nonnegative splitting: for some $\delta,\eta>0$, every admissible
reference with $|\theta-1|<\eta$ and $\chi\ge0$ must satisfy
\begin{equation}\label{eq:near-irrotational-localization}
 D_4+\delta\le D\le D_*,\qquad
 \delta\le r\le r_g(D,\theta)-\delta,\qquad h\ge\delta .
\end{equation}
Take a sequence with $\theta\to1$ and $\chi\ge0$. Its depths are bounded by
\Cref{prop:all-density-sign}, and every limiting depth is at least $D_4$. At $D\to D_4$, the
closed geometric inequality gives $r\to0$ and $A_0,A_1$ coalesce, so $y,G\to0$. The weighted
estimates in the proof of \eqref{eq:least-rigid} apply: $b,c$ have a common positive limit,
$m_I=O(rj)$ and $w=O(rG)$, and the lower velocity and regular interface contributions
vanish. The limiting surface mean diagonal, second-harmonic divisor and flat carrier
derivative are $-3/4$, $-a^2/\coth D_4$ and $2+a^2D_4\csch^2D_4>0$, respectively. Hence
$L\to L_0$ and $\mathcal R/(r\nu)\to R_s$ at these rigid data.
Equation \eqref{eq:critical-flat-identity} gives
$(G/r)(L\mathcal D f+\mathcal R)\to U'_s P(0)$, since
$yG^2/(rh)\lesssim1$ and $b=c_s$ in the limit.
At $(D_4,1)$, continuity from \Cref{prop:thin-density}, for instance along $r=r_g/2$, gives
$P(0)\le-1/8$, contradicting $\chi\ge0$. At limiting depths above $D_4$,
\Cref{cor:pure-entire-ray} excludes $r\to0$ and \Cref{prop:density-edge-law} excludes
$r_g-r\to0$. For interior densities the locally uniform expansion
\eqref{eq:thin-density-splitting} excludes $h\to0$, since $P(r)\le-1/8$ at $\theta=1$.
Subsequence compactness yields \eqref{eq:near-irrotational-localization}.

At equal Bernoulli offsets in pure gravity, the existence of an exterior reference with
$\chi=0$ remains open outside the exclusion regions. By
\Cref{prop:all-density-sign,prop:least-depth-sign}, its upper depth must lie in $[D_{\rm
c}+\varepsilon,D_*]$ and its density ratio must stay a fixed distance below $1/2$. The sign
of $B$ at such a reference remains open. The positive $B_2$ in \Cref{cor:pure-entire-ray}
occurs at $\chi<0$.

\subsection{Uniform reduction of the surface pair at a fixed finite depth}
\begin{proposition}\label{prop:rigid-surface}
Fix $D,\theta$ with $D\coth D>3+\theta$. Let $p_{\rm b},q_{\rm b}$
be the carrier coefficients in carrier units of the upper fluid over a
rigid bed at depth $D$, with limiting surface and bed speeds
$\sqrt D A_0$, $\sqrt D\theta A_0$. Use the unit first surface cosine
and the induced mean at its group speed, as in \eqref{eq:cubic-id}.
With $\epsilon_0$ as in \eqref{eq:fixed-shear-limit}, as
$m\downarrow m_g$ one has
\begin{equation}\label{eq:rigid-surface}
 p=p_{\rm b}+O(\epsilon_0^2),\qquad
 q_{\rm sp}=q_{\rm b}+O(\epsilon_0^2),\qquad p_{\rm b}<0 ,
\end{equation}
uniformly for all $\Gamma>\Gamma_{\rm cut}(D,r,\theta)$.
At each fixed admissible $(D,r,\theta)$ the same rigid coefficients
are the limits as $\Gamma\to+\infty$, with errors $O(1/\Gamma)$.
The constants and the density neighborhood in \eqref{eq:rigid-surface} can be taken locally
uniformly in $(D,\theta)$ in the stated open range.
\end{proposition}
\begin{proof}
Use $y=b-c$ from \eqref{eq:cut-max} and set $J=1+1/d+1/P_A(y)$. The endpoint expansion in
\eqref{eq:fixed-shear-profile} and $\epsilon\le\epsilon_0$ give $1/J=O(\epsilon_0^2)$.
The collision identity is $\Gamma=y/d-1/P_A(y)$, so
$|\Gamma|\le C J$. At wave number $k$ and speed $v$ the lower
kinetic diagonal, apart from its density multiplier, is $(b+v)\{(b+v)k\coth(kd)-y/d+1/P_A(y)\}$. In a fixed real neighborhood of $(D,0)$ it is comparable to $J$:
$b+v$ and $b+v-y$ are bounded below, and
$k\coth(kd)\ge1/d$. The upper-block terms remain bounded.
The same lower bound for the modulus of the full interface diagonal
holds on a smaller complex neighborhood independent of $d,\Gamma$.
Indeed $|k\coth(kd)|\le C(1+1/d)$ on a fixed disk with
$\Re k>D/2$, by the small-argument series for small $d$ and the
exponential formula otherwise. Cauchy's estimate on a smaller disk
bounds the first derivatives of the diagonal by $CJ$ there.
At the carrier its surface diagonal is $K^2/I=O(1/J)$, so that
$A-A_0=O(1/J)$, as $A_0>0$.
Eliminate the interface to obtain the rigid-bed surface entry at $A_0$ up to $O(1/J)$ on
this complex neighborhood. The rigid root is simple, with speed derivative $(2D\coth
D-1)A_0+B_0>0$ at $(D,0)$. Rouch\'e's theorem gives the unique root on a fixed speed contour
for $k$ in a smaller disk. Factoring the rigid entry at its simple zero bounds the root
difference by $O(1/J)$. Cauchy's estimate gives the same bound for the first two $k$
derivatives, hence for the group speed and $p$ in either set of units.

For the curvature sign put $T=\tanh k$, $\gamma=A_0-B_0$ in
upper-depth units. The rigid-bed intrinsic frequency is
$T f(k/T)$, where $f(u)=\gamma/2+\sqrt{\gamma^2/4+u}$.
The moving-frame frequency differs by the linear term $-A_0 k$.
Twice differentiating, with $u=k/T$, gives $[T f(k/T)]''=T f''(u)(u')^2+T''(f(u)-uf'(u))$. Here $T''<0$, $f''<0$, and
$f-uf'=f(u)^2/(2\sqrt{\gamma^2/4+u})>0$. The curvature is therefore strictly negative.

For the cubic coefficient use \eqref{eq:cubic-id} and \eqref{eq:mean-id}, \eqref{eq:second},
\eqref{eq:cubic}. Return to carrier units, where the lower thickness is $Dd$. The changes in
speed, shear and wavenumber are fixed scale factors. The mode-two interface diagonal is
comparable to $J$
by the preceding real estimate at $k=2D,v=0$. The same is true on
the mean at group speed: in upper-depth units replace $k\coth(kd)$
by $1/d$ and use $b+c_{\rm gr}-y=c+c_{\rm gr}\ge c_++c_{\rm gr}$,
bounded below locally at this density edge by \eqref{eq:automatic-group}.
The rigid surface diagonal on that mean is bounded away from zero
since $-c_{\rm gr}$ lies strictly between $c_-$ and $c_+$ with
uniform separation there. On mode two the rigid surface diagonal
is positive since $k\coth k$ is strictly increasing.

The first interface displacement $e_I=K/I$ is $O(1/J)$.
The lower first harmonic has trace $f_-=O(1/J)$ and
$f'_-=O(1)$ since $1+1/d\le J$. Thus at the lower endpoint
$L_-=O(1)$, $B_-=O(1/J)$, $\mathcal J_-=O(1)$ in
\eqref{eq:stress}, including the terms with lower vorticity.
On the upper strip the first harmonic is the rigid solution with
error $O(1/J)$ in both endpoint traces and derivatives.
In \eqref{eq:mean-id} the forcing is bounded since $B_-/(Dd)=O(1)$.
In \eqref{eq:second} the lower known conormal of $B_-$ is also
bounded. Eliminating the interface in these two systems now gives
$m_I,t_I=O(1/J)$, and the surface components differ from their
rigid values by $O(1/J)$: the off-diagonals are bounded, the
surface forcings have that accuracy, and the two limiting surface
diagonals just identified are invertible. The lower mean velocity
is bounded by \eqref{eq:meanmass}; the lower second harmonic has
trace $O(1/J)$ and derivative $O(1)$ by \eqref{eq:second}.
The upper mean velocity and the upper second harmonic and its
derivatives thus have the corresponding rigid values up to $O(1/J)$.

Finally set $l=C=0$ in the cubic residual $\mathcal T$ of
\Cref{res:13}. Its lower Dirichlet correction has size $O(1/J)$:
the terms are $L_-(m_I+t_I/2)$, $3f_-e_I^2/8$, $h'_-e_I/2$
and $M_-e_I$. Its conormal is bounded. The remaining lower pressure
terms are bounded as well, since $\gamma_-m_I,\gamma_-t_I=O(1)$.
The surface component agrees with the rigid cubic residual to
$O(1/J)$, and the bounded interface pressure is multiplied by
$e_I$ in the left projection. Likewise
$\alpha=E^tM_v E$ differs from its rigid value by $O(1/J)$,
since $\partial_v I=O(J)$ and $e_I=O(1/J)$. Dividing the cubic
projection by $\alpha$ proves \eqref{eq:rigid-surface}. All lower
bounds used in the proof persist on a sufficiently small compact
parameter neighborhood.

At fixed admissible density and $\Gamma\to+\infty$, one still has
$1/J=O(1/\Gamma)$ by $\Gamma=y/d-1/P_A(y)$ and boundedness of $y$.
The lower diagonal estimates in the entire proof used only $b-y>c_+$,
the bounded endpoints and the gap in \eqref{eq:automatic-group};
at fixed data that gap is uniform on $A_0\le A\le A_1$, by the
strict bounds there (allowing $b=c_+$ at $A_1$).
Thus the same argument starting at the real diagonal estimate gives
the $O(1/J)$ convergence on this tail. The limiting $A_0$ depends
only on $D,\theta$, giving exactly the same rigid coefficients.
\end{proof}

\begin{corollary}\label{cor:finite-focus}
Fix $D$ with $D\coth D>4$. For all $\theta$ sufficiently close
to one and $m$ sufficiently close to and above $m_g(D,\theta)$,
one has $p<0$ and $q_{\rm sp}<0$ on the entire admissible shear
ray. For these $D,\theta$ and any fixed admissible density the same
signs hold for all sufficiently large positive lower shear.
There is also $D_0<\infty$ such that for each $D\ge D_0$ both
conclusions hold for every geometrically admissible ratio
$0<\theta<D\coth D-3$. The density neighborhood and the positive
shear threshold in these assertions may depend on $D,\theta$.
Where $\chi\ne0$, the number of growing modes near zero is determined by
the sign of $\chi$. Both pairs contribute a growing mode for $\chi<0$,
and only the surface pair does so for $\chi>0$.
\end{corollary}
\begin{proof}
At $\theta=1$, use carrier units and write $a=\sqrt{\tanh D}$,
$u=a+c_{g,{\rm b}}=a/2+D\sech^2D/(2a)$ and
$J_0=(a^{-2}-a^2)/4$. On the surface $f=a$, $L=1/a$ and
$B=1/(2a)$. Write $m_0,M_0$ for its mean displacement and upper
mean velocity and $t_2,h_2$ for its mode-two displacement and
streamfunction trace. The rigid-bed versions of
\eqref{eq:meanmass}, \eqref{eq:meanmom} and \eqref{eq:second} give
\[
 M_0=-\frac{1/(2a)+u J_0}{D-u^2},\quad m_0=u M_0-J_0,\qquad
 t_2=\frac{3-a^4}{4a^6},\quad h_2=\frac{3(1-a^4)}{4a^5}.
\]
Indeed $h_2=a t_2-1/(2a)$, and $h'_2=(a^{-2}+a^2)h_2$.
For $o=m_0+t_2/2$, the cubic Dirichlet correction at $l=C=0$
is $-(o/a+3a/8+h'_2/2+M_0)$ and its derivative is that
value divided by $a^2$. Collecting \eqref{eq:cubic} gives the
projected residual $N=1+(a^{-2}-a^2)o+h_2/a^3+2M_0/a$. Here the two terms involving $h'_2$ add to $h'_2/a$, leaving
$h'_2/a-a h_2=h_2/a^3$.
The depth inequality implies $D>3$. Since $e^6>100$,
$9/10<a<1$ and $D\sech^2D<4D e^{-2D}<12e^{-6}$, hence
$0<u<2/3$ and $0<J_0<1/8$. The displayed mean equations give
$|M_0|<1/4$ and $|m_0|<7/24$.
As $t_2,h_2>0$ and $a^{-2}-a^2<1/2$, it follows that
$N>1-7/48-5/9>0$. The rigid speed derivative is $2/a$,
so $q_{\rm b}=-4N/(2/a)<0$. The rigid mean and mode-two
denominators are nonzero by the preceding proof; consequently
$q_{\rm b}<0$ persists on an open interval about $\theta=1$.

For large $D$ and general upper ratios, set $C_D=\coth D$, $l=1/a^2=C_D-(1-\theta)/D$, where
$a$ is the rigid surface speed in carrier units.
The geometric range implies
$C_D-1/D<l<2C_D-4/D$. Along any sequence $D\to\infty$ take a
subsequence with $l\to L\in[1,2]$. The normalized surface shear is
$\gamma/a=C_D-l$. The formula
\[
 u/a=\frac{l+D\csch^2D}{C_D+l}
\]
follows by differentiating the rigid dispersion
$\coth(kD)\Omega^2-\gamma\Omega-k=0$ at $k=1$, $\Omega=a$.
The mean equations in these units read
$M_0=(u m_0-B)/D$ and
$(1+\gamma u)m_0-u M_0+J_0=0$ with
$B=a(C_D+l)/4$, $J_0=a^2(l^2-1)/4$. Their scalar denominator
$(1+\gamma u-u^2/D)/a^2$ tends to $2L/(1+L)>0$.
Consequently $M_0/a\to0$ and
$m_0\to-(L^2-1)(1+L)/(8L)$. At the second harmonic
$h_2=a t_2-B$, $h'_2=(C_D+1/C_D)h_2$, and
$(1+a\gamma)t_2-a(h'_2+a/2)+J_0=0$ with $1+a\gamma=a^2C_D$.
Thus $t_2\to(L^2+2L-1)/4$, $h_2/a\to(L^2+L-2)/4$, and
$o=m_0+t_2/2\to(L+1/L)/8$.

At this shear the surface cubic projection is
\[
 N=a^2(l^2-1)o+a(C_D+l)M_0+
 a[(C_D+l)(C_D+1/C_D)/2-1]h_2+a^2(3l+C_D)/4 .
\]
Indeed in \eqref{eq:cubic} the cubic trace is
$-(al o+3a/8+h'_2/2+M_0)$ and its derivative is $C_D$ times this
trace. The shear part of the mean and second-harmonic horizontal
velocity contributes $-al\gamma o$, giving the displayed coefficient
of $o$. Passing to the limit gives
\[
 \lim N/a^2=
 (L^2-1)(L+1/L)/8 + L(L^2+L-2)/4 +(3L+1)/4\ \ge 1 .
\]
The speed derivative $a(C_D+l)$ is positive. A sequence of
admissible ratios with $q_{\rm b}\ge0$ at increasing depths would
therefore contradict $q_{\rm b}=-4N/[a(C_D+l)]$.
Apply \Cref{prop:rigid-surface} and the two discriminants of \Cref{cor:two-test}. The
remaining two mean speeds stay simple and real by \Cref{lem:count}.
\end{proof}

The bound $D\coth D>3+\theta$ is sharp as density and lower shear vary.
At fixed upper data the cutoff diverges quadratically in the inverse
distance to the density boundary by \eqref{eq:fixed-shear-limit}.
Near this boundary the surface pair is focusing for $\theta$ close
to one when $D\coth D>4$, and for all admissible $\theta$ at sufficiently
large $D$ by \Cref{prop:rigid-surface,cor:finite-focus}.

\subsection{Finite sign tests on a whole shear ray}
\begin{proposition}\label{prop:finite-shear-sign}
Fix any admissible triple $(D,r,\theta)$ in \eqref{eq:cut-budget}.
Parametrize its full collision ray by the lower-to-upper depth
ratio $d>0$, with lower shear recovered by \Cref{th:shear-cut}.
There is a finite list of real polynomials $Q(d,E)$ constructed
from the flat harmonic equations such that the positive zeros of
\begin{equation}\label{eq:ray-exp}
 Q(d,\exp(-Dd))
\end{equation}
partition the ray into points and intervals carrying the signs of
$p,q_{\rm sp},\chi$. Identically zero functions are omitted from
this list. A single fiber evaluation of the flat equations gives
all three signs on an interval; point fibers give the signs at
its endpoints. The number of cuts has an absolute finite upper
bound independent of the triple. The construction can also label
$B$ from \eqref{eq:critical-minor} wherever $\chi=0$.
Thus it applies to exceptional rays, including a coefficient
identically zero there. The curvature $p$ never vanishes identically,
by \Cref{prop:rigid-surface}.
\end{proposition}
\begin{proof}
Treat $d,E$ as independent. In upper-depth units impose
$B_0=\theta A$, $b^2=2(1-r)+B_0^2$, the carrier equation at wave
number $D$, and the mean collision equations at $-c$. Select
$A,b>0$, $U(c)=(c-A)(c-B_0)>1$, $\max(A,B_0)<c<\min(b,b-\Gamma d)$,
and a positive surface entry at the carrier. On $E=e^{-Dd}$,
\Cref{th:shear-cut} gives a unique solution. At harmonic $n>0$ the
lower symbols are rational in $E$ because
$\coth(nDd)=(1+E^{2n})/(1-E^{2n})$ and
$\csch(nDd)=2E^n/(1-E^{2n})$. Wave-number derivatives introduce
powers of $d$, the zero-mode coefficients are rational in $d$, and
all upper symbols are fixed.

Adjoin the equations in \eqref{eq:curv}, \eqref{eq:off} and
\eqref{eq:physical-chi}, their nonzero divisors and the unit
eigenvectors with positive surface component. Clearing denominators
by their squares preserves signs. The fourth-order test in
\eqref{eq:derivative-check} also uses finitely many harmonics.
At degree $j$ the steady Taylor equations involve only $|n|\le j$:
products add Fourier supports, while differentiation and flat
extension preserve them. Division of the simple bifurcation equation
by the amplitude requires at most one additional order. In the
spectral inverse each amplitude derivative inserts a Taylor
coefficient between flat diagonal inverses, so $j$ derivatives
shift a Fourier index by at most $j$. Wave-number derivatives
preserve the index. The mixed derivatives up to fourth amplitude
order after division by $\mu^2$ thus require only finitely many
flat fields. Their vertical derivatives follow from the harmonic
equation. The resulting polynomial sign conditions, including those
for $B$ on a critical fiber, have a fixed list of variables and
degrees independent of $(D,r,\theta)$.

Eliminate auxiliary variables in reverse order down to $(d,E)$, retaining all coefficients
in the last variable at each step. For each subset product $T$, include its coefficients and
the Sylvester minors of $T,T'$ for each positive specialized degree, using the corresponding
truncation. Coefficients suffice for degree zero or below. This gives $Q$.
On a connected base cell with constant projected signs, the
identically vanishing factors are fixed. For the product of the
others, the coefficient and rank tests fix the degree and the degree
of the greatest common divisor with its derivative (the Sylvester
nullity). The number of distinct complex roots is therefore constant.
Disjoint disks about these roots preserve multiplicities locally and
contain one distinct root each. Conjugation preserves reality, and
the same disks fix which factors vanish on each root graph. The
ordered real root graphs are continuous. Signs are constant on each
graph and in each intervening region, which is connected by
interpolation between adjacent graphs or by translation on an exterior
region. Successive lifting therefore gives sign-invariant cells,
each projecting onto its base cell. Existence with a prescribed sign
is constant there. Uniqueness on the physical curve gives the claimed
signs even if a discriminant vanishes on an entire cell.

After combining terms, a nonzero function in \eqref{eq:ray-exp}
has the form $f(d)=\sum_{j=1}^{l}p_j(d)e^{\lambda_jd}$ with
distinct real $\lambda_j$. It has at most
$\sum_j(1+\deg p_j)-1$ real zeros counted with multiplicity.
Indeed divide by $e^{\lambda_1d}$ and differentiate. The first
polynomial loses one degree (or disappears) and the other degrees remain fixed. Rolle's theorem with multiplicities gives the
bound by induction from a constant times an exponential. The
terms are linearly independent in this representation, as is also
seen by comparing the largest exponent at $+\infty$.
The recursion also locates the cuts. Test the zeros of the normalized
derivative, then use the endpoint signs and limits on each interval
of strict monotonicity. This uses exact signs, including equality.
The initial list has fixed size and degrees, each projection uses
finitely many coefficient, product and minor operations, and
specialization can only lower the degree bounds. Summing the zero
counts gives the asserted uniform bound. The simple maximum,
simple carrier crossing and finite systems give analyticity on the
open ray, so a coefficient that vanishes on an interval vanishes
on the whole ray.

\end{proof}

\section{Uniform splitting and the one-fluid growth comparison}\label{chap:uniform}
\subsection{Leading coefficients on the thin lower strip}
The band-edge rates require both splittings in the thin-layer limit. In carrier units
$g=k_0=1$, the depths are $D$ and $h=Dd$. In upper-depth units use speeds $A=ta_s$,
$B=ta_+$, $b=ta_-$ and $e=b-\Gamma d$. Set $c_+=(A+B+\sqrt{(A-B)^2+4})/2$ and $z=(b-c_+)/t$.
The physical double speed is $V_*=-c_D/t$, with $c_D$ the positive collision coordinate in
upper-depth units.

\begin{proposition}\label{th:free-sharp}
Fix $\Theta>0$ and a compact interval of scaled lower vorticities.
For every sufficiently large $D$, $0<\theta\le\Theta$, $0<z\le1$,
and each $\Gamma$ in that interval, there exists a locally neutral
exterior reference with an in-phase carrier. It is the unique such
reference in the selection variable $a_s$ near one for those
$D,\theta,z,\Gamma$. Its density deficit $m=1-2r$ and its two
squared speed splittings have the uniform estimates
\begin{equation}\label{eq:image}
 m-m_g=2tz(1+O(t)),\qquad h=tz^3(16/27+O(t)),
\end{equation}
\begin{equation}\label{eq:free-jets}
 \begin{aligned}
 -\frac{(2\theta+R_D)\chi}{z}
    &=\frac{1+\theta}{3}+\frac{2z}{9}+O(t),&
 \frac{t^5\eta}{z}&=\frac{2}{27}+O(t),\\
 p&=-\tfrac18+O(t),& q_{\rm sp}&=-2+O(t).
 \end{aligned}
\end{equation}

Here $m_g$ is given by \eqref{eq:geo-boundary}. The spectral
neighborhood and admissible amplitudes can depend on the branch.
\end{proposition}
\begin{proof}
Prescribe $a_+=\theta a_s$, $b=c_++tz$, $m=b^2-B^2-1$ and
$r=(1-m)/2$. For $a_s$ close to one, $r=1/2+O(t)$.
With $U(c)=(c-A)(c-B)$, \eqref{eq:zero-spring} gives
\[
 rP_0(-c/t)=(U-1)\{(b-c)^2/d-\Gamma(b-c)\}-(U-1+r).
\]
For $c\in(c_+,b)$, set $w=(U-1)/(U-1+r)$ and solve for $d$:
\[
 T(c)=\frac{(b-c)^2w}{1+\Gamma(b-c)w}.
\]
A double root is a critical point of this fixed-shear depth
function. With $\epsilon=tz$ and $c=c_++\epsilon v$ one has
\[
 w=\epsilon v\frac{U'(c_+)+\epsilon v}
                 {r+\epsilon v(U'(c_+)+\epsilon v)}.
\]
Thus $T/\epsilon^3=v(1-v)^2 J_1(v)$ on $[0,1]$, with
$J_1=4+O(t)$ in $C^2$, since the denominator remains bounded away
from zero. Dividing its derivative by $1-v$ leaves
$(1-3v)J_1+v(1-v)J_1'$, strictly decreasing with opposite
endpoint signs. The unique maximum is analytic in the endpoint
parameters by the implicit function theorem and gives
\begin{equation}\label{eq:saturate-max}
 v_*=1/3+O(t),\quad d=\epsilon^3(16/27+O(t)),\quad
 T''(c_D)=\epsilon(-8+O(t)).
\end{equation}
In particular $e-c_D=b-c_D-\Gamma d>0$. Bounded derivatives
of $d/\epsilon^3$ in $A,B,r,\epsilon,\Gamma$ follow from the
same rational formula and its nondegenerate maximum.

Use $O_{\exp}(1)$ for a quantity bounded by $C e^{-cD}$, allowing a
smaller $c>0$ to absorb powers of $1/t$. At harmonic one the
interface diagonal $I_1\asymp1/(t^2h)$, since $a_-=b/t$ and
$\coth h=1/h+O(h)$. Its inverse is $O(t^2h)$ also after one
$a_s$ derivative in this reference selection, since $h/(tz^3)$
and $b$ have bounded derivatives and are bounded below. The
surface coupling is exponentially small. Eliminating the interface
row gives the carrier equation $a_s^2[\coth D-(1-\theta)/D]-1+h O_{\exp}(1)=0$. Its selection derivative is $2a_s+O(t)$ near one, giving a unique
root $a_s=1+O(t^2)$, continuous down to $z=0$. Put
$a_0=[\coth D-(1-\theta)/D]^{-1/2}$, so $a_s-a_0=h O_{\exp}(1)$.
At $z=0$ both geometric inequalities in the proof of
\Cref{prop:fixed-depth-bound} are equalities, yielding $m=m_g$.
Writing $c_{+,0}$ for $c_+$ at $a_0$ gives
$m-m_g=2c_{+,0}tz+(tz)^2+hO_{\exp}(1)$ and proves \eqref{eq:image}.
For every $z>0$ the coupling is positive, so the selected root is in phase.

Choose the unit kernel vector with $H_S>0$. At collision
$U(c)-1=(2/3+O(t))tz$, so
$H_S=1+O((tz)^2)$, $H_I=O(tz)$, with notation as in
\Cref{prop:physical-chi}. In $v=(c-c_+)/(tz)$ the polynomial
$rP_0(-c/t)$ converges with two $v$ derivatives and error $O(t)$
to $2v(1-v)^2/(16/27)-1/2$. The complementary eigenvalue is
$(3/2+O(t))/(tz)$ and $dV/dv=-z$. The determinant curvature and
\eqref{eq:my-double} therefore give
\[
 m_2=-\frac{t}{z}(9/2+O(t)),\qquad
 m_y=t^{-4}(1/3+O(t)).
\]
At bounded speed the inverse interface mean diagonal is $O(t^2h)$
and the upper mean off-diagonal is $O(t^2)$. To check uniformity
of the wave coefficients, write $e_I$ for the first interface
displacement. The mode-one interface row gives
$e_I=O(t^2h\exp(-cD))$,
$f_-=O(th\exp(-cD))$, $f'_-=O(t\exp(-cD))$.
Thus $B_-=O(t^3h\exp(-cD))$ in \eqref{eq:stress}.
The right sides in the relative mean equation \eqref{eq:mean-id}
at $0,c_g$ are $O(t^2)$ even after taking the lower derivative
of $B_-$. This gives $m_S=O(t^2)$, $m_I=O(t^4h)$ and mean velocities of orders $O(t^2)$ and $O(t^3)$ in the upper and lower layers, respectively. The same interface inversion
at harmonic two gives an interface displacement $hO_{\exp}(1)$:
its forcing is exponentially small by the preceding bounds, and
the only lower derivative of the known trace divides $B_-$ by $h$.
Its lower streamfunction trace is also $hO_{\exp}(1)$, so its upward derivative is bounded without a negative power of $z$. In \eqref{eq:cubic}
the lower Dirichlet correction at $l=C=0$ has a factor $h$ in
every term, from $m_I,t_I$ or $e_I$. At $V=0,c_g$ the upper mean
Schur diagonal is $-1+O(t^2)$, while the surface Schur dispersion
near $k=1,V=0$ is $k(1+V)^2-1+O(t)$ with two derivatives.
It follows that $c_g=-1/2+O(t)$, $p=-1/8+O(t)$ and
$\alpha=2+O(t)$. For both mean choices the limiting surface equations
at harmonic two are $h_S=t_S-1/2$ and $t_S-2h_S-1/2=0$.
Thus $t_S=1/2+O(t)$ and $h_S,h'_S=O(t)$. In \eqref{eq:cubic} at
$l=C=0$, $o_S=1/4+O(t)$, $F'_S=-5/8+O(t)$ and
$U_{20,S},U_{22,S},W_{22,S}=1/2+O(t)$. The bracket multiplied by
$U_S$ has zero limit since $-5/8+1/4+3/8=0$. The projected
residual $E^tR\mathcal T$ is $1+O(t)$, the sum of $1/2,1/4,1/4$ at
leading order. By \Cref{res:13} this gives $q_{\rm sp}=-2+O(t)$
at the induced mean. Write $N=E^tR\mathcal T=1+O(t)$ at the
steady mean relative to the running flat state. These estimates use
only upper bounds on $a_+$ and $|\gamma_+|$, and the mean and
second-harmonic inverses just computed; their constants are uniform
for $0<\theta\le\Theta$.

On the flat family define $\mathcal D=2a_sa_+\partial_\lambda$ at
the reference. The flux identities and the common offset give
\begin{align*}
 \mathcal D a_s&=a_+,\qquad \mathcal D a_+=a_s,\qquad \mathcal D D=-D,\\
 \mathcal D a_-&=(a_+a_s-(1-r)D)/a_-,\qquad
 \mathcal D h=-h\,\mathcal D a_-/(a_--\gamma_-h).
\end{align*}
In particular $|\mathcal D a_-|\le C/t$, $|\mathcal D h|\le Ch$.
For the mode-one surface Schur entry $S$ at zero speed, write
$S=a_s^2\coth D-\gamma_+a_s-1-K^2/I_1$.
Here $K=a_sa_+\csch D$, so $K=O(\theta e^{-D})$,
$\mathcal D K=O((1+D)e^{-D})$. Also
$|\mathcal D I_1|\le C I_1$ follows from
$I_1\asymp a_-^2\coth h$ and $h\csch^2h\le\coth h$.
Consequently $|\mathcal D(K^2/I_1)|\le C\theta(1+D)e^{-2D}$.
Since $\gamma_+=(a_s-a_+)/D$ is fixed along this differentiation,
\begin{align*}
 \mathcal D S
 &=2a_sa_+\coth D-\gamma_+a_+
       +a_s^2D\csch^2D-\mathcal D(K^2/I_1)\\
 &=(2\theta+R_D)(1+O(t^2))>0 .
\end{align*}
The depth derivative term keeps the estimate positive uniformly for arbitrarily small
$\theta$. The carrier coupling is positive at each $\theta>0$, giving fixed-flux
transversality. The relative mean at zero is invertible, so \eqref{eq:fixed-head-derivative}
gives the running flat state. Put
$L=(\log(D/\widehat D))^{\displaystyle\cdot}$ at the reference,
where the dot denotes $\partial_{s^2}|_0$.

Expanding the carrier pressure residual about that flat state gives
$\dot\lambda E^t(\partial_\lambda M(1,0))E=N$. Indeed its
linear carrier term is $-sM(1,0;\lambda(s))E$, the complementary
cubic unknown is annihilated by $E^t$, and the remaining cubic
projection is exactly $N$. Since $E$ has surface component one,
the projected derivative equals the derivative of the surface Schur
entry. The upper flux gives $L=\dot\lambda/(2a_sa_+)$, whence
\begin{equation}\label{eq:free-drift}
 L=\frac{1+O(t)}{2\theta+R_D},\qquad
 \dot{\widehat f}=L\,\mathcal D f
\end{equation}
for any flat-state quantity $f$. In particular $L$ has a uniform
strictly positive lower bound.

In normalized coordinates
$\mathcal D A=t(a_++a_s/2)$, $\mathcal D B=t(a_s+a_+/2)$,
$\mathcal D b=B\mathcal D B/b=O(t^2)$ and
$\mathcal D\Gamma=-\Gamma/2$. Thus, writing $\epsilon=b-c_+=tz$,
\[
 \mathcal D\epsilon=-t\{3(1+\theta)/4+O(t)\},\qquad
 \mathcal D d=d(3/2+O(t^2)).
\]
For the latter equality differentiate
$b d-\Gamma d^2/2$ along the flat family: its derivative under
$\mathcal D$ equals $3(bd-\Gamma d^2/2)/2$ since the physical lower
flux is fixed. Divide by $b-\Gamma d$. For the moving maximum
$d_o=\epsilon^3 J$, $J=16/27+O(t)$, one has
$\mathcal D J=O(t)$ by its bounded endpoint derivatives and
$J_\Gamma=O(\epsilon^2)$. At collision this gives
\[
 \mathcal D(d-d_o)=\epsilon^2 t
 \big\{4(1+\theta)/3+8z/9+O(t)\big\}.
\]

Let $\chi_{\rm flat}$ denote the $s^2$ derivative at zero of the squared half-difference of the two physical mean speeds along the flat family at the running Bernoulli head. Expand $T(c)$ at its running maximum before differentiation. The squared half-difference in
$c$ has first derivative $2(\dot d-\dot d_o)/T''$. Conversion to
physical speed multiplies this by $D$, since the splitting is zero
at the reference. Thus
$-\chi_{\rm flat}/(zL)=(1+\theta)/3+2z/9+O(t)$.

Subtract the flat-state derivative in
\eqref{eq:physical-direct}--\eqref{eq:physical-chi}; the direct
entry now contains only the relative means estimated above. In their
notation the upper affine slope is $O(t)$, and the lower slope
is $O(1/z)$ since $|U_--V_*|=O(z)$, $H_I=O(tz)$ and $h\asymp tz^3$.
At the surface $L_S=a_s+O(t^2)$ and $v_{20,S}=a_s/2+O(t^2)$.
Adding the cosine energy $(L_SH_S-b_{0,S})^2/2$, the pressure
term $-a_sL_SH_S^2/2$ and the affine term $2b_{0,S}v_{20,S}H_S$
cancels their constant and linear slope contributions up to $O(t^2)$.
The upper interface terms obey the same bound by their trace
estimates. At the lower endpoint $v_{20,-}=O(t^3)$ and
$m_I=O(t^4h)$ control the affine and pressure terms, but the
cosine energy contains $\coth h$ multiplying
$w_-^2=O(t^4 z^2 e^{-cD})$.
Write $n=\coth h$ and $I_1=U_-^2 n/r+I_b$ for the mode-one
interface diagonal at $\mu=0$; $I_b=O(1)$ since $\gamma_-a_-=O(1)$.
Let $b_I$ denote the interface component of the first-harmonic vertex
\eqref{eq:physical-vertex}. At zero,
\[
 b_I=\frac{U_- n w_-}{2r}+R_I,\qquad
 |R_I|\le C e^{-cD}/z .
\]
In fact the omitted lower terms are $u_{1,-}b_{0,-}$, the shear
and the graph multipliers, divided by $r$; the omitted upper
interface terms contain an exponentially small interface trace
or $\operatorname{csch}D$. The regular part of the two reflected
Schur terms in the interface direction subtracts $2b_I^2/I_1$.
The exact residual of the two potentially unbounded leading terms is
\[
 \frac{n w_-^2}{2r}
 -\frac{2}{I_1}\left(\frac{U_- n w_-}{2r}\right)^2
 =\frac{n w_-^2}{2r}\frac{I_b}{I_1}.
\]
It is uniformly exponentially small because $n/I_1=O(t^2)$.
The cross term is bounded by $C|w_-/U_-|\,|R_I|$ and the square
remainder by $Ct^2h |R_I|^2$; both are uniformly exponentially
small as well. We therefore subtract the regular part before taking the limit
$z\downarrow0$.

For the pole part write $q=(1,-(M_+)_{12}/I_1)^t$ at zero and
continue the quotient with $I_1(\mu)=(M_+(\mu))_{22}$.
Here $q_I,q_I'=hO_{\exp}(1)$ since $|I_1'|/I_1=O(1)$ and
the surface coupling and its derivative are exponentially small.
Differentiation of \eqref{eq:physical-vertex} gives
$|b_I|+|b_I'|\le Ce^{-cD}/z^2$: in the lower conormal term
$w_-/h=O(t e^{-cD}/z^2)$ and
$\partial_k(k\coth(kh))|_{k=1}=O(h)$; the incoming mean slope
has zero first derivative in $\mu$. All other lower endpoint
terms obey the same bound. Since $h\asymp tz^3$, the projection
$k_1=q^tb$ has $k_1(0)=O(t)$ and $k_1'(0)=O(1)$.
For the first estimate, at the surface the constant terms at zero are
$U_SL_SH_S/2+U_S^2 H_S/2=O(t^2)$; the other surface terms are
$O(t)$. For the derivative the two potentially large terms sum to
$-V_*L_SH_S/2+U_S(U_S-V_*)H_S/2=O(1)$ since
$L_S+U_S=O(t^2)$. Differentiation of a term containing the upper
affine slope contributes at most $O(|V_*|t)=O(1)$. The preceding bounds
on $q_I,b_I$ and their derivatives control the interface projection.
For the surface Schur entry $S$ one has $|S'|\asymp1/t$, $S''=O(t^{-2})$.
Indeed both derivatives of $I_1(\mu)/I_1(0)$ are bounded at
zero by the hyperbolic symbols, and the off-diagonal derivatives
remain exponentially small. The constant part of $k_1^2/S$ is
$2k_1k_1'/S'-k_1^2S''/(2(S')^2)=O(t^2)$. This proves a uniform
$O(t^2)$ bound on the total shape coefficient. Dividing by
$|m_2|\asymp t/z$ proves the claimed $O(tz)$ estimate.

In particular $|\chi-\chi_{\rm flat}|/(zL)=O(t)$ by
\eqref{eq:free-drift}. Combining with the flat drift proves
\eqref{eq:free-jets}. The flat double root splits into real speeds, the other mean speeds
are simple, and the mean block is invertible at $c_g$. The six roots exhaust the small
temporal disk by \Cref{lem:count}; \Cref{cor:two-test} gives two growing modes on each
branch.
\end{proof}

\subsection{Dependence of the exact spectral factors on the thin layer}
\begin{lemma}\label{lem:joint-control}
For the reference states in \Cref{th:free-sharp} with $0<\theta,z\le1$,
put $P=2+D+\theta^{-1}+z^{-1}$. There are constants $C,M<\infty$
independent of the reference such that the exact branch and its two
squared speed splittings $D_j$, $j=\mathrm c,\mathrm i$, exist for
$|x|+|y|<2P^{-M}$, where $x=s^2$ and $y=\mu^2$ (the branch
itself is parametrized by $s$). On $|x|+|y|<P^{-M}$,
\[
 \max_{j,\,|\beta|\le2}|\partial_{x,y}^{\beta} D_j|\le CP^M .
\]
For real parameters in a possibly smaller inverse-power neighborhood
the other two low-frequency speeds remain real and simple.
\end{lemma}
\begin{proof}
Cauchy's estimates bound the first two derivatives of a holomorphic map of norm at most
$K\ge2$ on a ball of radius $K^{-1}$ by $CK^2$ and $CK^3$ on the half-ball. Suppose
$F(0,0)=0$ and the inverse $A$ of its partial
derivative in the unknown has norm at most $K$. On an unknown
ball of radius $(C_0K)^{-4}$, with parameter radius $(C_0K)^{-8}$,
the map $v\mapsto v-AF(v,p)$ has derivative of norm at most
$CK^4(\|v\|+|p|)<1/2$. Its value at zero has norm at most
$CK^3|p|$, less than half the unknown radius. Its iterates give
the holomorphic solution on that parameter ball. The same
estimates give a Neumann inverse of norm at most $2K$ when an
invertible operator varies by less than $1/(2K)$. If a scalar
vanishes to order two in one variable, division by its square on
the half-disk costs at most $4K^2$ in supremum norm, by the maximum
principle. Thus each of these operations can replace $K$ by
$(C_0K)^{16}$, bounding both the output norm and the reciprocal
radius. A fixed finite number of operations preserves a bound
by a power of $P$. Constants may depend on the fixed compact
vorticity interval and the chosen regularity.

By \eqref{eq:image}, $h\asymp tz^3$, $a_s\asymp1$,
$a_+\asymp\theta$ and $a_-\asymp a_b\asymp t^{-1}$.
In particular $h^{-1}\lesssim D^{1/2}z^{-3}\le P^{7/2}$,
$a_+^{-1}\lesssim P$, and $r$ stays bounded away from zero.
Thus all layer depths, endpoint speeds and their reciprocals are bounded
by a fixed power of $P$. For a flat strip of height $H=D$ or
$h$, the zero-trace inverse of $\Delta$ on $C^{j,\nu}$ has a
$C^{j+2,\nu}$ bound by a power of $P$ at each fixed $j$,
$0<\nu<1$. Indeed, the barrier $z'(H-z')/2$ in the vertical coordinate
$0<z'<H$ bounds the solution in supremum norm by a constant times
$H^2\|f\|_\infty$. Apply the interior and flat-boundary Schauder
estimates on patches of radius $\min(1,H)/8$ after scaling to
unit size. Scaling back introduces at most a fixed inverse power of the radius;
the global H\"older quotient for more distant points is bounded by
the supremum divided by the radius to the power $\nu$. In particular
with $\ell_0=\min(1,H)/8$ a bound for the flat inverse is
$C_j(1+H^2)\ell_0^{-(j+2+\nu)}$. Traces are
lifted by a vertical cutoff on this same scale. Flattening the graph
strips by affine vertical interpolation introduces powers of $H^{-1}$,
and its Jacobian remains separated from zero on inverse-power balls.
A Neumann series for the zero-trace Dirichlet problem now bounds the
steady pressure map of \Cref{unit:1} (and the Bloch conormal map)
on such balls, for instance from $C^{4,\nu}$ graphs to $C^{3,\nu}$
pressures. The fluxes and flat streamfunctions also satisfy polynomial bounds.
The depth derivatives in the two implicit flux equations for the flat
heights have magnitudes $a_+$ and $a_b$, respectively. Their reciprocals
therefore satisfy the same polynomial bound.

For the boundary bifurcation problem in \Cref{unit:3}, consider first
the steady block on the zero mode. Its determinant is
$k_uk_l$ and both its entries and the reciprocal of its determinant satisfy polynomial bounds.
For $n\ge2$ the flat surface diagonal is at least $cn$,
the interface diagonal at least $cDn$, and their coupling is
$O(n e^{-nD})$. These follow from \eqref{eq:P}, $a_s=1+O(t^2)$
and the endpoint estimates above. Thus $\|M(n,0)^{-1}\|\le C/n$.
The inverse gains one derivative in H\"older spaces with norm bounded by a power of $P$. To
verify this, put $A_\infty=\operatorname{diag}(a_s^2,a_+^2+a_-^2/r)$. The bounds $0<\coth
v-1\le1/v$ and $0<\csch v\le1/v$ give $\|M(n,0)-nA_\infty\|\le CP^k$. The inverse identity
gives $M(n,0)^{-1}-(nA_\infty)^{-1}=O(P^k/n^2)$. The differentiated remainder has an $L^2$
convolution kernel and hence an $L^1$ bound $O(P^k)$ on the circle, which controls the
H\"older seminorm. The differentiated principal inverse is bounded by the periodic Hilbert
transform. At $n=1$, the complementary eigenvalue is at least the interface diagonal,
comparable to $1/(t^2h)$, since the carrier eigenvalue is zero. Finally the derivative of
the projected carrier equation in
$\lambda$ is, up to a bounded nonvanishing normalization,
$\mathcal DS/(2a_sa_+)\asymp(2\theta+R_D)/\theta$
by the fixed-flux calculation in \Cref{th:free-sharp}.
Both implicit inversions in the local branch construction and
the change to the first surface cosine coefficient thus give a
holomorphic wave on an inverse-power disk. The same bounds with
one more fixed derivative apply to all traces in \eqref{eq:pencil}.
On a smaller disk the graphs stay disjoint and the real wave
retains positive relative speeds by the preceding lower bounds.

Retain both means and the two carrier vectors as in
\eqref{eq:six-count}. At the flat origin the complementary inverse
uses only the nonconstant blocks just estimated. For $|V|$ bounded
by any prescribed power of $P$, the multiplier
$\mu V D_\mu^{-1}$ is power bounded, including its continued
mean. We can also require
$|\mu|\le\min(1/4,\pi/(4D),\pi/(4h))$, an inverse-power restriction.
In particular the zero harmonic avoids the nonremovable complex
poles of $\mu\coth(H\mu)$ on both strips. Thus the Schur determinant is holomorphic with a power bound
on inverse-power $(s,\mu)$ disks, uniformly for those $V$. For the spectral calculation one can work
throughout in the trace spaces $H^{1/2}\to H^{-1/2}$ of
\Cref{unit:7}. At a flat endpoint extend the datum with Fourier
coefficients $g_n$ by $g_n\exp[-(1+|n|)d']$ at inward distance $d'$,
times a cutoff supported in $d'<H/2$ and equal to one near zero.
Integration mode by mode gives an $H^1$ lift of norm at most
$C(1+H^{-1})\|g\|_{H^{1/2}}$. For the zero-trace correction,
vertical Poincar\'e bounds the inverse of the Dirichlet energy form
by $C(1+H^2)$ in the $H^1$ norm. For the vertical change $z\mapsto z+\psi(q,z)$ by affine interpolation,
the pulled-back Dirichlet matrix has entries
$1+\psi_z,-\psi_q,(1+\psi_q^2)/(1+\psi_z)$, with the off-diagonal
entry repeated. The norms of $\psi_q,\psi_z$ are bounded by
$C(1+H^{-1})$ times the boundary graph norms. On a smaller disk
$|\psi_z|\le1/2$. Write $\eta$ for the pair of boundary changes.
Use the bilinear energy form with horizontal
derivatives $\partial_q+i\mu$ and $\partial_q-i\mu$ on the two
arguments. Its perturbation in $H^1_0\to H^{-1}$ is bounded by
$C[(1+H^{-1})\|\eta\|_{C^1}+|\mu|]$ for small
arguments; this bound also holds at complex parameters. Multiplying
by the preceding inverse bound and shrinking the disks makes the
product less than $1/2$. Pairing the Neumann solution against the
same lifts now bounds the conormal.  The complementary Fourier inverse gains one Sobolev
derivative directly from $\|M(n,0)^{-1}\|\le C/n$.
Reflection and translation permit division by $\mu^2$ as in
\Cref{lem:count}; Cauchy's formula bounds the quotient with another
power. With the normalization there, the flat value is
$L(V)=(V-c_g)^2P_0(V)$.

The internal root approaches a third mean speed as the lower layer thins,
so the separation of these roots must be estimated in terms of the depth. The leading coefficient
of $P_0$ is $1/(rDh)$; by \eqref{eq:zero-spring}, all coefficients and the reciprocal of the
leading coefficient satisfy polynomial bounds. The same holds for the
moduli of the roots. At $c_g$ the mean surface Schur entry
is $-1+O(t^2)$ and the interface entry is comparable to $1/(t^2h)$.
At the exterior double speed,
$P_0''(V_*)/2=\ell m_2$ has magnitude comparable to $z^{-2}$ by
the estimates in \Cref{th:free-sharp}. Factoring the quartic, these
two lower bounds separate $c_g$ from every mean root and $V_*$
from the other two by inverse powers of $P$: all the other factors
in the products are power bounded. The two simple roots are also
separated from each other. In the coordinate $c=-tV$ they lie on
opposite sides of the smaller root of $U(c)=1$ and $\max(b,e)$,
respectively, by \Cref{prop:fixed-depth-bound}; these two points
are separated by a constant since $A,B=O(t)$ and $b=1+O(t)$.
Choose disjoint circles of a common inverse-power radius about the
four distinct speeds. Factorization gives $|L|\ge cP^{-k}$ on all
four circles. If the first $(s,\mu)$ derivatives of the divided
determinant are bounded by $CP^j$ there, restriction to
$|s|+|\mu|\le c_1P^{-(j+k)}$, with $Cc_1<c/2$ and within the
original disks, keeps its difference from $L$ below $|L|/2$.
Rouch\'e's theorem thus preserves every root count. The two simple roots
remain real by the reflection-conjugation symmetry. For each double cluster the contour integrals give holomorphic power
sums $p_1,p_2$. Every root stays inside its fixed circle, hence
$|p_j|\le2(\lvert V_{\rm center}\rvert+R)^j$ on the complex
parameter disks of radius $R_p$, where $R$ is the contour radius.
The center $p_1/2$ and the squared splitting $p_2/2-p_1^2/4$ are
therefore power bounded, even at a double root. Evenness gives
holomorphic functions on $|x|,|y|<R_p^2$. For a bound $K_s$ there,
a derivative of total order $j$ on the half-disks is bounded by
$j!K_s(2/R_p^2)^j$. The reciprocal radius and the bound for each fixed derivative grow at most
as powers of $P$. Taking the largest of these exponents for $j\le2$
gives the required $M$.

The disk isolating the six temporal eigenvalues can also be chosen with
an inverse-power radius. In the variables
$\lambda=i\Lambda$, $\tau=\mu/\lambda$ of \Cref{lem:count} the
regularized mean block at the origin has determinant $1/(rDh)$.
Its inverse and the nonconstant inverses have power bounds. The
same strip estimates apply to the two regularized multipliers displayed
there. The reduced determinant divided by $\lambda^2$ equals
$-\alpha^2$ at the origin, with $\alpha=2+O(t)$. Cauchy's estimate
keeps it nonzero on an inverse-power polydisk. Thus a root at small
$|\Lambda|$ has $|V|\le P^{k_0}$ for a fixed $k_0$, including
$V=0$. Choose a larger power disk in the previous Schur construction.
Outside the four circles the product formula gives the same inverse-power lower bound for
$|L|$. The power bounds on the quotient's derivatives preserve nonvanishing there. A further
inverse-power restriction on $|\mu|$ places all six roots in the temporal disk.
\end{proof}

\Cref{lem:joint-control} gives estimates uniform as the lower depth tends to zero
for the two pairs in \Cref{sec:six-summary}.
\subsection{Growth on the full one-fluid instability band}\label{sec:gain-proof}
\begin{proof}
By Theorem~2.1 of \citep{bmvdeep}, the one-fluid first cosine coefficient is analytic in its
amplitude parameter $e$ and equals $e+O(e^3)$. Matching it to $|s|$ gives the unique small
positive $e=|s|+O(|s|^3)$. Their Theorem~1.1 gives $b_{\rm B}=\sqrt8\,|s|(1+O(|s|))$.
For $0\le\mu\le b_{\rm B}$ the one-fluid squared rate is
$\mu^2 Q(\mu)/64$, where $Q=8e^2-\mu^2+R(\mu)$ and $Q(b_{\rm B})=0$.
The analytic remainders multiplying $8e^2$ and $\mu^2$ in their
formula vanish at the origin and have bounded first derivatives.
Thus $|R'(\mu)|\le C e^2$ throughout this interval. Subtract the
value at $b_{\rm B}$ and divide by $b_{\rm B}^2-\mu^2$.
The error is at most $Ce^2/(b_{\rm B}+\mu)=O(e)$, giving
\begin{equation}\label{eq:one-fluid-factor}
 \sigma_{\rm B}=\tfrac18 |\mu|\sqrt{b_{\rm B}^2-\mu^2}
                         (1+O(|s|))
\end{equation}
with a relative error even at arbitrarily small distances from the
cutoff. Reflection supplies the negative half of the band.

For the two-fluid branch use \Cref{th:free-sharp} at
$\theta=t^5T$, keeping $T$ in a compact positive interval around
$T_0$. Write $x=s^2$, $y=\mu^2$, $a_j=-\partial_xD_j(0,0)$
and $B_j=\partial_yD_j(0,0)$ for the two squared speed splittings.
Since $R_D=o(t^m)$ for each fixed $m$, \eqref{eq:free-jets} gives
\[
 B_{\rm c}=\tfrac1{64}(1+O(t)),\quad
 B_{\rm i}=\frac{2z}{27t^5}(1+O(t)),\quad
 \frac{a_{\rm c}}{B_{\rm c}}=8(1+O(t)),\quad
 \frac{a_{\rm i}}{B_{\rm i}}=\frac{9+6z}{4T}(1+O(t)).
\]
In the last quotient the intercept is
$z(3+2z+O(t))/(18t^5T)$. In particular the $2z/9$ term in
\eqref{eq:free-jets} contributes at leading order here.
In \Cref{lem:joint-control} the inverse radii and derivative bounds grow at most polynomially in $1/t$, since $2+D+\theta^{-1}+z^{-1}=O(t^{-5})$.
Choose a fixed $C_1$ larger than $C^2$ and both limiting cutoff
squares in units of $x$, uniformly in $T$. On $0\le y\le C_1 x$,
Taylor's theorem, with $N$ sufficiently large, gives
\[
 D_j(x,0)=-a_jx(1+O(t)),\qquad
 \partial_yD_j(x,y)=B_j(1+O(t)).
\]
The absolute errors before division are $O(t^{-m}x^2)$ and $O(t^{-m}x)$ for fixed $m$, with
$a_j,B_j$ bounded below. Monotonicity and the endpoint signs give the unique zero
$b_j^2=x(a_j/B_j)(1+O(t))$. Integration from this zero yields
$-D_j(x,y)=(b_j^2-y)B_j(1+O(t))$ uniformly from below. Then $|\mu|\sqrt{-D_j}$ gives
\eqref{eq:gain-bands}--\eqref{eq:gain-factors}. By \Cref{lem:joint-control}, the two other
speeds stay simple and real and the two pairs stay in disjoint neighborhoods, so the count
includes the cutoffs.

If $L>1$ is fixed then $b_{\rm i}>b_{\rm B}$ for large $D$.
The quotient $(b_{\rm i}^2-y)/(b_{\rm B}^2-y)$ is increasing for
$0\le y<b_{\rm B}^2$, with minimum $b_{\rm i}^2/b_{\rm B}^2$
at zero. Equations \eqref{eq:one-fluid-factor} and
\eqref{eq:gain-factors} sandwich the ratio of rates between
$1\pm Ct$ times the same explicit comparison function.
Taking the infimum proves the first line of \eqref{eq:gain-comparison}.
For the second, $\max_{0\le u\le b}u\sqrt{b^2-u^2}=b^2/2$ by
completing the square in $u^2$.

Finally each exact squared cutoff varies continuously with $T$
by the reference construction and its simple zero in $y$. Uniformly
near $T_0$ the difference $(b_{\rm i}^2-L^2 b_k^2)/x$, for
$k=\mathrm B$ or $\mathrm c$, equals $(9+6z)/(4T)-8L^2+O(t)$.
The leading function has a strictly negative derivative bounded
away from zero. Its values at $T_0\pm Kt$ dominate the uniform
error with opposite signs for a sufficiently large fixed $K$.
The intermediate value theorem gives the prescribed cutoff. Equal internal and carrier
cutoffs yield distinct double frequencies since the speed neighborhoods are disjoint and
$\mu\ne0$. For equal internal and one-fluid cutoffs, the square-root factors cancel in the
rate ratio.
\end{proof}

\subsection{The sharp density boundary}
Let $r_2(D;\theta)$ be the supremum of density ratios admitting a locally neutral branch
with two growing eigenvalues at a common exponent arbitrarily close to $(s,\mu)=(0,0)$. Let
$r_2(D)$ be the supremum over $\theta>0$. On coexisting branches near these boundaries,
$\mu_{\rm both}(s)$ is the positive endpoint of the common band issuing from zero, and
$G(s)$ is the maximum of the smaller growth rate there. At fixed $D,r$ and over a fixed
nonempty compact interval of $\Gamma$, define $\mathcal W(D,r)$ and $\mathcal G(D,r)$ as the
suprema of the branchwise limits $\lim_{s\to0}\mu_{\rm both}/|s|$ and $\lim_{s\to0}G/s^2$.
We also estimate both quantities at nonzero amplitude as $D$ increases.
\begin{theorem}\label{main:density}
For each fixed $\theta>0$ and all sufficiently large finite $D$,
$r_2(D;\theta)=(1-m_g)/2$, with $m_g$ defined in \eqref{eq:geo-boundary}.
Allowing all upper endpoint ratios gives
\begin{equation}\label{eq:free-sharp}
 r_2(D)=(1-m_*)/2,\qquad
 m_*=(1+\sqrt{1+4L_D})/(2L_D).
\end{equation}
Neither supremum is attained. Every density $m_g<1-2r\le m_g+t$
at fixed $\theta$, and every density $m_*<1-2r\le m_*+t$ with
free $\theta$, is realized. The lower vorticity $\Gamma$ can be
prescribed throughout any fixed compact interval, with a common
lower bound on $D$ for that interval.
\end{theorem}
For example, $r_2(D;1)=1/2-\sqrt{\tanh D/D}$. The leading density deficit $1-2r_2$ is
$(1+\theta)/\sqrt D$ at fixed $\theta$ and $1/\sqrt D$ after optimization. At fixed large
$D$, every sequence approaching the unrestricted boundary has $\theta\to0$.

\begin{proof}
At fixed $\theta$, apply \Cref{th:free-sharp} with $\Theta\ge\max(1,\theta)$. For large $D$,
the continuous image of $0\le z\le1$ in \eqref{eq:image} contains $(m_g,m_g+t]$. Conversely,
\eqref{eq:free-rigidity} requires $m>m_g$, proving the fixed-ratio supremum. The positive
root $m_g$ tends
to $m_*$ as $\theta\downarrow0$, and $m_g>m_*$ by
\eqref{eq:geo-boundary}. All $\theta\le1$ use the same depth
threshold. Given $m\in(m_*,m_*+t]$, choose $\theta>0$ small
enough that $m_g<m\le m_g+t$ and use the fixed-ratio image.
Inequality \eqref{eq:free-rigidity} excludes $m\le m_*$ for every
positive $\theta$ and forces $\theta\to0$ at the free optimum.

Subtracting the equations for the two positive roots gives
\begin{equation}\label{eq:rootdiff}
 m_g-m_*=
 \frac{(2-m_g^2)\theta+(1-m_g)\theta^2}
 {L_D(m_g+m_*)-1}=O(t\theta)\qquad(0<\theta\le1);
\end{equation}
the denominator is at least $\sqrt{1+4L_D}$.
\end{proof}

\subsection{Generic nondegeneracy on lower-shear rays}
For fixed $\theta>0$, large $D$ and $m_g<m\le m_g+t$, all three coefficients are nonzero at
$\Gamma=0$ by \Cref{th:free-sharp} and the density realization in \Cref{main:density}. Thus
the unbounded shear ray has a finite sign partition, and the interval containing zero
satisfies both growth inequalities.

\begin{corollary}
\label{cor:generic-rays}
Use the physical triples $(D,\theta,m)$ in \eqref{eq:cut-budget}
with $0<m<1$. Outside a relatively closed real analytic zero set of
measure zero, none of $p,q_{\rm sp},\chi$ vanishes identically on
the corresponding lower-shear ray. On each such ray a finite set of points separates intervals on which the three signs, and hence the nondegenerate two-mode criterion, are constant. More precisely, an exceptional
discrete set of upper depths may be removed; at each remaining
depth a discrete set of upper speed ratios may be removed; at each
remaining pair it suffices to remove a discrete set of densities.
Some of the excluded rays may themselves be regular.
\end{corollary}
\begin{proof}
Zero lower shear belongs to every admissible ray. There the product
$f=pq_{\rm sp}\chi$ depends real analytically on the three parameters:
the strict maximum and simple carrier crossing in \Cref{th:shear-cut}
give the flat data by analytic implicit equations, and the finite
systems of \Cref{prop:finite-shear-sign} have nonzero denominators.
There is a point with $f\ne0$ by \Cref{th:free-sharp} at zero shear.
For an explicit product chart put $W=D\coth D-3$,
$\theta=\alpha W$, $m=m_g+\beta(1-m_g)$,
$0<\alpha,\beta<1$. The admissible depths are $W>0$, an interval
since $D\coth D$ is strictly increasing. The unique positive root
$m_g$ of the equality in \eqref{eq:cut-budget} is simple and analytic.
Indeed, the quadratic has positive leading coefficient and negative
constant term; its value at one has the sign of $W-\theta$.
This gives a real analytic chart of the entire admissible base.
Choose $(D_0,\alpha_0,\beta_0)$ with $f\ne0$. The zeros of $f(D,\alpha_0,\beta_0)$ are
discrete. At every other depth, the zeros of $f(D,\alpha,\beta_0)$ are discrete, and at
every remaining pair the zeros in $\beta$ are discrete. Fubini gives measure zero for the
closed zero set, also in physical coordinates by the analytic chart. Off this set, no factor
vanishes identically on its ray. Apply \Cref{prop:finite-shear-sign}.
\end{proof}

\section{Intersecting figure eights and optimal common growth}\label{chap:opt}
\subsection{Uniform comparison at prescribed density and shear}
On each branch set $w=\lim_{s\to0}\mu_{\rm both}/|s|$ and $g_b=\lim_{s\to0}G/s^2$. The
estimates are uniform up to the density boundary at each upper speed ratio for $\Gamma$ in
the same fixed compact interval.

\begin{proposition}\label{th:profile}
Let $0<\Delta=r_2(D)-r=o(t)$ as $D\to\infty$, and put $m=1-2r$.
The admissible ratios are precisely $0<\theta<\theta_{\max}$, where
$\theta_{\max}$ is the positive solution of
\begin{equation}\label{eq:ratio-budget}
 (1-m)\theta_{\max}^2+(2-m^2)\theta_{\max}=L_Dm^2-m-1 .
\end{equation}
Each such ratio is realized at the prescribed density and lower
vorticity. Set $\delta=r_2(D;\theta)-r$, $E=t+\Delta/t$ and
\[
 b=\frac{2\delta}{27t^6},\qquad
 V=\frac{9t^5}{2(2\theta+R_D)},\qquad W=\min(8,V).
\]
Uniformly over all the resulting branches,
\begin{align}
 w^2&=W\,[1+O(E)],\nonumber\\
 g_b^2&=[1+O(E)]\max_{0\le v\le W}
 \min\left\{\frac{v(8-v)}{64},\;bv(V-v)\right\}.\label{eq:profile}
\end{align}
To state the finite-amplitude estimates, put
\begin{equation}\label{eq:joint-size}
 x=s^2,\qquad \mathcal P=2+D+\theta^{-1}+t/\delta .
\end{equation}
There is a finite $N$, uniform for the specified compact set of lower
vorticities, such that on every such reference and for every
$0<x\le\mathcal P^{-N}$,
\begin{equation}\label{eq:joint-observables}
 \frac{\mu_{\rm both}(s)^2}{x}=w^2[1+O(D^{-1})],
 \qquad
 \frac{G(s)^2}{x^2}=g_b^2[1+O(D^{-1})] .
\end{equation}
Both $O(D^{-1})$ errors are bounded in modulus by
$C D^{-1}x\mathcal P^N$. In particular \eqref{eq:profile} gives relative errors $O(E)$ for
the exact Euler observables throughout this joint limit.
\end{proposition}
The relative bounds include $\delta/\Delta\to0$, where the peak growth tends to zero.

\begin{proof}
By \eqref{eq:free-rigidity}, each candidate satisfies the strict form of
\eqref{eq:ratio-budget} with $\theta$ in place of $\theta_{\max}$. The right side is
$2\Delta[L_D(m+m_*)-1]=O(\Delta/t)$ since $m_* \sim t$ and $m=m_*+o(t)$. Both coefficients
on the left are positive, so $\theta_{\max}=O(\Delta/t)=o(1)$.
Throughout this interval the fixed-ratio result in \Cref{main:density}
holds uniformly by \Cref{th:free-sharp}. The strict inequality is
equivalent to $m>m_g$ since \eqref{eq:geo-boundary} has a single
positive root. Also $m-m_g\le 2\Delta<t$, so \Cref{th:free-sharp}
and the image argument above realize every ratio at the prescribed
density and every allowed lower vorticity.

By \Cref{prop:fixed-depth-bound} every coexisting reference has an
exterior double speed. Set $A_0=(L_D+\theta)^{-1/2}$ in upper-depth
units. Positivity of the carrier surface diagonal and the strict
ellipse inequality in the proof of that proposition give
\[
 A_0<A<\frac{m}{\sqrt{(1+\theta)^2+m(1-\theta^2)}}.
\]
Thus $A/t\to1$ uniformly. The exterior gap
$\epsilon(A)=\sqrt{1+m+\theta^2A^2}-c_+(A,\theta A)$ decreases
on this interval: the square-root derivative is $O(t)$ and
$\partial_A c_+(A,\theta A)\ge(1+\theta)/2$.
At $A_0$ the gap vanishes for $m=m_g$ by the endpoint calculation
in \Cref{th:free-sharp}. Rationalization gives
\[
 0<\epsilon(A)\le\epsilon(A_0)=
 \frac{m-m_g}{\sqrt{1+m+\theta^2 A_0^2}
                  +\sqrt{1+m_g+\theta^2 A_0^2}}.
\]
Consequently $z=\epsilon(A)/t=O(\Delta/t)$. The divided derivative
of the fixed-shear depth function in \Cref{th:free-sharp} selects
a unique exterior maximum at those endpoints. Its carrier equation
has just one root near $A/t=1$. Thus every candidate belongs to
the family of \Cref{th:free-sharp}.

Now $2\delta=m-m_g$. Equation \eqref{eq:image} gives
$z=(\delta/t)[1+O(t)]$ even if $m-m_g$ is much smaller than
$m-m_*$. Write $V_c,V_i$ for the exact carrier and internal edge
coefficients and $B_c,B_i$ for the curvatures in \eqref{eq:both-opt}.
Since $\theta+z=O(\Delta/t)$, \eqref{eq:free-jets} gives
\[
 V_c=8[1+O(t)],\quad B_c=\tfrac1{64}[1+O(t)],\quad
 V_i=V[1+O(E)],\quad B_i=b[1+O(t)] .
\]
In particular $w^2=\min(V_c,V_i)=W[1+O(E)]$.
Choose $e=CE<1/2$ so that all four relative errors are at most $e$.
In the model maximum in \eqref{eq:profile} replace $v$ by $(1-e)v$
in the exact expression. Each exact factor
$B_j(1-e)v[V_j-(1-e)v]$ is at least $(1-e)^3$ times its model
value, on the entire model interval. Conversely, writing each exact
argument as $(1+e)v$ maps it into the model interval after division
by $1+e$. Each exact factor is then at most $(1+e)^3$ times the
corresponding model value. Taking the lesser factor and maximizing
proves \eqref{eq:profile}. The comparison uses no lower bound on
the common width or the peak.

For every reference just identified,
$z=(\delta/t)[1+O(t)]$, so $P$ in \Cref{lem:joint-control}
is comparable to $\mathcal P$ in \eqref{eq:joint-size}. Write
$a_j=B_j V_j$ for the exact first-order intercepts. The four
positive quantities $a_j,B_j$ and their reciprocals are power
bounded: this follows from \eqref{eq:free-jets},
$z^{-1}\le P$, $2\theta+R_D\ge2\theta$ and boundedness of
$\theta,z,R_D$. The lemma and the first derivatives in
\Cref{cor:two-test} give, on $0\le y\le10x$,
\[
 D_j(x,y)=-a_jx+B_jy+O(P^M x^2),\qquad
 \partial_yD_j=B_j+O(P^M x).
\]
Choose a single $N$ in \eqref{eq:joint-observables} large enough
that this interval is in the lemma's neighborhood (also for the
temporal localization), the derivative error is at most $B_j/2$,
and the first remainder is at most $e a_jx$, where $e=D^{-1}x\mathcal P^N\le D^{-1}$.
This is possible uniformly since $D\le P$ and all losses above
are powers. At zero both discriminants are negative. The carrier
edge is before $y=10x$, since $V_c=8+O(t)$. Monotonicity therefore
identifies the first zero of either discriminant with the common
edge and excludes any intervening gap.

At $v=y/x$ the normalized squared rates $-vD_j(x,xv)/x$ lie between $v[(1-e)a_j-B_jv]$ and
$v[(1+e)a_j-B_jv]$ on the growing interval. With $w^2=\min_jV_j$, the exact squared edge
divided by $x$ lies between $(1-e)w^2$ and $(1+e)w^2$. Evaluate the lower comparison at
$(1-e)v$ for $0\le v\le w^2$. For the upper comparison divide each exact argument by $1+e$.
Taking the smaller rate and maximizing bounds $G(s)^2/x^2$ between $(1-e)^2g_b^2$ and
$(1+e)^2g_b^2$ by \eqref{eq:both-opt}. This gives \eqref{eq:joint-observables} even when
$g_b\to0$, with the relative accuracy of \eqref{eq:profile} since $D^{-1}\le E$.
\end{proof}

\subsection{Geometry of the two spectral curves}

For each eigenvalue pair, follow the nonimaginary arcs traced by real $\mu$ in the moving
frame. Their closure contains the origin and both imaginary-axis tips. The single-fluid
carrier traces one figure eight \citep{bmvdeep,bmv}.

\begin{proposition}\label{th:double-eight}
Consider a branch from an exterior long-wave collision. Suppose for
each pair the squared half-difference of its two characteristic
speeds has negative $s^2$ derivative and positive $\mu^2$ derivative
at the flat origin, as in \Cref{cor:two-test}. Then each
of the carrier and internal pairs traces a figure eight for every
sufficiently small nonzero $s$: its upper and lower lobes are simple
closed curves meeting at the origin, where its two tangents are
distinct. For both curves use the coordinates $X=\Re\Lambda/s^2$, $Y=\Im\Lambda/|s|$. Let $\rho=\theta/t^3$, $\zeta=(r_2(D)-r)/t^2$ remain in compact
subintervals of $(0,\infty)$, with the scaled lower vorticity
bounded. These parameters are realized for large $D$. There is a
finite $N$ such that uniformly for $0<s^2\le t^N$ the two curves
have equations $X^2=Y^2\Phi_j(Y^2)$ on $\Phi_j\ge0$, where
\begin{equation}\label{eq:eight-profiles}
 \Phi_{\rm c}(w)=\tfrac12-\tfrac14 w+O(t),\qquad
 \Phi_{\rm i}(w)=\frac{\zeta}{6\rho}-\frac{2\zeta}{27}w+O(t).
\end{equation}
The errors are in $C^1$ on bounded $w$ intervals. Away from
$\zeta=3\rho$ and $\rho=9/8$, put $J=(\zeta-3\rho)(9/8-\rho)$. For fixed parameters with $J>0$ each lobe of one exact figure
eight lies inside the corresponding lobe of the other, with only
the origin in common. For $J<0$ there are exactly four additional
transverse intersections. They occur at distinct Floquet exponents
for the two modes. Both conclusions are uniform on compact subsets
separated from the transition lines.
\end{proposition}
At fixed data the test uses the two drift speeds and the first discriminant derivatives.
Near the density boundary, comparable openings and tip heights require $\theta\asymp t^3$
and $r_2(D)-r\asymp t^2$. The openings match on $\zeta=3\rho$, the tips on $\rho=9/8$, and
the limiting curves where the two lines meet (\Cref{fig:double-eight}).

\begin{proof}
Put $x=s^2$, $y=\mu^2$, with $j=\mathrm c,\mathrm i$. The first contour power sum gives real
analytic centers $M_j(x,y)$ (\Cref{res:5,cor:two-test}), with $M_j(0,0)=c_j$, $c_{\rm
c}=c_g<0$ and $c_{\rm i}=V_*<0$ by \Cref{prop:automatic-carrier} and the exterior geometry.
The squared splittings are
\[
 D_j=-a_j x+B_j y+O((x+y)^2),\quad
 (a_{\rm c},B_{\rm c})=(pq_{\rm sp}/2,p^2),\quad
 (a_{\rm i},B_{\rm i})=(-\chi,\eta).
\]
All four coefficients are positive. On the complex arcs the exact
temporal eigenvalues have imaginary part $-\mu M_j(x,y)$ and
real parts $\pm\mu\sqrt{-D_j(x,y)}$. For fixed small $x$ the
imaginary part is strictly increasing in $\mu$, since its derivative
is $-M_j-2y\partial_yM_j>0$. The splitting has exactly one positive
zero in $y$, which is simple. Thus the right and left arcs for
$\mu>0$ form one Jordan lobe with endpoints the origin and the
upper imaginary tip. The reflected arcs form the lower lobe.
Their distinct tangents at zero follow from $D_j(x,0)<0$.
At a nonzero tip the simple zero of the splitting joins the two arcs
smoothly, with horizontal tangent. These assertions concern the
closure of the nonimaginary arcs of each pair.

Set $v=y/x$, $w=Y^2$. The exact change of variable and graph equation
are
\begin{equation}\label{eq:eight-height}
 w=vM_j(x,xv)^2,\qquad
 \Phi_j(w)=-\frac{D_j(x,xv)}{xM_j(x,xv)^2}.
\end{equation}
The inverse in $v$ exists near the entire rescaled lobe for small
$x$, including its endpoints. On any fixed bounded $w$ interval
one can continue the signed graph function beyond the tip. At a
fixed reference Taylor expansion gives in $C^1$ there
\[
 \Phi_j(w)=S_j-T_jw+O(x),\qquad
 S_j=a_j/c_j^2,\quad T_j=B_j/c_j^4 .
\]
In particular the squared tip height tends to $S_j/T_j$. Comparing
at the same $\mu$ would discard the factors $c_j$ and give different
transition conditions. At a fixed reference the same comparison
already gives the finite-depth test: if both factors are nonzero,
the sign of
\[
 (S_{\rm i}-S_{\rm c})
 \big(S_{\rm i}/T_{\rm i}-S_{\rm c}/T_{\rm c}\big)
\]
distinguishes nesting (positive) from four extra crossings (negative)
for all sufficiently small nonzero amplitudes. The two factors give
the signs of the affine profile difference at zero and at the
smaller limiting squared tip, respectively. Equal signs keep the
difference away from zero on that interval. Opposite signs give
one simple zero with nonzero slope. The $C^1$ perturbation preserves
these alternatives on the interval ending at the smaller exact tip.
Reflection gives four nonaxial intersections in the crossing case.

For the joint limit, the fixed-ratio density boundary differs from
$r_2(D)$ by $O(t\theta)$ by \eqref{eq:rootdiff}. The image formula
\eqref{eq:image} therefore gives $z/t=\zeta+O(t)$ and realizes every
prescribed density in this regime by \Cref{th:profile}. Also
$c_g=-1/2+O(t)$ and $V_*=-t^{-1}(1+O(t))$ by \Cref{th:free-sharp}.
Using \eqref{eq:free-jets} gives
\[
 S_{\rm c}=1/2+O(t),\quad T_{\rm c}=1/4+O(t),\quad
 S_{\rm i}=\zeta/(6\rho)+O(t),\quad T_{\rm i}=2\zeta/27+O(t).
\]
To obtain the $C^1$ bounds at nonzero amplitude, note that
$P=2+D+\theta^{-1}+z^{-1}=O(t^{-3})$ in \Cref{lem:joint-control}.
Its contour estimate for the second power sum applies also to the
first, hence to $M_j$ and its first two derivatives on a smaller
disk. All are bounded by a fixed power of $1/t$, as are the first
two derivatives of $D_j$. On a fixed $v$ interval Taylor's formula
with one $v$ derivative thus gives
$D_j(x,xv)/x=-a_j+B_jv+O(xt^{-K})$ and
$w=c_j^2 v+O(xt^{-K})$ in $C^1$ for some finite $K$.
Since $|c_j|$ is bounded below, the inverse in \eqref{eq:eight-height}
satisfies $v=w/c_j^2+O(xt^{-K'})$ in $C^1$ on any prescribed
bounded $w$ interval (increase the $v$ interval first).
Substitution in the second equation gives
$\Phi_j=S_j-T_jw+O(xt^{-K''})$ in $C^1$ after a finite number of
power losses. Take $N>K''+1$, enlarged to remain in the spectral
disks. The exponents depend only on the chosen compact parameter sets; interval
lengths fixed in the scaled coordinates affect the constants.
This proves \eqref{eq:eight-profiles}. The branchwise amplitude limit also gives necessary conditions for these scales. In the wider range
$0<\Delta=r_2(D)-r=o(t)$, the proof of \Cref{th:profile} gives
$\theta+z=o(1)$. From \eqref{eq:free-jets},
\[
 S_{\rm i}\sim \frac{t^2 z}{3(2\theta+R_D)},\qquad
 S_{\rm i}/T_{\rm i}\sim \frac{9t^3}{2(2\theta+R_D)}.
\]
If both the opening and the tip height stay comparable to the
surface values in the common scaled plane, the second relation forces
$\theta\asymp t^3$, and the first then forces $z\asymp t$.
The image and density equations give $\Delta\asymp t^2$.
In particular the squared
tip heights are $2+O(t)$ and $9/(4\rho)+O(t)$.

At $w=0$ the difference $\Phi_{\rm i}-\Phi_{\rm c}$ has the
limiting sign of $\zeta-3\rho$. At the lower of the two tips its
sign is that of $9/8-\rho$. If these signs agree, the limiting
affine difference remains strictly on that side of zero throughout
the shared height interval, including its endpoints. The exact
lobes are consequently nested. If the signs disagree, the affine
difference has a simple interior zero and nonzero derivative.
The exact difference is strictly monotone there and throughout the
shared interval by $C^1$ convergence. Its unique zero gives two
crossings in each half-plane $\pm Y>0$, all transverse because
the graph difference has nonzero derivative at positive $w$.
The centering speeds are separated, so equal nonzero spectral height
at such a crossing requires different $\mu$ for the two pairs.
For example at $(\rho,\zeta)=(1/2,3/4)$ the four scaled intersections
converge to
\[
 (X,Y)=\left(\pm\frac{3\sqrt5}{14},\ \pm\frac{3}{\sqrt7}\right)
\]
with independent signs. This proves the classification.
\end{proof}

\subsection{Resolving the matched figure eights}
\begin{theorem}\label{th:eight-crossings}
In the regime of \Cref{th:double-eight} fix the scaled lower
vorticity. Near $(\rho,\zeta)=(9/8,27/8)$, for each sufficiently large $D$ and each
$0<x=s^2\le t^N$ (increasing $N$ if necessary), the two positive heights
of intersection can be prescribed as follows. Given any fixed fractions
$0<u_1<u_2<1$, the squared heights are these fractions of the squared
height of the carrier tip. The required parameter pair is locally
unique. The two exact Euler figure eights have precisely eight
transverse intersections away from the origin. Eight is the maximum
number of nonzero intersections off the imaginary axis in this regime.

At any fixed fraction $0<u_*<1$ a locally unique parameter pair
gives four nonaxial quadratic tangencies there. Along any smooth
one-parameter family transverse to the tangency curve, eight crossings
occur on one side and none on the other, locally in parameter space.
Use normalized squared height $u=Y^2/w_c$, where $w_c$ is
the squared carrier tip height, and set $f(u)=(\Phi_{\rm i}-\Phi_{\rm c})(w_cu)$.
Write $u_m$ for the current maximizer and $d_m=f(u_m)$. For small
$d_m>0$, the two crossing heights satisfy
\begin{equation}\label{eq:split-heights}
 |u_{\pm}-u_m|
   =\frac{1}{w_c}\sqrt{\frac{729d_m}{5\ell}}\,(1+O(t)),
 \qquad \ell=s^2D^2 .
\end{equation}

There is also a locally unique choice matching the exact
tangents at zero and both imaginary tips. At this choice the
internal lobes strictly enclose the carrier lobes between these
contacts. Thus complete coincidence in \Cref{fig:double-eight}
holds only to leading order.
\end{theorem}
\begin{proof}
Put $F(w)=\Phi_{\rm i}(w)-\Phi_{\rm c}(w)$ and let $C_j=[y]M_j(0,y)$, $E_j=[y^2]D_j(0,y)$,
where brackets denote Taylor coefficients. Invert $b=yM_j(x,y)^2$, where $b=(\Im\Lambda)^2$,
and write $H_j(x,b)=-D_j(x,y)/M_j(x,y)^2$ at the inverse. Then $\Phi_j(w)=H_j(x,xw)/x$. At
$x=0$, the inverse is $y=b/c_j^2-2C_jb^2/c_j^5+O(b^3)$. Therefore
\begin{equation}\label{eq:flat-curvature}
 \tfrac12\Phi_j''(w)=x\left(-\frac{E_j}{c_j^6}
                           +\frac{4B_jC_j}{c_j^7}\right)
                           +O(x^2t^{-K}).
\end{equation}
Indeed $\Phi_j''=x\,\partial_b^2H_j(x,xw)$, so only the pure
flat derivatives enter the coefficient. The error holds on bounded
$w$ intervals: the contour estimates of \Cref{lem:joint-control}
bound each fixed number of derivatives by powers of $1/t$ on
smaller disks, and the derivative of $yM_j^2$ at zero is $c_j^2$,
bounded away from zero. The inverse estimates of that lemma
therefore apply to $H_j$. On the carrier $E_{\rm c},C_{\rm c}=O(1)$.
In fact the flat signed frequencies are obtained by Taylor expanding
$\omega(1+\mu)$ and $-\omega(1-\mu)$. Near $k=1$ the surface Schur
equation has uniformly bounded analytic coefficients on a fixed
complex disk: the upper symbols approach their infinite-depth
values exponentially, the interface inverse is $O(t^2 h)$ there
by $k\coth(kh)=1/h+O(h)$, and the surface speed derivative tends
to two. Cauchy estimates bound the required frequency derivatives.

Use the construction $z=\kappa t$, $\theta=\rho t^3$ of
\Cref{th:free-sharp}, with $\kappa,\rho$ in compact positive intervals.
Put $\epsilon=tz$, $q=y/(t^4\epsilon)$ and $c=c_++\epsilon v$.
In upper-depth units the wave number $k$ now satisfies $k^2=\epsilon q$
and the physical characteristic speed is $-c/t$. On bounded complex
$v,q$ sets the flat determinant has the limit
\begin{equation}\label{eq:flat-three}
 rP(\sqrt y,-c/t)=\frac{(2v+q/3)(1-v)^2}{16/27}-\frac12+O(t)
\end{equation}
in carrier normalization (the matrix entries have the same gravity
normalization in either set of units).
To check this, the upper surface diagonal is
$U-1+(k\coth k-1)(A-c)^2
 =\epsilon[2v+q/3+O(t)]$, and the coupling has magnitude
$k\csch k\,U=1+O(t)$ on the real slice, with the same analytic
expansion. The interface diagonal multiplied by $r\epsilon$ is
$(1-v)^2/(16/27)+O(t)$: the only large term is
$(b-c)^2 k\coth(kd)$, where $b-c=\epsilon(1-v)$,
$d=\epsilon^3(16/27+O(t))$ and $k\coth(kd)=1/d+O(k^2d)$.
All expansions use symbols even in $k$ and hold holomorphically
through $q=0$. On a fixed circle around $v=1/3$ excluding $4/3$,
the limiting determinant remains nonzero for small complex $q$.
Its two-root power sums and their first two Taylor coefficients
therefore approximate the exact ones with error $O(t)$ by the
contour formulas.

To compute those coefficients, set $a=q/6$, $u=v-1/3$. The
limiting cubic is $u^2(u-1)+a(u-2/3)^2=0$. Substitution at
the simple third root gives $u_3=1-a/9+4a^2/81+O(a^3)$.
The mean of the other two roots is $(1-a-u_3)/2$ and their
product is $-4a/(9u_3)$. Subtracting the product from the square
of the mean gives $4a/9+20a^2/81+O(a^3)$.
Multiplying by $z^2$ to return to squared physical speeds and
using $q=y/(t^5z)$ yields
\[
 E_{\rm i}=t^{-10}(5/729+O(t)),\quad
 B_{\rm i}=O(t^{-4}),\quad C_{\rm i}=O(t^{-5}).
\]
The last bound uses the factor $-z$ for the center.
As $c_{\rm i}=-t^{-1}(1+O(t))$, the second term in the parentheses
in \eqref{eq:flat-curvature} for this pair is only $O(t^{-2})$.
For sufficiently large $N$, uniformly on the common height interval
and its continuation to the carrier tip,
\begin{equation}\label{eq:strict-bend}
 F''(w)=-2xt^{-4}(5/729+O(t)).
\end{equation}
Set $\ell=xt^{-4}=s^2D^2$. At the squared carrier tip $w_c$ put
$g_1=F(w_c)$ and put $g_0=F(0)$. Linear interpolation and
\eqref{eq:strict-bend} yield, uniformly for $0\le u\le1$,
\begin{equation}\label{eq:concave-unfolding}
 F(w_c u)=(1-u)g_0+ug_1+
 \ell w_c^2(5/729+O(t))u(1-u).
\end{equation}
Indeed, for $0<u<1$ subtract from $F$ its endpoint interpolant
and a multiple of $w(w-w_c)$ chosen to give a zero at $w_c u$.
Rolle's theorem applied twice determines that multiple as
$F''(\xi)/2$ for some $0<\xi<w_c$. The same argument with
nodes $w_c u_1,w_c u_2$ applies at every third point of $[0,w_c]$,
including points outside the two nodes. Thus when the prescribed
values are zero, $F(w_c u)=\ell w_c^2(5/729+O(t))(u-u_1)(u_2-u)$. In particular $F$ is strictly concave at every nonzero admitted
amplitude. Each interior zero gives exactly four nonaxial
intersections. Strict concavity bounds their number by eight.

Let $w_c$ be the exact positive zero of $\Phi_{\rm c}$, so
$w_c=2+O(t)$ is the squared carrier tip height. For any fixed
$0\le u_1<u_2\le1$ consider the map
$(\rho,\kappa)\mapsto (F(w_c u_1),F(w_c u_2))$. Its leading map is
\begin{equation}\label{eq:two-ordinates}
 (L_0+2u_1 L_1,\ L_0+2u_2 L_1),\qquad
 L_0=\kappa/(6\rho)-1/2,\quad L_1=1/4-2\kappa/27 .
\end{equation}
The Jacobian of this map is invertible at the matched point. To pass to
the exact map we need the $O(t)$ estimate also for its first parameter derivatives.

At $x=0$ the graphs are exactly $S_j-T_jw$. The fixed finite
formulas for these four coefficients have differentiable asymptotics
in the scaled parameters on a neighborhood of the matched point.
In the proof of
\Cref{th:free-sharp}, $\epsilon=\kappa t^2$, and the maximum
equation after division by $1-v$ has a simple root at $v=1/3$
when $t=0$. Its coefficients after extraction of $\epsilon^3$
are analytic in $t,\rho,\kappa,a_s$. The carrier surface Schur
equation at this maximum has simple $a_s$ derivative tending to
two. In the nonzero upper harmonics write $e^{-1/t^2}=e$ as an
independent variable; $\coth(nD)$ and $\csch(nD)$ are rational
analytic functions of $e$ at zero. The lower functions
$h n\coth(nh)$ are analytic at $h=0$. On clearing the lower
interface diagonal by $t^2 h$, the carrier equation is analytic
also at $(t,e)=(0,0)$ with the same simple derivative.
Thus the selected flat data after the displayed power scalings
are holomorphic on a fixed complex neighborhood of $(\rho,\kappa)$,
also for $e=0$ and $t$ near zero.

The coefficients $S_j,T_j$ are obtained by finite algebraic operations
and flat symbol derivatives in \eqref{eq:curv}, \eqref{eq:off},
\eqref{eq:double-jet} and \eqref{eq:physical-chi}. After setting $e=0$, the coefficients can have at most poles of finite order in $t$. The denominators in the complementary inverses are the
mode-one and mode-two interface diagonals of order $1/(t^2h)$,
the nonzero mode-two surface Schur entry, and the mean Schur entries
at zero and $c_g$ tending to $-1$. In solving the bordered system at fixed flux, we use the decomposition relative to the flat state at the same head in
\eqref{eq:free-drift}; its remaining drift divisor
$\mathcal D S/t^3$ tends to $2\rho$ at $e=0$.
The mean curvature divisor $m_2$ tends to $-9/(2\kappa)$ and
the carrier pole slope after eliminating its interface is of order
$t^{-1}$ with nonzero leading coefficient (from
$\alpha(V_*-c_g)$). The kernel vector of the carrier may be written
$(1,K/I_1)$, avoiding division by the upper coupling.
These leading terms remain separated from zero on a smaller fixed
complex parameter neighborhood. Flat wave-number differentiation
adds only powers of the depths. Restoring $e=e^{-1/t^2}$ changes
these finite quotients and their first parameter derivatives by
$O(t^{-K}e^{-1/t^2})$ for a finite $K$: the numerators before
division are analytic after extraction of powers of $t$, and the
scaled denominators keep their lower bounds. The Laurent expansions
at $e=0$ thus give the expansions along physical $t>0$ to any
fixed algebraic order. Their coefficients are holomorphic in the
two parameters. The real estimates in \eqref{eq:eight-profiles}
identify the constant terms and force every negative-power coefficient
to vanish on a real open set, hence identically there by analytic
continuation. Cauchy's estimate on a smaller fixed parameter
neighborhood gives the stated $O(t)$ error also in first derivatives.

For the finite-amplitude correction put $p=(\rho,\kappa)$.
Here $P\asymp t^{-3}$ and $h\asymp t^4$ on compact positive
$p$ sets. Fix a real center $p_0$. Pull the varying lower strip back
to its height at $p_0$; the change of variables depends on the relative height change
$|\delta h|/h(p_0)$. The flat data just constructed are holomorphic
with power bounds on a fixed complex neighborhood. Thus this factor,
the graph coefficients in the pulled-back form, and the flat
multipliers vary by at most $Ct^{-a}|p-p_0|$ on a smaller disk,
for some finite $a$. For the conormal the multiplier bound is in
$H^{1/2}\to H^{-1/2}$ by the same lift and zero-trace inversion as
in \Cref{lem:joint-control}. Keep the complementary spaces and the
speed contours fixed at $p_0$. Including $p-p_0$ among the parameters
in each of the two implicit equations, the complementary inverse
and the contour estimate of that lemma give complex disks of
inverse-power radii, with a common bound $Ct^{-a'}$ after finitely
many such steps. The projection is fixed throughout this differentiation.
The flat collision and the stationary carrier hold throughout by
analytic continuation in the selected data.

At $x=b=0$ the derivative of the inverse of $b=yM_j(x,y)^2$ with respect
to $b$ has magnitude $|c_j|^{-2}$, bounded for both pairs. The same implicit estimate
therefore applies to $H_j(x,b;p)$. Since $H_j(0,0;p)=0$, Taylor's
formula gives the exact identity, with $\partial_w^*=\partial_x+w\partial_b$,
\[
 \Phi_j(w)-(\partial_w^*H_j)(0,0;p)
   =x\int_0^1(1-v)(\partial_w^*)^2H_j(vx,vxw;p)\,{\rm d}v .
\]
The integrand is power bounded uniformly for $w$ on a fixed complex
neighborhood of $[0,3]$, after shrinking the $x$ disk. The flat
carrier graph is affine with slope $-1/4+O(t)$ on the parameter
neighborhood above. On a fixed small circle about its simple tip,
the correction $O(|x|t^{-K})$ is smaller than the flat graph for
$|x|\le t^N$ with $N$ large. The exact tip is holomorphic there,
and its shift is $O(|x|t^{-K})$ by the affine slope bound. Composing
with this tip preserves the same type of estimate for $F(w_cu)$.
Cauchy's formula on parameter half-disks of radius $t^m/2$ bounds
the first parameter derivative of the correction by $2C|x|t^{-K-m}$.
A fixed smaller $u$ disk gives the same estimate after one $u$
derivative. Taking $N\ge K+m+1$ bounds all these errors by $O(t)$.
The physical density coordinate $\zeta$ can likewise replace
$\kappa$: \eqref{eq:image} and \eqref{eq:rootdiff}, or the same
analytic expansion of $m=b^2-B^2-1$, give
$\zeta=\kappa+O(t)$ in $C^1$.

In the leading coordinates \eqref{eq:two-ordinates} the exact
map is the identity plus a $C^1$ error of size $O(t)$. On a
small fixed ball about zero, the equation with zero right side
is therefore a contraction after subtracting this error from zero.
It has a unique solution there within $O(t)$ of the limiting one.
The same argument gives unique nearby solutions for nearby target
values. For interior $u_1,u_2$ both graphs are positive at the
prescribed heights. The two zeros are simple by strict concavity
and no third is possible. The separation of their Floquet exponents
follows from \eqref{eq:eight-height}.
For the coalescence of two heights put $f(u)=F(w_c u)$ and fix
$0<u_*<1$. Use $(f(u_*),f'(u_*))$ as target coordinates. Their
leading values are $(L_0+2u_*L_1,2L_1)$, again invertible.
Indeed, the preceding parameter estimates hold after one $u$
derivative: at $x=0$ the profile is affine, and for $x>0$ its
error is holomorphic and power bounded on the slightly larger
$w$ disks used for \eqref{eq:flat-curvature}. Thus $(a,b)=(f(u_*),f'(u_*))$ are local coordinates for each fixed
$D,x$. At $(a,b)=(0,0)$ the strict maximum is at $u_*$, and
$\Phi_{\rm c}(w_cu_*)\to(1-u_*)/2>0$. Since $f''(u_*)<0$ and
$u$ is a regular coordinate on each of the four arcs there, the
two signed $X$ coordinates have contact of order two.

The equation $f'(u_m)=0$ continues the maximum analytically near this
parameter pair. Put $d_m=f(u_m)$. At the contact, differentiation
gives $\nabla_{a,b}d_m=(1,0)$ since $f'(u_*)=0$. Hence $d_m=0$
defines a smooth tangency curve and $d_m$ changes sign along every
transverse family. Shrink the neighborhood so that $u_m$ stays in a
fixed compact subinterval of $(0,1)$. If $d_m<0$ there is no crossing.
If $0<d_m\le c_*\ell$, with $c_*>0$ sufficiently small depending on
$u_*$, \eqref{eq:strict-bend} and Taylor's theorem at $u_m$ give
$f(0),f(1)<0$. Strict concavity gives exactly two simple zeros
$u_-<u_m<u_+$, both in the interior, where the carrier profile is
positive. At each zero $d_m=-f''(\xi_\pm)(u_\pm-u_m)^2/2$ for some
$\xi_\pm$ between $u_m$ and $u_\pm$. Since
$f''(u)=w_c^2 F''(w_c u)$, \eqref{eq:strict-bend} yields
the height law \eqref{eq:split-heights}.
The error is uniform as $d_m\downarrow0$, and each zero yields four transverse crossings. On
$b=0$ the center is $u_m=u_*$. With $(u_1,u_2)=(0,1)$ the construction matches the tangents
and tips exactly. Strict concavity gives $F>0$ between them, proving strict enclosure there.
\end{proof}
\begin{figure}[!htbp]\centering
\begin{tikzpicture}[font=\small,>=Stealth,line cap=round,line join=round]
\begin{scope}[x=3.25cm,y=1.15cm]
\draw[->,black!45] (-.72,0)--(.79,0) node[right,black] {$X$};
\draw[->,black!45] (0,-1.6)--(0,1.66) node[right,black] {$Y$};
\draw[curvegreen,line width=1.2pt,domain=0:360,samples=161,variable=\v]
 plot ({sin(\v)*cos(\v)},{sqrt(2)*sin(\v)});
\foreach \sx in {-1,1}{\foreach \sy in {-1,1}{
 \fill ({\sx*sqrt(3)/4},{\sy/sqrt(2)}) circle[radius=1.7pt];
 \fill ({\sx*sqrt(3)/4},{\sy*sqrt(1.5)}) circle[radius=1.7pt];}}
\node[font=\small\bfseries] at (0,2.12) {Common limiting eight};
\end{scope}
\begin{scope}[shift={(4.85cm,.43cm)},x=5.3cm,y=12cm]
\draw[->,black!45] (-.06,0)--(1.09,0) node[right,black] {$u$};
\draw[->,black!45] (0,-.205)--(0,.108) node[left,black] {$G$};
\draw[curverust,line width=1.2pt,domain=0:1,samples=61,variable=\v]
 plot (\v,{(\v-.25)*(.75-\v)});
\foreach \u/\lab in {.25/{1/4},.75/{3/4}}{
 \fill (\u,0) circle[radius=1.6pt];\node[below=2pt] at (\u,0) {$\lab$};}
\node[below=2pt] at (1,0) {$1$};
\node[font=\small\bfseries] at (.5,.167) {First separation of the two graphs};
\end{scope}
\end{tikzpicture}

\caption{The left panel shows the coincident limiting curves. Dots mark the limiting
positions of eight transverse intersections at $1/4$ and $3/4$ of the squared carrier tip
height. The right panel gives the leading normalized profile difference $G$. Where $G>0$,
the internal lobe is wider at the same height.}\label{fig:split-eight}
\end{figure}
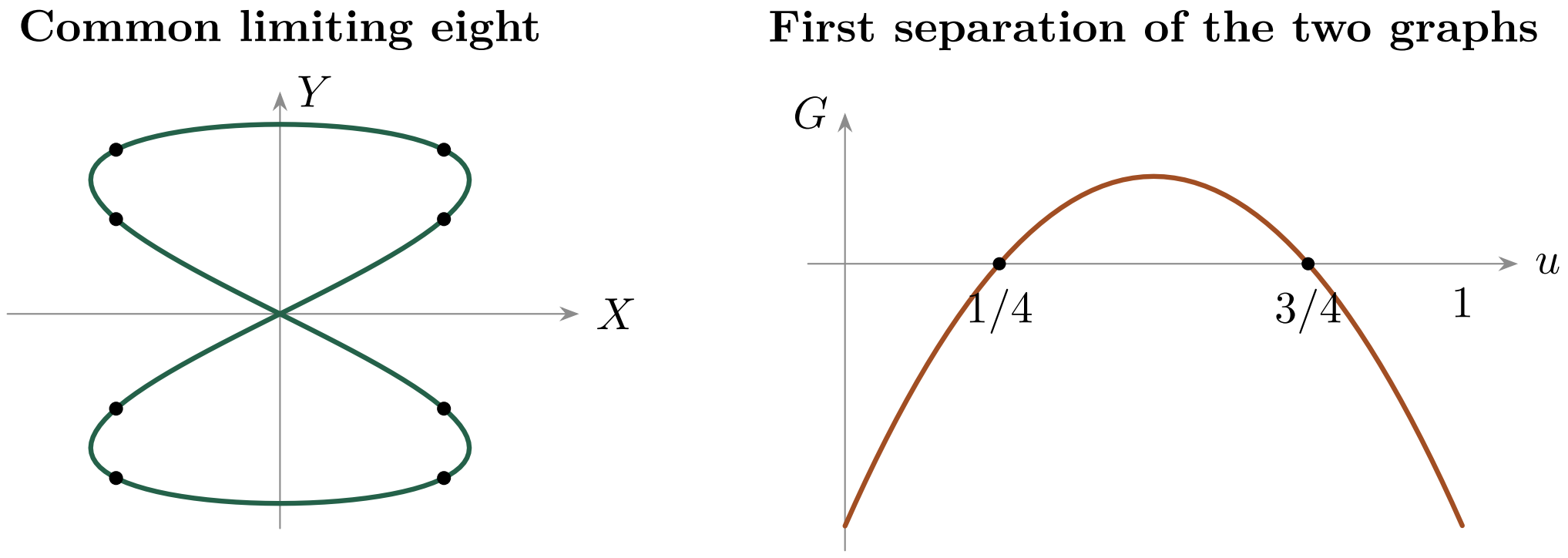
\FloatBarrier
For $(u_1,u_2)=(1/4,3/4)$, the intersections tend to $(\pm\sqrt3/4,\pm1/\sqrt2)$ and
$(\pm\sqrt3/4,\pm\sqrt{3/2})$ with independent signs. The two modes reach each point at
distinct exponents. By \eqref{eq:concave-unfolding} and interpolation, $G=729(\Phi_{\rm
i}-\Phi_{\rm c})(w_cu)/(20s^2D^2)$ tends uniformly to $(u-1/4)(3/4-u)$
(\Cref{fig:split-eight}).

Fix $\Gamma$ and let $w_j$ be the squared positive tip height of pair $j$ in $(X,Y)$
coordinates. With $\ell=s^2D^2$ and $c_0=20/729$, define
\begin{equation}\label{eq:observable-deficits}
 a=\frac{\Phi_{\rm c}(0)-\Phi_{\rm i}(0)}{c_0\ell},
 \qquad b=\frac{w_{\rm c}-w_{\rm i}}{4c_0\ell}.
\end{equation}
The first numerator is the difference of squared slopes $({\rm d}X/{\rm d}Y)^2$ at the
origin. Thus the two curves determine both deficits.

To obtain the internal curvature from the flat determinant, set $w=V-V_*$ and $y=\mu^2$ and
expand
\[
 P(w,0)=P_2w^2+P_3w^3+P_4w^4,\quad
 [y]P=Q_0+Q_1w+Q_2w^2+O(w^3),\quad [y^2]P(0,y)=R_0 ,
\]
Here $P(w,y)=P(\sqrt y,V_*+w)$ and $P_2\ne0$. Write the relative center as $Cy+O(y^2)$ and
squared splitting as $By+Ey^2+O(y^3)$. Divide out the monic quadratic of the two roots and
match the coefficients of $y,wy,w^2y,y^2$ in order:
\[
 \begin{aligned} B&=-Q_0/P_2,&\qquad
 C&=-(Q_1+BP_3)/(2P_2),\\
 J&=Q_2+2CP_3+BP_4,&\qquad
 E&=C^2-(R_0+BJ)/P_2 .\end{aligned}
\]
At $y=0$ the complementary factor is $P_2+P_3w+P_4w^2$, and its $y$ coefficient at $w=0$ is
$J$. In the limiting cubic \eqref{eq:flat-three}, set $w=u$ and use $a=q/6$ in place of $y$.
This gives $B=4/9$, $C=-4/9$, $J=1/9$ and $E=20/81$. The physical quadratic coefficient is
$z^2(20/81)/(6t^5z)^2=(5/729)t^{-10}$ to leading order, agreeing with the third-root
calculation.

\begin{proposition}\label{th:window}
On the exterior reference family of \Cref{th:double-eight}, let
$(\rho,\zeta)$ range over a fixed compact rectangle in the positive
quadrant containing $(9/8,27/8)$ in its interior. Take $D$ sufficiently
large and $0<s^2\le t^N$, increasing $N$ if needed. The set of
parameters giving eight transverse nonaxial intersections is a
single domain. It lies in $a,b>0$. Write
\[
 R=(\sqrt a+\sqrt b)^2,\qquad v=\frac{\sqrt a}{\sqrt a+\sqrt b}.
\]
For $0<v<1$ the domain is exactly $0<R<R_*(v)$, where
$R_*(v)=1+O(t)$ uniformly. On its outer boundary the four nonaxial
contacts are quadratic. At its endpoints $v=0,1$ the first
difference of the two branches has degree five at the origin and
degree four at each imaginary tip, respectively. The proof gives the count in the other sign sectors and on the axes.

At fixed $D,s,\Gamma$ the area of this domain in the physical
endpoint speed ratio $\theta=a_+/a_s$ and density ratio $r=\rho_+/\rho_-$
satisfies
\begin{equation}\label{eq:window-area}
 |\mathcal E_8|_{\theta,r}
   =\frac{25}{13122}\,s^4D^{3/2}\big(1+O(D^{-1/2})\big).
\end{equation}
The error is uniform down to arbitrarily small nonzero amplitudes
in the stated window.
\end{proposition}

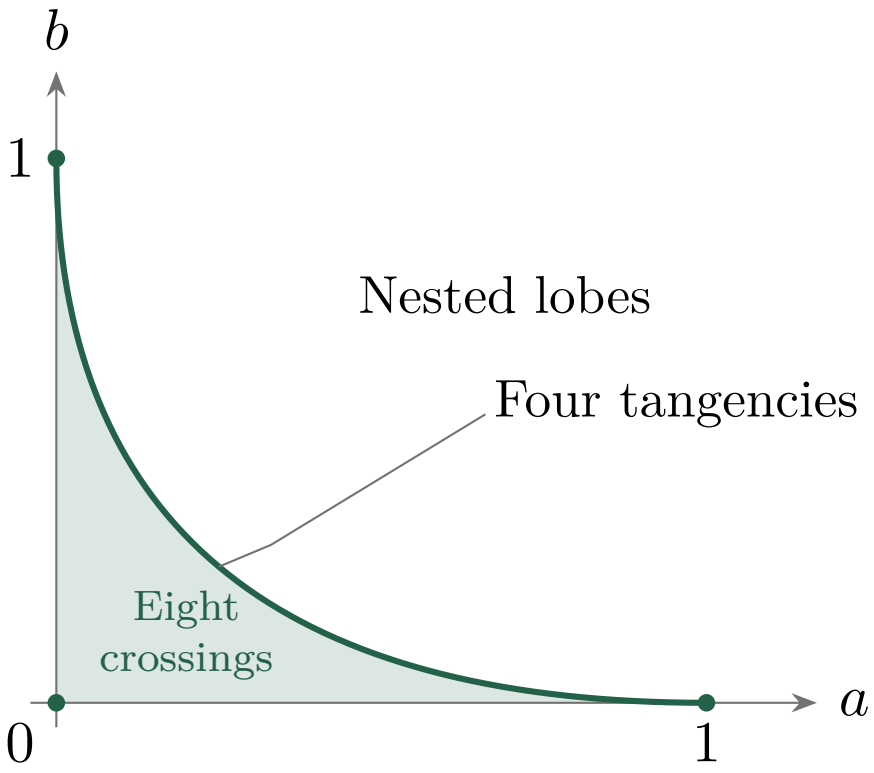
\begin{figure}[!htbp]\centering
\begin{tikzpicture}[x=4.3cm,y=3.6cm,font=\small,>=Stealth]
\fill[curvegreen!16] (0,0)--(1,0) .. controls ({1/3},0) and (0,{1/3}) .. (0,1)--cycle;
\draw[->,black!55] (-.04,0)--(1.17,0) node[right,black] {$a$};
\draw[->,black!55] (0,-.045)--(0,1.16) node[above,black] {$b$};
\draw[curvegreen,line width=1.15pt,domain=0:1,samples=71,variable=\v]
 plot ({\v*\v},{(1-\v)*(1-\v)});
\foreach \pt in {(0,0),(1,0),(0,1)}{\fill[curvegreen] \pt circle[radius=1.65pt];}
\node[below left] at (0,0) {$0$};
\node[below] at (1,0) {$1$};
\node[left] at (0,1) {$1$};
\node[font=\scriptsize,align=center,curvegreen] at (.20,.125) {Eight\\crossings};
\node[font=\footnotesize] at (.69,.75) {Nested lobes};
\draw[black!55] (.66,.53)--(.33,.29)--(.25,.25);
\node[font=\footnotesize,anchor=west] at (.64,.55) {Four tangencies};
\end{tikzpicture}

\caption{Limiting window in the deficits \eqref{eq:observable-deficits}. On the curved
boundary $(a,b)=(v^2,(1-v)^2)$, the endpoint $(0,1)$ gives fifth-degree contact at the
origin and $(1,0)$ gives fourth-degree contact at the tips. At finite $D$ the radial
coordinate is $R_*(v)$ of \Cref{th:window}.}\label{fig:window}
\end{figure}
\FloatBarrier

\begin{proof}
Put $w_c=w_{\rm c}$, $w_i=w_{\rm i}$, $F=\Phi_{\rm i}-\Phi_{\rm c}$ and $f(u)=F(w_cu)$. Each
zero with $0<u<1$ lies on both physical arcs since the carrier profile is positive there and
equals the internal profile. Both profiles decrease through their tips. Set
\[
 Q=-4\int_0^1\Phi_{\rm i}'(w_i+z(w_c-w_i))\,{\rm d}z>0 .
\]
Then $f(1)=-c_0\ell Qb$, also when the tips coincide. Subtract the
chord joining $f(0)$ and $f(1)$. The resulting exact identity is
\begin{equation}\label{eq:window-chord}
 H(u):=\frac{f(u)}{c_0\ell}
  =-(1-u)a-uQb+u(1-u)K(u).
\end{equation}
The function $K$ extends analytically through $u=0,1$. By
\eqref{eq:strict-bend} and interpolation, $K=1+O(t)$ uniformly
on $[0,1]$, since $w_c=2+O(t)$. The function $H$ is strictly concave.

Two interior zeros force $a,b>0$. More generally if $a,b>0$ and
$H\ge0$ somewhere, division of \eqref{eq:window-chord} by
$u(1-u)$ gives $a/u+Qb/(1-u)\le K(u)$. On the chosen compact parameter set
$Q$ remains bounded above and below by positive constants by
\eqref{eq:eight-profiles}. Thus $a,b$ are bounded. Bounded deficits
force $(\rho,\zeta)=(9/8,27/8)+O(t+\ell)$ by the leading squared
openings and tip heights in \Cref{th:double-eight}. Near this
point the two unscaled deficits give analytic coordinates. Indeed,
the map $(\rho,\zeta)\mapsto(c_0\ell a,c_0\ell b)$ is
\begin{equation}\label{eq:deficit-map}
 \left(\frac12-\frac{\zeta}{6\rho},       \frac12-\frac{9}{16\rho}\right)+O(t)
       \qquad\text{in } C^1 .
\end{equation}
This follows from the parameter estimates in the proof of
\Cref{th:eight-crossings} and implicit differentiation at the two
simple tips. The leading Jacobian determinant at the common zero is
$(4/27)(4/9)=16/243$. Composing with the leading local inverse
gives an identity plus a $C^1$ error of size $O(t)$. The contraction
argument used for \eqref{eq:two-ordinates} therefore yields a
unique exact inverse on a fixed neighborhood of zero in the
unscaled coordinates. In particular any fixed bounded $(a,b)$
set is in this chart for all admitted $t,x$. There $Q=1+O(t)$
since $\Phi_{\rm i}'=-1/4+O(t)$, taking $N\ge6$.

We need one derivative to show that the transition along each ray
is unique. Uniformly on bounded deficit sets,
\[
 |\nabla_{a,b} Q|+\sup_{0\le u\le1}|\nabla_{a,b}K(u)|=O(t).
\]
 In $(\rho,\zeta)$ the first derivatives of $Q$ and $f''/\ell$ are bounded by $Ct^{-m}$ for a fixed
$m$ independent of $x$. For $Q$ use the integral above and the
simple-tip inverse. For $f''/\ell$, the exact identity preceding
\eqref{eq:flat-curvature} cancels the factor $x$ before differentiation:
each contribution is $w_c^2 t^4\partial_b^2 H_j(x,xw_cu)$ in the
local notation of that formula, where $b$ there is the squared
unscaled height. Its parameter disks and Cauchy estimates give the
asserted power bound. To pass this bound to $K$, subtract the chord
of a parameter derivative of $f/(c_0\ell)$; its absolute value is at
most half its supremum second derivative times $u(1-u)$ by Rolle's
theorem. Finally \eqref{eq:deficit-map} gives a factor $O(\ell)$
per derivative in $(a,b)$. Choose $N>m+5$.

For $a=Rv^2$, $b=R(1-v)^2$, set
$W_v(u)=(1-u)v^2+u(1-v)^2$. The identity
$W_v(u)-u(1-u)=(u-v)^2$ implies
$\max_{[0,1]}u(1-u)/W_v(u)=1$ for $0<v<1$.
Uniformly for bounded $R$,
\[
 \max_{[0,1]} H/W_v=1-R+O(t),\qquad
 \partial_R(H/W_v)=-1+O(t).
\]
For the derivative, divide \eqref{eq:window-chord} by $W_v$:
the weights $u(1-v)^2/W_v$ and $u(1-u)/W_v$ are both at most one.
The derivative estimate thus holds even as $v$ approaches an endpoint.
The maximum is continuous and strictly decreases in $R$ by the
same two-sided difference bounds. Its unique zero $R_*(v)$ lies
between $1-Ct$ and $1+Ct$ for one fixed $C$. Localization above
excludes any further component: wherever a nonnegative maximum
is possible the deficits lie in a fixed bounded set, where these
estimates apply. For $R>0$ both endpoints are negative.
Strict concavity gives two simple interior zeros, one double zero,
or no zero according as $R<R_*$, $R=R_*$, or $R>R_*$.
The maximum at transition is interior and nondegenerate. Applying
the implicit function theorem to $(H,H_u)=(0,0)$ with unknowns
$(R,u)$ shows that $R_*$ is analytic for $0<v<1$.

Opposite strict signs of $a,b$ give exactly one simple interior
zero. If both are negative there are none. On $a=0,b>0$ there is
one simple interior zero precisely when $H'(0)>0$; on $b=0,a>0$
the criterion is $H'(1)<0$. A zero deficit with the other negative,
or two zero deficits, gives no interior zero. These tests follow
from strict concavity with the prescribed endpoint values.
Each simple interior zero gives four transverse intersections.
On $v=0$ the transition equation is $H'(0)=K(0)-RQ=0$;
on $v=1$ it is $H'(1)=R-K(1)=0$. Each has a unique solution
$R=1+O(t)$ by the same derivative bounds (outside bounded $R$,
the uniform bounds on $Q,K$ exclude equality).
These values extend $R_*$ continuously to the endpoints. Indeed,
along an approaching sequence any limiting critical zero satisfies
$H=H_u=0$. Strict concavity and the endpoint zero force this
critical zero to be that endpoint.

At the first endpoint $F(0)=F'(0)=0$ and $F''(0)<0$.
On the branches $X=Y\sqrt{\Phi_j(Y^2)}$ the difference is
$YF(Y^2)/(\sqrt{\Phi_{\rm i}}+\sqrt{\Phi_{\rm c}})$, with both
profiles evaluated at $Y^2$. Its first nonzero term is of degree
five. At the other endpoint write $P_j(w)=w\Phi_j(w)$, so that
$X^2=P_j(w)$. At the common tip $w_c$, $P_{\rm i}$ and $P_{\rm c}$
have a common nonzero first derivative and their second derivatives
differ by $w_c F''(w_c)\ne0$. For the local inverse of $P_j$ the
quadratic coefficient equals $-P_j''/(2(P_j')^3)$. Composing with
$w\mapsto\pm\sqrt w$ and $X\mapsto X^2$ shows that the first
difference in $Y$ has degree four at both tips.

The absolute Jacobian of $(R,v)\mapsto(a,b)$ is $2Rv(1-v)$, so the area in deficit
coordinates is $\int_0^1 v(1-v)R_*(v)^2\,{\rm d}v=1/6+O(t)$. On this region the determinant
in \eqref{eq:deficit-map} is $16/243+O(t)$. Multiplication by $(c_0\ell)^2$ and the
reciprocal Jacobian gives $(25/13122)\ell^2(1+O(t))$ in $(\rho,\zeta)$. The change
$\theta=t^3\rho$, $r=r_2(D)-t^2\zeta$ contributes $t^5$, yielding \eqref{eq:window-area}.
\end{proof}

\begin{proposition}\label{prop:eight-contact}
Exact Euler waves realize both types of contact in the same joint regime. Near any point of $\zeta=3\rho$ off the other
line one can match the two opening angles; the arcs then have cubic
contact at the origin. Near any point of $\rho=9/8$ off the first
line one can match the two tips; at each matched tip the curves
have a common tangent and different curvatures. Near their
intersection one can match both the tips and the tangents at zero.
\end{proposition}
\begin{proof}
Fix the scaled lower vorticity and use $\theta=\rho t^3$, $z=\kappa t$ in
\Cref{th:free-sharp}. Then $\zeta=\kappa+O(t)$ uniformly by \eqref{eq:image} and
\eqref{eq:rootdiff}. At fixed $D,x$ the graph functions and simple tips are continuous in
these parameters by the implicit and contour constructions. Let $b_1$ be the difference of
the graph functions at zero and $b_2$ the difference of their squared tip heights, internal
minus carrier. Uniformly on compact sets,
\[
 (b_1,b_2)=\left(\frac{\kappa}{6\rho}-\frac12,                     \frac9{4\rho}-2\right)+O(t).
\]
Simultaneous matching follows by using the two ordinates $0,1$
in the proof of \Cref{th:eight-crossings}.
For each matching condition separately, the intermediate value theorem
on a segment crossing its limiting line gives a zero. Off the other line $T_{\rm i}\ne T_{\rm c}$ at the matching
point for large $D$. When $b_1=0$ the two analytic right-going
branches $X=Y\sqrt{\Phi_j(Y^2)}$ have equal linear terms and
different cubic coefficients $\Phi_j'(0)/(2\sqrt{\Phi_j(0)})$.
When $b_2=0$ the common upper tip $Y=h>0$ has local expansion
$Y=h+X^2/[2h^3\Phi'_j(h^2)]+O(X^4)$. The quadratic coefficients
differ. Reflection gives the same contact at the lower tip.
\end{proof}

An $O(t)$ parameter adjustment from the limiting transition lines
matches the exact tangents and tips as in \Cref{prop:eight-contact}.

\subsection{Optimal growth and the selection of endpoint ratios}
\begin{proposition}\label{th:free-growth}
Under the hypotheses of \Cref{th:profile}, put $\xi_D=\Delta/(tR_D)$.
Then $\mathcal W(D,r)\to\sqrt8$. Define
\[
 F(x)=\begin{cases}
 (8-64x/3)x/3,&0\le x\le3/16,\\
 1/4,&3/16\le x\le\infty .
 \end{cases}
\]
If $\xi_D\to\xi\in[0,\infty]$, then
\begin{equation}\label{eq:free-envelope}
 \mathcal G(D,r)^2\sim F(\xi_D).
\end{equation}
For each scaled lower vorticity in the stated interval, the two asymptotic optima are attained along the same sequence.

For $\xi_D$ bounded, let
$u=(r_2(D)-r_2(D;\theta))/\Delta$. Then $0<u<1$ and, uniformly,
\begin{equation}\label{eq:individual-exp}
 g_b^2\sim F\!\left(\frac{\xi_D(1-u)}{1+4u\xi_D}\right).
\end{equation}
In particular, if $\xi_D\to\xi<\infty$, then
$g_b/\mathcal G(D,r)\to1$ if and only if
\begin{equation}\label{eq:optimizer-set}
 \begin{cases}
 u\to0,&0\le\xi\le3/16,\\
 \displaystyle\limsup u\le(16\xi-3)/(28\xi),&3/16<\xi<\infty .
 \end{cases}
\end{equation}
Every limiting $u\in[0,1]$ occurs at the prescribed densities.
If $\xi_D\to\infty$, put $\sigma_D=\Delta/t^6$. For $\sigma\ge0$
let $U(\sigma)\in(0,1)$ be the unique solution of
\begin{equation}\label{eq:algebraic-fraction}
 36-63U-128\sigma U(1-U)=0.
\end{equation}
Then $g_b/\mathcal G(D,r)\to1$ if and only if
$\limsup u/U(\sigma_D)\le1$.
\end{proposition}

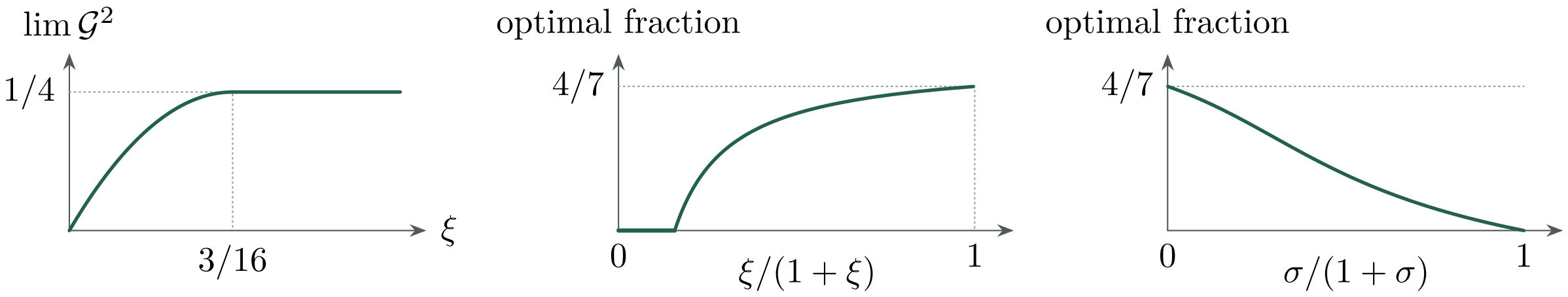
\begin{figure}[!htbp]\centering
\begin{tikzpicture}[diagram,font=\footnotesize]
\begin{scope}[x=8.8cm,y=5.6cm]
\draw[axis] (0,0)--(.41,0) node[right] {$\xi$};
\draw[axis] (0,0)--(0,.32) node[above] {$\lim\mathcal G^2$};
\draw[guide] (0,.25)--(.1875,.25)--(.1875,0);
\draw[primary,domain=0:.1875,samples=45] plot (\x,{(8-64*\x/3)*\x/3});
\draw[primary] (.1875,.25)--(.38,.25);
\node[left] at (0,.25) {$1/4$};\node[below] at (.1875,0) {$3/16$};
\end{scope}
\begin{scope}[shift={(5.55cm,0)},x=3.6cm,y=2.55cm]
\draw[axis] (0,0)--(1.11,0);
\draw[axis] (0,0)--(0,.7) node[above] {optimal fraction};
\draw[guide] (0,{4/7})--(1,{4/7})--(1,0);
\draw[primary,line width=1.2pt] (0,0)--({3/19},0);
\draw[primary,domain=0:0.57142857,samples=55] plot ({3/(19-28*\x)},\x);
\node[left] at (0,{4/7}) {$4/7$};
\node[below] at (0,0) {$0$};\node[below] at (1,0) {$1$};
\node[below] at (.53,-.045) {$\xi/(1+\xi)$};
\end{scope}
\begin{scope}[shift={(11.1cm,0)},x=3.6cm,y=2.55cm]
\draw[axis] (0,0)--(1.11,0);
\draw[axis] (0,0)--(0,.7) node[above] {optimal fraction};
\draw[guide] (0,{4/7})--(1,{4/7});
\draw[primary,domain=0:0.57142857,samples=55]
 plot ({(36-63*\x)/(36-63*\x+128*\x*(1-\x))},\x);
\node[left] at (0,{4/7}) {$4/7$};
\node[below] at (0,0) {$0$};\node[below] at (1,0) {$1$};
\node[below] at (.53,-.045) {$\sigma/(1+\sigma)$};
\end{scope}
\end{tikzpicture}
\caption{The left panel shows optimal squared growth \eqref{eq:free-envelope}. The middle
and right panels give the upper endpoints of optimal $u$ on the exponential and algebraic
density scales. They meet at $4/7$ for $tR_D\ll\Delta\ll t^6$.}
\label{fig:envelope}\end{figure}

\FloatBarrier
The fraction $u$ measures the loss in the density interval at a fixed endpoint ratio. For
$\xi\le3/16$, optimality requires $u\to0$. Above the threshold the interval of optimal
limiting fractions widens, with upper endpoint $4/7$ for $tR_D\ll\Delta\ll t^6$. Across the
$t^6$ scale that endpoint decreases towards zero (\Cref{fig:envelope}).
\begin{proof}
Put $u=(m_g-m_*)/(2\Delta)$, so $\delta=\Delta(1-u)$. At the positive root of
\eqref{eq:geo-boundary}, the derivative in $m_g$ is positive and the derivative in $\theta$
is $m_g^2-2+2\theta(m_g-1)<0$. Thus as $\theta$ increases from zero to $\theta_{\max}$,
$m_g$ increases continuously from $m_*$ to $m$. Every $u\in(0,1)$ is attained at the
prescribed density.

Uniformly on this interval $m_g,m_*\sim t$ and $\theta=o(1)$, so
\eqref{eq:rootdiff} yields $m_g-m_*=t\theta[1+o(1)]$. The relation
is relative even when $u\to0$. Substitution in \Cref{th:profile}
gives, for $x_D=\xi_D(1-u)/(1+4u\xi_D)$,
\[
 bV=\frac{\delta}{3t(2\theta+R_D)}
     =\frac{x_D}{3}[1+o(1)] .
\]
The relative error is uniform, since replacing $2\theta/R_D$ by
$4u\xi_D[1+o(1)]$ in $1+2\theta/R_D$ has that same accuracy.

If $\xi_D$ is bounded then $\theta=O(R_D)$, whence
$V\to\infty$ uniformly. For $0\le v\le8$, the internal model
rate $bv(V-v)$ therefore lies between $(1-e_D)vx_D/3$ and
$(1+e_D)vx_D/3$ for some $e_D\to0$ independent of the branch.
The same bounds persist on taking the minimum with $f(v)=v(8-v)/64$
and maximizing, with the common multiplicative factors placed
outside the minimum. For $x\ge0$ the maximum of
$\min(f(v),vx/3)$ on $[0,8]$ is $F(x)$. Indeed $f$ peaks at $4$,
where the line reaches $f(4)$ for $x\ge3/16$. For $0<x<3/16$
the line meets the decreasing part of $f$ at $v=8-64x/3$.
This proves the relative branch formula \eqref{eq:individual-exp}.

The function $F$ is increasing up to $3/16$ and constant thereafter.
For any $\xi_D$ the surface rate bounds $g_b^2$ by $(1+o(1))/4$,
and $w^2\le8[1+o(1)]$ by \Cref{th:profile}. Choose
$0<\theta=o(\min(R_D,\Delta/t))$. This ratio is admissible because
$\theta_{\max}\sim2\Delta/t$ by \eqref{eq:rootdiff} at $m_g=m$.
On the corresponding branch $u=o(1)$, $V\to\infty$ and
$bV\sim\xi_D/3$. For bounded $\xi_D$ this attains the upper bound
$F(\xi_D)[1+o(1)]$ since $x_D\sim\xi_D$ and $F(x)\sim8x/3$
at zero. For $\xi_D\to\infty$ the internal rate at $v=4$ diverges,
so the surface maximum is attained asymptotically. The same choice
gives $w^2\to8$ in both regimes.

Finally, if $\xi_D\to0$, \eqref{eq:individual-exp} gives
$g_b^2/\mathcal G^2=(1-u)[1+o(1)]$ uniformly.
For $0<\xi<\infty$, take any subsequence on which $u\to u_0$.
Optimality on that subsequence is equivalent to
$F(\xi(1-u_0)/(1+4u_0\xi))=F(\xi)$.
When $\xi\le3/16$ the only solution is $u_0=0$.
When $\xi>3/16$ this is equivalent to
$16\xi(1-u_0)\ge3(1+4u_0\xi)$, which gives
\eqref{eq:optimizer-set} by compactness of $[0,1]$.

For $\xi_D\to\infty$ optimality means that the model peak tends to
$1/4$. Consider first any subsequence with $\sigma_D\to\sigma<\infty$
and $u\to u_0$. Then $b\to2\sigma(1-u_0)/27$. If $u_0>0$, the
formula for $bV$ above gives $bV\to(1-u_0)/(12u_0)$; for $u_0=0$
it gives $bV\to\infty$. In the latter case $v=4$ realizes the surface
peak. In the former case a necessary condition is
$\lim b(V-4)\ge1/16$: at a maximizing argument $v_D$ convergence to
the surface peak forces $v_D\to4$ by
$f(v)=1/4-(v-4)^2/64$. Then $b(V-v_D)\ge1/16-o(1)$ and $b$ is
bounded. The condition is also sufficient by evaluation at $4$,
which belongs to the common interval eventually.
Writing it out gives $36-63u_0-128\sigma u_0(1-u_0)\ge0$.
This polynomial is convex, positive at zero and negative at one,
and thus has one root in $(0,1)$, with the inequality precisely on
$[0,U(\sigma)]$. The root depends continuously on $\sigma$, decreases
strictly from $4/7$, and tends to zero: the polynomial strictly
decreases with $\sigma$ at each interior argument and eventually
becomes negative there. Its equation then yields
$U(\sigma)\sim9/(32\sigma)$ as $\sigma\to\infty$.

On any subsequence with $\sigma_D\to\infty$, optimality again forces
$v_D\to4$, hence $V\ge4-o(1)$ and $\limsup\theta/t^5\le9/16$.
Conversely this last bound gives $u=o(1)$ since
$\theta/t^5=2\sigma_Du[1+o(1)]$. Thus $b\to\infty$ and
$V\ge4-o(1)$. Each fixed $0<v<4$ eventually lies in the common band
and has divergent internal rate, giving a limiting lower bound
$f(v)$. Let $v\uparrow4$. Since $u/U(\sigma_D)\sim
(16/9)\theta/t^5$, this is precisely the asserted condition.
The finite and infinite subsequence criteria combine by compactness
of $[0,\infty]$ and $[0,1]$.
\end{proof}

\subsection{The algebraic density scale}
On the algebraic scale $t^6$, peak growth depends on the density distance to the boundary at
the chosen endpoint ratio.

\begin{corollary}\label{cor:free-width}
Suppose $\theta/t^5\to\rho>0$ and $\Delta/t^6\to\sigma$ with
$\rho/2<\sigma<\infty$. All such pairs of parameters are realized.
The limiting squared width is $\min(8,9/(4\rho))$. The limiting squared growth attains the surface maximum $1/4$ if and only if
\begin{equation}\label{eq:critical-surface}
 0<\rho<9/16,\qquad
 \sigma\ge\frac{\rho}{2}+\frac{27\rho}{8(9-16\rho)} .
\end{equation}
If instead $t^6\ll\Delta\ll t$ and $\theta/t^5\to\rho\in[0,\infty)$,
write $V_*=9/(4\rho)$ with $V_*=\infty$ at $\rho=0$, and
$v_p=\min(4,V_*)$. Then $w^2\to\min(8,V_*)$ and
$g_b^2\to v_p(8-v_p)/64$.
\end{corollary}
Here $a\ll b$ means $a/b\to0$. In the latter regime, full width persists up to $\rho=9/32$
and the full peak up to $\rho=9/16$. At finite $\sigma$, the full peak also requires the
density condition in \eqref{eq:critical-surface}, even when full width persists.

\begin{corollary}\label{cor:joint-scales}
Fix a compact subinterval of $(0,\infty)$. If $\xi_D$ belongs to this
interval, there is $C<\infty$ such that for all $0<x=s^2\le e^{-CD}$
one can realize, at the prescribed density and lower vorticity,
\[
 \mu_{\rm both}(s)^2/x=8+o(1),\qquad G(s)^2/x^2=F(\xi_D)+o(1).
\]
If $\sigma_D=\Delta/t^6$ belongs to the interval, the same conclusions
hold with $F(\xi_D)=1/4$ for large $D$ and $0<x\le D^{-C}$.
Both errors are uniform in $x$ and the scaled density. In either
case these are also the asymptotics of the separate suprema over
all branches satisfying \eqref{eq:joint-size} with $x\mathcal P^N\le1$.
\end{corollary}

\begin{proof}
For the first scale in \Cref{cor:free-width}, take finite $\sigma>\rho/2$. At
$\theta\sim\rho t^5$, \eqref{eq:rootdiff} gives $(m_g-m_*)/t^6\to\rho$, so
$\delta/t^6\to\sigma-\rho/2>0$. The model coefficients tend to $b_*=2(\sigma-\rho/2)/27$ and
$V_*=9/(4\rho)$.
After rescaling the common interval to $[0,1]$ its two polynomials
converge uniformly, giving limiting squared width $\min(8,V_*)$
and the maximum in \eqref{eq:profile} with $b_*,V_*$. The surface
quadratic attains $1/4$ only at $v=4$. Thus its peak survives
exactly when $4b_*(V_*-4)\ge1/4$. Substitution gives \eqref{eq:critical-surface}, including the equality case.

If $t^6\ll\Delta\ll t$, then $\delta\sim\Delta$, $b\to\infty$,
and $V\to V_*$ in the extended positive reals.
On every fixed $0<v<\min(8,V_*)$ the internal rate tends to infinity.
The surface maximum on the closed limiting interval bounds the
limsup, and interior points tending to its maximizing argument
give the same liminf. Its maximizer is $\min(4,V_*)$.
\end{proof}

At fixed $\theta>0$, put $\delta=r_2(D;\theta)-r$ and $C_0=(1+\theta)/(6\theta)$. For
$0<\delta=o(t)$, the same family has $z\sim\delta/t$, $-\chi\sim C_0z$ and
$t^5\eta\sim2z/27$. The internal edge $-\chi/\eta\sim(27C_0/2)t^5$ lies strictly inside the
carrier band. There the carrier factor tends uniformly to $1/8$ and the internal factor is
$O(z)$. By \eqref{eq:both-opt}, $\lim_{s\to0}\mu_{\rm both}/|s|\sim t^{5/2}\sqrt{27C_0/2}$
and $\lim_{s\to0}G/s^2\sim(C_0/2)\sqrt{27/2}\,t^2\sqrt\delta$.

\begin{proof}
On a compact positive $\xi_D$ interval take $\theta=R_D/D$. Then $\theta/\theta_{\max}\to0$
uniformly since $\theta_{\max}\sim2\Delta/t$, and $\delta\sim\Delta$ by \eqref{eq:rootdiff}.
By \eqref{eq:joint-size}, $\mathcal P\le C_1e^{2D}$, so for $C>2N+1$ the estimates in
\eqref{eq:joint-observables} hold throughout the exponential window. Since $u=o(1)$ and
$V\to\infty$, \eqref{eq:individual-exp} and \eqref{eq:profile} give the claimed limits. On a
compact positive
$\sigma_D$ interval take $\theta=t^6$. Here $\delta\sim\Delta$,
$\mathcal P=O(D^3)$, $b$ remains bounded away from zero and infinity,
and $V\to\infty$. Thus $v=4$ attains the limiting surface peak
and $W=8$ eventually. The joint bounds hold for $C>3N+1$.
In both cases the branch exists for each prescribed lower vorticity
by \Cref{th:profile}. For the upper bounds on the suprema use
\eqref{eq:joint-observables} on each admitted branch and
\Cref{th:free-growth}. Uniformity on the stated compact intervals
follows by applying the sequential results along convergent
subsequences of the scaled density.
\end{proof}

\subsection{The neutral side of the collision at fixed density}

For a coexisting reference of \Cref{th:profile}, decrease the lower depth from $h_*$ to
$h_*-H$ in carrier units. Hold $D,r,\gamma_-$ and the carrier wave number fixed, together
with either the upper speed ratio or the upper vorticity. Continue the surface speed by the
laminar carrier equation. The parameters $\theta,\delta,E,\mathcal P$ refer to $H=0$. On
each new Stokes branch, both fluxes and vorticities are fixed. Set $G(s,H)=0$ when the
low-frequency pairs have no common band.

\begin{proposition}\label{th:depth-tolerance}
Under the assumptions of \Cref{th:profile}, after increasing the
uniform exponent $N$ if necessary, let $0<x=s^2\le\mathcal P^{-N}$.
For each reference there is an analytic threshold $H_{\rm on}(x)$,
with $H_{\rm on}(0)=0$, such that on the locally neutral side
$H\ge0$ near the collision there are two growing modes at a common
small exponent exactly for $H<H_{\rm on}(x)$. Its width is
\begin{equation}\label{eq:depth-tolerance}
 H_{\rm on}(x)=
 \frac{4x\delta^2}{3t(2\theta+R_D)}[1+O(E)] .
\end{equation}
For $0\le H<H_{\rm on}$ set $q=1-H/H_{\rm on}(x)$. The width and
growth formulas in \eqref{eq:profile} hold for
$\mu_{\rm both}(s,H)^2/x$ and $G(s,H)^2/x^2$ with $V$ replaced
by $qV$ and $W$ by $\min(8,qV)$. The errors are relative and
uniform for every $0<q\le1$.

In particular let $\xi_D=\Delta/(tR_D)$ range over a compact
subinterval of $(0,\infty)$ and prescribe $H=\beta x tR_D$ with
$\beta\ge0$ in a fixed bounded interval. For some $C<\infty$ and
all $0<x\le e^{-CD}$, the supremum over the collision references
at these $D,r$ satisfying $x\mathcal P^N\le1$ obeys
\begin{equation}\label{eq:shifted-envelope}
 \begin{aligned}
 \sup\frac{H_{\rm on}(x)}{xtR_D}&=\frac{4\xi_D^2}{3}[1+O(t)],\\
 \sup\frac{G(s,H)^2}{x^2}&=
 F\!\left(\left[\xi_D-\frac{3\beta}{4\xi_D}\right]_+\right)+O(t).
 \end{aligned}
\end{equation}
Here $[a]_+=\max(a,0)$, $F$ is from \Cref{th:free-growth}, and
the error is uniform in $x,\xi_D,\beta$. The same assertions hold
for each prescribed scaled lower vorticity in the specified interval
and for either continuation above.
\end{proposition}

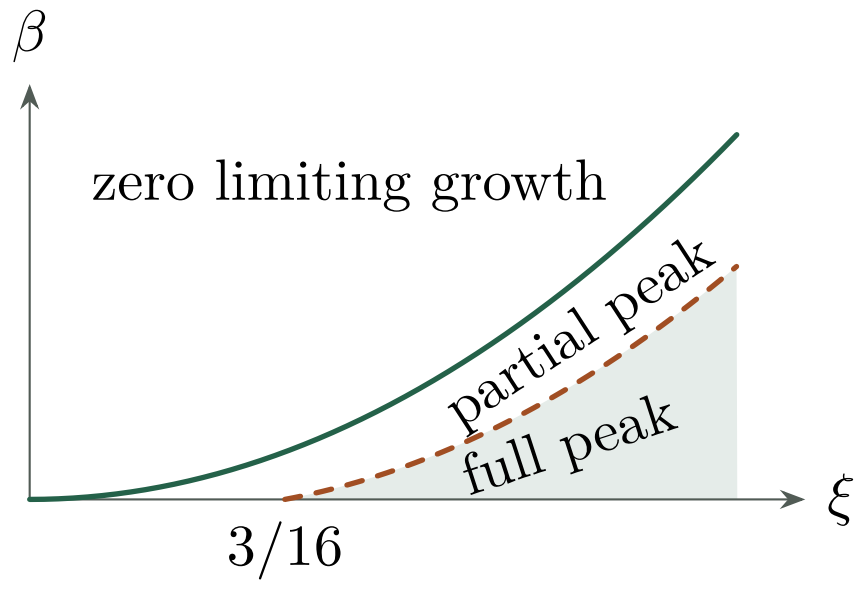
\begin{figure}[!htbp]\centering
\begin{tikzpicture}[diagram,x=9cm,y=6.7cm,font=\small]
\fill[curvegreen!12] (0.1875,0) --
 plot[domain=.1875:.52,samples=50] (\x,{4*\x*(\x-.1875)/3}) -- (.52,0)--cycle;
\draw[axis] (0,0)--(.57,0) node[right] {$\xi$};
\draw[axis] (0,0)--(0,.41) node[above] {$\beta$};
\draw[primary,domain=0:.52,samples=50] plot (\x,{4*\x*\x/3});
\draw[secondary,domain=.1875:.52,samples=50] plot (\x,{4*\x*(\x-.1875)/3});
\node[below] at (.1875,0) {$3/16$};
\node at (.235,.31) {zero limiting growth};
\node[rotate=33] at (.405,.164) {partial peak};
\node[rotate=18] at (.397,.051) {full peak};
\end{tikzpicture}
\caption{On the exponential scale, the solid curve $\beta=4\xi^2/3$ bounds positive growth.
The dashed curve $\beta=4\xi(\xi-3/16)/3$, $\xi\ge3/16$, bounds attainment of the full
peak.}
\label{fig:two-depths}
\end{figure}
\FloatBarrier
For $\xi_D\to\xi>0$, the boundaries for positive limiting growth and full surface peak are
$\beta<4\xi^2/3$ and $\xi-3\beta/(4\xi)\ge3/16$, respectively (\Cref{fig:two-depths}).

To resolve the last growing band beyond the additive accuracy of
\eqref{eq:shifted-envelope}, define $H_{\max}=\sup H_{\rm on}(x)$ at fixed $D,r,x$, over its
branches and with the same continuation. A branch without common growth has zero width.

\begin{proof}
Put $a=a_s$, $h=h_*-H$ and use the flat surface Schur entry $S=a^2\coth
D-\gamma_+a-1-K^2/I_1$ of \Cref{th:free-sharp}. At fixed ratio, $a_+=\theta a$ and
$\gamma_+=(a-a_+)/D$. At fixed upper vorticity, $a_+=a-\gamma_+D$. In both cases
$a_-^2=a_+^2+2(1-r)D$.
At the reference the partial derivative $S_a=2+O(t)$ in either
parametrization. Indeed, the surface terms give $2a\coth D+O(1/D)$,
$K=a a_+\csch D$ and its $a$ derivative are exponentially small,
and $|\partial_a I_1|\le C I_1$ by \eqref{eq:P}. At fixed $a$,
\[
 \partial_h I_1=-r^{-1}a_-^2\csch^2 h,\qquad
 I_1\asymp t^{-2}\coth h,\qquad |\partial_h I_1^{-1}|\le Ct^2 .
\]
Thus $a(h)$ exists analytically with $|a'(h_*)|\le Ct^2 K^2$.
The unequal fluxes on distinct references are their flat fluxes;
the branch from each reference uses those two fluxes. For the
quantity $P=2+D+\theta^{-1}+z^{-1}$ in \Cref{lem:joint-control},
the admissible radius in $H$ is at least an inverse power of $P$.
Indeed $h_*\asymp tz^3$, the flat speeds and their reciprocals
are power bounded and $S_a$ is bounded below. The analytic inverse
estimate of that lemma applies to the scalar carrier equation, using
$h I_1$ to remove the pole of $\coth h$.

Let $d_o(h)=\max_c T(c)$ for the endpoints associated to $a(h)$;
$T$ is the fixed-shear function in \eqref{eq:saturate-max}.
Thus $d_o(h_*)=h_*/D$. At the maximizing point $c_m(h)$ one has
$T''<0$. The analytic coordinate
\[
  w=(c-c_m)\sqrt{\frac{2[T(c)-T(c_m)]}{T''(c_m)(c-c_m)^2}}
\]
has derivative one at $c_m$ and reduces the flat equation to
$w^2=2(h/D-d_o)/T''(c_m)$. Its inverse is $c=c_m+w+O(w^2)$.
Subtracting the inverse at opposite roots shows that the squared
half-difference in $c$ is $w^2+O(w^4)$. In physical speed it is
$D$ times this value. On differentiating with respect to $H=h_*-h$,
\begin{equation}\label{eq:k-depth}
 k:=\partial_H D_{\rm i}(0,0,0)
 =-\frac{2[1-Dd_o'(h_*)]}{T''(c_D)}
 =\frac{1+O(t)}{4tz}=\frac{1+O(t)}{4\delta}.
\end{equation}
For the last equality use \eqref{eq:image}. To bound the endpoint
correction, $d_o=\epsilon^3 J$ with $\epsilon=b-c_+=tz$ and
bounded $J$ and first derivatives in
$A,B,r,\epsilon,\Gamma$, by \eqref{eq:saturate-max}.
At fixed $D,r,\Gamma$ the $a$ derivatives of $A,B,b,c_+$ are
$O(t)$ under both continuations. Consequently
$|d_o'(h_*)|\le C\epsilon^2 t|a'(h_*)|$.
This proves \eqref{eq:k-depth} with a positive sign on the
side of decreasing $h$. The other two mean roots are simple and
the carrier has real flat speeds. Since $\partial_yD_{\rm i}>0$,
the perturbed flat references on this side remain locally neutral.

Use $x=s^2$, $y=\mu^2$ and include $H$ as a third argument of the
two discriminants. The inverse-power radii and derivative bounds
of \Cref{lem:joint-control} hold also with this third variable.
In detail, the new strip in the flattening has relative height
change $H/h_*$, with $1/h_*$ power bounded. The analytically
continued fluxes, vorticities and $a(h)$ have the same power bounds
by the first step. One may keep the retained carrier vectors and
the contours fixed at $H=0$: the complement inverse persists by
its Neumann series and the contour lower bounds persist on a smaller
three-variable polydisk by Cauchy's estimate. The translation kernel
and reflection for each continued wave still permit division by
$\mu^2$. This gives the two factors, as well as the two remaining
simple real speeds, on the smaller disks. In particular first
derivatives are Lipschitz there with constant $CP^M$ for some $M$.

Write $a_i=-\chi$, $a_c=pq_{\rm sp}/2$, $B_i=\eta$, $B_c=p^2$,
all at $H=0$. At the origin $\partial_xD_j=-a_j$ and
$\partial_yD_j=B_j$; also $D_c(0,0,H)=0$ identically, since at
each new carrier the two flat carrier speeds agree at zero exponent.
The positive quantities $a_j,B_j,k$ and their reciprocals are
power bounded by \eqref{eq:free-jets} and \eqref{eq:k-depth}.
On a smaller inverse-power ball all these first derivatives
(including $\partial_HD_i$) therefore keep their reference values
within relative error $O(D^{-1})$. The signs at $x=y=0$ in the
preceding step hold throughout this neighborhood.

Apply the implicit function theorem to $D_i(x,0,H)=0$ in $H$.
It gives an analytic $H_{\rm on}$, and the contraction estimate
of \Cref{lem:joint-control} gives an inverse-power $x$ radius.
Integrating first in $x$ at $H=0$ and then in $H$ gives
\[
 H_{\rm on}(x)=x\frac{a_i}{k}[1+O(D^{-1})].
\]
Using $\theta+z=O(\Delta/t)$ and \eqref{eq:free-jets} yields
\eqref{eq:depth-tolerance}. Enlarge $N$ to keep $x$, $10x$ and
$2xa_i/k$ in the derivative neighborhood; $P\asymp\mathcal P$
by \eqref{eq:image}. Both discriminants increase in $y$.
The carrier has negative intercept for $x>0$ and its first zero
lies below $10x$. The internal intercept has the sign of
$H-H_{\rm on}(x)$. Together with the two simple roots this proves
the exact local coexistence criterion. At equality the zero internal
intercept and its positive slope preclude a common growing interval.

For $H<H_{\rm on}$ integrate $\partial_H D_i$ from the exact
onset, then integrate $\partial_yD_i$ from zero. Uniformly on
$0\le y\le10x$, the intercept is $-qxa_i[1+O(D^{-1})]$
and the slope is $B_i[1+O(D^{-1})]$. The carrier has intercept
$-xa_c[1+O(D^{-1})]$ and slope $B_c[1+O(D^{-1})]$ by the
identical flat zero. This use of the exact onset keeps the error
relative even for arbitrarily small $q$. More explicitly, if $e$
bounds these relative errors then the negative discriminant divided
by $x$ lies between $(1-e)A_j-(1+e)B_j v$ and
$(1+e)A_j-(1-e)B_j v$, with $v=y/x$,
$A_i=q a_i$ and $A_c=a_c$. Rescaling $v$ by
$(1-e)/(1+e)$ for the lower bound and its reciprocal for the
upper bound gives relative errors $O(e)$ for both the first edge
and the maximum of the lesser squared rate. Applying the coefficient
comparison in \Cref{th:profile} gives the claimed model with $qV$.

On the specified compact intervals $E=O(t)$, $R_D=o(t^m)$ for
every fixed $m>0$, and $0<\delta\le\Delta$. Thus
\eqref{eq:depth-tolerance} gives
$H_{\rm on}/(xtR_D)\le(4/3)\xi_D^2[1+O(t)]$.
To bound the growth rate, consider
$A(H)=-D_i(x,0,H)/x$, which may be negative. The same derivative
bounds as above, for $H=\beta xtR_D$, give
\[
 A(H)= a_i[1+O(D^{-1})]-k\beta tR_D[1+O(D^{-1})].
\]
Uniformly over all candidates,
$a_i\le(1+O(t))\xi_D/3$ and
$k\ge(1-O(t))/(4\Delta)$ by \eqref{eq:free-jets} and
\eqref{eq:k-depth}. It follows, also when $k$ is very large, that $A(H)\le A_*+O(t)$, $A_*=\xi_D/3-\beta/(4\xi_D)$. The internal slope in $y$ is positive. On $0\le v\le10$ the
internal signed squared rate is therefore at most $vA_*+O(t)$
in units of $x^2$. The corresponding carrier quantity is
$f(v)+O(t)$, $f(v)=v(8-v)/64$. Taking the positive part of the
lesser of the signed values gives the squared common growth, with
zero assigned outside the band; the common edge lies below $10x$
in $y$. The maximum of $[\min(f(v),vA_*)]_+$ here is
$F(3[A_*]_+)$ by the elementary maximization in \Cref{th:free-growth}.

For the reverse bound take $\theta=R_D/D$ and any allowed lower
vorticity. Equation \eqref{eq:rootdiff} gives
$\delta/\Delta=1+O(D^{-1})$ and $2\theta+R_D=R_D[1+O(D^{-1})]$.
This branch realizes the upper bound for $H_{\rm on}$ to relative
error $O(t)$. Moreover $A(H)=A_*+O(t)$ and
$B_i=O(R_D/t^5)=o(t)$ by \eqref{eq:free-jets}. Its internal
signed rate is $vA_*+O(t)$ on the full bounded $v$ interval.
Minimum, positive part and maximum each preserve a uniform additive
error. This gives the matching growth bound, including the zero
and full-peak boundaries. Here $\mathcal P\le C_1e^{2D}$ as in
\Cref{cor:joint-scales}; taking $C>2N+1$ makes the realizing
branch admissible for every stated $x$. This proves
\eqref{eq:shifted-envelope}.
\end{proof}

\begin{corollary}\label{cor:last-band}
In the exponential density range and amplitude window of
\Cref{th:depth-tolerance}, let $H=(1-Q)H_{\max}$ with
$0<Q\to0$. Define
\[
 B_0=\frac{2\xi_D R_D}{27t^5},\qquad
 L=\frac{9t^5 Q}{2R_D},\qquad v_p=\min(8,L/2).
\]
Uniformly along such sequences, even for $L\to0$ or $L\to\infty$,
\begin{equation}\label{eq:last-band}
 \sup\frac{\mu_{\rm both}(s,H)^2}{x}\sim\min(8,L),
 \qquad
 \sup\frac{G(s,H)^2}{x^2}\sim B_0 v_p(L-v_p).
\end{equation}
The two relative asymptotics can be realized along the same sequence
of branches. Any choice of branch and exponent attaining a fraction
$1-o(1)$ of the optimal growth satisfies $\mu^2/(xv_p)\to1$.
The scale $L\asymp1$ corresponds to a physical
depth gap $H_{\max}-H\asymp xD^4\csch^4 D$.
\end{corollary}
The full squared width returns at $L=8$. The internal maximum occurs
at $v=L/2$ for $L\le16$ and is approached at $v=8$ for $L>16$.
As $L\to0$, $\sup G(s,H)/x\sim\sqrt{B_0}L/2$.

\begin{proof}
Positive common growth requires $H<H_{\rm on}\le H_{\max}$, so $H_{\rm on}/H_{\max}\to1$.
With $u=1-\delta/\Delta$, divide \eqref{eq:depth-tolerance} by the first line of
\eqref{eq:shifted-envelope} in the same depth units to obtain, uniformly,
\[
 \frac{H_{\rm on}}{H_{\max}}
 =\frac{(1-u)^2}{1+2\theta/R_D}[1+O(t)] .
\]
Both factors on the right before the error are at most one. Thus
$u=o(1)$ and $\theta/R_D=o(1)$ uniformly among the survivors.
It follows that $b/B_0\to1$ and $V/V_0\to1$, where
$V_0=9t^5/(2R_D)$. Their remaining fractions
$q=1-H/H_{\rm on}$ satisfy $0<q\le Q$. Conversely, by the
definition of the supremum there is a reference within
$Q^2H_{\max}$ of $H_{\max}$; it survives and $q/Q\to1$.
This uses the exact threshold at each $x$, including when the
distance being resolved is smaller than the error in its expansion.

Apply the relative comparison of \Cref{th:depth-tolerance}.
The upper bounds use $qV\le L[1+o(1)]$ and $b=B_0[1+o(1)]$.
On the selected reference $qV=L[1+o(1)]$. Relative changes of
these two positive coefficients give relative changes $1+o(1)$
in the model width and peak for all $L>0$: the two-sided dilation
argument in \Cref{th:profile} applies to both parabolas, without
a lower bound on either root or curvature. It therefore suffices
to maximize $\min\{f(v),B_0v(L-v)\}$ on $[0,\min(8,L)]$.
The internal parabola alone gives the upper bound $B_0v_p(L-v_p)$.
Set $v=(1-\sqrt Q)v_p$. Then
\[
 f(v)/v=(8-v)/64\ge\sqrt Q/8,\qquad
 B_0(L-v)\le B_0L=\xi_D Q/3 .
\]
For large $D$ the internal rate is the lesser one there, and it
attains at least $(1-\sqrt Q)B_0v_p(L-v_p)$. This proves both
relative equivalents.

For a near-maximizing choice write $v=\mu^2/x$. The same upper
dilations give $w=v/(1+e_D)\in[0,\min(8,L)]$, $e_D=o(1)$,
with the squared common rate at most
$(1+o(1))B_0w(L-w)$ in units of $x^2$. Hence
$w(L-w)/[v_p(L-v_p)]\to1$. For $w\le v_p$ the relative deficit
equals $(1-w/v_p)(1-w/(L-v_p))\ge(1-w/v_p)^2$.
For $w>v_p$ one necessarily has $v_p=L/2$, and the deficit equals
$(1-w/v_p)^2$. Thus $v/v_p\to1$ as asserted. Finally $H_{\max}\asymp xtR_D$ and
$L\asymp1$ means $Q\asymp R_D/t^5$. Their product is of order
$xR_D^2/t^4=xD^4\csch^4 D$.
\end{proof}

Fix a sufficiently small nonzero amplitude at a finite-depth reference of
\Cref{th:depth-tolerance}. Approach the exact onset $H_{\rm on}(x)$ and set $\delta_h=H_{\rm
on}(x)-H$. At $(x,0,H_{\rm on})$ write $k_x=\partial_HD_{\rm i}>0$, $b_x=\partial_yD_{\rm
i}>0$ and $m_x=M_{\rm i}<0$. The positive tip height $h_{\rm i}$ and maximum real part
$l_{\rm i}$ in the original spectral plane satisfy
\begin{equation}\label{eq:eight-collapse}
 h_{\rm i}\sim |m_x|\sqrt{k_x/b_x}\,\sqrt{\delta_h},\qquad
 l_{\rm i}\sim \frac{k_x}{2\sqrt{b_x}}\,\delta_h .
\end{equation}
The zero-exponent intercept is $-k_x\delta_h+O(\delta_h^2)$. The implicit function theorem
gives the unique positive squared edge $(k_x/b_x)\delta_h+O(\delta_h^2)$. At $y=\delta_hv$,
the squared growth divided by $\delta_h^2$ tends uniformly to $v(k_x-b_xv)$ on the rescaled
interval. Its maximum and the tip formula \eqref{eq:eight-height} yield
\eqref{eq:eight-collapse}. On the shrinking internal lobes,
$|\Re\Lambda/\Im\Lambda|=O(\sqrt{\delta_h})$. At equal heights the carrier ratio stays
bounded below since $D_{\rm c}(x,0,H_{\rm on})<0$ and its center is nonzero. Thus the lobes
are nested near onset. At and just beyond $H_{\rm on}$, the carrier figure eight persists
and the internal pair is locally imaginary.

\FloatBarrier
\subsection{Interfacial slip and short-wave stabilization}
First allow unequal Bernoulli offsets under pure gravity. If $a_-=a_+=a_I$, then $U=L=0$ at
$v=-a_I$ and $P_0=gG>0$ by \eqref{eq:zero-spring}. At the two roots of $U=g$ on either side,
$P_0=-g^2$. The quartic is positive at both infinities, so these signs give four simple real
speeds. By \Cref{lem:count}, a small wave from a simple isolated carrier then has at most
one growing mode near zero. In the equal-offset family the slip gives unbounded flat
short-wave growth (\Cref{unit:2}). Interfacial tension suppresses that growth while allowing
two growing modes on the periodic wave.

In carrier units $g=k_0=1$, let $\tau$ be interfacial tension divided by the upper density.
Keep zero free-surface tension and impose $P_--P_+=-\rho_+\tau I_{qq}(1+I_q^2)^{-3/2}$. With
$e_2=(0,1)^t$, the flat matrix and determinant become
\[
 M_\tau(k,v)=M(k,v)-\tau k^2e_2e_2^t,\qquad
 P_\tau(k,v)=\det M_\tau(k,v).
\]
\begin{proposition}
\label{th:capillary-persistence}
Fix a finite exterior gravity reference with $p q_{\rm sp}>0$ and
$\chi<0$, for instance one supplied by \Cref{th:free-sharp}.
For all sufficiently small $\tau>0$ outside a countable, locally
finite exceptional set in the positive interval, there is a nearby
exterior reference with the same $D,r,\theta,\Gamma$.
Its small fixed-flux periodic Euler waves have two growing modes
at every $0<|\mu|<b(s,\tau)$, with
\[
 \lim_{s\to0}\frac{b(s,\tau)^2}{s^2}
 =\min\left\{\frac{q_{\rm sp}(\tau)}{2p(\tau)},
             -\frac{\chi(\tau)}{\eta(\tau)}\right\}>0 .
\]
Here $b$ is the first common cutoff, and the four coefficients
converge to their gravity values as $\tau\downarrow0$ through
admissible tensions. At each such fixed tension all four flat
frequencies are real and simple for all sufficiently large real
wave numbers. A bounded interval of unstable flat wave numbers
can persist. The small-amplitude neighborhood may depend on $\tau$.
\end{proposition}
\begin{proof}
At fixed endpoints the mean polynomial is independent of tension. Follow its double-root
locus $u=u(A,\Gamma)$ from \eqref{eq:cut-max}. The carrier eigenvalue has positive $A$
derivative along this locus by the kinetic-form argument in \Cref{th:shear-cut}. The added
carrier term is proportional to $-\tau$ in fixed upper-depth units, so the implicit function
theorem gives analytic $A(\tau),u(\tau)$ near zero.
The complementary mean eigenvalue, the negative coefficient $m_2$,
and the group-speed gap persist. In carrier units the flat
$k^2$ coefficient becomes $m_y-\tau (e_2^tH)^2$ at the new
endpoints, with $H$ the unit mean kernel vector. It remains positive.

For each integer $n\ge2$, $P_\tau(n,0)$ along this family is
analytic, with positive value at zero by \Cref{res:1}. Its zeros
are isolated. On a compact positive tension interval the large
$n$ diagonals are $a_s^2 n+O(1)$ and $-\tau n^2+O(n)$, and the
coupling is exponentially small. These bounds are uniform by the
positive lower bounds for both depths on that interval. Only
finitely many $n$ can resonate there. Excluding their zeros on
all compact subintervals gives the exceptional set in the statement.

Fix a remaining tension. The steady graph construction in
\Cref{unit:3} uses the additional analytic curvature in the second
row. More explicitly, for an integer $m\ge4$ and $0<\nu<1$ take
even graphs in $C^{m+1,\nu}\times C^{m+2,\nu}$ and residuals in
$(C^{m,\nu})^2$. The strip solves have the same analytic bounds
using the lower of the two boundary regularities. Curvature maps
the smoother interface analytically into $C^{m,\nu}$. On high
harmonics the complementary inverse has diagonal principal symbols
$(a_s^2|n|)^{-1}$ and $-(\tau n^2)^{-1}$ with exponentially small
off-diagonals. Expanding the reciprocals of the affine and quadratic
diagonals in $1/|n|$ gives the required one and two derivatives,
as in \Cref{unit:3}; after these derivatives the remainders are
$O(1/|n|)$ and have integrable convolution kernels by Parseval.
The mean is unchanged. On the remaining finite harmonics use
nonresonance, projecting out the carrier. The fixed-flux derivative
at that harmonic is nonzero by continuity from
\Cref{prop:automatic-carrier}, since it involves only the flat
flux relations and the first harmonic. The two implicit equations
of \Cref{unit:3} now give the analytic branch parametrized by $s$.

For the spectral equation add the interface entry
$\tau D_\mu[(1+I_q^2)^{-3/2}D_\mu\zeta_I]$ to
\eqref{eq:pencil}. Use $H^1\times H^2\to (L^2)^2$.
The first-order conormal maps $H^1$ boundary data to $L^2$
by the flat strip estimate and elliptic regularity on the smooth
flattened strips (equivalently interpolate the trace estimates
$H^{1/2}\to H^{-1/2}$ and $H^{3/2}\to H^{1/2}$).
The same complementary inverse is bounded on these spaces by its
Fourier symbol. The added term respects translation and reflection.
Mean regularization by $W$ in \Cref{lem:count} preserves its
analyticity since the added entry has no speed pole. Thus the
divided determinant again has the two separated double clusters
and two real simple speeds. Their contour discriminants have the
same parity and the same expansions as in \Cref{cor:two-test}
with coefficients at this tension. Equivalently define
$q_{\rm sp}(\tau)=-2\partial_xD_{\rm c}/p(\tau)$,
$\chi(\tau)=\partial_xD_{\rm i}$ and
$\eta(\tau)=\partial_yD_{\rm i}$ at the origin;
$\partial_yD_{\rm c}=p(\tau)^2$ follows from the flat dispersion.

Continuity of these four numbers at zero does not require a
uniform inverse on all harmonics. To see this, differentiate the
reduced determinant at the flat wave on fixed circles about the
gravity centers. The two power sums, their derivatives in $x,y$,
and the division by $\mu^2$ require only finitely many Taylor
coefficients in $s,\mu$. In the steady Taylor equations the term
of degree $j$ in $s$ has Fourier support $|n|\le j$: induction
uses multiplication of lower-order terms, differentiation, and
flat harmonic extension, which preserves Fourier modes. The
scalar bifurcation equation for each branch coefficient can
require one further Taylor order; it still involves only finitely
many harmonics. In the spectral inverse, differentiation inserts
a coefficient of degree $j$ between flat inverses and shifts a mode
by at most $j$; $\mu$-derivatives of flat multipliers preserve modes.
The contour calculation thus samples a fixed finite set. Its flat complementary inverses,
steady scalar divisor and contour determinant stay separated from zero on this finite set as
$\tau\to0$, by their gravity limits. The contour integrals therefore converge and both
strict signs persist. The positive $y$ derivatives and implicit zeros give the exact common
open band and its leading width.

Finally let $v_-<v_+$ be the two roots of the surface diagonal
$C_+(v+a_s)^2-\gamma_+(v+a_s)-g$. They bracket $-a_s$ and converge
to it at large $k$. At either root $P_\tau=-K^2<0$ for all large $k$:
neither equals $-a_s$, and equality with $-a_+$ would require
$C_+(a_s-a_+)^2-\gamma_+(a_s-a_+)-g=0$, impossible eventually.
At $-a_s$ the surface entry is $-g$, the coupling vanishes and
the interface entry is $-\tau k^2+O(k)$, so $P_\tau>0$.
At both speed infinities the quartic is positive by the positive
leading kinetic determinant. Four successive sign changes give four
simple real roots. Conversely choose one fixed large, finite $k$
at which the gravity reference has a nonreal root in \Cref{unit:2}.
A small contour disjoint from the real axis retains that root
under a sufficiently small change of tension and reference, also
for nearby wave numbers. This distinguishes eventual short-wave
stability from stability at every frequency.
\end{proof}

\begin{lemma}
\label{th:inertia-obstruction}
Fix the endpoints, depths, densities and vorticities of a finite
exterior collision of \Cref{th:shear-cut}. At these fixed endpoints
allow any $\tau>0$ satisfying $m_y-\tau H_I^2>0$, so the two middle
mean speeds split into distinct real speeds for small $k>0$.
Here $H_I$ is the interface component of the unit kernel vector.
If all four flat frequencies are real at every $k>0$, then
$a_s\ne a_+$ and there is a unique possible tension, determined by
\begin{align}
 (a_s-a_+)^2\bigl[k_d\coth(k_d d_+)-1/d_+\bigr]&=g,
 \nonumber\\
 \tau k_d^2&=r^{-1}\bigl[
 k_d\coth(k_d d_-)(a_--a_+)^2-\gamma_-(a_--a_+)-(1-r)g\bigr].
 \label{eq:exceptional-tension}
\end{align}
In this formula $g=1$ in carrier units. Moreover all-frequency neutrality requires $a_s<a_+$.
Thus throughout $0<\theta\le1$, including the families in
\Cref{th:gain,th:eight-crossings} at sufficiently large $D$,
every such positive tension leaves an open interval of unstable wave
numbers between the stable long and short waves. For $\theta>1$
the same conclusion holds whenever
\eqref{eq:exceptional-tension} fails. The exceptional equality is
a necessary condition for stability.
\end{lemma}
\begin{proof}
Suppose the four roots of $P_\tau(k,v)$ are real for every $k>0$. In nondecreasing order,
$v_1,\ldots,v_4$ are continuous through multiple roots. The quartic has positive leading
coefficient since $C_+^2-S_+^2=k^2$ and $C_+C_->0$. Factoring it at $v_m=(v_2+v_3)/2$ gives
$\det M_\tau(k,v_m)\ge0$.
For small $k$ the two simple outer roots remain separated and the two
middle roots split by the strict sign assumption and $m_2<0$.
At their midpoint the determinant is positive, and the trace
is positive by continuity from the positive complementary eigenvalue
at the exterior collision. The matrix there is positive definite.
For large $k$ the four sign intervals in the preceding proof place
$-a_s$ strictly between $v_2$ and $v_3$. At that speed the matrix
is negative definite, and its determinant has no zeros in the open middle interval. Hence it
is negative definite at $v_m$ for large $k$.

By continuity the trace must vanish at some intermediate $k$.
A real symmetric two by two matrix with zero trace and nonnegative
determinant is the zero matrix. The vanishing off-diagonal forces
$v_m=-a_s$ or $-a_+$, since $k\csch(kd_+)>0$. At $-a_s$ the
surface entry is $-g$. At $-a_+$ the two diagonal equations are
exactly \eqref{eq:exceptional-tension}, using
$\gamma_+=(a_s-a_+)/d_+$. For nonzero upper shear the first
left-hand side increases strictly from zero to infinity, since
$\sinh(2q)>2q$ for $q>0$. Hence it fixes $k_d$ and the second
row fixes the sole candidate tension. For zero upper shear the
first equation is impossible.

Suppose $\Delta=a_s-a_+>0$.
At $v=-a_+$ the upper-layer part of $\partial_v M_\tau$ is
\[
 \Delta\begin{pmatrix}
 2C_+-1/d_+&-S_+\\ -S_+&1/d_+
 \end{pmatrix}.
\]
Its determinant times $d_+^2/\Delta^2$ is
$q^2-(q\coth q-1)^2>0$ with $q=kd_+$:
$0<q\coth q-1<q$ follows from $q>\tanh q$ and $e^{2q}>1+2q$.
Its diagonals are positive. The lower layer adds
$[2C_-(a_--a_+)-\gamma_-]/r>0$ to the last diagonal.
Indeed, the exterior speed geometry gives $a_b>a_+$ and $a_->a_+$;
thus $\gamma_-=(a_--a_b)/d_-<(a_--a_+)/d_-$.
Consequently $\partial_v M_\tau$ is positive definite.
At a zero matrix its determinant as a function of $v$ then
has an exactly double zero with positive quadratic coefficient.
But $v_m$ can be a root only when $v_2=v_3$; at an exactly double
middle root the coefficient is negative, by the quartic factorization
and the strict separation from $v_1,v_4$. This contradiction excludes
$\Delta>0$. Failure of the necessary conditions
gives a nonreal conjugate pair at some $k$; a contour disjoint
from the real axis preserves a nonreal root on an open interval.
Small and sufficiently large positive $k$ have already been excluded.
\end{proof}

For upper speed ratios greater than one, a finite-depth region excludes the exceptional case
of \Cref{th:inertia-obstruction} even for unbounded positive lower shear.

The next result gives the exclusion near the density boundary.

\begin{corollary}
\label{th:tension-edge}
Fix $\theta>1$ and $D\coth D>3+\theta$. Use the density-edge
quantities $m_g,r_g,\epsilon_0,k_g$ of \eqref{eq:fixed-shear-limit}.
For each fixed $a>-4k_g$, for $m>m_g$ sufficiently close to $m_g$
and every admissible $\epsilon_0^2\Gamma\ge a$, every positive
tension with real nondegenerate long-wave splitting admits an open interval of unstable finite wave numbers. More precisely, in common
units let $\tau_d$ denote the tension specified in
\eqref{eq:exceptional-tension} and $\tau_L=m_y/H_I^2$ the long-wave
threshold. Uniformly in the stated region,
\[
 \tau_d/\tau_L\ \ge\ c/\epsilon_0 .
\]
The assertion concerns the flat spectrum at fixed endpoints.
\end{corollary}
\begin{proof}
Use upper-depth units with unit gravity, scaling physical tension by $\rho_+ g d_+^2$. Write
$Y=b-c$, $\epsilon=b-c_+$, and $l=\epsilon-Y$ at the maximum. Since $A_0<A<A_1$ and $A_1\to
A_0$, $(A,B,b,c)\to(A_0,B_0,c_0,c_0)$ uniformly. Here $b-B$ stays away from zero and
$0<\epsilon\le\epsilon_0$.
The first row of \eqref{eq:exceptional-tension} selects a wave number
bounded above and away from zero since $B_0-A_0>0$.
We write $u=1/d$ and $w=(U-1)/(U-1+r)$, where
$U=(c-A)(c-B)$; then $U-1=l(2c_+-A-B+l)\asymp l$.
The unit mean kernel has $H_I/H_S=(U-1)/U\asymp l$.
From \eqref{eq:my-double},
$\tau_L\le C(l^{-2}+dY^2)$.
The second candidate equation, $k\coth(kd)\ge u$, and
$\Gamma=uY-1/(Yw)$ give
\[
 r k_d^2\tau_d\ge (b-B)(b-B-Y)u+(b-B)/(Yw)-(1-r).
\]
In particular $\tau_d\ge c u$ for small $\epsilon_0$ whenever
$u\to\infty$.

For $a\le\epsilon_0^2\Gamma\le0$ (if nonempty), the compact
subinterval of $(-4k_g,\infty)$ in \eqref{eq:fixed-shear-profile}
gives $u\asymp\epsilon_0^{-3}$, $\epsilon\asymp\epsilon_0$ and
$l\asymp\epsilon_0$. Uniformity follows by passing to a convergent
subsequence of the scaled shear and using the unique interior
maximizer. Thus $u l^2\gtrsim1/\epsilon_0$.

For $\Gamma\ge0$ the bound is uniform in $\Gamma$.
Since $w\asymp l$, the inequality $uY\ge1/(Yw)$ implies
$u\ge c/(Y^2l)$. If $l\ge c_1Y$, this gives
$u l^2\ge c c_1/Y$. If $l<c_1Y$, differentiate $1/(Yw)$ at the
maximizer, using $U_Y=-(2c-A-B)$, to obtain
\[
 u l^2=\frac{r(2c-A-B)l^2}{Y(U-1)^2}
       -\frac{l^2}{Y^2}\left(1+\frac{r}{U-1}\right).
\]
The first term is at least $c_2/Y$, and the second has magnitude
at most $C l/Y^2$. Choose $c_1<c_2/(2C)$. This gives
$u l^2\gtrsim1/Y\ge1/\epsilon_0$ also in this case.
In particular $d\to0$ uniformly, hence $\tau_L\le C l^{-2}$.
The ratio bound follows. The long-wave sign requires
$\tau<\tau_L$, while neutrality at every wave number requires
$\tau=\tau_d$. Apply \Cref{th:inertia-obstruction}.
\end{proof}

Away from the density edge, take a compact set of finite admissible exterior references at
$\theta=1$ in the interior of the shear ray. In a neighborhood extending to $\theta>1$,
every $0<\tau<\tau_L$ leaves an open interval of unstable flat wave numbers. Indeed, with
$\delta=a_+-a_s\downarrow0$, the first equation in \eqref{eq:exceptional-tension} gives
$k_d=g/\delta^2+O(1)$ uniformly, since the depths stay away from zero and $\coth(k_d d_+)-1$
decays exponentially. The second equation gives
\[
 \tau_d=\frac{(a_--a_+)^2}{r g}\,\delta^2+O(\delta^4).
\]
The interfacial slip is nonzero at each limiting gravity reference. At a finite wave number
with a nonreal gravity root (\Cref{unit:2}), a disk about that root disjoint from the real
axis retains a root under small changes of the flat data and tension. Subsequence
compactness excludes the candidate as the compact set is approached.
\Cref{th:inertia-obstruction} excludes all other tensions. Continuity gives an open
instability interval in wave number.

The flat data give a scalar test for the exceptional candidate. Put $s_\pm(k)=\sinh(kd_\pm)$
and form
\[
 L(k,v)=s_+(k)^2 s_-(k)P_\tau(k,v),\qquad
 R(k)=\operatorname{Res}_v(L,\partial_v L).
\]
For $k>0$ the multiplier and the leading quartic coefficient are positive. The surface
diagonal has two real zeros. The coupling vanishes at most at one, since $-a_s$ is never a
zero. Thus the determinant is negative at some real speed. It tends to $+\infty$ in both
directions, giving at least two distinct real roots. The resultant has the discriminant sign
since $(-1)^{4\cdot3/2}=1$. Four simple real roots give positive sign, and two real roots
with a conjugate pair give negative sign. A multiple root and at least two distinct real
roots force all four roots to be real, counting multiplicity. Hence the unstable wave
numbers are exactly $\{k>0:R(k)<0\}$.

Each coefficient of $L$ is a sum of $k^j\exp(k(i d_++l d_-))$ with $0\le j\le3$, $|i|\le2$,
$|l|\le1$. The multiplier clears the two upper and one lower denominators in \eqref{eq:P},
and curvature has degree two in $k$. The $7\times7$ Sylvester determinant has $j\le21$,
$|i|\le14$, $|l|\le7$. Combine equal exponents. By the short-wave sign proof in
\Cref{th:capillary-persistence}, $R$ is nonzero at sufficiently large $k$ for each fixed
positive tension. The Rolle recursion of \Cref{prop:finite-shear-sign} determines its
finitely many positive zeros. All-frequency neutrality is equivalent to nonnegative sign at
one point of each complementary interval.

\subsection{Two growing modes from an all-wave-number neutral current}
\label{sec:neutral-current}
Use the upper depth and corresponding gravity-wave speed as units. Put $c=-V$,
$C_j=k\coth(kj)$ for strip heights $j=1,d$, and $S_1=k\csch k$. For dimensional interfacial
tension $\sigma$, set $T=\sigma/(\rho_-g d_+^2)$, equal to $r$ times the upper-density
normalization. The lower vorticity is zero. With $A,B=\theta A,b=(B^2+2(1-r))^{1/2}$, scale
the interface row and column to obtain the real symmetric matrix with the same determinant
roots:
\begin{equation}\label{eq:neutral-matrix}
 \mathcal M=\begin{pmatrix}
 F &-\sqrt r\, S_1(A-c)(B-c)\\
 -\sqrt r\, S_1(A-c)(B-c)&J+r[C_1(B-c)^2+(A-B)(B-c)]
 \end{pmatrix}.\end{equation}
Here the two scalar factors are
\[
 \begin{aligned}
 F&=C_1(c-A)^2+(A-B)(c-A)-1,\\
 J&=C_d(b-c)^2-(1-r)-Tk^2 .
 \end{aligned}
\]

The proof of \Cref{th:neutral-two} uses the normalization in
\eqref{eq:neutral-matrix}.
\begin{proof}
Put $e=\sqrt r$, $U=(c-A)(c-B)$, and let $c_+$ be the larger root of $U=1$. At $r=0$ set
$A_0=(D\coth D-1+\theta)^{-1/2}$. At $\theta=1$ and $D\ge8$, $y_0=b-c_+>0$ at $A=A_0$ since
$\sqrt{2+A_0^2}>1+A_0$ is equivalent to $A_0<1/2$. The inequality persists near $\theta=1$.
Allow $A$ to vary near $A_0$. With zero lower vorticity the exterior collision maximizes
$d=(b-c)^2(U-1)/(U-1+r)$ and satisfies
$2(U-1)(U-1+r)=r U'(b-c)$. Put $c=c_++ew$ and
$u_1=2c_+-A-B$. After division by $e^2$ the left side is
$2w(u_1+ew)[w(u_1+ew)+e]$. The positive limiting root
$w_0=\sqrt{(b-c_+)/(2u_1)}$ is simple. The implicit construction
of $w$ and the formula for $d$ are analytic in $e,A$ through zero
after cancelling the common $e$ in the quotient. At zero
$d_0=(b-c_+)^2$. For positive $e$ this is the exterior maximum
of \Cref{prop:fixed-depth-bound}.

Write $\delta=B-A>0$. For every nearby $A$ prescribe
\begin{equation}\label{eq:neutral-tune}
 \delta^2(C_1(k_d)-1)=1,\qquad
 T=\frac{C_d(k_d)(b-B)^2-(1-r)}{k_d^2}.
\end{equation}
Here $C_j(k)$ denotes the multiplier just defined. These equations
make the entire matrix vanish at $(k_d,B)$. At $e=0$, as
$\theta\downarrow1$, $k_d\sim\delta^{-2}$ and
$T\sim(b-B)^2/k_d>0$, since $d_0$ remains bounded below at fixed $D$.
At $k=D,c=0$, $J$ is positive in this limit since $D b^2>1$.
At $e=0$ the surface Schur entry is $F(D,0)$, with simple zero
$A_0$ and derivative $2A_0(D\coth D-1+\theta)>0$. Thus the
capillary carrier selects $A=A_0+O(r)$ analytically in $e$ at
each fixed $\theta>1$ sufficiently near one. Its interface
diagonal is positive and the off-diagonal in the original variables
is negative, so the carrier is in phase. The same carrier selection
works with $r,d$ independent near $(0,d_0)$ by using
\eqref{eq:neutral-tune} at that $d$.

At $r=0$ the determinant factors as $FJ$. The larger upper speed
and the smaller lower speed are
\[
 S(k)=A+\frac{\delta+\sqrt{\delta^2+4C_1}}{2C_1},
 \qquad L(k)=b-\sqrt{(1+Tk^2)/C_d}.
\]
The other upper speed is smaller than $A$; the other lower speed
is greater than $b$. The function $S$ decreases strictly from
$c_+$ and $b>S$. Define $j(k)=\{C_d(k)(b-S(k))^2-1\}/k^2$. It has a strictly positive limit at zero: the numerator vanishes
there by $d_0=(b-c_+)^2$, and both $C_d$ and $b-S$ have positive
derivative in $k^2$ at zero. The numerator increases on $k>0$.
On each fixed compact $k$ interval $j$ is bounded below by a
positive constant uniformly for $\theta$ near one, including one.
For large $k$ the explicit square root gives
$S=A+O(k^{-1/2})$, $S'=O(k^{-3/2})$, while
$C_d=k+O(k e^{-2kd})$, $C_d'=1+O((1+k)e^{-2kd})$.
Hence $j'=-(b-A)^2/k^2+O(k^{-5/2})$ uniformly in these
$\theta$. It is strictly decreasing on a common tail. Since
$T=j(k_d)\to0$ and $k_d\to\infty$, one has $L>S$ on $(0,k_d)$
and $L<S$ on $(k_d,\infty)$, with a transverse crossing at $k_d$.
Indeed, the sign of $L-S$ is the sign of $j-T$. This also shows
that the derivative of $L-S$ in $k^2$ at zero is strictly positive
for the limiting data under consideration.

Near $k=0$ isolate the middle two roots of the rescaled determinant
on a fixed speed circle. Their squared half-difference $D_m$ and
all its fixed derivatives in $y=k^2$ are continuous down to $e=0$
by the contour power sums. At $e=0$ it is $(L-S)^2/4$, so
$\partial_y^2D_m(0)>0$. At positive $e$, $D_m(0)=0$ by construction
and $\partial_yD_m(0)>0$: the gravity coefficient $m_y$ in
\eqref{eq:my-double} is bounded below by a positive constant
from the surface term, whereas $H_I^2/r$ remains bounded by
$H_I/H_S=(U-1)/U=O(e)$. These bounds can be chosen uniformly
for $\theta$ near one and $e$ small at fixed $D$ by the stationary
equation. The capillary subtraction is $T H_I^2/r$, and $T$ can
first be made as small as required. Since $m_2<0$, this proves
the derivative sign. Taylor's formula with positive second
derivative now gives $D_m>0$ on a fixed punctured neighborhood
of zero for all sufficiently small $e$ at this $\theta$. The
outer roots stay simple and real.

On a circle enclosing the two middle roots near $k_d$ repeat the
argument in $k$. At $e=0$ their squared splitting has positive
second derivative by transversality. At positive $e$ the splitting
and its first $k$ derivative vanish at the moving $k_d$.
Indeed, the matrix vanishes at $(k_d,B)$, so its determinant and its
$k$ derivative vanish there; the complementary factor is nonzero.
The positive second derivative persists locally. Thus the only
coincidence in this neighborhood occurs at $k_d$ and its boundary
kernel has dimension two.
On compact subintervals of $0<k<k_d$ away from these neighborhoods
the four limiting roots are simple and ordered. On compact
subintervals above $k_d$, take a speed strictly between $S$ and
the larger of $L$ and the smaller upper root. Both diagonal entries
are negative there at $e=0$. Negative definiteness persists on a
finite cover. For sufficiently large $k$ it holds at $c=A$,
uniformly as $e\to0$ at fixed $\theta>1$: the surface diagonal
is $-1$, the coupling vanishes and the lower diagonal is
$-Tk^2+O(k+1)$ with $T$ bounded below.
At each fixed $k$ the matrix is positive definite at both speed
infinities by its positive definite leading kinetic coefficient.
If it is negative definite in between, both ordered matrix
eigenvalues must cross zero on each side. Two simultaneous crossings
would require a zero matrix, possible only at $(k_d,B)$ by the two
diagonal equations. Degree four gives precisely four simple roots.
Together these arguments cover every $k>0$. Uniqueness of the tuning
uses the median-speed argument in \Cref{th:inertia-obstruction};
that argument depends only on the exterior mean collision and the
flat symbols, irrespective of the carrier selection.

The same argument answers the fixed-endpoint question posed after
\Cref{th:inertia-obstruction} for the original gravity-selected
references as well. Select the stationary carrier using $T=0$ at
$k=D,c=0$, then impose \eqref{eq:neutral-tune} for the flat spectral
test at those endpoints. This second selection again has
$A=A_0+O(r)$ since $D b^2\coth(Dd)>1$ at the limit. The collision,
ordering and compactness arguments are unchanged. For the periodic
waves below we use the first selection, for which the carrier itself
is stationary at the tuned tension.

At $e=0$ take $\theta>1$ outside the stationary resonances
$J(nD,0)=0$, $n\ge2$. For each $n$ this is a discrete set on a
small interval above one: the function is analytic there and its
limit at one is strictly positive. Also $F(nD,0)>0$ for $n\ge2$.
Thus arbitrarily small positive $\theta-1$ are available. For
each fixed such $\theta$ the high-harmonic interface diagonal is
$-T(nD)^2+O(nD)$ uniformly at small $e$. Only finitely many low
harmonics then need continuity to preserve nonresonance. In steady
and spectral equations multiply the original interface row by $r$
(without scaling the displacement). At $r=0$ the lower pressure
depends only on its own interface and head; its nonconstant
linear blocks are $J$. The zero steady block at fixed
$\kappa_{\rm B}$ has nonzero determinant after the same multiplication
by the formula $r k_u k_l>0$ interpreted at the limit.
The fixed-flux carrier derivative tends to the derivative of the
rigid surface entry, strictly positive by
$\mathcal D F=(2D\coth D-1)AB+B^2+A^2(D\csch D)^2$ in upper-depth
units. Here the lower entry is nonzero and the feedback into the
carrier Schur entry is $O(r)$ also after one flat derivative.
The construction of \Cref{th:capillary-persistence} therefore
gives the exact branch and its separated spectral factors.
At $r=0$ the carrier group speed is separated from the mean
collision: at $\theta=1$ its positive $c$ coordinate is strictly
between the two upper mean speeds (the upper intrinsic group speed
is positive and smaller than the shallow-water speed), and the
larger lower mean speed lies above $c_+$. This persists near one.

To determine the internal sign, vary $r,d$ independently and retain
the selected carrier. Use carrier units and write $x=s^2$. At $r=0$
the lower fluid is flat at the running head. Indeed $b^2/d>1$ in
upper-depth units gives local uniqueness at fixed flux and head, and
the nonconstant stationary blocks are invertible. The linearized
system is triangular. With zero lower displacement its upper block
is the rigid-bed wave. Denote the simple mean speeds in the upper
and lower blocks by $C_s(x,d)$ and $C_l(x,d)$ in the positive $c$
coordinate. The latter is the lower endpoint speed minus the square
root of the lower depth. Both depend analytically on $x$. The lower
block is invertible at the carrier group speed, so the focusing
product tends to its positive rigid value for $D$ large and
$\theta$ near one (\Cref{cor:finite-focus}).

For fixed nonresonant $D,\theta$, retain both means and both first
harmonics on a single contour about the mean collision, multiplying
the interface row by $r$. The complementary inverse is uniformly
bounded down to $r=0$. At high harmonics the diagonal entries have
orders $n$ and $-Tn^2$ with exponentially small coupling, and at low
harmonics nonresonance gives invertibility. Translation and reflection
give divisibility by $\mu^2$, which extends to $r=0$ by analyticity.
Hence the contour power sums in \Cref{lem:count} are analytic in
$r,d$ through the collision. At $r=0$, triangularity gives the exact
squared splitting $(C_l-C_s)^2/4$. Its $x$ derivative at fixed $d$
therefore approximates the Euler derivative with error $O(r)$,
locally uniformly near $d_0$. It follows that

\begin{equation}\label{eq:neutral-sign}
 \chi=\tfrac12(C_l-C_s)(\partial_x C_l-\partial_x C_s)+O(r)
 \quad\text{at }x=0,\ d=d(e),
\end{equation}
where both speeds on the right are evaluated at zero density ratio.
Their gap is $2\sqrt D\,w_0 e+O(r)>0$:
expanding $\sqrt d=(b-c)\sqrt{(U-1)/(U-1+r)}$ gives the two
contributions $w_0$ and $(b-c_+)/(2u_1w_0)=w_0$.
Replacing $A,b$ by their zero-density values introduces an $O(r)$ error.

Evaluate the drift first at $r=0$, $\theta=1$. Only finitely many
harmonics enter these Taylor coefficients. Their divisors remain
nonzero as $T\to0$, and no nonconstant lower harmonic is forced.
Thus the drift extends continuously to this limit even though the
stationary nonresonance condition at positive tension is imposed
only on the selected ratios. In carrier units let $a=\sqrt{\tanh D}$,
$b_p=\sqrt{a^2+2D}$ and $h=(b_p-a-\sqrt D)^2$. The flat speeds
are $a+\sqrt D$ and $b_p-\sqrt h$. The rigid upper problem at the
running head is precisely the one in
\Cref{th:gravity-sign-exclusion,prop:gravity-critical-test}. Its
steady projection gives $L_0=1/2+O(D^{-1})$, and its shape correction
to the upper mean speed is $O(1)$, by the proof of
\eqref{eq:rigid-critical-ratio}. The lower fluid contributes only
its flat drift.

The fixed-flux identities give
$\mathcal D a=a$, $\mathcal D D=-D$,
$\mathcal D b_p=(a^2-D)/b_p$ and
$\mathcal D h=-h\mathcal D b_p/b_p$. Consequently
\begin{align*}
 \partial_x(C_l-C_s)
 &=L_0\left[\left(1+\frac{\sqrt h}{2b_p}\right)
       \frac{a^2-D}{b_p}-a+\frac{\sqrt D}{2}\right]+O(1),\\
 \frac{\partial_x(C_l-C_s)}{\sqrt D}
 &=-\frac{3(\sqrt2-1)}8+O(D^{-1/2}).
\end{align*}
The last evaluation uses $b_p/\sqrt D\to\sqrt2$.
Thus for every sufficiently large finite $D$ the drift is strictly
negative. Continuity of the finite jets preserves the sign for
$\theta>1$ sufficiently near one and $d$ near $d_0$.
By \eqref{eq:neutral-sign}, $\chi<0$ for sufficiently small $r>0$ on the tuned branch. Both
discriminants have negative amplitude derivatives and positive $\mu^2$ derivatives. Their
first positive zeros give the common cutoff by \Cref{cor:two-test}.
\end{proof}

\begin{corollary}
\label{cor:neutral-width}
Use the references and upper ratios of \Cref{th:neutral-two}.
With $y_\infty=\sqrt2-1$, their first surface cosine amplitude $s$ in
carrier units satisfies the iterated law
\[
 \lim_{D\to\infty}\lim_{\theta\downarrow1}\lim_{r\downarrow0}
 \lim_{s\to0} D^2\frac{b_{\rm both}(s)^2}{s^2}
   =\frac{9 y_\infty}{4(1+y_\infty^5)}.
\]
The limit in $\theta$ is taken through the nonresonant ratios in \Cref{th:neutral-two}. On these references sufficiently far along the indicated
successive choices the internal cutoff is the smaller one.
\end{corollary}
\begin{proof}
In upper-depth units put $y=k^2$. At the same $d(e)$, the rescaled flat determinant and
fixed contour give $(L-S)^2/4$ for the squared splitting up to $O(r)$, also after a $y$
derivative. As above, $L(0)-S(0)=2e w_0+O(r)$. Since $k=D|\mu|$ and squared physical speed
is $D$ times squared upper-depth speed, $\eta=D^3e w_0(L_y-S_y)+O(r)$ at fixed $D,\theta$,
with $L_y-S_y$ evaluated at the limiting reference.
By \eqref{eq:neutral-sign},
$\chi=\sqrt D\, e w_0\,\partial_x(C_l-C_s)+O(r)$.
As $\theta\downarrow1$, $T\to0$ and
$S_y(0)=-1/6$, $L_y(0)=d_0^{5/2}/6$ in the limit, by the
small-argument series of $\tanh$. As $D\to\infty$,
$\sqrt{d_0}\to y_\infty$ and the physical drift divided by
$\sqrt D$ tends to $-3y_\infty/8$. The carrier squared cutoff
in units of $s^2$ tends to $8$ by the one-fluid rigid limit
($p\to-1/8$, $q_{\rm sp}\to-2$ in the normalization of
\Cref{cor:finite-focus}). The internal squared cutoff is
$-\chi/\eta$ in the same amplitude limit. Taking their minimum
proves the formula in the stated order.
\end{proof}

\begin{theorem}
\label{th:neutral-detachment}
Fix $D,\theta$ as in \Cref{th:neutral-two}, sufficiently far along
their successive choices. Let $e=\sqrt r$, put
$X=s^2/e$, $Y=\mu^2/e$, and take speeds in carrier units.
At the limiting $d_0,r=0$ write
\[
 P=\partial_x(C_l-C_s)<0,\qquad
 Q=D^{5/2}\partial_{k^2}(L-S)(0)>0,\qquad G=2\sqrt D\,w_0>0 .
\]
In the bounded $(X,Y)$ range the internal squared speed splitting
obeys, uniformly with two derivatives,
\begin{equation}\label{eq:neutral-detached-profile}
 e^{-2}D_{\rm i}(eX,eY)=
 \tfrac14(PX+QY)(2G+PX+QY)+O(e).
\end{equation}
For each sufficiently small $r>0$ the exact internal speed splitting at zero Floquet exponent returns to neutrality at
\[
 s_{\rm ret}^2=\frac{2G}{-P}\sqrt r+O(r).
\]
For $X$ in a compact neighborhood of $2G/(-P)$ the two exact edges
in signed $Y$ coordinates are
\[
 Y_-=(-2G-PX)/Q+O(e),\qquad Y_+=-PX/Q+O(e).
\]
On the physical half-line the internal mode grows between these
edges. Below the return amplitude this band issues from $\mu=0$.
Above it the lower edge is strictly positive. At the transition
the lower edge is zero, and the growth for small nonzero $\mu$ is
quadratic in $|\mu|$ at this fixed $r$. The carrier grows throughout
the internal band in this neighborhood. Hence after detachment there
is one growing mode at arbitrarily small nonzero exponents and two
at exponents strictly inside the detached band.
\end{theorem}
\begin{figure}[!htbp]
\centering
\begin{tikzpicture}[x=3.2cm,y=1.45cm,>=Stealth,font=\small]
 \fill[curvegreen!14] (0,0)--(2.15,2.15)--(2.15,1.15)--(1,0)--cycle;
 \draw[curvegreen,thick] (0,0)--(2.15,2.15);
 \draw[curvegreen,thick] (1,0)--(2.15,1.15);
 \draw[black!45,dashed] (1,0)--(1,1);
 \draw[->] (0,0)--(2.4,0) node[right] {$u$};
 \draw[->] (0,0)--(0,2.38) node[above] {$v$};
 \node[below] at (0,0) {$0$};
 \node[below] at (1,0) {$1$};
 \node[rotate=24,above] at (.79,.79) {$v=u$};
 \node[rotate=24,below] at (1.76,.76) {$v=u-1$};
 \node[rotate=24,font=\footnotesize] at (1.48,.98) {internal growth};
\end{tikzpicture}
\caption{Internal band near detachment, in $u=-PX/(2G)$ and $v=QY/(2G)$. The limiting
squared splitting is $G^2(v-u)(1+v-u)$. The band reaches the zero-exponent axis up to $u=1$.
For $u>1$ its lower edge lies above the axis.}
\label{fig:neutral-detach}
\end{figure}
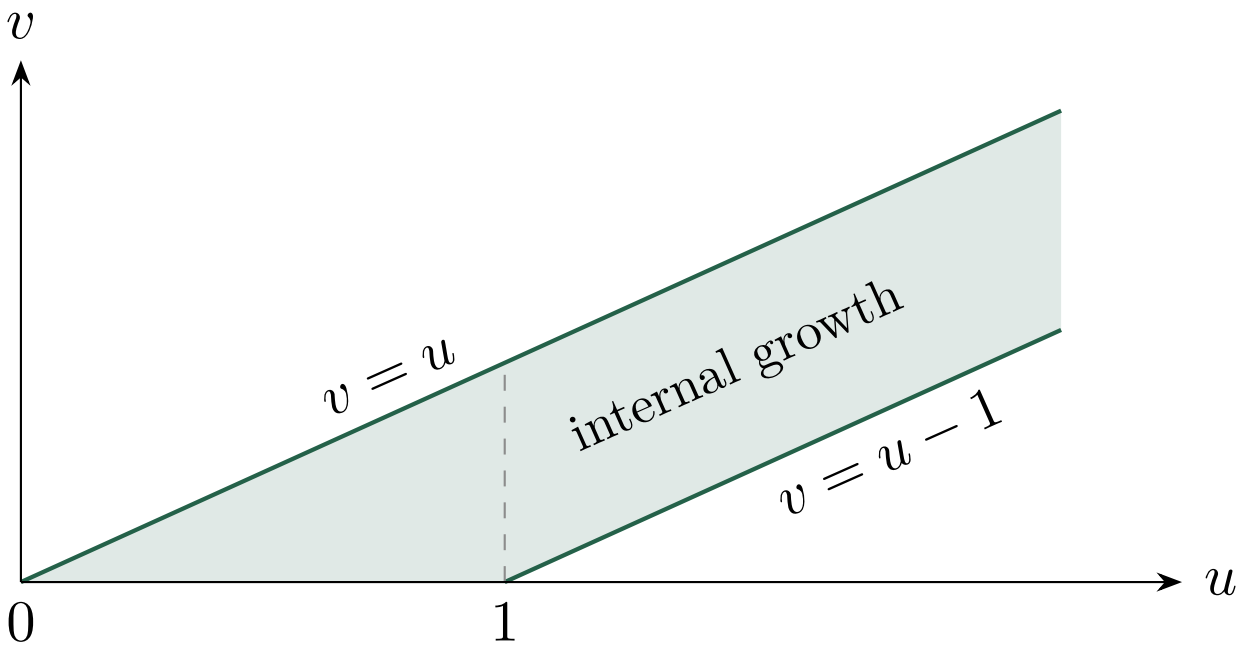
\FloatBarrier
The limiting band is shown in \Cref{fig:neutral-detach}.

\begin{proof}
In the auxiliary zero-density family each block has a simple mean speed near the common
speed. Let $g(x,y;d)$ be their analytic difference, now with $y=\mu^2$ in carrier units. By
\eqref{eq:neutral-sign}, $g(0,0;d(e))=Ge+O(e^2)$. Its derivatives at $d_0$ are $P,Q$, with
the factor $D^{5/2}$ in $Q$ converting speed and squared wavenumber. The same two-root
contour gives $D_{\rm i}=g^2/4+rR(x,y,r,d)$, with $R$ analytic on a fixed neighborhood for
these nonresonant $D,\theta$.
Subtract its value at $x=y=0$ at the same $d(e),r$; the left
side there is exactly zero. Taylor expansion at $x=eX,y=eY$
gives \eqref{eq:neutral-detached-profile}. The expansion is analytic
in $e$ after the indicated division: all Taylor terms of lower
degree cancel in the subtraction. On bounded sets Cauchy estimates
therefore give the same accuracy for the derivatives.

At $Y=0$ the limiting polynomial has a simple zero at $X=-2G/P$.
Its $X$ derivative there is $-GP/2>0$, and its $Y$ derivative is
$-GQ/2<0$. The two distinct simple $Y$ zeros continue analytically,
with the lower one increasing through zero as $X$ increases.
Strict convexity in $y$ persists in a fixed neighborhood since
$\partial_y^2 D_{\rm i}\to Q^2/2$ at the origin. Thus there are
no other edges there. At the exact return
$D_{\rm i}(x,y)=\partial_yD_{\rm i}(x,0)y+O(y^2)$ with strictly
negative derivative, giving the quadratic temporal growth by
$\sigma_{\rm i}=|\mu|\sqrt{-D_{\rm i}}$. At $Y=0$ the original
zero at $X=0$ is exact, and strict convexity in $x$ likewise follows
from $P^2/2>0$. In particular the positive return is locally unique.

The carrier squared edge divided by $e$ tends to
$X q_{\rm sp}(0)/(2p(0))$ uniformly on the specified compact
$X$ interval. This follows from its simple zero in $y$ and
analyticity with respect to the auxiliary parameters.
By the limits in \Cref{cor:neutral-width}, $-P/Q$ is strictly
smaller than this rigid carrier edge coefficient at our fixed
$D,\theta$. This strict margin places the upper internal edge
inside the carrier band for all sufficiently small $r$. The remaining two simple mean speeds are real, which completes the count.
\end{proof}

\begin{proposition}
\label{prop:neutral-detune}
Fix a sufficiently small positive density ratio as in
\Cref{th:neutral-two} and keep its flat endpoints and depths fixed.
Change $T$ by $z$. For small $z\ne0$ exactly one open interval
of positive flat wave numbers is unstable. Its endpoints are
$k_d+v_1 z+O(z^2)$ and $k_d+v_2 z+O(z^2)$, reordered if necessary,
where the two real slopes are distinct. The width of this interval is $|v_1-v_2|\,|z|+O(z^2)$.
\end{proposition}
\begin{proof}
Put $X=c-B$ and $Y=k-k_d$ at the crossing. The linear part of \eqref{eq:neutral-matrix} is
\[
 \begin{pmatrix}
 aX+b_1Y & nX\\ nX & fX+h_1Y-k_d^2z
 \end{pmatrix}.
\]
Here the coefficients are the $c,k$ partial derivatives of the
respective entries at the crossing. In particular $a>0$ at the
larger surface root, $b_1=C_1'(k_d)(B-A)^2>0$,
$n\ne0$ since $r>0$ and $B>A$, and $f<0$ by continuity from
$-2C_d(k_d)(b-B)<0$ at $r=0$. Put $p_0=af-n^2<0$.
With $j=h_1Y-k_d^2z$, the discriminant of this leading quadratic
determinant in $X$ is $(aj-fb_1Y)^2+4n^2 b_1Yj$. It equals $a^2(j-u_+ b_1Y)(j-u_- b_1Y)$ with
$u_\pm=(af-2n^2\pm2|n|\sqrt{-p_0})/a^2$. For the exact squared
splitting its quadratic term is this expression divided by
$4p_0^2$: factor the determinant by the two-root monic quadratic,
whose nonvanishing complementary factor at zero is $p_0$.
The positive curvature in $k$ proved above gives
$(h_1-u_+b_1)(h_1-u_-b_1)>0$. Set $Y=zv$ and divide the exact
splitting by $z^2$. Its two simple limiting zeros
$v_{1,2}=k_d^2/(h_1-u_\pm b_1)$ continue analytically.
Strict positive curvature makes the splitting negative precisely
between them locally. Elsewhere all flat speeds remain real: near
zero the strict initial $k^2$ slope at this fixed $r$ persists
(the flat mean collision is independent of $T$); on the remaining
compact intervals use simple-root separation, and for all sufficiently large wave numbers use negative definiteness at $c=A$. This proves the global
count and the width.
\end{proof}

\appendix
\section{Harmonic coefficients of the boundary equations}\label{app:coefficients}
We use the traces and period averages of \Cref{unit:4} to compute the harmonic coefficients and the off-diagonal entry in \eqref{eq:off}.

For the Bernoulli projections in \Cref{unit:5}, the quadratic terms
use $\cos^2\theta=(1+\cos2\theta)/2$ and
$\sin^2\theta=(1-\cos2\theta)/2$. Their second harmonic in the
kinetic energy is $J_j$ from \eqref{eq:stress}; the displaced trace
contributes the term $U_je_jf_j/2$ in \eqref{eq:second}. At cubic
order, the products of first- and second-harmonic velocities have
first cosine coefficients $L_j U_{22,j}/2$ and $f_j W_{22,j}/2$,
using the product-to-sum identities. The constant horizontal velocity
correction contributes $L_j U_{20,j}$, as in \eqref{eq:cubic}.

For the boundary variations of \Cref{unit:9}, the displayed $T_n$
and $N_j$ come from the continued multiplier and the upward conormal,
respectively. The graph term $G=-1-u(uZ')'$ contributes $U^2z_1$ at
first order. At second order its shift by two is
$4U^2z_2+3Uu_1z_1$: the two linear placements of the velocity
variation contribute $2Uu_1z_1$ and $Uu_1z_1$, respectively.
These are the graph terms in the formulas for $B_1$ and $B_2$.

\phantomsection

\end{document}